\documentclass[11pt,a4paper]{article}
\usepackage[margin=25mm]{geometry}
\usepackage[T1]{fontenc}
\usepackage{lmodern,microtype}
\usepackage{amsmath,amssymb,amsthm,mathtools,mathrsfs,enumitem,xcolor,hyperref,booktabs,graphicx,array}
\usepackage{tikz,pgfplots}
\usepackage{float}
\usetikzlibrary{arrows.meta,calc}
\pgfplotsset{compat=1.18}
\tikzset{
  meltoutline/.style={draw=black, line width=0.9pt},
  meltaux/.style={draw=black!60, line width=0.7pt, densely dashed},
  meltfill/.style={draw=black, line width=0.9pt, fill=black!10},
  meltheavy/.style={draw=black, line width=1.0pt},
  meltlabel/.style={font=\small}
}
\hypersetup{colorlinks=true,linkcolor=blue!55!black,citecolor=blue!55!black,urlcolor=blue!55!black,
  pdftitle={Melting Bodies in Convex Geometry: Rigidity, Approximation, lp Geometry, and Comparisons with Floating Bodies},
  pdfauthor={Joscha Prochno},
  pdfsubject={2020 Mathematics Subject Classification: 52A40; 52A38, 52A22, 31B15},
  pdfkeywords={melting bodies, floating bodies, Stefan problem, intersection bodies, Newtonian capacity, rigidity, random polytopes, lp balls, stability}}
\newtheorem{theorem}{Theorem}[section]
\newtheorem{proposition}[theorem]{Proposition}
\newtheorem{lemma}[theorem]{Lemma}
\newtheorem{corollary}[theorem]{Corollary}
\theoremstyle{definition}
\newtheorem{definition}[theorem]{Definition}
\theoremstyle{remark}
\newtheorem{remark}[theorem]{Remark}
\newtheorem{problem}[theorem]{Problem}
\newtheorem{conjecture}[theorem]{Conjecture}
\newcommand{\R}{\mathbb R}
\newcommand{\Sph}{\mathbb S}
\newcommand{\Capacity}{\operatorname{Cap}}
\newcommand{\conv}{\operatorname{conv}}
\newcommand{\supp}{\operatorname{supp}}

\newcommand{\TV}{\operatorname{TV}}
\newcommand{\KL}{D_{\mathrm{KL}}}

\newcommand{\dd}{\,\mathrm d}

\newcommand{\as}{\operatorname{as}}
\newcommand{\BM}{d_{\mathrm{BM}}}
\newcommand{\rad}{\operatorname{rad}}
\newcommand{\PiHi}{\Pi_{\ge3}}
\newcommand{\PiLo}{\Pi_{\le2}}

\numberwithin{equation}{section} 
\newcommand{\Qform}{\mathcal Q}
\begin{document}
\begin{center}
{\Large\bfseries Melting Bodies in Convex Geometry}\\[5pt]
{\large Rigidity, approximation, $\ell_p$ geometry, and\\[2pt]
comparisons with floating bodies}\\[8pt]
Joscha Prochno\\[4pt]
\vspace{1em}
\begin{center}
\emph{Dedicated to the memory of Jan Pr\"u{\ss}}
\end{center}
\vspace{1em}
\end{center}

\begin{abstract}
We introduce affinely covariant capacitary melting bodies motivated by
quasistationary melting as described by a Stefan problem. In volume-one
isotropic position, we radially contract the boundary using the fixed initial
density of Newtonian equilibrium probability relative to cone probability, then
convexify. Initial floating-body matching is governed by the discrepancy between
equilibrium probability and normalized affine-area probability. Near ellipsoids,
we prove rigidity, uniform nonlinear $H^2$ stability and sharp Hausdorff bounds.
We construct smooth positively curved bodies approaching the cube with vanishing
approximation deficit, ruling out global Banach--Mazur stability for that
deficit. For every convex body $K\subset\mathbb R^n$, $n\ge3$, melting volume is
log-convex and at least $e^{-nt}|K|$ for $t\ge0$, with equality at positive time
exactly for ellipsoids. One positive-time volume observation controls the
preceding trajectory and gives global shape stability. For centrally symmetric
$C^{1,\beta}$ bodies, $0<\beta<1$, normalized terminal matching with floating
bodies characterizes ellipsoids. For $\ell_p$ balls, $1<p<\infty$, we give
explicit affine-area sampling laws, comparisons with floating bodies in
coordinate directions and expected missing-volume asymptotics for random
polytopes from equilibrium and affine-area sampling. The ratio of the two
expected losses tends to the approximation penalty. Its two-sided quadratic
expansion at $p=2$ has cubic remainder despite the failure of $C^2$ convergence.
After exponential rescaling, the melting bodies of the cube converge to the
crosspolytope, and those of the crosspolytope to a scaled cube.
\end{abstract}
 
\noindent\textbf{2020 Mathematics Subject Classification.}
Primary 52A40; Secondary 52A38, 52A22, 31B15.

\noindent\textbf{Keywords.}
Melting bodies, floating bodies, Stefan problem, Newtonian equilibrium probability,
affine surface area, ellipsoid rigidity, random polytopes, $\ell_p$ balls.

\begingroup
\small\setlength{\baselineskip}{11pt}
\setlength{\parskip}{0pt}
\setcounter{tocdepth}{2}
\tableofcontents
\endgroup

\section{Introduction}\label{sec:introduction}

We use Newtonian equilibrium probability to define a novel family of
contracting convex bodies and study how the initial boundary data
determine volume, shape and approximation properties. The motivation comes from the quasistationary one-phase Stefan problem
\cite{Stefan1891,PruessSimonett2016}. In its classical formulation
without surface tension, the temperature field in the liquid
surrounding the solid satisfies Laplace's equation at each fixed
time, i.e., it is harmonic in the spatial variables. The inward
normal speed of the interface is proportional to the heat flux
into the solid \cite[Sec.~2]{MorrowKingMoroneyMcCue2019}. When the interface is held
at the melting temperature and the temperature at infinity is a
larger constant, the heat-flux density is proportional to the density
of the Newtonian equilibrium charge of the solid. Normalizing this
charge to total mass one gives Newtonian equilibrium probability.

Let $K\subset\R^n$, $n\ge3$, be a convex body in isotropic position.
Recall that this means that $|K|=1$, the centroid of $K$ is at the origin,
and there exists a constant $L_K>0$ such that
\[
\int_K\langle x,\theta\rangle^2\,dx=L_K^2
\qquad\text{for all }\theta\in\Sph^{n-1}.
\]
The constant $L_K$ is called the isotropic constant of $K$. Every convex
body has an invertible affine image in isotropic position, unique up to
orthogonal transformations. We choose this position because Newtonian
equilibrium probability transforms by pushforward under orthogonal
transformations, but this transformation rule does not hold for general
affine maps. Isotropic position thus
allows us to define the construction directly on $K$ and subsequently
extend it to arbitrary convex bodies by affine covariance. Writing $B_p^n$ for the unit ball of $\ell_p^n$, we denote its
volume-one dilation by
\[
 \mathbb D_p^n=|B_p^n|^{-1/n}B_p^n,\qquad 1\le p\le\infty.
\]
In particular, $\mathbb D_2^n=\omega_n^{-1/n}B_2^n$ is the Euclidean
ball of volume one, where $\omega_n=|B_2^n|$.

Let $\mu_K$ denote the Newtonian equilibrium
probability measure on $\partial K$, i.e., the unique minimizer of
\[
\int_{\partial K}\int_{\partial K}
\frac{1}{\lVert x-y \rVert_2^{\,n-2}}\,d\mu(x)\,d\mu(y)
\]
over all Borel probability measures $\mu$ on $\partial K$.
Here $\lVert\cdot\rVert_2$ denotes the Euclidean norm, and the integrand
is understood to be $+\infty$ when $x=y$. The minimum is finite,
since normalized surface measure on the Lipschitz boundary $\partial K$
has finite Newtonian energy.
Let $\nu_K$ denote the cone probability measure on $\partial K$
with vertex at the origin. The measures $\mu_K$ and $\nu_K$ are mutually
absolutely continuous, as recalled in Section~\ref{sec:equilibrium}.
By the Radon--Nikodym theorem and mutual absolute continuity,
we may choose a Radon--Nikodym density
\[
f_K\colon\partial K\longrightarrow(0,\infty),\qquad
f_K=\frac{d\mu_K}{d\nu_K}.
\]
For each $t\ge0$, we consider the map
\[
T_{K,t}\colon \partial K\longrightarrow K,
\qquad
x\longmapsto e^{-tf_K(x)}x,
\]
which contracts boundary points radially toward the origin.
We transport $\nu_K$ under this map and take the convex hull
of the origin together with the support of the resulting
probability measure.
This defines the \emph{capacitary melting body}
$\mathcal M_t(K)$. More precisely,
\[
\mathcal M_t(K)
:=
\operatorname{conv}\!\left(
\{0\}\cup
\operatorname{supp}\bigl((T_{K,t})_\#\nu_K\bigr)
\right),
\qquad t\ge0.
\]
Here $(T_{K,t})_\#\nu_K$ denotes the image probability measure
of $\nu_K$ under $T_{K,t}$, defined by
\[
\bigl((T_{K,t})_\#\nu_K\bigr)(A)
=
\nu_K\bigl(T_{K,t}^{-1}(A)\bigr)
\]
for every Borel set $A\subset K$. The symbols
$\operatorname{supp}$ and $\operatorname{conv}$ denote the
closed support and the convex hull, respectively.
Changes to $f_K$ on $\nu_K$-null sets do not affect the pushforward
measure and hence leave the construction unchanged; see
Definition~\ref{def:frozen-melting} below.
Theorem~\ref{thm:global} proves existence, affine covariance,
Hausdorff continuity in time, and strict decrease of volume
for every convex body.

The density $f_K$ is determined by the initial isotropic body $K$
and is kept fixed for all $t\ge0$. If $K$ has a smooth boundary
with strictly positive Gauss curvature, then, after rescaling
time by a positive constant depending on $K$, the initial inward
normal speed agrees with that of the quasistationary Stefan
evolution starting from $K$
(see Proposition~\ref{prop:stefan}). In a quasistationary Stefan
evolution, the harmonic temperature field is recomputed on
the exterior of the evolving solid at each time, and the
normal speed is determined by the resulting heat flux.
In general, the operators $\mathcal M_t$ do not form a semigroup.

The normalization also has a role in the local analysis: centering and
covariance normalization fix the affine degrees of freedom to first
order, while the remaining spherical harmonics describe perturbations
transverse to ellipsoids. Freezing the density allows us to compare
different observations of the same initial boundary measure: its relation
to curvature at the initial time, its effect on volume at positive times,
and the geometry of its slowest-contracting boundary points.

Translations, orthogonal transformations, and uniform dilations
carry the Newtonian equilibrium probability measure of a convex
body to the equilibrium probability measure of the transformed
body. This transformation rule does not hold for general
invertible affine maps. The choice of isotropic position ensures
that the isotropic representatives of affinely equivalent
convex bodies differ only by an orthogonal transformation.
Such a transformation carries both equilibrium and cone
probability measures to the corresponding measures of the
transformed body. The radial contraction and the convex-hull
operation also commute with orthogonal transformations.
For an arbitrary convex body $H$, choose an invertible affine map
$S:\R^n\to\R^n$ such that $S(H)$ is isotropic and define
\[
\mathcal M_t(H):=S^{-1}\bigl(\mathcal M_t(S(H))\bigr).
\]
The orthogonal covariance just described makes this definition independent
of the choice of $S$. It also proves affine covariance. In particular,
for a body with centroid zero and scalar covariance, the direct radial
construction agrees with $\mathcal M_t$ without imposing volume one,
since the required normalization is just a uniform dilation.

Our comparison of capacitary melting bodies with floating
bodies connects the geometric theory of capacity with affine
surface area and ellipsoid characterizations. The geometric
theory of capacity includes Borell's capacitary
Brunn--Minkowski inequality \cite{Borell1983}, its equality
theory \cite{CaffarelliJerisonLieb1996}, and Jerison's
Minkowski problem for electrostatic capacity \cite{Jerison}.
The floating body $K_\delta$ is the intersection of all
closed halfspaces whose complementary caps in $K$ have
volume at most $\delta$. Its small-cap volume loss recovers
affine surface area \cite{SchuettWerner1990}; homothety
questions led to ellipsoid characterizations under the
regularity and cap-size hypotheses of
\cite{SchuettWerner1994,Stancu2006,WernerYe2011}.

Floating bodies also connect to approximation by polytopes.
Economic cap coverings relate wet parts to random polytopes
sampled from volume \cite{BaranyLarman1988}, and floating
bodies enter polyhedral approximation \cite{Schuett1991}.
For random polytopes sampled from volume, the rescaled
expected missing-volume limit is governed by affine surface
area. This limit was established first for $C^3$ bodies
with positive curvature \cite[Theorem~1]{Barany1992}, and
then for arbitrary convex bodies \cite{Schuett1994}.
Boundary sampling has a different exponent and coefficient
\cite{Reitzner2002,SchuettWerner2000,SchuettWerner2003,BoroFodorHug2013},
related to the surface bodies of \cite{SchuettWerner2004}.
These results provide the approximation framework used below.

Boundary sampling asks how the choice of a probability on the boundary
affects approximation by the convex hull of finitely many independent
points. Normalized affine surface area minimizes the leading expected
volume error in the classical smooth setting
\cite{SchuettWerner2003}. For the present construction, the natural
comparison is with equilibrium probability: its density comes from a
global exterior harmonic problem, whereas the affine-area density is
determined by local curvature. Comparing these two laws therefore
measures how well sampling from the initial capacitary measure
approximates the body, and gives a concrete approximation meaning to the
discrepancy that also governs initial melting--floating matching.

The connections between melting, floating bodies, and
approximation are expressed through two comparisons of
probability measures that organize our results. Equality
of equilibrium and cone probability governs melting volume
and admits a global ellipsoid classification. Equality of
equilibrium and normalized affine surface-area probability
governs initial floating--melting matching and optimal
boundary sampling; its general exact classification remains
open. The probabilities and their transported versions are
collected in Section~\ref{sec:equilibrium}.

The local stability theorem and the global obstruction below also have
a formulation independent of the contraction. They ask whether agreement
between Newtonian equilibrium probability and normalized affine surface
area determines the shape, and whether approximate agreement controls it
quantitatively. Near ellipsoids this is answered by a uniform nonlinear
stability theorem. On the full smooth class, the normalized curvature
measure can degenerate while its discrepancy from equilibrium probability
tends to zero. This contrast is the principal link between the
potential-theoretic and affine-geometric parts of the paper.

\paragraph{Main contributions.}
The following subsections of this introduction present our
main results. We begin by introducing a defect that measures
the discrepancy between equilibrium and normalized affine
surface-area probabilities. We present a uniform nonlinear
$H^2$ stability theorem near ellipsoids and a sequence of
smooth positively curved bodies converging to the cube
that rules out unrestricted global stability for this
defect. We then turn to global volume laws and show how
a single volume observation at a positive time controls
the preceding melting trajectory and the shape of the
initial body. Next, we compare melting bodies with
floating bodies, both initially and in their terminal
behavior. Finally, we study the $\ell_p$ family, including
the rescaled terminal shapes of the cube and the
crosspolytope and a two-sided expansion of the defect
at $p=2$, despite the failure of $C^2$ convergence of
the radial functions. For every $1<p<\infty$, we also establish
the expected missing-volume asymptotics for equilibrium sampling
and for sampling directly from normalized affine surface area.
Their ratio gives the approximation penalty a probabilistic
interpretation throughout this family.

\subsection*{Local stability and its global limitation}

For an isotropic $C^2_+$ body $K$, i.e., a body with $C^2$ boundary
and strictly positive Gauss curvature, let $\kappa_K(x)$ denote
the Gauss curvature at $x\in\partial K$ and let $dS$ denote
the surface measure on $\partial K$. The affine surface area of $K$
is given by
\[
\as(K):=\int_{\partial K}\kappa_K(x)^{1/(n+1)}\,dS(x).
\]
We denote by $\alpha_K$ the normalized affine surface-area
probability measure on $\partial K$, given by
\[
d\alpha_K(x)
=\frac{\kappa_K(x)^{1/(n+1)}}{\as(K)}\,dS(x).
\]
This is the classical optimal law for
boundary random approximation \cite{SchuettWerner2003,BoroFodorHug2013}.
Equilibrium sampling incurs the relative penalty
\[
 \mathscr R(K)
 =\int_{\partial K}
   \left(\frac{d\alpha_K}{d\mu_K}\right)^{(n+1)/(n-1)}d\mu_K
 \ge1.
\]
The same integral governs equilibrium surface floating. These are
applications of the established boundary approximation and surface-body
coefficients to the capacitary measure.

For the same number of independent boundary points, $\mathscr R(K)$ is
the limiting ratio of the expected missing volumes under equilibrium
and affine-area sampling (Corollary~\ref{cor:random-approx}). Hence
$\mathscr R(K)-1$ is the relative excess of the leading volume error
caused by choosing the equilibrium law.

Set $D(K)=\mathscr R(K)-1$. To use the unit ball as the reference
in the local calculations, put $K^\flat=K/(\sqrt{n+2}\,L_K)$.
This is just a dilation of the isotropic body, and its covariance is
that of $B_2^n$. Fix $0<\alpha<1$. For $\rho_{K^\flat}=1+h$ in a
fixed sufficiently small $C^{2,\alpha}$ neighborhood of the ball,
Theorem~\ref{thm:coercivity} gives the uniform estimate
\begin{equation}\label{eq:intro-coercivity}
 c\|h\|_{H^2(\Sph^{n-1})}^2
 \le D(K)
 \le C\|h\|_{H^2(\Sph^{n-1})}^2.
\end{equation}
The proof controls the nonlinear capacitary flux remainder on a fixed
exterior domain; exact centroid and covariance identities remove the
affine null modes. The resulting sharp local Hausdorff bounds have
orders $D^{1/2}$ in dimensions three and four,
$(D\log(e/D))^{1/2}$ in dimension five, and
$D^{(2+\alpha)/(n-1+2\alpha)}$ in higher dimensions
(Theorem~\ref{thm:sharp-modulus}).

The distinction between the $C^{2,\alpha}$ neighborhood and the $H^2$
norm in \eqref{eq:intro-coercivity} is essential. The need to control a
Taylor remainder in the norm of coercivity is a central issue in
quantitative shape optimization; see Dambrine--Lamboley
\cite{DambrineLamboley2019}. Here the curvature term leads to an $H^2$
quadratic form. We prove a remainder bounded by
$C\lVert h\rVert_{C^{2,\alpha}}\lVert h\rVert_{H^2}^2$, which is
uniform over the stated neighborhood. The capacitary ingredient is
isolated in Lemma~\ref{lem:flux-mixed-remainder}; the theorem follows by
combining it with the curvature expansion and the exact moment identities.

This local control has a global limitation.
Theorem~\ref{thm:initial-obstruction} constructs smooth positively
curved isotropic bodies $K_k$ with all cube
symmetries, such that
\begin{equation}\label{eq:intro-cube-obstruction}
 K_k\longrightarrow\mathbb D_\infty^n=[-1/2,1/2]^n,\qquad
 0<D(K_k)\longrightarrow0,\qquad
 \BM(K_k,B_2^n)\longrightarrow\sqrt n.
\end{equation}
Here $\BM$ is the affine Banach--Mazur distance defined in
Subsection~\ref{sec:snapshot-stability}. The construction prescribes the
leading affine-area density on bent cube facets and controls the effect
of smoothing their seams. Thus small $D$ alone cannot control the
shape globally. The defects remain strictly positive, so this sequence
does not settle the exact equality problem.

Lemma~\ref{lem:facet-density-realization} isolates the local realization
step: a Monge--Amp\`ere equation prescribes a positive smooth density as
the affine-area density of a slightly bent facet, up to its common
scaling factor. Passing from this local identity to a closed body requires
separate control of the rounding regions. Cube symmetry is used in that
global construction and makes the final isotropic normalization a scalar
dilation. The vanishing defect is therefore a consequence of a prescribed
distribution of curvature, beyond the vanishing of the total affine
surface area at a polytopal limit.

A local approximation consequence is given by
Theorem~\ref{thm:local-normalized-maximum}. For sampling from the
equilibrium probability of the isotropic body, ellipsoids locally maximize the leading
relative missing-volume coefficient among bodies in the above
normalized neighborhood. The identity
$\widehat\Psi=(1+D)(1-\Delta_{\mathrm{AI}})^{1/(n-1)}$ separates the
sampling penalty from the affine isoperimetric deficit
$\Delta_{\mathrm{AI}}$. A spectral comparison shows that the latter
dominates locally. The loss from the ellipsoidal coefficient is
comparable to both deficits, with optimal limiting constants. This is
an asymptotic random-polytope statement; no uniform finite-sample
threshold is asserted near ellipsoids.

\subsection*{Global volume laws and geometric stability}

The volume-one ball melts by $\mathcal M_t(\mathbb D_2^n)=e^{-t}\mathbb D_2^n$. For every
isotropic convex body $K$, Theorem~\ref{thm:actual-volume} gives
\begin{equation}\label{eq:intro-volume-law}
 |\mathcal M_t(K)|\ge e^{-nt}\qquad(t\ge0),
\end{equation}
with equality at one positive time exactly for $K=\mathbb D_2^n$. By affine
covariance this gives $|\mathcal M_t(K)|\ge e^{-nt}|K|$ for arbitrary
convex bodies, with equality exactly for ellipsoids at positive time.
For isotropic $K$, melting volume and its normalized value
$e^{nt}|\mathcal M_t(K)|$ are log-convex in time. The proof applies
Saroglou's exponential-vertex theorem
\cite[Theorem~6.2]{Saroglou2016} to finite approximations of the
essential-support construction. The lower bound and equality case
follow from Jensen's inequality and the classical inverse-Newton
characterization of ellipsoids.

For isotropic $K$, define the finite-time volume excess
\[
 \Delta_t(K)=e^{nt}|\mathcal M_t(K)|-1.
\]
Log-convexity gives
$\Delta_s(K)\le(1+\Delta_T(K))^{s/T}-1$ for $0\le s\le T$.
Theorem~\ref{thm:actual-volume-TV} also bounds the normalized symmetric
difference between $\mathcal M_s(K)$ and $e^{-s}K$ by this
single volume observation. Its measure estimate is
\[
 \TV(\mu_K,\nu_K)\le\frac{\sqrt{2\Delta_T(K)}}{nT}.
\]
Compactness and weak continuity of the two probabilities then yield a
dimension-only modulus $\varpi_n(s)\to0$ as $s\downarrow0$ such that
\begin{equation}\label{eq:intro-global-volume-stability}
 d_H(K,\mathbb D_2^n)
 \le\varpi_n\!\left(\frac{\sqrt{2\Delta_T(K)}}{nT}\right).
\end{equation}
This modulus is nonexplicit and requires no boundary regularity or
symmetry (Theorem~\ref{thm:actual-volume-shape-modulus}). In particular,
the sequence in \eqref{eq:intro-cube-obstruction} satisfies
$\liminf_k\Delta_T(K_k)>0$ for every fixed $T>0$
(Corollary~\ref{cor:cube-finite-time-separation}). Finite-time volume
therefore detects the degeneration missed by the initial defect.

A single centered homothetic melting snapshot forces an ellipsoid
under strict convexity and a continuous positive density
(Theorem~\ref{thm:floating-homothety}). With common inner and outer
radii, a uniform radial $C^{2,\alpha}$ bound and a positive lower bound
on principal curvatures, Theorem~\ref{thm:snapshot-power} gives power
estimates from a snapshot discrepancy or its volume excess, uniformly
on compact positive time intervals. No initial closeness to an
ellipsoid is needed, and these powers are not asserted optimal.
The normalized logarithmic volume-decay rate is
$\operatorname*{ess\,inf}f_K$ for every isotropic convex body, without an
assumption on the dimension of the minimizing set
(Theorem~\ref{thm:actual-decay-rate}).

\subsection*{Initial and terminal comparisons with floating bodies}

On an isotropic $C^2_+$ body, the leading floating displacement is proportional to
$\kappa_K^{1/(n+1)}$, and the melting displacement to the equilibrium density $p_K$. Matching the leading volume losses
gives
\begin{equation}\label{eq:intro-initial}
 \lim_{\delta\downarrow0}\delta^{-2/(n+1)}
 d_H\!\left(K_\delta,\mathcal M_{t_K(\delta)}(K)\right)
 =b_n\as(K)\|p_K-p_K^{\rm aff}\|_\infty,
 \qquad
 t_K(\delta)=\frac{b_n\as(K)}{n}\delta^{2/(n+1)}.
\end{equation}
The same limit holds with exact volume matching
(Theorem~\ref{thm:matching} and Corollary~\ref{cor:equal-volumes}).
Here $p_K^{\rm aff}$ is the density of $\alpha_K$, and $p_K$ is the
surface density of $\mu_K$. The discrepancy vanishes exactly when
$\mu_K=\alpha_K$. The corresponding formula for arbitrary bodies uses
the equilibrium probability transported from isotropic position.
Theorem~\ref{thm:local} proves rigidity near the normalized ball; the
global question remains open:
\begin{problem}[Global initial-speed rigidity]\label{prob:global-initial}
Let $n\ge3$ and let $K\subset\R^n$ be an isotropic $C^2_+$
convex body. If
\[
 q_K(x)^{n+1}=c\,\kappa_K(x)\quad(x\in\partial K)
\]
for some constant $c>0$, must $K=\mathbb D_2^n$?
\end{problem}
Here $q_K$ is the exterior capacitary flux. The equilibrium--cone
identity in Lemma~\ref{lem:rigidity} relates flux to the support factor
and forces a quadratic interior potential. The curvature relation
above does not supply that Euler-type identity. The overdetermined
equation in \cite{CrastaFragala2024} also has a different homogeneity.
Dimension two uses logarithmic capacity and is outside the present
construction.

Terminal matching gives a global characterization under central
symmetry. Let $K=-K$ (not necessarily isotropic) be $C^{1,\beta}$, $0<\beta<1$, let $g_K$ be the
frozen density transported from isotropic position to $\partial K$, and set
\[
 m_K=\min g_K,\qquad Q_K=\conv\{x\in\partial K:g_K(x)=m_K\}.
\]
Then $e^{m_Kt}\mathcal M_t(K)\to Q_K$ as $t\to\infty$. As
$\delta\uparrow|K|/2$, the corresponding floating profile is the polar
intersection body $W_K=(IK)^\circ$, as in Berck's isoperimetrix limit
\cite{BerckIsoperimetrix}. We give the cap-volume proof with the
normalization used here. Busemann's theorem \cite{Busemann1949},
together with $C^1$ regularity of the central section function, makes
$W_K$ strictly convex. Equality of the limiting shapes then forces
constant frozen density and hence an ellipsoid.

For the unique cap level $\delta_K(t)$ satisfying
$|K_{\delta_K(t)}|=|\mathcal M_t(K)|$, this yields
\begin{equation}\label{eq:intro-terminal}
 \lim_{t\to\infty}
 \frac{d_H(\mathcal M_t(K),K_{\delta_K(t)})}
 {|\mathcal M_t(K)|^{1/n}}=0
 \quad\Longleftrightarrow\quad K\text{ is an ellipsoid}.
\end{equation}
For a nonellipsoid the limit is positive and finite if $Q_K$ has
interior, and infinite otherwise
(Theorem~\ref{thm:terminal-rigidity} and
Corollary~\ref{cor:terminal-volume-matching}). The comparison uses fixed
coordinates and scalar normalization about the symmetry center.
The terminal discrepancy need not be continuous even at the ball
(Proposition~\ref{prop:terminal-near-ball}).

\subsection*{The $\ell_p$ family}

The bodies $B_p^n$ connect the crosspolytope, the Euclidean ball and
the cube. Their signed permutation symmetries make passage to isotropic position a uniform dilation. At the two nonsmooth endpoints,
Theorem~\ref{lp:thm:endpoint-duality} determines the terminal profiles
exactly:
\[
 Q_\infty=B_1^n,\qquad Q_1=n^{-1}B_\infty^n.
\]
A strict moving-plane comparison locates the capacitary flux minima at
the facet centers. This also complements Theorem~\ref{thm:facet}:
equilibrium surface floating preserves interior facet patches, whereas
melting moves every supporting facet inward immediately.

A separate argument is needed near $p=2$, since $B_p^n$ does not
converge to the ball in $C^2$. Using $C^{1,\beta}$ dependence of the
flux and integrable logarithmic curvature derivatives,
Proposition~\ref{lp:prop:quadratic-penalty} proves the two-sided expansion
\[
 \mathscr R_p-1=A_n(p-2)^2+O_n(|p-2|^3),\qquad A_n>0.
\]
The terminal melting rate has opposite-sign one-sided derivatives at
$p=2$ (Corollary~\ref{lp:cor:penalty-terminal-rate}).
Theorem~\ref{lp:thm:random} gives $\mathscr R_p$ a direct random-polytope
interpretation for every $1<p<\infty$. If $P_N^{\mu_p}$ and
$P_N^{\alpha_p}$ are the convex hulls of $N$ independent boundary
points sampled from equilibrium probability and normalized affine
surface-area probability on $B_p^n$, respectively, then
\[
 \lim_{N\to\infty}
 \frac{|B_p^n|-\mathbb E|P_N^{\mu_p}|}
      {|B_p^n|-\mathbb E|P_N^{\alpha_p}|}
 =\mathscr R_p.
\]
The same ratio holds on the volume-one body $\mathbb D_p^n$.
Thus the quadratic expansion describes the actual asymptotic
sampling penalty from both sides of $p=2$. The limit in $N$ is
taken for each fixed $p$.

The sampling theorem requires control near the coordinate sections:
for $1<p<2$ the inner-rolling-ball condition fails, while for $p>2$
the affine-area density vanishes there. Theorem~\ref{lp:sample:thm:all-p}
handles both cases, as well as the unbounded affine-area density for
$1<p<2$. Anisotropic boundary patches give an integrable bound for
the scaled radial loss, and an exact local comparison with a smooth
body identifies the classical coefficient. The argument applies
directly to the affine-area probability itself.

The proof of the quadratic expansion separates two kinds of regularity.
Lemma~\ref{lem:flux-c1beta-variation}
gives the flux variation for general radial perturbations admitting a
$C^{1,\beta}$ expansion. The $L^3$ expansion of the affine-area density
then uses the explicit product formula of the $\ell_p$ family. Thus the
argument identifies both the reusable potential-theoretic estimate and
the additional integrability supplied by this particular family.

For $1<p<\infty$, we use the known affine surface-area formula to
identify the sampling law: under normalized affine area,
$(|X_i|^p)_{i=1}^n$ has equal Dirichlet parameters
$(n+p-1)/(p(n+1))$. Equilibrium and affine-area probabilities coincide
exactly at $p=2$. Homothetic melting snapshots and terminal
synchronization also single out this value. Symmetry makes $Q_p$ full
dimensional, with inradius at least its circumradius divided by
$\sqrt n$. For $p\ne2$, this profile is not
strictly convex (Corollary~\ref{lp:cor:terminal-not-strictly-convex});
the endpoint identity therefore cannot extend as $Q_p=cB_{p^*}^n$.
The more specific axial--diagonal description remains a conjecture.

The axial floating recession has exponent $p/(n+p-1)$, while melting
recedes linearly in time. Under exact volume matching the time has
order $\delta^{2/(n+1)}$. This gives different signed axial
discrepancies on either side of $p=2$ and a divergent
$\delta^{2/(n+1)}$-rescaled Hausdorff discrepancy for $1<p<2$.
These statements concern the actual floating intersection and
convexified melt. The tailored sequence in
\eqref{eq:intro-cube-obstruction} is a separate construction and gives
no claim about $D(B_p^n)$ as $p\to\infty$.

\paragraph{Organization and conventions.}
Section~\ref{sec:equilibrium} gives the construction and the boundary
measure conventions; Section~\ref{sec:global-volume} proves the global
volume laws. Sections~\ref{sec:floating-tests} and \ref{sec:rigidity}
treat initial comparison, snapshots and terminal synchronization.
Section~\ref{sec:approximation} relates the measure to random
approximation and surface floating. The local theory and its normalized
approximation application occupy Section~\ref{sec:local-stability} and
Subsection~\ref{sec:normalized-local-application}; the global obstruction
and the $\ell_p$ family follow in Sections~\ref{sec:initial-obstruction}
and \ref{sec:lp}. The latter section includes the full boundary-sampling
proof for $1<p<\infty$ and the resulting two-sided probabilistic
interpretation of the expansion at $p=2$.

For the boundary-measure comparison, the local stability results in
Section~\ref{sec:local-stability} and the construction of the cubical
sequence in Section~\ref{sec:initial-obstruction} can be read after the
measure conventions in Section~\ref{sec:equilibrium} and the definition
of the approximation ratio in Section~\ref{sec:approximation}.
Their proofs do not use the positive-time volume and synchronization
results. The final finite-time separation corollary then connects the
construction to the volume theory. The schematic illustrations accompany the facet comparison in
Section~\ref{subsec:every-facet} and the $\ell_p$ models in
Section~\ref{sec:lp}.

Throughout, a convex body is compact, convex and has nonempty interior,
$n\ge3$, $B=B_2^n$, and $C^2_+$ means $C^2$ boundary with positive
Gauss curvature. We write $|K|$ for $n$-dimensional volume,
$\lVert x\rVert_2$ for the Euclidean norm and $\omega_d=|B_2^d|$.
The outer unit normal is $\mathbf n_K$, the surface element is
$dS=d\mathcal H^{n-1}$ and $\kappa_K$ denotes Gauss curvature.
The support function and Hausdorff distance are
\[
 h_K(u)=\max_{x\in K}\langle x,u\rangle,\qquad
 d_H(K,L)=\|h_K-h_L\|_{C(\Sph^{n-1})}.
\]
For $0\in\operatorname{int}K$, put
$\rho_K(u)=\max\{r\ge0:ru\in K\}$ and
$K^\circ=\{y:\langle x,y\rangle\le1\text{ for all }x\in K\}$.
When $K$ is strictly convex, $x_K(u)$ is its unique support point in
direction $u$. The centroid and covariance refer to uniform volume
probability:
\[
 b_K=\frac1{|K|}\int_Kx\dd x,\qquad
 \Sigma_K=\frac1{|K|}\int_K(x-b_K)(x-b_K)^T\dd x.
\]
For a measurable map $T$, $T_\#\mu(E)=\mu(T^{-1}E)$, and
$\supp\mu$ denotes the closed support. The cap parameter $\delta$
is an absolute volume. On the sphere,
$d\sigma=dS/|\Sph^{n-1}|$ is probability surface measure.
Generic positive constants may change from line to line, with their
indicated dependencies fixed. In local and perturbative statements,
$n$ is fixed; constants need not be dimension-uniform unless stated.
We use isotropic position with volume one whenever the argument calls
for affine normalization. General-coordinate statements and auxiliary
physical bodies do not require this normalization; the local calculations
use only an additional uniform dilation to the unit-ball scale.
\section{Equilibrium probability and frozen melting}\label{sec:equilibrium}

This section establishes the common setting for the later geometric
results. We specify the potential-theoretic conventions and define the
convexified frozen construction through an essential support, so that
it remains meaningful without smoothness assumptions. Existence,
affine covariance, continuity in time and the initial-velocity interpretation
are the foundational properties needed in subsequent sections.

\subsection{Potential-theoretic conventions}
Let $K\subset\R^n$ be a convex body, $n\ge3$. The Newton kernel and the (Dirichlet) capacity convention are
\[
\Gamma_n(x)=\frac{\lVert x\rVert_2^{2-n}}{(n-2)|\Sph^{n-1}|},\qquad
\Capacity(B_R^n)=n(n-2)\omega_n R^{n-2},\quad \omega_n=|B_2^n|.
\]
The formula for $\Gamma_n(x)$ is understood for $x\ne0$, with
$\Gamma_n(0)=+\infty$.
The capacitary potential $U_K$ is the continuous function equal to one
on $K$, harmonic in $\R^n\setminus K$, and tending to zero at infinity.
In the above convention,
$\Capacity(K)=\int_{\R^n\setminus K}\lVert \nabla U_K\rVert_2^2\dd x$.
Denote by $\mu_K$ the Newtonian equilibrium \emph{probability} of $K$.
We distinguish this probability from the unnormalized equilibrium charge of total
mass $\Capacity(K)$: their densities differ by exactly that factor.
Thus $q_K$ is a capacitary flux density, while
$q_K/\Capacity(K)$ is a probability density. The potential representation is
$U_K=\Capacity(K)\,\Gamma_n*\mu_K$; see \cite[Sec.~1]{Jerison}.
For smooth $K$ its positive capacitary flux density satisfies
\[
q_K(x)=-\partial_{\mathbf n_K}U_K(x),\qquad
\dd\mu_K(x)=\frac{q_K(x)}{\Capacity(K)}\dd S(x),\qquad
\int_{\partial K}q_K\dd S=\Capacity(K).
\]

\paragraph{The quasistationary Stefan motivation.}
Consider a solid at its melting temperature $T_m$, surrounded by liquid
whose temperature tends to $T_\infty>T_m$ at infinity. In the one-phase
model, heat conduction in the solid is omitted. Neglecting convection,
surface tension, and interfacial kinetics, the quasistationary
approximation replaces the exterior heat equation by a harmonic problem
\cite[Sec.~2]{MorrowKingMoroneyMcCue2019}. Its normalized temperature is
\[
 \Theta_K=\frac{T-T_m}{T_\infty-T_m}=1-U_K,\qquad
 \Delta\Theta_K=0\ \text{in }\R^n\setminus K,\qquad
 \Theta_K|_{\partial K}=0,\qquad \Theta_K\longrightarrow1
 \ \text{at infinity}.
\]
Here $\mathbf n_K$ points from the solid into the liquid, so
$\partial_{\mathbf n_K}\Theta_K=q_K>0$. The Fourier heat-flux vector
points into the solid. If $k>0$ is the thermal conductivity and
$\mathcal L>0$ the latent heat per unit volume, the interfacial energy
balance gives
\[
 \mathcal L V_{\mathbf n}=-k(T_\infty-T_m)q_K.
\]
After absorbing the positive thermal constants into time, the Stefan law
is $V_{\mathbf n}=-q_K$. In an evolving quasistationary problem, $K=K(\tau)$
and the harmonic field is recomputed for every current body.
The frozen construction below retains the initial equilibrium-to-cone
density; Proposition~\ref{prop:stefan} proves the exact connection of
its initial normal velocity with this law.

\paragraph{Cone probability.}
For $a\in\operatorname{int}K$, the cone probability (see also Schneider~\cite{Schneider}) is
\[
\dd\nu_{K,a}(x)=\frac{\langle x-a,\mathbf n_K(x)\rangle}{n|K|}\dd\mathcal H^{n-1}(x).
\]
The normal exists almost everywhere; the divergence theorem implies that $\nu_{K,a}$ has mass $1$.
Geometrically, cone measure is the law of the boundary point where a
uniformly chosen point on $K$ meets the ray issuing from $a$; more
precisely the uniform law decomposes into an independent radial
factor of density $nr^{n-1}\dd r$ and this boundary law.  This
simple observation is responsible for the factor $n$ in the first
melting-volume variation.

The complement of a convex body is a Lipschitz domain locally at its boundary.
The precise nonsmooth inputs are Dahlberg's mutual absolute-continuity
theorem for harmonic and surface measures on Lipschitz boundaries
\cite{Dahlberg}, and Jerison's treatment of the equilibrium measure
and capacitary boundary integrals on arbitrary convex domains
\cite[Proposition~1.5 and Theorem~1.7]{Jerison}. The equilibrium measure here is the
exterior harmonic measure at infinity, normalized to total mass one;
its almost-everywhere normal-flux density is $q_K/\Capacity(K)$.
These are boundary-measure statements, not claims that the flux is
continuous at edges or vertices.  By Dahlberg's theorem, $\mu_K$
and $\mathcal H^{n-1}|_{\partial K}$ are mutually absolutely continuous.
Hence $\mu_K$ and $\nu_{K,a}$ are mutually absolutely continuous.
By the Radon--Nikodym theorem and mutual absolute continuity, we may
choose a Radon--Nikodym density
\[
f_{K,a}\colon\partial K\longrightarrow(0,\infty),\qquad
f_{K,a}=\frac{\dd\mu_K}{\dd\nu_{K,a}},
\]
so that
\begin{equation}\label{eq:meanone}
\int_{\partial K}f_{K,a}\dd\nu_{K,a}=1.
\end{equation}

For an arbitrary convex body $K$, let $b_K$ and $\Sigma_K$ denote the
centroid and covariance matrix of uniform probability on $K$. The
following affine map gives the canonical isotropic representative of
volume one:
\begin{equation}\label{eq:J}
 S_K(x)=\frac{(\det\Sigma_K)^{1/(2n)}}{|K|^{1/n}}
             \Sigma_K^{-1/2}(x-b_K),\qquad K^{\rm iso}=S_K(K).
\end{equation}
Indeed $|K^{\rm iso}|=1$, $b_{K^{\rm iso}}=0$ and
$\Sigma_{K^{\rm iso}}=L_{K^{\rm iso}}^2I_n$, where
$L_{K^{\rm iso}}=(\det\Sigma_K)^{1/(2n)}/|K|^{1/n}$ and $I_n$ is the
$n\times n$ identity matrix. If $K$ is already isotropic, $S_K$ is the
identity. We use $K$ directly in isotropic position and the notation
$K^{\rm iso}$ only when an arbitrary original body is being considered.
For any convex body $K$ containing the origin in its interior, we
abbreviate $\nu_K=\nu_{K,0}$ and $f_K=f_{K,0}$.
The Radon--Nikodym densities above give, surface-almost everywhere,
\begin{equation}\label{eq:density}
f_K(x)=\frac{n|K|}{\Capacity(K)}\frac{q_K(x)}{\langle x,\mathbf n_K(x)\rangle}.
\end{equation}
For $C^{1,\beta}$ bodies the formula holds pointwise with the
continuous representatives supplied by Lemma~\ref{lem:continuous-flux}.
The radial parametrization preserves the spatial dependence of this
density even on a flat facet.

\paragraph{Boundary probabilities and normalization.}\label{par:boundary-probabilities}
For a $C^2_+$ body $K$ with $0\in\operatorname{int}K$, the three boundary
probabilities used below have the following densities with respect to
$dS$. Here $\as(K)=\int_{\partial K}\kappa_K^{1/(n+1)}\,dS$.
\begin{center}
\small
\renewcommand{\arraystretch}{1.18}
\begin{tabular}{>{\raggedright\arraybackslash}p{.13\textwidth}
                >{\raggedright\arraybackslash}p{.37\textwidth}
                >{\raggedright\arraybackslash}p{.39\textwidth}}
\toprule
Probability & Surface density & Role in the paper\\
\midrule
$\nu_K$ & $\langle x,\mathbf n_K(x)\rangle/(n|K|)$
 & Radial volume and the reference melting rate.\\
$\mu_K$ & $q_K/\Capacity(K)$
 & The frozen capacitary contraction.\\
$\alpha_K$ & $\kappa_K^{1/(n+1)}/\as(K)$
 & Initial floating velocity and optimal boundary sampling.\\
\bottomrule
\end{tabular}
\end{center}
The symbol $\mu_K$ always denotes physical equilibrium probability on
$K$. For isotropic $K$, it is also the probability used by the melting
construction. When an arbitrary original body is considered, we write
\[
 \widehat\mu_K=(S_K^{-1})_\#\mu_{K^{\rm iso}}.
\]
Thus $\widehat\mu_K=\mu_K$ whenever passage to isotropic position is a
similarity, whereas these measures generally differ. Normalized affine
surface area commutes with affine pushforward. Consequently the comparison
of $\widehat\mu_K$ with $\alpha_K$ is equivalent to that of $\mu_{K^{\rm iso}}$
with $\alpha_{K^{\rm iso}}$; the density transformation is recorded in
Section~\ref{sec:floating-tests}. Similarly, cone probability from the
centroid is preserved under affine transport. In isotropic position, the
comparison of $\mu_K$ and $\nu_K$ governs the global melting-volume laws.

\subsection{Equilibrium--cone rigidity}
The smooth-boundary form of the following classical characterization
is recorded by Ebenfelt--Khavinson--Shapiro
\cite[Proposition~4.10]{EbenfeltKhavinsonShapiro2002}. We include the
reduction to the inverse Newton theorem for arbitrary convex bodies,
as required by the construction below.

\begin{lemma}[Equality characterizes ellipsoids]\label{lem:rigidity}
If $J$ is a convex body with $0\in\operatorname{int}J$ and
$\mu_J=\nu_J$, then $J$ is an ellipsoid. If $J$ is isotropic, it is $\mathbb D_2^n$. If its covariance is a scalar multiple of $I_n$, it is a Euclidean ball.
\end{lemma}
\begin{proof}
Let $N_J(x)=\int_J\Gamma_n(x-y)\dd y$. By the divergence theorem, for $x\in\operatorname{int}J$,
\[
n|J|\int_{\partial J}\Gamma_n(x-y)\dd\nu_J(y)
=2N_J(x)-x\cdot\nabla N_J(x).
\]
To justify this identity at an interior point of a convex Lipschitz
body, apply the divergence theorem after excising a small ball about
$x$. Its extra boundary term tends to zero, and the Newton kernel
and its first derivatives are locally integrable.
The potential of the equilibrium probability is constant, $\int\Gamma_n(x-y)\dd\mu_J(y)=\Capacity(J)^{-1}$ in $J$. Equality of the measures therefore yields
\[
2N_J(x)-x\cdot\nabla N_J(x)=\frac{n|J|}{\Capacity(J)}.
\]
The Newton potential is real analytic in the interior and solves
$\Delta N_J=-1$.  Its homogeneous Taylor expansion at $0$ shows
that the Euler operator $2-x\cdot\nabla$ has multiplier $2-k$
on degree $k$.  Since its value is constant, the linear term and
every term of degree $k\ge3$ vanish, while the quadratic term is
unrestricted. Thus $N_J$ agrees with a quadratic polynomial in a
neighborhood of the origin. Analytic continuation on the connected
set $\operatorname{int}J$ gives this identity throughout the interior; continuity extends it
to $J$. The classical
inverse Newton theorem makes $J$ an ellipsoid. The original
three-dimensional results are due to Dive \cite{Dive1931} and
Nikliborc \cite{Nikliborc1932}; the all-dimensional version needed
here is given by Karp \cite{Karp}.  Isotropic position makes it the volume-one Euclidean ball.
\end{proof}

\subsection{Definition and global existence}\label{sec:global}

\begin{definition}[Capacitary melting body (frozen construction)]\label{def:frozen-melting}
Let $K\subset\R^n$, $n\ge3$, be a convex body in isotropic position.
Write $\nu_K$ for cone probability from the origin, $\mu_K$ for
normalized Newtonian equilibrium probability. Let
$f_K\colon\partial K\longrightarrow(0,\infty)$ be a Radon--Nikodym
density of $\mu_K$ with respect to $\nu_K$.
For $t\ge0$ define
\[
T_{K,t}\colon\partial K\longrightarrow K,\qquad
T_{K,t}(x):=e^{-tf_K(x)}x,\qquad
\pi_{K,t}:=(T_{K,t})_\#\nu_K.
\]
The \emph{capacitary melting body} at time $t$ is defined by
convexifying the frozen radial contraction:
\begin{equation}\label{eq:convhull}
\mathcal M_t(K):=\conv\bigl(\{0\}\cup\supp\pi_{K,t}\bigr).
\end{equation}
The support of the pushforward probability, rather than the image of
an arbitrarily selected pointwise version of $f_K$, is used in this
definition. It makes the construction independent of all changes of
$f_K$ on $\nu_K$-null sets. The associated (generally nonconvex)
\emph{radial precursor} $R_t(K)$ is the star set whose radial endpoint
at $x\in\partial K$ is $e^{-tf_K(x)}x$, understood up to Lebesgue-null
sets. It satisfies $R_t(K)\subseteq\mathcal M_t(K)$ up to null sets.

For an arbitrary convex body $K$ define
\[
\mathcal M_t(K):=S_K^{-1}\bigl(\mathcal M_t(K^{\rm iso})\bigr),
\]
where $S_K$ is the affine map in \eqref{eq:J}. The extension is
independent of the choice of the isotropic representative, as shown
in the proof of Theorem~\ref{thm:global}.
\end{definition}

For an auxiliary convex body $J$ with $0\in\operatorname{int}J$, we write
$C_t(J)$ and $R_t(J)$ for the same essential-support construction and
its radial precursor formed with the physical probabilities $\mu_J$
and $\nu_J$, without imposing isotropic position. If $J$ has centroid
zero and scalar covariance, in particular if it is isotropic, then
$C_t(J)=\mathcal M_t(J)$ by similarity covariance.

\begin{figure}[t]
\centering
\begin{minipage}[t]{0.30\textwidth}
\centering
\begin{tikzpicture}[scale=1.15]
\draw[meltfill] plot coordinates {
    (1.0600000000,0.0000000000) (1.0580745564,0.0519798698) (1.0523246711,0.1036449336) (1.0428288084,0.1546890411)
    (1.0297148698,0.2048230225) (1.0131559981,0.2537823662) (0.9933649271,0.3013339562) (0.9705870884,0.3472816133)
    (0.9450927359,0.3914702289) (0.9171683820,0.4337883382) (0.8871078684,0.4741690344) (0.8552034051,0.5125891946)
    (0.8217369118,0.5490670505) (0.7869719834,0.5836582014) (0.7511467770,0.6164502287) (0.7144680812,0.6475561227)
    (0.6771067812,0.6771067812) (0.6391948822,0.7052428739) (0.6008241885,0.7321063920) (0.5620466758,0.7578322144)
    (0.5228765266,0.7825400229) (0.4832937351,0.8063268837) (0.4432491269,0.8292607900) (0.4026705852,0.8513754211)
    (0.3614702289,0.8726663291) (0.3195522495,0.8930887082) (0.2768210919,0.9125568428) (0.2331896490,0.9309452627)
    (0.1885871395,0.9480915740) (0.1429663528,0.9638008627) (0.0963099679,0.9778515140) (0.0486356909,0.9900022323)
    (0.0000000000,1.0000000000) (-0.0494996577,1.0075886801) (-0.0997243128,1.0125179393) (-0.1504945962,1.0145521573)
    (-0.2015935046,1.0134789868) (-0.2527707108,1.0091172437) (-0.3037482627,1.0013238287) (-0.3542274573,0.9899994221)
    (-0.4038966358,0.9750927359) (-0.4524396016,0.9566031651) (-0.4995443468,0.9345817387) (-0.5449117533,0.9091303363)
    (-0.5882639394,0.8803992017) (-0.6293519332,0.8485828485) (-0.6679623798,0.8139145147) (-0.7039230275,0.7766593768)
    (-0.7371067812,0.7371067812) (-0.7674341696,0.6955617870) (-0.7948741297,0.6523363396) (-0.8194430795,0.6077404076)
    (-0.8412023128,0.5620734156) (-0.8602538149,0.5156162938) (-0.8767346603,0.4686244392) (-0.8908102043,0.4213218486)
    (-0.9026663291,0.3738966358) (-0.9125010419,0.3264980935) (-0.9205157444,0.2792353983) (-0.9269065083,0.2321779936)
    (-0.9318556910,0.1853576216) (-0.9355242115,0.1387719078) (-0.9380447823,0.0923893470) (-0.9395163560,0.0461554789)
    (-0.9400000000,0.0000000000) (-0.9395163560,-0.0461554789) (-0.9380447823,-0.0923893470) (-0.9355242115,-0.1387719078)
    (-0.9318556910,-0.1853576216) (-0.9269065083,-0.2321779936) (-0.9205157444,-0.2792353983) (-0.9125010419,-0.3264980935)
    (-0.9026663291,-0.3738966358) (-0.8908102043,-0.4213218486) (-0.8767346603,-0.4686244392) (-0.8602538149,-0.5156162938)
    (-0.8412023128,-0.5620734156) (-0.8194430795,-0.6077404076) (-0.7948741297,-0.6523363396) (-0.7674341696,-0.6955617870)
    (-0.7371067812,-0.7371067812) (-0.7039230275,-0.7766593768) (-0.6679623798,-0.8139145147) (-0.6293519332,-0.8485828485)
    (-0.5882639394,-0.8803992017) (-0.5449117533,-0.9091303363) (-0.4995443468,-0.9345817387) (-0.4524396016,-0.9566031651)
    (-0.4038966358,-0.9750927359) (-0.3542274573,-0.9899994221) (-0.3037482627,-1.0013238287) (-0.2527707108,-1.0091172437)
    (-0.2015935046,-1.0134789868) (-0.1504945962,-1.0145521573) (-0.0997243128,-1.0125179393) (-0.0494996577,-1.0075886801)
    (-0.0000000000,-1.0000000000) (0.0486356909,-0.9900022323) (0.0963099679,-0.9778515140) (0.1429663528,-0.9638008627)
    (0.1885871395,-0.9480915740) (0.2331896490,-0.9309452627) (0.2768210919,-0.9125568428) (0.3195522495,-0.8930887082)
    (0.3614702289,-0.8726663291) (0.4026705852,-0.8513754211) (0.4432491269,-0.8292607900) (0.4832937351,-0.8063268837)
    (0.5228765266,-0.7825400229) (0.5620466758,-0.7578322144) (0.6008241885,-0.7321063920) (0.6391948822,-0.7052428739)
    (0.6771067812,-0.6771067812) (0.7144680812,-0.6475561227) (0.7511467770,-0.6164502287) (0.7869719834,-0.5836582014)
    (0.8217369118,-0.5490670505) (0.8552034051,-0.5125891946) (0.8871078684,-0.4741690344) (0.9171683820,-0.4337883382)
    (0.9450927359,-0.3914702289) (0.9705870884,-0.3472816133) (0.9933649271,-0.3013339562) (1.0131559981,-0.2537823662)
    (1.0297148698,-0.2048230225) (1.0428288084,-0.1546890411) (1.0523246711,-0.1036449336) (1.0580745564,-0.0519798698)
  } -- cycle;
  \fill (0,0) circle (1pt);
\end{tikzpicture}

\small (a) the original body $K$
\end{minipage}
\hfill
\begin{minipage}[t]{0.30\textwidth}
\centering
\begin{tikzpicture}[scale=1.15]
\draw[meltaux] plot coordinates {
    (1.0600000000,0.0000000000) (1.0580745564,0.0519798698) (1.0523246711,0.1036449336) (1.0428288084,0.1546890411)
    (1.0297148698,0.2048230225) (1.0131559981,0.2537823662) (0.9933649271,0.3013339562) (0.9705870884,0.3472816133)
    (0.9450927359,0.3914702289) (0.9171683820,0.4337883382) (0.8871078684,0.4741690344) (0.8552034051,0.5125891946)
    (0.8217369118,0.5490670505) (0.7869719834,0.5836582014) (0.7511467770,0.6164502287) (0.7144680812,0.6475561227)
    (0.6771067812,0.6771067812) (0.6391948822,0.7052428739) (0.6008241885,0.7321063920) (0.5620466758,0.7578322144)
    (0.5228765266,0.7825400229) (0.4832937351,0.8063268837) (0.4432491269,0.8292607900) (0.4026705852,0.8513754211)
    (0.3614702289,0.8726663291) (0.3195522495,0.8930887082) (0.2768210919,0.9125568428) (0.2331896490,0.9309452627)
    (0.1885871395,0.9480915740) (0.1429663528,0.9638008627) (0.0963099679,0.9778515140) (0.0486356909,0.9900022323)
    (0.0000000000,1.0000000000) (-0.0494996577,1.0075886801) (-0.0997243128,1.0125179393) (-0.1504945962,1.0145521573)
    (-0.2015935046,1.0134789868) (-0.2527707108,1.0091172437) (-0.3037482627,1.0013238287) (-0.3542274573,0.9899994221)
    (-0.4038966358,0.9750927359) (-0.4524396016,0.9566031651) (-0.4995443468,0.9345817387) (-0.5449117533,0.9091303363)
    (-0.5882639394,0.8803992017) (-0.6293519332,0.8485828485) (-0.6679623798,0.8139145147) (-0.7039230275,0.7766593768)
    (-0.7371067812,0.7371067812) (-0.7674341696,0.6955617870) (-0.7948741297,0.6523363396) (-0.8194430795,0.6077404076)
    (-0.8412023128,0.5620734156) (-0.8602538149,0.5156162938) (-0.8767346603,0.4686244392) (-0.8908102043,0.4213218486)
    (-0.9026663291,0.3738966358) (-0.9125010419,0.3264980935) (-0.9205157444,0.2792353983) (-0.9269065083,0.2321779936)
    (-0.9318556910,0.1853576216) (-0.9355242115,0.1387719078) (-0.9380447823,0.0923893470) (-0.9395163560,0.0461554789)
    (-0.9400000000,0.0000000000) (-0.9395163560,-0.0461554789) (-0.9380447823,-0.0923893470) (-0.9355242115,-0.1387719078)
    (-0.9318556910,-0.1853576216) (-0.9269065083,-0.2321779936) (-0.9205157444,-0.2792353983) (-0.9125010419,-0.3264980935)
    (-0.9026663291,-0.3738966358) (-0.8908102043,-0.4213218486) (-0.8767346603,-0.4686244392) (-0.8602538149,-0.5156162938)
    (-0.8412023128,-0.5620734156) (-0.8194430795,-0.6077404076) (-0.7948741297,-0.6523363396) (-0.7674341696,-0.6955617870)
    (-0.7371067812,-0.7371067812) (-0.7039230275,-0.7766593768) (-0.6679623798,-0.8139145147) (-0.6293519332,-0.8485828485)
    (-0.5882639394,-0.8803992017) (-0.5449117533,-0.9091303363) (-0.4995443468,-0.9345817387) (-0.4524396016,-0.9566031651)
    (-0.4038966358,-0.9750927359) (-0.3542274573,-0.9899994221) (-0.3037482627,-1.0013238287) (-0.2527707108,-1.0091172437)
    (-0.2015935046,-1.0134789868) (-0.1504945962,-1.0145521573) (-0.0997243128,-1.0125179393) (-0.0494996577,-1.0075886801)
    (-0.0000000000,-1.0000000000) (0.0486356909,-0.9900022323) (0.0963099679,-0.9778515140) (0.1429663528,-0.9638008627)
    (0.1885871395,-0.9480915740) (0.2331896490,-0.9309452627) (0.2768210919,-0.9125568428) (0.3195522495,-0.8930887082)
    (0.3614702289,-0.8726663291) (0.4026705852,-0.8513754211) (0.4432491269,-0.8292607900) (0.4832937351,-0.8063268837)
    (0.5228765266,-0.7825400229) (0.5620466758,-0.7578322144) (0.6008241885,-0.7321063920) (0.6391948822,-0.7052428739)
    (0.6771067812,-0.6771067812) (0.7144680812,-0.6475561227) (0.7511467770,-0.6164502287) (0.7869719834,-0.5836582014)
    (0.8217369118,-0.5490670505) (0.8552034051,-0.5125891946) (0.8871078684,-0.4741690344) (0.9171683820,-0.4337883382)
    (0.9450927359,-0.3914702289) (0.9705870884,-0.3472816133) (0.9933649271,-0.3013339562) (1.0131559981,-0.2537823662)
    (1.0297148698,-0.2048230225) (1.0428288084,-0.1546890411) (1.0523246711,-0.1036449336) (1.0580745564,-0.0519798698)
  } -- cycle;
\draw[meltfill] plot coordinates {
    (0.6784000000,0.0000000000) (0.6840902244,0.0336071977) (0.6844741285,0.0674148175) (0.6796130876,0.1008110785)
    (0.6697173128,0.1332150562) (0.6551328828,0.1641022443) (0.6363225654,0.1930263399) (0.6138417787,0.2196361004)
    (0.5883113011,0.2436865198) (0.5603884670,0.2650440057) (0.5307385636,0.2836856725) (0.5000079951,0.2996932589)
    (0.4688005170,0.3132424909) (0.4376575050,0.3245889276) (0.4070428435,0.3340514286) (0.3773326433,0.3419943730)
    (0.3488096531,0.3488096531) (0.3216619603,0.3548992828) (0.2959853843,0.3606592343) (0.2717888768,0.3664648777)
    (0.2490022354,0.3726581805) (0.2274855136,0.3795366502) (0.2070396290,0.3873439019) (0.1874178238,0.3962616950)
    (0.1683377695,0.4064033262) (0.1494942210,0.4178083582) (0.1305721807,0.4304387942) (0.1112605330,0.4441769460)
    (0.0912660383,0.4588253587) (0.0703274597,0.4741092222) (0.0482294378,0.4896816993) (0.0248155692,0.5051325162)
    (0.0000000000,0.5200000000) (-0.0262232498,0.5337865126) (-0.0537740356,0.5459769456) (-0.0824836557,0.5560596392)
    (-0.1120968249,0.5635487946) (-0.1422783987,0.5680072072) (-0.1726248870,0.5690679883) (-0.2026804392,0.5664538801)
    (-0.2319566268,0.5599928343) (-0.2599550160,0.5496287022) (-0.2861912533,0.5354261755) (-0.3102192167,0.5175694947)
    (-0.3316537210,0.4963548700) (-0.3501903345,0.4721770061) (-0.3656210511,0.4455105398) (-0.3778448519,0.4168875513)
    (-0.3868725681,0.3868725681) (-0.3928258672,0.3560366126) (-0.3959306082,0.3249318528) (-0.3965051976,0.2940682964)
    (-0.3949448863,0.2638937362) (-0.3917031717,0.2347778459) (-0.3872715622,0.2070009626) (-0.3821589514,0.1807477228)
    (-0.3768717186,0.1561053771) (-0.3718954644,0.1330663249) (-0.3676790146,0.1115342097) (-0.3646210376,0.0913328153)
    (-0.3630593378,0.0722169924) (-0.3632626580,0.0538849251) (-0.3654246634,0.0359911879) (-0.3696597074,0.0181602169)
    (-0.3760000000,0.0000000000) (-0.3843939004,-0.0188840614) (-0.3947052168,-0.0388750707) (-0.4067135930,-0.0603302625)
    (-0.4201162552,-0.0835663189) (-0.4345315501,-0.1088444871) (-0.4495047981,-0.1363557898) (-0.4645169897,-0.1662068365)
    (-0.4789967558,-0.1984069526) (-0.4923358474,-0.2328575137) (-0.5039080787,-0.2693444796) (-0.5130913528,-0.3075351217)
    (-0.5192920222,-0.3469798361) (-0.5219704993,-0.3871197059) (-0.5206667436,-0.4273001536) (-0.5150240694,-0.4667906073)
    (-0.5048096531,-0.5048096531) (-0.4899302032,-0.5405546792) (-0.4704414783,-0.5732345999) (-0.4465506946,-0.6021039111)
    (-0.4186113231,-0.6264961185) (-0.3871102987,-0.6458545148) (-0.3526482044,-0.6597583861) (-0.3159135026,-0.6679429816)
    (-0.2776523148,-0.6703119841) (-0.2386355624,-0.6669417177) (-0.1996254459,-0.6580769024) (-0.1613432448,-0.6441183393)
    (-0.1244402639,-0.6256034533) (-0.0894734598,-0.6031810705) (-0.0568868753,-0.5775821377) (-0.0269995402,-0.5495882663)
    (-0.0000000000,-0.5200000000) (0.0240528282,-0.4896065661) (0.0452231749,-0.4591586006) (0.0636873090,-0.4293449626)
    (0.0797189705,-0.4007743287) (0.0936725587,-0.3739618166) (0.1059652114,-0.3493204874) (0.1170587328,-0.3271572416)
    (0.1274420815,-0.3076724016) (0.1376148523,-0.2909621590) (0.1480719203,-0.2770230783) (0.1592891901,-0.2657579582)
    (0.1717102481,-0.2569825468) (0.1857336552,-0.2504328435) (0.2017006611,-0.2457729666) (0.2198832428,-0.2426037729)
    (0.2404725681,-0.2404725681) (0.2635682078,-0.2388842989) (0.2891686511,-0.2373145790) (0.3171638675,-0.2352247556)
    (0.3473307708,-0.2320790013) (0.3793324641,-0.2273631292) (0.4127220459,-0.2206045296) (0.4469515475,-0.2113923385)
    (0.4813862639,-0.1993967193) (0.5153243498,-0.1843860007) (0.5480211280,-0.1662403917) (0.5787171337,-0.1449610956)
    (0.6066685415,-0.1206738758) (0.6311783317,-0.0936264611) (0.6516263911,-0.0641795977) (0.6674967136,-0.0327920108)
  } -- cycle;
  \fill (0,0) circle (1pt);
\end{tikzpicture}

\small (b) the radial precursor $R_t(K)$
\end{minipage}
\hfill
\begin{minipage}[t]{0.30\textwidth}
\centering
\begin{tikzpicture}[scale=1.15]
\draw[meltfill] plot coordinates {
    (-0.5219704993,-0.3871197059) (-0.5206667436,-0.4273001536) (-0.5150240694,-0.4667906073) (-0.5048096531,-0.5048096531)
    (-0.4899302032,-0.5405546792) (-0.4704414783,-0.5732345999) (-0.4465506946,-0.6021039111) (-0.4186113231,-0.6264961185)
    (-0.3871102987,-0.6458545148) (-0.3526482044,-0.6597583861) (-0.3159135026,-0.6679429816) (-0.2776523148,-0.6703119841)
    (-0.2386355624,-0.6669417177) (-0.1996254459,-0.6580769024) (-0.1613432448,-0.6441183393) (-0.1244402639,-0.6256034533)
    (-0.0894734598,-0.6031810705) (0.5480211280,-0.1662403917) (0.5787171337,-0.1449610956) (0.6066685415,-0.1206738758)
    (0.6311783317,-0.0936264611) (0.6516263911,-0.0641795977) (0.6674967136,-0.0327920108) (0.6784000000,0.0000000000)
    (0.6840902244,0.0336071977) (0.6844741285,0.0674148175) (0.6796130876,0.1008110785) (0.6697173128,0.1332150562)
    (0.6551328828,0.1641022443) (0.6363225654,0.1930263399) (0.6138417787,0.2196361004) (0.5883113011,0.2436865198)
    (0.5603884670,0.2650440057) (0.5307385636,0.2836856725) (0.5000079951,0.2996932589) (-0.0262232498,0.5337865126)
    (-0.0537740356,0.5459769456) (-0.0824836557,0.5560596392) (-0.1120968249,0.5635487946) (-0.1422783987,0.5680072072)
    (-0.1726248870,0.5690679883) (-0.2026804392,0.5664538801) (-0.2319566268,0.5599928343) (-0.2599550160,0.5496287022)
    (-0.2861912533,0.5354261755) (-0.3102192167,0.5175694947) (-0.3316537210,0.4963548700) (-0.3501903345,0.4721770061)
    (-0.3656210511,0.4455105398) (-0.3778448519,0.4168875513) (-0.3868725681,0.3868725681) (-0.3928258672,0.3560366126)
    (-0.5130913528,-0.3075351217) (-0.5192920222,-0.3469798361)
  } -- cycle;
\draw[meltaux] plot coordinates {
    (0.6784000000,0.0000000000) (0.6840902244,0.0336071977) (0.6844741285,0.0674148175) (0.6796130876,0.1008110785)
    (0.6697173128,0.1332150562) (0.6551328828,0.1641022443) (0.6363225654,0.1930263399) (0.6138417787,0.2196361004)
    (0.5883113011,0.2436865198) (0.5603884670,0.2650440057) (0.5307385636,0.2836856725) (0.5000079951,0.2996932589)
    (0.4688005170,0.3132424909) (0.4376575050,0.3245889276) (0.4070428435,0.3340514286) (0.3773326433,0.3419943730)
    (0.3488096531,0.3488096531) (0.3216619603,0.3548992828) (0.2959853843,0.3606592343) (0.2717888768,0.3664648777)
    (0.2490022354,0.3726581805) (0.2274855136,0.3795366502) (0.2070396290,0.3873439019) (0.1874178238,0.3962616950)
    (0.1683377695,0.4064033262) (0.1494942210,0.4178083582) (0.1305721807,0.4304387942) (0.1112605330,0.4441769460)
    (0.0912660383,0.4588253587) (0.0703274597,0.4741092222) (0.0482294378,0.4896816993) (0.0248155692,0.5051325162)
    (0.0000000000,0.5200000000) (-0.0262232498,0.5337865126) (-0.0537740356,0.5459769456) (-0.0824836557,0.5560596392)
    (-0.1120968249,0.5635487946) (-0.1422783987,0.5680072072) (-0.1726248870,0.5690679883) (-0.2026804392,0.5664538801)
    (-0.2319566268,0.5599928343) (-0.2599550160,0.5496287022) (-0.2861912533,0.5354261755) (-0.3102192167,0.5175694947)
    (-0.3316537210,0.4963548700) (-0.3501903345,0.4721770061) (-0.3656210511,0.4455105398) (-0.3778448519,0.4168875513)
    (-0.3868725681,0.3868725681) (-0.3928258672,0.3560366126) (-0.3959306082,0.3249318528) (-0.3965051976,0.2940682964)
    (-0.3949448863,0.2638937362) (-0.3917031717,0.2347778459) (-0.3872715622,0.2070009626) (-0.3821589514,0.1807477228)
    (-0.3768717186,0.1561053771) (-0.3718954644,0.1330663249) (-0.3676790146,0.1115342097) (-0.3646210376,0.0913328153)
    (-0.3630593378,0.0722169924) (-0.3632626580,0.0538849251) (-0.3654246634,0.0359911879) (-0.3696597074,0.0181602169)
    (-0.3760000000,0.0000000000) (-0.3843939004,-0.0188840614) (-0.3947052168,-0.0388750707) (-0.4067135930,-0.0603302625)
    (-0.4201162552,-0.0835663189) (-0.4345315501,-0.1088444871) (-0.4495047981,-0.1363557898) (-0.4645169897,-0.1662068365)
    (-0.4789967558,-0.1984069526) (-0.4923358474,-0.2328575137) (-0.5039080787,-0.2693444796) (-0.5130913528,-0.3075351217)
    (-0.5192920222,-0.3469798361) (-0.5219704993,-0.3871197059) (-0.5206667436,-0.4273001536) (-0.5150240694,-0.4667906073)
    (-0.5048096531,-0.5048096531) (-0.4899302032,-0.5405546792) (-0.4704414783,-0.5732345999) (-0.4465506946,-0.6021039111)
    (-0.4186113231,-0.6264961185) (-0.3871102987,-0.6458545148) (-0.3526482044,-0.6597583861) (-0.3159135026,-0.6679429816)
    (-0.2776523148,-0.6703119841) (-0.2386355624,-0.6669417177) (-0.1996254459,-0.6580769024) (-0.1613432448,-0.6441183393)
    (-0.1244402639,-0.6256034533) (-0.0894734598,-0.6031810705) (-0.0568868753,-0.5775821377) (-0.0269995402,-0.5495882663)
    (-0.0000000000,-0.5200000000) (0.0240528282,-0.4896065661) (0.0452231749,-0.4591586006) (0.0636873090,-0.4293449626)
    (0.0797189705,-0.4007743287) (0.0936725587,-0.3739618166) (0.1059652114,-0.3493204874) (0.1170587328,-0.3271572416)
    (0.1274420815,-0.3076724016) (0.1376148523,-0.2909621590) (0.1480719203,-0.2770230783) (0.1592891901,-0.2657579582)
    (0.1717102481,-0.2569825468) (0.1857336552,-0.2504328435) (0.2017006611,-0.2457729666) (0.2198832428,-0.2426037729)
    (0.2404725681,-0.2404725681) (0.2635682078,-0.2388842989) (0.2891686511,-0.2373145790) (0.3171638675,-0.2352247556)
    (0.3473307708,-0.2320790013) (0.3793324641,-0.2273631292) (0.4127220459,-0.2206045296) (0.4469515475,-0.2113923385)
    (0.4813862639,-0.1993967193) (0.5153243498,-0.1843860007) (0.5480211280,-0.1662403917) (0.5787171337,-0.1449610956)
    (0.6066685415,-0.1206738758) (0.6311783317,-0.0936264611) (0.6516263911,-0.0641795977) (0.6674967136,-0.0327920108)
  } -- cycle;
  \fill (0,0) circle (1pt);
\end{tikzpicture}

\small (c) the convexified melt $\mathcal M_t(K)$
\end{minipage}
\caption{The geometric construction in Definition~\ref{def:frozen-melting}
(schematic). A radial contraction of the original boundary can produce
inward dents. The final panel shows the convex hull of the sampled
precursor, whose boundary is retained as a dashed curve. The contours
illustrate contraction and convexification; they are not a computed
capacitary trajectory.}
\label{fig:melting-construction}
\end{figure}
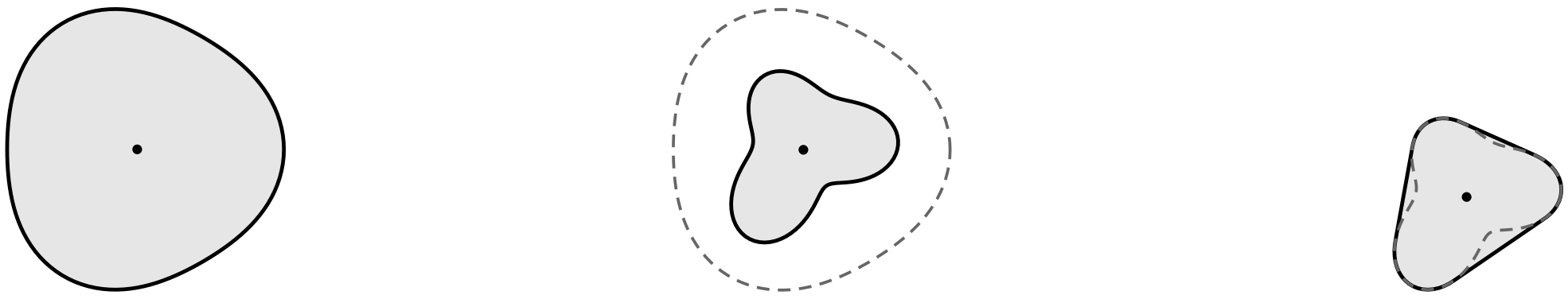

Figure~\ref{fig:melting-construction} summarizes the three geometric objects entering Definition~\ref{def:frozen-melting}: the original body, the raw radial precursor, and the convexified body that becomes the actual melting set.

\begin{theorem}[Existence and affine covariance of melting bodies]\label{thm:global}
For every convex body $K$, the bodies $\mathcal M_t(K)$ of
Definition~\ref{def:frozen-melting} have the following properties:
\begin{enumerate}[label=(\roman*),leftmargin=11mm]
\item $\mathcal M_t(K)$ is a convex body for each finite $t\ge0$, $\mathcal M_0(K)=K$, and $\mathcal M_s(K)\subset\mathcal M_t(K)$ whenever $s\ge t$.
\item $t\mapsto\mathcal M_t(K)$ is Hausdorff-continuous on $[0,\infty)$.
\item The construction is affinely equivariant:
$\mathcal M_t(AK+b)=A\mathcal M_t(K)+b$ for every invertible $A$ and every $b\in\R^n$.
\item There exists $m_0=m_0(K)>0$ such that, in isotropic position,
\begin{equation}\label{eq:uniform}
\mathcal M_{t+s}(K)\subset e^{-m_0s}\mathcal M_t(K),\qquad s,t\ge0.
\end{equation}
For arbitrary $K$ the same inclusion holds about its centroid, i.e.,
$\mathcal M_{t+s}(K)-b_K\subset e^{-m_0s}(\mathcal M_t(K)-b_K)$.
In particular $\mathcal M_t(K)$ shrinks to $\{b_K\}$ in Hausdorff distance as $t\to\infty$.
\item The volume is continuous and strictly decreasing from $|K|$ to $0$. Therefore for every $\lambda\in[0,1)$ there is exactly one $t_\lambda(K)\ge0$ with
\[
|\mathcal M_{t_\lambda(K)}(K)|=(1-\lambda)|K|.
\]
The \emph{volume-calibrated melting body}
$\operatorname{Melt}_\lambda(K):=\mathcal M_{t_\lambda(K)}(K)$ is consequently well defined and affinely equivariant.
\end{enumerate}
\end{theorem}

The proof uses a uniform lower flux bound, obtained from the comparison principle and the Hopf boundary lemma \cite{GilbargTrudinger}.

\begin{lemma}[A positive flux lower bound]\label{lem:flux}
There exists $c_n>0$, depending only on $n$, such that for every convex body $J$, with diameter $D$, the flux density on its Lipschitz boundary satisfies
\begin{equation}\label{eq:qbound}
q_J(x)\ge\frac{c_n}{D}\quad\text{for }\mathcal H^{n-1}\text{-a.e. }x\in\partial J.
\end{equation}
If $0\in\operatorname{int}J$ then, with $f_J$ as above,
\begin{equation}\label{eq:mbound}
f_J(x)\ge m_J:=\frac{n|J|\,c_n}{\Capacity(J)D^2}>0
\quad\text{for }\nu_J\text{-a.e. }x.
\end{equation}
\end{lemma}
\begin{proof}
At a boundary point $x$ admitting an outer supporting normal $u$, the compact half-ball
\[
H_{x,u}=\overline B_D(x)\cap\{z:\langle z-x,u\rangle\le0\}
\]
contains $J$. At $x$ its boundary has a smooth flat patch. Capacity potential is monotone with respect to set inclusion: $U_J\le U_{H_{x,u}}$ in the exterior of $H_{x,u}$. Both potentials equal $1$ at $x$. Therefore
\[
1-U_J(x+ru)\ge1-U_{H_{x,u}}(x+ru),\qquad r>0.
\]
The Hopf boundary lemma at the center of the flat face of $H_{x,u}$, together with scaling, gives
\[
\lim_{r\downarrow0}\frac{1-U_{H_{x,u}}(x+ru)}r=\frac{c_n}{D},\qquad c_n>0.
\]
At almost every $x$, the gradient has a nontangential boundary trace
\cite[Theorem~1.7]{Jerison}. The normal ray is nontangential because
$\operatorname{dist}(x+ru,J)=r$ by the supporting-plane inequality.
Integrating the directional derivative along this ray and passing to
its trace shows that the left difference quotient tends to $q_J(x)$.
This proves \eqref{eq:qbound}. Finally, since $0\in J$,
$0<\langle x,\mathbf n_J(x)\rangle\le D$ almost everywhere,
\eqref{eq:density} and \eqref{eq:qbound} give \eqref{eq:mbound}.
\end{proof}

\begin{proof}[Proof of Theorem~\ref{thm:global}]
First suppose $K$ is isotropic, and let $m_K>0$ be the lower bound
from Lemma~\ref{lem:flux}.
The pushforward $\pi_{K,t}$ is supported in the compact set $K$.
Its support is compact, and the convex hull in \eqref{eq:convhull}
is therefore compact by Carath\'eodory's theorem. Its support function is
\[
 h_{\mathcal M_t(K)}(u)=\max\left\{0,
   \operatorname*{ess\,sup}_{x\in\partial K}
       e^{-tf_K(x)}\langle x,u\rangle\right\},
\]
where the essential supremum is with respect to $\nu_K$.
If $0$ were not interior to $\mathcal M_t(K)$, a separating plane through
$0$ would give a direction $u$ with
$\langle y,u\rangle\le0$ for all $y\in \mathcal M_t(K)$.
The relatively open patch
$\{x\in\partial K:\langle x,u\rangle>0\}$ has positive
cone measure; finiteness of $f_K$ makes its radial factor strictly
positive almost everywhere. Its image would have positive
$\pi_{K,t}$-measure in the opposite open halfspace, a contradiction.
Thus $0\in\operatorname{int}\mathcal M_t(K)$ at every finite time.
At $t=0$, the pushforward is $\nu_K$, with support $\partial K$,
so $\mathcal M_0(K)=K$.

For almost every $x$, $T_{K,t}(x)$ belongs to
$\operatorname{supp}\pi_{K,t}\subset \mathcal M_t(K)$.
Since $T_{K,t+s}(x)=e^{-sf_K(x)}T_{K,t}(x)$ and
$e^{-sf_K(x)}\le e^{-m_Ks}$, the image at time $t+s$ lies
in the closed convex body $e^{-m_Ks}\mathcal M_t(K)$ almost everywhere.
That closed set consequently contains its pushforward support and
then its convex hull. This proves \eqref{eq:uniform}.

For $t_0>0$, uniform convergence of the scalar factors
\[
 \sup_{z\ge0}|e^{-tz}-e^{-t_0z}|\longrightarrow0
 \quad (t\to t_0)
\]
and the essential-supremum formula prove Hausdorff continuity.
To treat $t\downarrow0$, fix $u$ and
$0<\eta<\tfrac12\min_v h_K(v)$. The patch
\[
 P_{u,\eta}=
 \{x\in\partial K:\langle x,u\rangle>h_K(u)-\eta\}
\]
has positive cone measure. Since $f_K$ is finite almost everywhere,
there is $M<\infty$ such that
$\nu_K(P_{u,\eta}\cap\{f_K\le M\})>0$. Hence
\[
 e^{-tM}(h_K(u)-\eta)\le h_{\mathcal M_t(K)}(u)\le h_K(u).
\]
Letting first $t\downarrow0$ and then $\eta\downarrow0$ gives
pointwise convergence. All these support functions are Lipschitz on
the sphere with the common constant $\max_{x\in K}\lVert x\rVert_2$;
a finite sphere net therefore upgrades the convergence to uniform
convergence. No upper bound on $f_K$ has been used.
The contraction gives $\mathcal M_t(K)\subset e^{-m_Kt}K$ and hence
extinction. For $s>0$, full dimensionality and \eqref{eq:uniform}
give $|\mathcal M_{t+s}(K)|\le e^{-nm_Ks}|\mathcal M_t(K)|<|\mathcal M_t(K)|$.
Volume is continuous under Hausdorff convergence of convex bodies.

Let $F(x)=Ax+b$ be an invertible affine map and set $H=F(K)$.
The map $S_H\circ F\circ S_K^{-1}$ sends $K^{\rm iso}$ to $H^{\rm iso}$.
Both bodies have volume one, centroid zero and scalar covariance.
Consequently this map has zero translation part and determinant of
absolute value one. Its linear part $V$ satisfies
$L_{K^{\rm iso}}^2 VV^T=L_{H^{\rm iso}}^2I_n$.
Taking determinants gives $L_{K^{\rm iso}}=L_{H^{\rm iso}}$, so $V$ is
orthogonal. This also proves uniqueness of isotropic representatives up
to orthogonal transformations. Both equilibrium and cone probabilities
commute with orthogonal transformations; the same is true of $f_K$, the
pushforward construction and convex hull. Hence the affine extension in
Definition~\ref{def:frozen-melting} is well defined and satisfies (iii).
Returning from isotropic position by $S_K^{-1}$ transfers (i), (ii)
and (iv) to arbitrary convex bodies. Continuity and strict decrease of
volume give (v), and affine covariance transfers to its uniquely
defined volume parameter. The radial construction itself commutes with
uniform dilations, by similarity covariance of the two probabilities.
Thus it agrees with $\mathcal M_t$ also for centered bodies with scalar
covariance, regardless of their volume.
\end{proof}

\subsection{Boundary regularity and initial velocity}

\begin{lemma}[Continuous positive flux on $C^{1,\beta}$ convex bodies]
\label{lem:continuous-flux}
If a convex body $K$ has $C^{1,\beta}$ boundary for some $0<\beta<1$,
then $q_K$ is continuous and strictly positive on $\partial K$.
For every $a\in\operatorname{int}K$, the density
$f_{K,a}=d\mu_K/d\nu_{K,a}$ is also continuous and strictly positive.
\end{lemma}
\begin{proof}
Consider the capacitary potential in the bounded region between
$\partial K$ and a sufficiently large sphere. Its inner boundary
value is one, and its outer boundary values are smooth because the
sphere stays away from $K$. Boundary regularity for the Dirichlet
problem on a $C^{1,\beta}$ domain gives a $C^{1,\beta}$ potential
up to $\partial K$ \cite[Theorems~8.33--8.34]{GilbargTrudinger}.
Thus $q_K$ is continuous.

At $x\in\partial K$ with outer normal $\mathbf n(x)$, convexity places
the open ball $B_r(x+r\mathbf n(x))$ in the exterior of $K$, tangent at
$x$. The function $1-U_K$ is positive in this ball and vanishes
at $x$. The interior-ball Hopf lemma gives $q_K(x)>0$.
Finally $\langle x-a,\mathbf n(x)\rangle$ is continuous and bounded
below by the inradius about $a$. The formula
\[
 f_{K,a}(x)=\frac{n|K|q_K(x)}
 {\Capacity(K)\langle x-a,\mathbf n(x)\rangle}
\]
proves the assertion about $f_{K,a}$. Compactness gives uniform
positive lower and finite upper bounds for both densities.
\end{proof}

\begin{proposition}[Initial Stefan velocity]\label{prop:stefan}
Suppose the isotropic body $K$ has $C^\infty$ boundary with strictly positive Gauss curvature. For sufficiently small $t$, the convex-hull operation does not change the radially eroded body. If $h_t$ is the support function of $\mathcal M_t(K)$, then
\begin{equation}\label{eq:stefan}
\left.\frac{\partial}{\partial t}h_t(u)\right|_{t=0}
=-\frac{n}{\Capacity(K)}\,q_K(x_K(u)).
\end{equation}
Thus a change of time with $t(0)=0$ and
$\left.\dd t/\dd\tau\right|_{\tau=0}=\Capacity(K)/(n)$ makes
its initial normal velocity equal to $-q_K$, the quasistationary Stefan
law in isotropic coordinates. Furthermore
$\left.\frac{\dd}{\dd t}\log|\mathcal M_t(K)|\right|_{t=0}=-n$.
\end{proposition}
\begin{proof}
For a smooth strictly convex body the radial representation of its boundary is smooth, and sufficiently small $C^2$ perturbations remain strictly convex. Hence $\mathcal M_t(K)=R_t(K)$ initially. A material point moves with velocity $\dot x(0)=-f_K(x)x$; its outer normal velocity is $-f_K(x)\langle x,\mathbf n_K(x)\rangle$, which is \eqref{eq:stefan} by \eqref{eq:density}. The volume derivative also follows from the uniform support-profile first variation, proved in Lemma~\ref{lem:volumeprofile}, using $\int_{\partial K}(q_K/\Capacity(K))\dd S=1$.
\end{proof}

\begin{remark}[Frozen density and the semigroup law]
\label{rem:frozen-nonsemigroup}
The family $t\mapsto\mathcal M_t(K)$ uses $f_{K^{\rm iso}}$ \emph{frozen at
the initial body}. It does not satisfy the semigroup law in general.
Indeed, let $K$ be a nonellipsoidal convex body with $C^\infty$ boundary
and positive Gauss curvature. By affine
covariance we may assume that $K$ is isotropic. For all sufficiently
small $t\ge0$, Proposition~\ref{prop:stefan} identifies
$\mathcal M_t(K)$ with its smooth positively curved radial precursor.
Polar integration and $\int f_K\,d\nu_K=1$ give
\[
 |\mathcal M_t(K)|=\int_{\partial K}e^{-ntf_K}\,d\nu_K,
 \qquad
 \left.\frac{d^2}{dt^2}\log|\mathcal M_t(K)|\right|_{t=0}
 =n^2\int_{\partial K}(f_K-1)^2\,d\nu_K>0.
\]
Differentiation under the integral is justified because $f_K$ is smooth
and bounded. Strict positivity follows from Lemma~\ref{lem:rigidity}:
$f_K=1$ almost everywhere would make $K$ an ellipsoid.
If $\mathcal M_{t+s}(K)=\mathcal M_s(\mathcal M_t(K))$ held for all
sufficiently small $s,t\ge0$, Proposition~\ref{prop:stefan}, applied
after affine normalization to the current smooth body $\mathcal M_t(K)$,
would imply
\[
 \frac{d}{dt}\log|\mathcal M_t(K)|=-n
\]
throughout a small time interval. This contradicts the strictly positive
second derivative above.

In quasistationary Stefan evolution, the capacitary flux is determined
by a new exterior Dirichlet problem at every time. The initial-velocity
identity motivates our frozen family without identifying the two
evolutions at positive times.
\end{remark}

\section{Global volume laws and trajectory control}
\label{sec:global-volume}

The first global geometric conclusion is a volume rigidity
principle: equality with the Euclidean model at one positive time
characterizes ellipsoids. Log-convexity then relates different times,
while the stability estimates translate finite-time volume data into
information about the shape of the original body and its trajectory.

The capacitary conclusions in this section hold for arbitrary convex bodies
$K\subset\R^n$, $n\ge3$. By affine covariance, all the proofs may be
carried out directly for isotropic $K$, with $\nu=\nu_K$, $\mu=\mu_K$
and $f=d\mu/d\nu$. We use precisely Definition~\ref{def:frozen-melting},
including its essential-support convexification. No smoothness, symmetry
or curvature bound is assumed. Set
\[
 H_t(K)=b_K+e^{-t}(K-b_K),\qquad
 \Delta_t(K)=\frac{e^{nt}|\mathcal M_t(K)|}{|K|}-1,\qquad
 G_K(t)=\log(1+\Delta_t(K)).
\]
For isotropic $K$, $H_t(K)=e^{-t}K$ and $\Delta_t(K)=e^{nt}|\mathcal M_t(K)|-1$.
The volume ratios are invariant under invertible affine maps. For probability measures
we use the convention
\[
 \TV(\mu,\nu)=\sup_E|\mu(E)-\nu(E)|
 =\frac12\int|f-1|\,d\nu=\int(1-f)_+\,d\nu
 \qquad(d\mu=f\,d\nu).
\]

\subsection{Volume comparison and interpolation in time}

The volume arguments first apply to an arbitrary positive frozen radial
rate with cone-probability mean one. We collect these facts before
specializing to equilibrium probability. The log-convexity input is
Saroglou's exponential-vertex theorem
\cite[Theorem~6.2]{Saroglou2016}: the volume of
$\conv\{e^{a_it}x_i\}$ is log-convex whenever these polytopes contain
the origin in their interiors.

\begin{proposition}[Volume laws for a frozen radial rate]
\label{prop:frozen-rate-laws}
Let $J\subset\R^n$, $n\ge3$, be a convex body with
$0\in\operatorname{int}J$, let $\nu=\nu_J$ be its cone probability,
and let $f\colon\partial J\longrightarrow(0,\infty)$ be measurable
with $\int f\,d\nu=1$. For $t\ge0$, set
\[
 T_t\colon\partial J\longrightarrow J,\qquad
 T_t(x)=e^{-tf(x)}x,\qquad
 C_t=\conv\bigl(\{0\}\cup\supp((T_t)_\#\nu)\bigr).
\]
The bodies depend only on the $\nu$-almost-everywhere class of $f$.
Write
\[
 m=\operatorname*{ess\,inf}_{\nu}f,\qquad
 d_f=\TV(f\nu,\nu),\qquad
 \Delta_f(t)=\frac{e^{nt}|C_t|}{|J|}-1.
\]
Then $0\le m\le1$, and the following statements hold without an upper
bound on $f$.
\begin{enumerate}[label=(\roman*),leftmargin=11mm]
\item Each $C_t$ is a convex body with $0\in\operatorname{int}C_t$,
$C_0=J$, and
\[
 C_{t+s}\subset e^{-ms}C_t\qquad(s,t\ge0).
\]
The function $t\mapsto\log|C_t|$ is convex, and
\[
 e^{-nt}\le\int_{\partial J}e^{-ntf}\,d\nu
       \le\frac{|C_t|}{|J|}\le e^{-nmt}.
\]
For $t>0$, equality $|C_t|=e^{-nt}|J|$ holds if and only if
$f=1$ $\nu$-almost everywhere.
\item For every $T>0$,
\[
 d_f\le\frac{\sqrt{2\Delta_f(T)}}{nT}.
\]
For every $s\ge0$, one also has
\[
 \frac{|C_s\mathbin\triangle e^{-s}J|}{e^{-ns}|J|}
       \le\Delta_f(s)+2nsd_f.
\]
\item The logarithmic volume-decay rate is
\[
 \lim_{t\to\infty}-\frac1{nt}\log\frac{|C_t|}{|J|}=m.
\]
The right logarithmic volume-loss rate
\[
 r_f(t)=-\frac1n\frac{d^+}{dt}\log|C_t|\qquad(t\ge0)
\]
is well defined, nonincreasing, takes values in $[m,1]$, and converges
to $m$ as $t\to\infty$.
\end{enumerate}
\end{proposition}

\begin{proof}
Changing $f$ on a $\nu$-null set does not change the pushforward.
The pushforward is supported in the compact set $J$, so $C_t$ is
compact and convex. Every relatively open boundary patch in a halfspace
$\langle x,u\rangle>0$ has positive cone measure. Its image under
$T_t$ still lies in that halfspace because $f$ is finite. A separating
hyperplane through zero therefore cannot contain $C_t$ on one side;
hence $0\in\operatorname{int}C_t$. Since $\nu$ has support $\partial J$,
we have $C_0=J$.
For fixed $t,s\ge0$, $T_t(x)\in C_t$ and $f(x)\ge m$ for almost
every $x$. Convexity and $0\in C_t$ give
$T_{t+s}(x)=e^{-sf(x)}T_t(x)\in e^{-ms}C_t$ almost everywhere.
This closed set contains the pushforward support and its convex hull,
proving the inclusion.

Let $R_t(J,f)$ be the radial precursor with endpoint $e^{-tf(x)}x$
on the ray through $x\in\partial J$, understood up to Lebesgue-null
sets. The cone decomposition of uniform volume gives
\begin{equation}\label{eq:actual-radial-laplace}
 \frac{|R_t(J,f)|}{|J|}=\int_{\partial J}e^{-ntf}\,d\nu.
\end{equation}
The precursor lies in $C_t$ up to a null set. Jensen's inequality and
the inclusion $C_t\subset e^{-mt}J$ prove the volume bounds in (i).
If $|C_t|=e^{-nt}|J|$ for $t>0$, equality in Jensen forces $f$ to be
constant almost everywhere; its mean is one. Conversely $f=1$ almost
everywhere gives $C_t=e^{-t}J$.

To prove log-convexity, fix $s,t\ge0$, $0<\lambda<1$, and
$\tau=(1-\lambda)s+\lambda t$. Intersect the three full-measure sets
on which $T_r(x)\in C_r$ for $r=s,t,\tau$, and call the result $S$.
Then
\[
 C_\tau=\overline{\conv}\bigl(\{0\}\cup\{T_\tau(x):x\in S\}\bigr).
\]
Approximate $C_\tau$ in volume by hulls of finitely many of these
generators. Each finite set can be enlarged so that its hull contains
zero in its interior, because $0\in\operatorname{int}C_\tau$.
Positive radial rescaling preserves the positive span, so the same
generators give polytopes containing zero in their interiors at every
time. Saroglou's theorem applies. At the endpoint times their hulls
lie in $C_s$ and $C_t$; passage to the approximation limit yields
\[
 |C_\tau|\le |C_s|^{1-\lambda}|C_t|^\lambda.
\]
This argument requires a common full-measure set only at the three
times involved and allows unbounded $f$.

For (ii), put $a=nT$. The elementary inequality
\[
 e^{-az}-1+az\ge\frac{a^2}{2}(z_-)^2\qquad(z\ge-1)
\]
follows from the tangent-line inequality when $z\ge0$ and from
$e^w\ge1+w+w^2/2$ when $w=-az>0$. Using $z=f-1$ and
$\int(f-1)\,d\nu=0$, we obtain
\[
 \Delta_f(T)\ge\int e^{-a(f-1)}\,d\nu-1
 \ge\frac{a^2}{2}\int(1-f)_+^2\,d\nu
 \ge\frac{a^2}{2}d_f^2.
\]
All terms are integrable: $f\in L^1(\nu)$, $(1-f)_+\le1$, and
$e^{-a(f-1)}\le e^a$. Next, since $R_s(J,f)\subset C_s$ up to null sets,
polar integration gives
\[
 \frac{|e^{-s}J\setminus C_s|}{e^{-ns}|J|}
 \le\int\bigl(1-e^{-ns(f-1)}\bigr)_+\,d\nu
 \le ns\int(f-1)_+\,d\nu=nsd_f.
\]
Combine this with
$|C_s|-|e^{-s}J|=\Delta_f(s)e^{-ns}|J|$ to obtain the
symmetric-difference bound.

For (iii), every $\eta>0$ gives
$\nu\{f<m+\eta\}>0$, and the radial lower bound yields
\[
 \nu\{f<m+\eta\}e^{-nt(m+\eta)}
       \le\frac{|C_t|}{|J|}\le e^{-nmt}.
\]
Taking logarithms, then letting $t\to\infty$ and $\eta\downarrow0$,
proves the decay-rate formula. Convexity and the exponential bounds
give finite right derivatives of $\log|C_t|$, including at zero.
Its initial right derivative is at least $-n$, while
$C_{t+s}\subset e^{-ms}C_t$ bounds every right derivative above by
$-nm$. The derivatives are nondecreasing by convexity, and their limit
is the recession slope $-nm$ by the secant bounds for a convex
function. This proves all assertions about $r_f$.
\end{proof}

For the capacitary rate $f=f_K$ in isotropic position, Lemma~\ref{lem:flux}
supplies the additional information $m>0$, and
Lemma~\ref{lem:rigidity} identifies $f=1$ with the Euclidean ball.
Affine covariance then gives the ellipsoid equality case in arbitrary
coordinates. These are the capacitary inputs to the following volume
and trajectory statements.

\begin{theorem}[Global volume comparison and time interpolation]
\label{thm:actual-volume}
For every convex body $K$ the functions
$t\mapsto\log|\mathcal M_t(K)|$ and $G_K$ are convex on $[0,\infty)$,
and
\begin{equation}\label{eq:actual-volume-min}
 |\mathcal M_t(K)|\ge e^{-nt}|K|\qquad(t\ge0).
\end{equation}
Equality at one time $t>0$ holds if and only if $K$ is an ellipsoid.
For $0<s<T$,
\begin{equation}\label{eq:actual-time-interpolation}
 0\le G_K(s)\le\frac{s}{T}G_K(T),\qquad
 \Delta_s(K)\le(1+\Delta_T(K))^{s/T}-1.
\end{equation}
Unless $K$ is an ellipsoid, $\Delta_t(K)$ is strictly increasing on
$(0,\infty)$. Conversely, every $t\ge T>0$ satisfies
\begin{equation}\label{eq:actual-forward-growth}
 1+\Delta_t(K)\ge(1+\Delta_T(K))^{t/T}.
\end{equation}
\end{theorem}

\begin{proof}
By affine covariance, assume that $K$ is isotropic. Apply
Proposition~\ref{prop:frozen-rate-laws} with $J=K$ and $f=f_K$.
It gives log-convexity and \eqref{eq:actual-volume-min}. Equality at
a positive time is equivalent to $f_K=1$ almost everywhere, hence to
$\mu_K=\nu_K$. Lemma~\ref{lem:rigidity} then gives
$K=\mathbb D_2^n$. Conversely this ball has $f_K=1$ and melts by
$\mathcal M_t(K)=e^{-t}K$. Affine covariance gives exactly the
ellipsoids as equality cases for arbitrary bodies.

The function $G_K(t)=nt+\log(|\mathcal M_t(K)|/|K|)$ is convex,
nonnegative and zero at $t=0$. Thus
$G_K(s)\le(s/T)G_K(T)$ for $0\le s\le T$, which proves
\eqref{eq:actual-time-interpolation}; applying the same inequality
with $s=T$ proves \eqref{eq:actual-forward-growth}. For a
nonellipsoid, the equality characterization gives $G_K(s)>0$ at
every $s>0$. Hence
$G_K(T)\ge(T/s)G_K(s)>G_K(s)$ when $T>s>0$, proving the strict
increase of $\Delta_t(K)$.
\end{proof}

\begin{theorem}[One volume observation controls the earlier trajectory]
\label{thm:actual-volume-TV}
Let $T>0$ and put $\Delta=\Delta_T(K)$. With
$d_K=\TV(\widehat\mu_K,\nu_{K,b_K})$ (equal to $\TV(\mu_K,\nu_K)$ for isotropic $K$), one has
\begin{equation}\label{eq:actual-volume-TV}
 d_K\le\frac{\sqrt{2\Delta}}{nT}.
\end{equation}
For every $0\le s\le T$, writing $\theta=s/T$,
\begin{align}
 \frac{|\mathcal M_s(K)\mathbin\triangle H_s(K)|}{e^{-ns}|K|}
 &\le (1+\Delta)^\theta-1+2\theta\sqrt{2\Delta}
       \label{eq:actual-trajectory-symmdiff}\\
 &\le\theta\bigl(\Delta+2\sqrt{2\Delta}\bigr).\notag
\end{align}
In particular these are global bounds for the convexified
trajectory, valid even for nonsmooth bodies.
\end{theorem}

\begin{proof}
Assume first that $K$ is isotropic. Proposition~\ref{prop:frozen-rate-laws}(ii),
with $J=K$ and $f=f_K$, gives \eqref{eq:actual-volume-TV} and
\[
 \frac{|\mathcal M_s(K)\mathbin\triangle e^{-s}K|}{e^{-ns}|K|}
       \le\Delta_s(K)+2nsd_K.
\]
For $0\le s\le T$, use \eqref{eq:actual-time-interpolation} and
$d_K\le\sqrt{2\Delta}/(nT)$ to obtain the first bound in
\eqref{eq:actual-trajectory-symmdiff}. The second follows from
$(1+\Delta)^\theta\le1+\theta\Delta$ for $0\le\theta\le1$.
Affine transport from isotropic position preserves the displayed
volume ratios and total variation and sends $e^{-s}K^{\rm iso}$ to
$H_s(K)$, proving the result for every original body.
\end{proof}

\begin{theorem}[The global logarithmic volume-decay rate]
\label{thm:actual-decay-rate}
Set $m(K)=\operatorname*{ess\,inf}_{\nu_{K^{\rm iso}}} f_{K^{\rm iso}}$.
This is the sharp essential lower density, which can be larger than
the explicit lower bound $m_{K^{\rm iso}}$ in Lemma~\ref{lem:flux}.
For isotropic $K$, this is simply the essential infimum of $f_K$.
Then $0<m(K)\le1$ and
\begin{equation}\label{eq:actual-decay-rate}
 \lim_{t\to\infty}-\frac1{nt}
       \log\frac{|\mathcal M_t(K)|}{|K|}=m(K).
\end{equation}
Moreover $m(K)=1$ if and only if $K$ is an ellipsoid. Thus every
nonellipsoid has
\begin{equation}\label{eq:actual-relative-decay}
 \frac{|\mathcal M_t(K)|}{e^{-nt}|K|}
     =\exp\bigl(n(1-m(K))t+o(t)\bigr)\longrightarrow\infty.
\end{equation}
No condition on the dimension or regularity of the minimizing set is
required. The right logarithmic volume-loss rate
\[
 r_K(t)=-\frac1n\frac{d^+}{dt}\log|\mathcal M_t(K)|
\]
exists for $t\ge0$, is nonincreasing, lies in $[m(K),1]$, and converges
to $m(K)$ as $t\to\infty$. For strictly convex $C^{1,\beta}$ initial bodies with $0<\beta<1$,
Lemma~\ref{lem:melting} gives $r_K(0)=1$.
\end{theorem}

\begin{proof}
Assume that $K$ is isotropic. Lemma~\ref{lem:flux} gives $m(K)>0$,
and the mean-one identity gives $m(K)\le1$.
Proposition~\ref{prop:frozen-rate-laws}(iii), applied with $J=K$
and $f=f_K$, proves \eqref{eq:actual-decay-rate} and all the
assertions about $r_K$ except its stated initial value on the smooth
class. Since $f_K\ge m(K)$ almost everywhere and $\int f_K\,d\nu_K=1$,
the identity $m(K)=1$ is equivalent to $f_K=1$ almost everywhere.
Lemma~\ref{lem:rigidity} and affine covariance therefore identify
exactly the ellipsoids. For a nonellipsoid $m(K)<1$, and
\eqref{eq:actual-decay-rate} gives \eqref{eq:actual-relative-decay}.
Finally, Lemma~\ref{lem:melting} yields $r_K(0)=1$ under the stated
strict convexity and $C^{1,\beta}$ assumptions. Affine covariance
transfers the conclusions to arbitrary original bodies.
\end{proof}

\subsection{A dimension-only global shape modulus, without boundary regularity}

This is a global compactness consequence with a nonexplicit modulus;
it is not an explicit power-law stability theorem.

\begin{theorem}[Global stability from the finite-time melting volume]
\label{thm:actual-volume-shape-modulus}
There is a nondecreasing function $\varpi_n:[0,\infty)\to[0,\infty)$,
depending only on $n$, with $\varpi_n(s)\to0$ as $s\downarrow0$, such that
every convex body and every $T>0$ satisfy
\begin{equation}\label{eq:actual-volume-shape-modulus}
 d_H\bigl(K^{\rm iso},\mathbb D_2^n\bigr)
 \le\varpi_n\left(\frac{\sqrt{2\Delta_T(K)}}{nT}\right).
\end{equation}
The same modulus satisfies
\begin{equation}\label{eq:actual-rate-shape-modulus}
 d_H\bigl(K^{\rm iso},\mathbb D_2^n\bigr)\le\varpi_n(1-m(K)).
\end{equation}
Thus no preliminary closeness, smoothness or common curvature bounds
are needed. The distance is measured in the canonical isotropic
coordinates and is affine invariant. For isotropic $K$, the left sides are simply $d_H(K,\mathbb D_2^n)$.
\end{theorem}

\begin{proof}
Let $\mathcal C_n$ be the class of isotropic convex bodies of volume one.
We first give elementary dimension-only bounds. If $x_0\in K\in\mathcal C_n$,
its half homothetic copy $S=x_0/2+K/2$ is contained in $K$, has relative
volume $2^{-n}$ and centroid $x_0/2$. Taking $u=x_0/\lVert x_0\rVert_2$ when $x_0\ne0$,
Jensen gives
\[
 L_K^2=\int_K\langle x,u\rangle^2\,dx
 \ge2^{-n}\left(\frac{\lVert x_0\rVert_2}{2}\right)^2.
\]
Hence $K\subset L_KR_n B_2^n$, where $R_n=2^{n/2+1}$. If $h=h_K(u)$ and
$X=\langle x,u\rangle$ under uniform probability on $K$, then
$-L_KR_n\le X\le h$, $\mathbb E X=0$ and $\mathbb E X^2=L_K^2$.
The inequality $(h-X)(X+L_KR_n)\ge0$ gives $L_K^2\le hL_KR_n$.
Consequently
\[
 \frac{L_K}{R_n}B_2^n\subset K\subset L_KR_nB_2^n.
\]
Since $|K|=1$, we have
$\omega_n^{-1/n}/R_n\le L_K\le R_n\omega_n^{-1/n}$, and therefore
\[
 R_n^{-2}\mathbb D_2^n\subset K\subset R_n^2 \mathbb D_2^n
 \qquad(K\in\mathcal C_n).
\]
Blaschke selection and continuity of volume and moments therefore make
$\mathcal C_n$ compact in Hausdorff distance. All limit bodies have
nonempty interior and remain isotropic of volume one.

Cone probability is weakly continuous on this class: its radial
representation has angular density proportional to $\rho_K^n$, and
the radial functions converge uniformly under these uniform inner and
outer bounds. Equilibrium probability is weakly continuous as well.
Indeed, if $K_i\to K$, then
$(1-\varepsilon_i)K\subset K_i\subset(1+\varepsilon_i)K$ for some
$\varepsilon_i\to0$. Capacity monotonicity and homogeneity give
$\Capacity(K_i)\to\Capacity(K)$. Every weak limit $\mu$ of the
equilibrium probabilities is supported on $K$. Write
\[
 I_\Gamma(\eta)=\iint\Gamma_n(x-y)\,d\eta(x)\,d\eta(y).
\]
The classical minimum-energy characterization of equilibrium
probability gives the unique minimum $\Capacity(K)^{-1}$ among
probabilities supported on $K$; see \cite[Chs.~I--II]{Landkof1972}.
The normalization can also be checked directly. For a probability
$\eta$ of finite energy on $K$, the identity
$\Gamma_n*\mu_K=\Capacity(K)^{-1}$ on $K$ gives
\[
 I_\Gamma(\eta,\mu_K)=I_\Gamma(\mu_K)=\Capacity(K)^{-1},\qquad
 I_\Gamma(\eta)=\Capacity(K)^{-1}+I_\Gamma(\eta-\mu_K).
\]
Here $I_\Gamma(\eta,\mu_K)$ is the corresponding bilinear energy.
Newtonian energy is strictly positive definite: by regularization,
$I_\Gamma(\zeta)=\int\lVert \nabla(\Gamma_n*\zeta)\rVert_2^2\,dx$ for compactly
supported signed measures of finite energy, and zero energy forces
$\zeta=0$. Thus the last term is nonnegative and vanishes only for
$\eta=\mu_K$. Probabilities of infinite energy cannot minimize.
Lower semicontinuity of the nonnegative Newtonian energy gives
\[
 I_\Gamma(\mu)\le\liminf_i I_\Gamma(\mu_{K_i})
       =\Capacity(K)^{-1}.
\]
The opposite inequality follows from the equilibrium minimization
principle. Uniqueness therefore identifies $\mu=\mu_K$.

Define
\[
 \varpi_n(s)=\sup\{d_H(K,\mathbb D_2^n):
   K\in\mathcal C_n,\ \TV(\mu_K,\nu_K)\le s\}.
\]
This is finite and nondecreasing. If it failed to tend to zero at zero,
compactness would give $K_i\to K$ with the distances bounded away
from zero and $\TV(\mu_{K_i},\nu_{K_i})\to0$.
The two weak-continuity assertions would force $\mu_K=\nu_K$.
Equilibrium--cone rigidity and isotropic position make
$K=\mathbb D_2^n$, a contradiction. Apply
\eqref{eq:actual-volume-TV} on the isotropic representative to obtain
\eqref{eq:actual-volume-shape-modulus}. Finally, for isotropic $K$,
\[
 \TV(\mu_K,\nu_K)
       =\int_{\partial K}(1-f_K)_+\,d\nu_K\le1-m(K),
\]
Applying this to the isotropic representative proves
\eqref{eq:actual-rate-shape-modulus}.
\end{proof}

\section{Initial comparison with classical floating bodies}\label{sec:floating-tests}\label{subsec:matching}
The first-order difference between floating and melting is determined
by $\mu_K-\alpha_K$ in isotropic position, and by
$\widehat\mu_K-\alpha_K$ in arbitrary coordinates, with the probabilities fixed in
Section~\ref{sec:equilibrium}. We first record their density
transformations, then pass from cap heights and radial generators to
the support functions of the actual convex bodies.

Let $n\ge3$, $\omega_d=|B_2^d|$, and set
\[
\beta_n=\frac{2}{n+1},\qquad
b_n=\frac12\left(\frac{n+1}{\omega_{n-1}}\right)^{\!\beta_n}.
\]
Let $K\subset\R^n$ be $C^2_+$, with positive Gauss curvature $\kappa_K$ and outer unit normal $\mathbf n$. Put
\[
A_K=\as(K)=\int_{\partial K}\kappa_K(x)^{1/(n+1)}\dd S(x),\qquad
p_K^{\rm aff}(x)=\frac{\kappa_K(x)^{1/(n+1)}}{A_K}.
\]
Thus $\alpha_K=p_K^{\rm aff}\dd S$. For the general-coordinate formulas,
set $J=K^{\rm iso}$, write $S_K^{-1}(x)=Ax+c$ (so $c=b_K$), and put
$p_J=q_J/\Capacity(J)$ and $\widehat\mu_K=\widehat p_K\dd S$.
For $x\in\partial J$, the normal and surface Jacobian transform as
\[
 \mathbf n_K(Ax+c)=\frac{A^{-T}\mathbf n_J(x)}{\lVert A^{-T}\mathbf n_J(x)\rVert_2},\qquad
 dS_K(Ax+c)=|\det A|\,\lVert A^{-T}\mathbf n_J(x)\rVert_2\,dS_J(x).
\]
Consequently,
\begin{equation}\label{eq:transported-density}
 \widehat p_K(Ax+c)=
 \frac{p_J(x)}{|\det A|\,\lVert A^{-T}\mathbf n_J(x)\rVert_2}.
\end{equation}
This definition is independent of the orthogonal ambiguity in the
normalized representative. In isotropic coordinates,
$\widehat p_K=p_K=q_K/\Capacity(K)$; in general the two densities differ.
Normalized affine surface area also commutes with affine pushforward:
the curvature transforms by
\[
 \kappa_K(Ax+c)=
 \frac{\kappa_J(x)}{|\det A|^2\lVert A^{-T}\mathbf n_J(x)\rVert_2^{n+1}},
\]
so its unnormalized measure acquires the constant factor
$|\det A|^{(n-1)/(n+1)}$. Thus
$\alpha_K=(x\mapsto Ax+c)_\#\alpha_J$.

Define the classical \emph{volume} floating body by
\[
K_\delta=\bigcap\big\{H^+: |K\cap H^-|\le\delta\big\},
\]
and let $\mathcal M_t(K)$ denote the actual (convexified) affinely normalized frozen capacitary melt. Its initial inward normal speed is $n|K|\widehat p_K$; this follows by applying the radial definition in isotropic coordinates and then affine covariance.
For isotropic $K$, this speed is simply $np_K$, and the time in
\eqref{eq:time} is $b_nA_K\delta^{\beta_n}/n$.

\begin{theorem}[Exact first-order floating--melting discrepancy]\label{thm:matching}
For every $C^2_+$ body $K\subset\R^n$, let
\begin{equation}\label{eq:time}
 t_K(\delta)=\frac{b_n A_K}{n|K|}\,\delta^{\beta_n}.
\end{equation}
Then, uniformly in $u\in\Sph^{n-1}$, writing $x_K(u)$ for the unique point with normal $u$,
\begin{equation}\label{eq:profile}
\lim_{\delta\downarrow0}\delta^{-\beta_n}\Bigl(h_{K_\delta}(u)-h_{\mathcal M_{t_K(\delta)}(K)}(u)\Bigr)
=b_n A_K\bigl(\widehat p_K-p_K^{\rm aff}\bigr)(x_K(u)).
\end{equation}
In particular,
\begin{equation}\label{eq:hd}
\lim_{\delta\downarrow0}\frac{d_H\!\left(K_\delta,\mathcal M_{t_K(\delta)}(K)\right)}{\delta^{\beta_n}}
=b_n A_K\|\widehat p_K-p_K^{\rm aff}\|_{L^\infty(\partial K)}.
\end{equation}
The two bodies have the same leading volume loss,
\begin{equation}\label{eq:vol}
|K|-|K_\delta|=b_n A_K\delta^{\beta_n}+o(\delta^{\beta_n}),\qquad
|K|-|\mathcal M_{t_K(\delta)}(K)|=b_n A_K\delta^{\beta_n}+o(\delta^{\beta_n}).
\end{equation}
Consequently, first-order Hausdorff matching occurs if and only if
$\widehat\mu_K$ equals normalized affine surface-area probability $\alpha_K$.
If $K$ is sufficiently close, after affine normalization, to a Euclidean ball in $C^{2,\alpha}$, Theorem~\ref{thm:local} then forces $K$ to be an ellipsoid; see Problem~\ref{prob:global-initial} for the general case.
\end{theorem}

\begin{corollary}[Matching by equal volumes]\label{cor:equal-volumes}
For sufficiently small $\delta>0$ there is a unique small $s_K(\delta)>0$ with
$|\mathcal M_{s_K(\delta)}(K)|=|K_\delta|$. It satisfies
$s_K(\delta)=t_K(\delta)+o(\delta^{\beta_n})$, and the limit in \eqref{eq:hd} remains valid with $s_K(\delta)$ instead of $t_K(\delta)$.
\end{corollary}

\begin{corollary}[Crossing of the two bodies]\label{cor:crossing}
If $\widehat\mu_K\ne\alpha_K$, then for all sufficiently small $\delta>0$ the signed support-function difference
$h_{K_\delta}-h_{\mathcal M_{t_K(\delta)}(K)}$ takes both positive and negative values. In particular neither of the two bodies contains the other. The assertion remains true with the exactly volume-matched time $s_K(\delta)$.
\end{corollary}
\begin{proof}
The continuous densities $\widehat p_K$ and $p_K^{\rm aff}$ both integrate to one on $\partial K$. Unless they are identical, their difference has both signs. Apply the uniform asymptotic \eqref{eq:profile} in a positive and a negative direction. The conclusion for $s_K$ follows from Corollary~\ref{cor:equal-volumes}.
\end{proof}

\begin{theorem}[Exact synchronization on ellipsoids]\label{thm:ellipsoids}
If $E\subset\R^n$ is an ellipsoid, then there is a strictly increasing function $\tau_E(\delta)>0$, defined for $0<\delta<|E|/2$, such that
\[
E_\delta=\mathcal M_{\tau_E(\delta)}(E)\qquad (0<\delta<|E|/2).
\]
Moreover $\tau_E(\delta)\sim t_E(\delta)$ as $\delta\downarrow0$.
\end{theorem}

\subsection{Cap asymptotics and support intersections}

\begin{lemma}[Uniform cap-volume inversion]\label{lem:caps}
Let $K$ be $C^2_+$. For each $u\in\Sph^{n-1}$ and $s>0$ set
$V_K(u,s)=|\{x\in K:\langle x,u\rangle\ge h_K(u)-s\}|$.
Then, uniformly in $u$ as $s\downarrow0$,
\begin{equation}\label{eq:cap}
V_K(u,s)=\frac{2^{(n+1)/2}\omega_{n-1}}{n+1}\frac{s^{(n+1)/2}}{\sqrt{\kappa_K(x_K(u))}}\,(1+o(1)).
\end{equation}
Consequently the cap height cutting off volume $\delta$ satisfies
\begin{equation}\label{eq:capheight}
s_\delta(u)=b_n\kappa_K(x_K(u))^{1/(n+1)}\delta^{\beta_n}+o(\delta^{\beta_n})
\end{equation}
uniformly in $u$.
\end{lemma}
\begin{proof}
Write $\partial K$ near the exposed point $x_K(u)$ as an inward normal graph over its tangent plane. In orthonormal principal coordinates its depth is
$\frac12\sum_{i=1}^{n-1}k_i(u)y_i^2+o(\lVert y\rVert_2^2)$.
The $C^2$ boundary, strictly positive principal curvatures and compactness of the normal sphere make the remainder uniform. Integrate the resulting paraboloidal cap; substituting
$y_i=(2s/k_i(u))^{1/2}z_i$ gives
\[
\frac{2^{(n-1)/2}s^{(n+1)/2}}{\sqrt{\kappa_K(x_K(u))}}
\int_{B_2^{n-1}}(1-\lVert z\rVert_2^2)\dd z
=\frac{2^{(n+1)/2}\omega_{n-1}}{n+1}
\frac{s^{(n+1)/2}}{\sqrt{\kappa_K(x_K(u))}}.
\]
Dominated comparison with uniformly nearby positive quadratic forms controls the relative remainder. Uniform inversion yields \eqref{eq:capheight}.
\end{proof}

A Wulff intersection is the convex body obtained by intersecting
supporting halfspaces with direction-dependent offsets. The next
lemma converts such offsets into a uniform first-order change of the
support function; it is the step that transfers the cap asymptotics to
the floating body itself.

\begin{lemma}[First variation of Wulff intersections]\label{lem:wulff}
Suppose $h$ is the support function of a $C^2_+$ body and $a\in C(\Sph^{n-1})$. If $g_t=h-ta+o(t)$ uniformly, set
$W_t=\bigcap_{u\in\Sph^{n-1}}\{x:\langle x,u\rangle\le g_t(u)\}$. Then
$h_{W_t}=h-ta+o(t)$ uniformly.
\end{lemma}
\begin{proof}
Fix $\eta>0$ and choose smooth $a_\eta$ with $\|a-a_\eta\|_\infty<\eta$. For $t$ sufficiently small, the uniform error in $g_t$ has norm at most $t\eta$, so
$h-t(a_\eta+2\eta)\le g_t\le h-t(a_\eta-2\eta)$.
Since $\nabla^2_\Sph h+hI$ is uniformly positive definite and $a_\eta$ is smooth, the two outer expressions are themselves support functions for all sufficiently small $t$. Their Wulff bodies sandwich $W_t$. Thus
$\|h_{W_t}-(h-ta)\|_\infty\le3t\eta$. Let $\eta\downarrow0$.
\end{proof}

\begin{lemma}[Volume variation from a uniform support profile]
\label{lem:volumeprofile}
Let $K$ and $L_t$ be convex bodies and suppose
$h_{L_t}=h_K-ta+o(t)$ uniformly, where $a\in C(\Sph^{n-1})$.
Then
\[
 |K|-|L_t|=t\int_{\Sph^{n-1}}a\,dS_K+o(t)
 =t\int_{\partial K}a(\mathbf n_K(x))\dd S(x)+o(t).
\]
Here $S_K$ is the surface-area measure on the sphere; no regularity
or positive-curvature assumption on $K$ is needed.
\end{lemma}
\begin{proof}
For any convex body $L$, differentiate the mixed-volume polynomial
of $(1-s)K+sL$. Integration in $s$ gives
\[
 |L|-|K|=\int_0^1\int_{\Sph^{n-1}}
 (h_L-h_K)\,dS_{(1-s)K+sL}\,ds.
\]
As $L_t\to K$, the intermediate Minkowski combinations converge
to $K$ uniformly in $s$. Weak continuity of surface-area measures
and the uniform convergence $(h_{L_t}-h_K)/t\to-a$ give the limit.
The final equality is the defining pushforward formula for $S_K$;
see \cite{Schneider} for these mixed-volume identities.
\end{proof}

\begin{corollary}[Uniform floating support profile]\label{cor:floating}
For $K\in C^2_+$,
\[
 h_{K_\delta}(u)=h_K(u)-b_n\kappa_K(x_K(u))^{1/(n+1)}\delta^{\beta_n}+o(\delta^{\beta_n})
\]
uniformly in $u\in\Sph^{n-1}$.
\end{corollary}
\begin{proof}
By definition $K_\delta$ is the Wulff intersection of the halfspaces
$\langle x,u\rangle\le h_K(u)-s_\delta(u)$.
Use Lemmas~\ref{lem:caps} and~\ref{lem:wulff}.
\end{proof}

\subsection{Uniform first variations and proof of the comparison}
\begin{lemma}[Uniform first variation of genuine melting]\label{lem:melting}
Let $K$ be strictly convex, contain the origin in its interior, and have
$C^{1,\eta}$ boundary for some $0<\eta<1$. With
$p_K=q_K/\Capacity(K)$, the physical-coordinate melt satisfies
\[
 h_{C_t(K)}(u)=h_K(u)-n|K|p_K(x_K(u))\,t+o(t)
\]
uniformly on $\Sph^{n-1}$. The same identity holds for the affine-normalized melting family $\mathcal M_t(K)$ on any strictly convex $C^{1,\eta}$ body, with $p_K$ replaced by $\widehat p_K$.
Consequently $|\mathcal M_t(K)|=|K|-n|K|t+o(t)$.
\end{lemma}
\begin{proof}
First use the physical probabilities on $K$. The radial endpoints are
$e^{-tf_K(x)}x$, where $f_K=n|K|p_K/(x\cdot\mathbf n)$.
Their convex hull, with the origin included, has support
\[
 h_{C_t(K)}(u)=\max\big\{0,\max_{x\in\partial K}e^{-tf_K(x)}x\cdot u\big\}.
\]
The density is continuous and positive by
Lemma~\ref{lem:continuous-flux}. At $t=0$, strict convexity makes
the maximizer $x_K(u)$ unique, and the support-point map is continuous.
For small $t$, the origin cannot maximize, uniformly in $u$.
Choose any maximizer $x_t(u)\in\partial K$.
Compactness and uniqueness show that
$\sup_u\lVert x_t(u)-x_K(u)\rVert_2\to0$: otherwise a convergent sequence
$(t_j,u_j,x_{t_j}(u_j))$ would produce a second support point in
the limiting direction. Uniform Taylor expansion of the exponential,
testing below at $x_K(u)$ and above at $x_t(u)$, now gives
\[
 h_K(u)-t f_K(x_K(u))h_K(u)+O(t^2)
 \le h_{C_t(K)}(u)
 \le h_K(u)-t f_K(x_t(u))\langle x_t(u),u\rangle+O(t^2).
\]
Uniform continuity of $f_K$ gives the asserted uniform $o(t)$
remainder. For $K=AJ+c$ the support identity
$h_{\mathcal M_t(K)}(u)=\langle c,u\rangle+
\lVert A^Tu\rVert_2h_{C_t(J)}(A^Tu/\lVert A^Tu\rVert_2)$ and
\eqref{eq:transported-density} transform the coefficient into
$n|K|\widehat p_K(x_K(u))$. This also handles translations.
Applying Lemma~\ref{lem:volumeprofile} and using
$\int\widehat p_K\dd S=1$ gives the volume expansion.
\end{proof}

\begin{proof}[Proof of Theorem~\ref{thm:matching}]
Combine Corollary~\ref{cor:floating} and Lemma~\ref{lem:melting} with $t=t_K(\delta)$. By definition of $p_K^{\rm aff}$,
\[
 b_n\kappa_K(x)^{1/(n+1)}=b_n A_Kp_K^{\rm aff}(x),\qquad
 n|K|\widehat p_K(x)t_K(\delta)=b_n A_K\widehat p_K(x)\delta^{\beta_n}.
\]
Subtracting the two support expansions proves \eqref{eq:profile}. The Euclidean Hausdorff distance of convex bodies is the uniform norm of the difference of their support functions, proving \eqref{eq:hd}. Lemma~\ref{lem:volumeprofile} applied to the floating support expansion gives
$|K|-|K_\delta|=b_n\int_{\partial K}\kappa_K^{1/(n+1)}\dd S\,\delta^{\beta_n}+o(\delta^{\beta_n})$.
For the melt, the \emph{uniform support expansion} of Lemma~\ref{lem:melting} and Lemma~\ref{lem:volumeprofile} imply
$|\mathcal M_t(K)|=|K|-t\int_{\partial K}n|K|\widehat p_K\dd S+o(t)
=|K|-n|K|t+o(t)$.
Substituting \eqref{eq:time} proves \eqref{eq:vol}. Since both densities are continuous, the right side of \eqref{eq:hd} vanishes precisely when the two probabilities agree. The final local-rigidity conclusion invokes the independently stated local theorem in Theorem~\ref{thm:local} below and does not assert its global analogue.
\end{proof}

\begin{proof}[Proof of Corollary~\ref{cor:equal-volumes}]
The melting volumes are continuous and strictly decreasing by
Theorem~\ref{thm:global}, and
Lemma~\ref{lem:melting} gives right derivative $-n|K|$ at zero, so for every sufficiently small $\delta>0$ a unique small time $s_K(\delta)$ realizes the floating body's volume. Formula \eqref{eq:vol} implies $s_K(\delta)=t_K(\delta)+o(\delta^{\beta_n})$. Lemma~\ref{lem:melting} shows that replacing $t_K$ by $s_K$ modifies the support function by $o(\delta^{\beta_n})$ uniformly.
\end{proof}

\begin{proof}[Proof of Theorem~\ref{thm:ellipsoids}]
Write $E=c+A B_2^n$ with $A$ invertible. Both floating bodies and the affinely normalized melt are affine-covariant (for floating, the cap volume scales by $|\det A|$). Hence it suffices to work with the unit ball. Rotational invariance and strict monotonicity of spherical cap volume imply $(B_2^n)_\varepsilon=r(\varepsilon)B_2^n$ for $0<\varepsilon<\omega_n/2$, with $r(\varepsilon)\in(0,1)$, $r(\varepsilon)\uparrow1$ as $\varepsilon\downarrow0$. On the ball, equilibrium probability equals cone probability and the frozen speed is one, so $\mathcal M_t(B_2^n)=e^{-t}B_2^n$. Set
$\tau_E(\delta)=-\log r(\delta/|\det A|)$.
The small-cap asymptotic gives the asserted equivalence with $t_E(\delta)$.
\end{proof}

\section{Homothety and terminal synchronization}\label{sec:rigidity}

Two complementary geometric rigidity tests are developed here.
A homothetic snapshot tests the melt at a single positive time,
whereas terminal synchronization compares the limiting shapes of the
rescaled melt and the classical floating body. Their hypotheses and
mechanisms differ, even though both identify ellipsoids.

\subsection{A centered homothetic snapshot}
\begin{theorem}[Rigidity of a centered homothetic melting snapshot]\label{thm:floating-homothety}
Let $J$ be strictly convex with $0\in\operatorname{int}J$ and assume that $f_J$ has a positive continuous representative on $\partial J$. If, for some $t_0>0$ and $c>0$, the \emph{actual convexified} melt satisfies $C_{t_0}(J)=cJ$, then $f_J\equiv1$ and $c=e^{-t_0}$. Consequently, for isotropic $J$, where $C_t(J)=\mathcal M_t(J)$, this is equivalent to $J=\mathbb D_2^n$. The corresponding affinely normalized result for arbitrary bodies characterizes ellipsoids. No assumption that $t_0$ is small is required.
\end{theorem}
\begin{proof}
The set $S=\{0\}\cup\{e^{-t_0 f_J(x)}x:x\in\partial J\}$ is compact and $C_{t_0}(J)=\conv S$. Strict convexity makes every $cx$, $x\in\partial J$, an extreme point of $cJ$. By Carath\'eodory's theorem, each extreme point of the convex hull of a compact set belongs to that set. Hence $cx=e^{-t_0f_J(y)}y$ for some $y\in\partial J$. Both $x$ and $y$ lie on the same positive ray, so $x=y$. Thus $e^{-t_0f_J(x)}=c$ at every boundary point. The density $f_J$ is constant; its cone-probability mean is one by~\eqref{eq:meanone}, so $f_J\equiv1$. The inverse-Newton rigidity lemma~\ref{lem:rigidity} gives the ball in isotropic coordinates. The ellipsoid statement follows by affine equivariance.
\end{proof}

\subsection{Quantitative stability of a homothetic snapshot}
\label{sec:snapshot-stability}

We strengthen the global volume modulus of
Theorem~\ref{thm:actual-volume-shape-modulus} and quantify the
centered homothety problem of Theorem~\ref{thm:floating-homothety}.
The inputs are a homothetic-snapshot discrepancy or the scalar
melting-volume excess. Uniformity is asserted on the regular classes
specified below, with no initial proximity to an ellipsoid assumed.

Fix $n\ge3$, $0<\alpha<1$, positive $r,R,H,\lambda$, and
$0<t_-\le t_+<\infty$. Let $\mathcal C$ be the class of isotropic convex bodies $K$ satisfying
\begin{equation}\label{eq:snapshot-controlled-class}
 rB_2^n\subset K\subset RB_2^n,\qquad
 \|\rho_K\|_{C^{2,\alpha}(\Sph^{n-1})}\le H,\qquad
 \kappa_i(K)\ge\lambda\quad(1\le i\le n-1).
\end{equation}
Here $\rho_K$ is the radial function and $\kappa_i$ are principal
curvatures. An upper curvature bound follows from the stated radial
bound and $r>0$. Write $R_0=\omega_n^{-1/n}$ for the radius of $\mathbb D_2^n$ and
\[
 f_K=\frac{d\mu_K}{d\nu_K},\qquad
 \mathcal M_t(K)=\conv\bigl(\{0\}\cup
       \{e^{-tf_K(x)}x:x\in\partial K\}\bigr).
\]
The continuous positive representatives are used throughout this subsection.
Define
\begin{equation}\label{eq:snapshot-actual-defects}
 \delta_t(K)=\inf_{c>0}d_H(\mathcal M_t(K),cK),\qquad
 \Delta_t(K)=e^{nt}|\mathcal M_t(K)|-1.
\end{equation}
For an arbitrary initial body $H$, its isotropic representative is
$H^{\rm iso}$ and its actual melting volume gives
$\Delta_t(H^{\rm iso})=e^{nt}|\mathcal M_t(H)|/|H|-1$.
The discrepancy $\delta_t(H^{\rm iso})$ is also affine invariant, since
isotropic representatives differ only by an orthogonal map. We use the affine
Banach--Mazur distance
\[
 \BM(K,B_2^n)=
 \inf\{a\ge1:K\subset E\subset z+a(K-z),
       z\in\operatorname{int}K,\ E\text{ an ellipsoid}\}.
\]
For convex bodies, $d_H(A,B)=\|h_A-h_B\|_{L^\infty(\Sph^{n-1})}$.

\begin{theorem}[Global power stability from a snapshot or its volume]
\label{thm:snapshot-power}
There is a constant $C$, depending only on the parameters in
\eqref{eq:snapshot-controlled-class}, on $n$, and on $t_-,t_+$, such that
for every $K\in\mathcal C$ and $t\in[t_-,t_+]$,
\begin{align}
 d_H(K,\mathbb D_2^n)&\le C\,\delta_t(K)^{1/4},
                 \label{eq:snapshot-snapshot-power}\\
 d_H(K,\mathbb D_2^n)&\le C\,\Delta_t(K)^{1/[2(n+1)]}.
                 \label{eq:snapshot-volume-power}
\end{align}
Both estimates also hold with the left side replaced by
$\BM(H,B_2^n)-1$ whenever $H^{\rm iso}\in\mathcal C$, using
$\delta_t(H^{\rm iso})$ and the actual volume defect of $\mathcal M_t(H)$.
No initial proximity to an ellipsoid is assumed. The exponents are not
asserted optimal, and the class constant is not explicit.
\end{theorem}

\subsubsection{Uniform density control and a support gap}

Boundary Schauder estimates for the exterior capacitary potential,
whose values lie between zero and one, give uniform $C^{1,\alpha}$
bounds for the flux pulled back by the radial parametrization; see
\cite{GilbargTrudinger}. The boundary charts are uniformly controlled by
\eqref{eq:snapshot-controlled-class}. Capacity lies between the capacities
of $rB_2^n$ and $RB_2^n$, and the support function is at least $r$.
Using
\[
 f_K(x)=\frac{n|K|q_K(x)}
              {\Capacity(K)\langle x,\mathbf n_K(x)\rangle},
\]
we obtain a constant $M\ge1$ such that, for all $K\in\mathcal C$,
\begin{equation}\label{eq:snapshot-density-bounds}
 0<f_K\le M,\qquad
 \|f_K^{\rm rad}\|_{C^{0,1}(\Sph^{n-1})}\le M,
 \qquad f_K^{\rm rad}(\theta)=f_K(\rho_K(\theta)\theta).
\end{equation}
Enlarging $M$ absorbs the equivalence of the relevant boundary charts.

The lower principal-curvature bound has a useful global consequence.
If $x_K(u)$ is the support point with normal $u$, then
\begin{equation}\label{eq:snapshot-support-gap}
 h_K(u)-\langle y,u\rangle
       \ge\frac\lambda2\lVert x_K(u)-y\rVert_2^2
       \qquad(y\in K).
\end{equation}
Indeed, the curvature-radius matrix of $h_K$ is at most
$\lambda^{-1}I$. Hence $\lambda^{-1}-h_K$ is a support function,
say of $L$, and $K+L=\lambda^{-1}B_2^n$. At $u$ one has
$x_L(u)=\lambda^{-1}u-x_K(u)$. The inequality
$\lVert y+x_L(u)\rVert_2\le\lambda^{-1}$, expanded as a square, is exactly
\eqref{eq:snapshot-support-gap}.

\subsubsection{Recovering the density through genuine convexification}

\begin{lemma}[Quantitative inversion of a homothetic snapshot]
\label{lem:snapshot-snapshot-density}
Uniformly for $K\in\mathcal C$ and $t\in[t_-,t_+]$,
\begin{equation}\label{eq:snapshot-density-from-snapshot}
 \|f_K-1\|_{L^\infty(\partial K)}\le C\,\delta_t(K)^{1/2}.
\end{equation}
Moreover, if $\eta=d_H(\mathcal M_t(K),cK)$ is sufficiently small, then
$|c-e^{-t}|\le C\eta^{1/2}$.
\end{lemma}

\begin{proof}
Put $a(x)=e^{-tf_K(x)}$ and $a_*=e^{-t_+M}>0$. Fix $c>0$ and
$\eta=d_H(\mathcal M_t(K),cK)$. We first assume $\eta$ smaller than a fixed
class-dependent threshold. Since $a_*K\subset \mathcal M_t(K)\subset K$,
\[
 a_*-\eta/r\le c\le1+\eta/r.
\]
Thus $a_*/2\le c\le2$ after decreasing the threshold. The upper
Hausdorff inequality gives
\[
 \mathcal M_t(K)\subset cK+\eta B_2^n\subset(c+\eta/r)K.
\]
Every generator $a(y)y$ belongs to $\mathcal M_t(K)$; applying the gauge of
$K$ shows that
\begin{equation}\label{eq:snapshot-generator-upper}
 a(y)\le c+\eta/r\qquad(y\in\partial K).
\end{equation}

Fix $u$ and write $x=x_K(u)$. The support maximum is attained at a
generator $a(y)y$. It is positive, so $\langle y,u\rangle>0$, and
\[
 a(y)\langle y,u\rangle=h_{\mathcal M_t(K)}(u)\ge c h_K(u)-\eta.
\]
Together with \eqref{eq:snapshot-generator-upper} this implies
\[
 (c+\eta/r)\bigl(h_K(u)-\langle y,u\rangle\bigr)
 \le\eta(1+h_K(u)/r)\le\eta(1+R/r).
\]
By \eqref{eq:snapshot-support-gap} and the lower bound for $c$,
$\lVert x-y\rVert_2\le C\eta^{1/2}$. Also
$a(y)\ge(c h_K(u)-\eta)/h_K(u)\ge c-\eta/r$,
where the numerator is positive for the chosen threshold. Thus
$|a(y)-c|\le\eta/r$.

The radial direction map on $\partial K$ is uniformly Lipschitz,
since $\lVert x\rVert_2\ge r$. Equation~\eqref{eq:snapshot-density-bounds} therefore
makes $a$ uniformly Lipschitz on $\partial K$. It follows that
$|a(x)-c|\le C\eta^{1/2}$ for every support point $x$, hence for
every boundary point. As $a$ and $c$ are bounded below, the logarithm
is uniformly Lipschitz on their range. With $b=-(\log c)/t$,
\[
 \|f_K-b\|_\infty\le C\eta^{1/2}.
\]
The cone-probability mean of $f_K$ equals one. Integrating gives
$|b-1|\le C\eta^{1/2}$, and then
$\|f_K-1\|_\infty+|c-e^{-t}|\le C\eta^{1/2}$.
Take an approximating sequence for the infimum over $c$. At
$\delta_t=0$ the same argument by a limit applies. For larger
$\delta_t$, enlarge the constant using the uniform bound for $f_K$.
\end{proof}

\subsubsection{A local inverse for the equilibrium-to-cone ratio}

Let $\sigma$ be probability surface measure on $\Sph^{n-1}$ and
$\langle h\rangle=\int h\,d\sigma$. For the spherical-harmonic decomposition
$h=\sum_{k\ge0}h_k$, let $\Pi_{\le2}$ project onto degrees zero, one
and two, and let $\Pi_{\ge3}=I-\Pi_{\le2}$. Spherical gradients and
Hessians use the round metric. The degree-$k$ eigenvalue of
$-\Delta_{\Sph}$ is $\lambda_k=k(k+n-2)$.

\begin{lemma}[Normalized cone-density inverse near the ball]
\label{lem:snapshot-local-cone-inverse}
Fix $0<\beta<1$. For $\rho_h=1+h$, let $K_h$ denote the corresponding
radial body near the unit ball. If
$b_{K_h}=0$ and $\Sigma_{K_h}=I_n/(n+2)$, then for sufficiently small
$\|h\|_{C^{1,\beta}}$,
\begin{equation}\label{eq:snapshot-local-cone-inverse}
 \|h\|_{C^{1,\beta}(\Sph^{n-1})}
 \le C\|f_{K_h}(\rho_h(\theta)\theta)-1\|_{C^\beta(\Sph^{n-1})}.
\end{equation}
\end{lemma}

\begin{proof}
Set $\phi_h(\theta)=(1+h(\theta))\theta$. The analytic construction
is made on an open neighborhood of zero in $C^{1,\beta}$: its radial
graphs are embedded star-shaped domains with $x\cdot\mathbf n>0$,
and the same potential and cone-density formulas define the extension
there. We restrict the resulting estimate to the convex bodies used
in the theorem. Thus no open-set claim about convexity in the
$C^{1,\beta}$ topology is needed. Let $V_h$ be the Newtonian
single-layer trace operator pulled back by $\phi_h$, with its density
measured against physical surface measure. Real-analytic dependence
of layer potentials on their support and density was established by
Lanza de Cristoforis--Rossi \cite{LanzaCristoforisRossi2004}.
The operator-valued formulation in
\cite[Theorem~3.2(i)]{DallaRivaLuzziniMusolino2022}
gives analytic dependence of
\[
 h\longmapsto V_h\in
 \mathcal L(C^\beta(\Sph^{n-1}),C^{1,\beta}(\Sph^{n-1})).
\]
On degree-$k$ spherical harmonics $V_0$ has eigenvalue
$(2k+n-2)^{-1}$. If $\Lambda_{\rm int}$ is the interior Dirichlet-to-Neumann
map on the unit ball, then
\[
 V_0^{-1}=2\Lambda_{\rm int}+(n-2)I:
 C^{1,\beta}\longrightarrow C^\beta.
\]
The usual harmonic boundary estimate makes this inverse bounded.
The identity holds as an identity of operators, or by harmonic
expansions in distributions; it needs no density assertion in a big
H\"older space. The operator Neumann series makes $V_h^{-1}$ analytic
near zero.

The pullback of the physical flux is $q_h\circ\phi_h=V_h^{-1}1$.
Indeed, its single-layer potential has boundary value one, is identically
one in the interior, and is the decaying capacitary potential outside;
the normal jump identifies its density with the capacitary flux.
The normal, surface Jacobian, support factor, volume and capacity are
analytic in these spaces, with nonzero denominators near the ball.
Consequently $h\mapsto f_{K_h}\circ\phi_h$ is analytic from
$C^{1,\beta}$ to $C^\beta$.

We compute its derivative without a smooth-density approximation.
For $x,y\in\Sph^{n-1}$,
\[
 \nabla\Gamma_n(x-y)\cdot x=-\frac{n-2}{2}\Gamma_n(x-y),\qquad
 \nabla\Gamma_n(x-y)\cdot y=\frac{n-2}{2}\Gamma_n(x-y).
\]
The surface Jacobian has derivative $(n-1)h$. Since $q_0=n-2$,
differentiating the analytic layer equation $V_h(q_h\circ\phi_h)=1$
gives
\[
 V'_0[h]q_0=-\frac{n-2}{2}h
                 +\frac{n(n-2)}2V_0h,
 \qquad
 (q_h\circ\phi_h)'_{h=0}[h]=(n-2)(\Lambda_{\rm int}-I)h.
\]
The derivative of $x\cdot\mathbf n$ is $h$, while the logarithmic derivative
of $n|K_h|/\Capacity(K_h)$ is $2\langle h\rangle$. Therefore
\begin{equation}\label{eq:snapshot-cone-linearization}
 D(f\circ\phi)_0[h]=(\Lambda_{\rm int}-2I)h+2\langle h\rangle.
\end{equation}
In particular the high-mode eigenvalues are $k-2$ for $k\ge3$.

Augment the high-mode density map by the centroid and covariance:
\[
 \mathcal F(h)=\bigl(\Pi_{\ge3}(f_{K_h}\circ\phi_h-1),\,
       b_{K_h},\,\Sigma_{K_h}-I_n/(n+2)\bigr).
\]
The normalization derivatives vanish on high modes and satisfy
\begin{align*}
 Db(0)[h]&=n\int_{\Sph^{n-1}}\theta h(\theta)\,d\sigma(\theta),\\
 D\Sigma(0)[h]&=n\int_{\Sph^{n-1}}\theta\theta^T h(\theta)\,d\sigma(\theta)
                       -\frac{n}{n+2}\langle h\rangle\,I_n.
\end{align*}
They form an isomorphism on the modes of degrees zero, one and two:
constants give the scalar covariance variation, degree one gives the
centroid variation, and traceless quadratics give traceless covariance.

On high modes $D\mathcal F(0)$ is $\Lambda_{\rm int}-2I$. This operator is a
compact perturbation of the isomorphism
$\Lambda_{\rm int}+(n-2)I/2=V_0^{-1}/2$, hence Fredholm of index zero from
$C^{1,\beta}$ to $C^\beta$. Its restriction to high modes still has
index zero, because the removed finite-dimensional block has index
zero. Its kernel on those modes is zero by \eqref{eq:snapshot-cone-linearization},
so that restriction is an isomorphism. Thus the augmented derivative
is an isomorphism. The inverse-function theorem, together with the
zero centroid and covariance residuals, proves
\eqref{eq:snapshot-local-cone-inverse}.
\end{proof}

\subsubsection{Globalization on the stated class}

The class \eqref{eq:snapshot-controlled-class} is precompact in
$C^{2,\alpha'}$ radial topology for every $0<\alpha'<\alpha$, and
in particular in $C^{1,\beta}$ for every fixed $\beta<1$. Limits retain
the inradius, normalization and positive curvature bounds. Equilibrium
fluxes and their cone-density ratios converge uniformly under these
parametrizations, by the same layer-potential continuity or boundary
Schauder theory.

Suppose $\|f_{K_j}-1\|_\infty\to0$ along this class. Every convergent
subsequence has a limit with $\mu_K=\nu_K$. Lemma~\ref{lem:rigidity}
makes the limit an ellipsoid, and isotropic position makes it $\mathbb D_2^n=
R_0B_2^n$. Consequently a sufficiently small uniform cone-density
defect, with a threshold depending only on the class, places the dilation
$K^\flat=K/(\sqrt{n+2}\,L_K)$ in the neighborhood required by
Lemma~\ref{lem:snapshot-local-cone-inverse}. This dilation has centroid
zero and covariance $I_n/(n+2)$, and the density ratio is unchanged
under dilation. Since $|K|=1$, we have $K=|K^\flat|^{-1/n}K^\flat$.
Near the ball, volume and the normalization factor are Lipschitz
continuous in Hausdorff distance, so
\[
 d_H(K,\mathbb D_2^n)\le C_n d_H(K^\flat,B_2^n).
\]
Thus the local inverse estimate in the unit-ball gauge controls the
Hausdorff distance in isotropic position as well. This compactness step
is why the constant is not explicit.

The elementary interpolation estimate and
\eqref{eq:snapshot-density-bounds} give
\begin{equation}\label{eq:snapshot-Holder-interpolation}
 \|f_K^{\rm rad}-1\|_{C^{1/2}}\le C\|f_K^{\rm rad}-1\|_\infty^{1/2}.
\end{equation}
Combining Lemmas~\ref{lem:snapshot-snapshot-density} and
\ref{lem:snapshot-local-cone-inverse}, with $\beta=1/2$, proves
\eqref{eq:snapshot-snapshot-power} whenever the snapshot defect is small.
For the remaining bodies the left side is uniformly bounded, so an
enlargement of the constant proves the estimate on the whole class.

\subsubsection{The scalar melting-volume input}

The radial precursor has volume
$\int e^{-ntf_K}\,d\nu_K$ and is contained in $\mathcal M_t(K)$.
Write $s=nt$. Since $\int f_K\,d\nu_K=1$ and $0\le f_K\le M$,
Taylor's theorem on $[0,M]$ yields
\begin{align}
 \Delta_t(K)
 &\ge\int e^{-s(f_K-1)}\,d\nu_K-1\notag\\
 &\ge\frac{s^2}{2}e^{-s(M-1)}
               \int(f_K-1)^2\,d\nu_K.
                    \label{eq:snapshot-volume-variance}
\end{align}
The coefficient has a positive lower bound on $[t_-,t_+]$.
Cone probability pulled back to the sphere has density
$\rho_K^n/\int\rho_K^n\,d\sigma$, uniformly bounded above and below.
Let $a=\|f_K^{\rm rad}-1\|_\infty$. A uniform Lipschitz bound provides a spherical
cap of radius comparable to $a$ on which $|f_K^{\rm rad}-1|\ge a/2$.
Since the sphere has dimension $n-1$,
\[
 \int(f_K-1)^2\,d\nu_K\ge c a^{n+1}
\]
for small $a$, and the corresponding inverse bound extends to the
bounded class by changing its constant. Hence
\begin{equation}\label{eq:snapshot-sup-from-volume}
 \|f_K^{\rm rad}-1\|_\infty\le C\Delta_t(K)^{1/(n+1)}.
\end{equation}
The same compactness threshold, the local inverse, and
\eqref{eq:snapshot-Holder-interpolation} prove \eqref{eq:snapshot-volume-power}.
This completes the two Hausdorff estimates.

If $d_H(K,\mathbb D_2^n)\le\varepsilon<R_0/2$, then
$(R_0-\varepsilon)B_2^n\subset K\subset(R_0+\varepsilon)B_2^n$.
It follows that $\BM(K,B_2^n)-1\le C\varepsilon$.
For larger defects use $rB_2^n\subset K\subset RB_2^n$ and enlarge
$C$. Affine invariance gives the conclusions for $H$ in its original
coordinates, and proves Theorem~\ref{thm:snapshot-power}.

\begin{remark}[Exponents and uniformity]
Using any fixed $0<\beta<1$ in the local inverse and the interpolation
$\|f_K^{\rm rad}-1\|_{C^\beta}\le C\|f_K^{\rm rad}-1\|_\infty^{1-\beta}$ gives the
snapshot exponent $(1-\beta)/2$ and the volume exponent
$(1-\beta)/(n+1)$. No endpoint exponent is claimed. Uniformity is only
asserted on the stated regularity class and compact positive time
interval. The local analytic argument and exact equilibrium--cone
rigidity are combined with a standard compactness globalization.
These results quantify finite-time homothety and a scalar volume
extremal problem for the actual melting family.
\end{remark}

\subsection{Terminal floating profiles and global synchronization rigidity}
\label{sec:terminal-synchronization}

Here the cap parameter $\delta$ is an \emph{absolute volume}, and the
floating family is considered as $\delta\uparrow|K|/2$, rather than
near zero. In this terminal regime the floating bodies shrink to the
symmetry center, while the frozen melting bodies shrink as
$t\to\infty$; suitable rescalings reveal two limiting convex shapes.
The terminal floating limit used below is the isoperimetrix limit identified
by Berck~\cite[Theorem~5.4]{BerckIsoperimetrix}. We include a proof to fix its
normalization. The comparison with the minimum set of the frozen melting
density gives a global rigidity statement. The first-order
equilibrium--affine-area classification is established here only
locally and within the $\ell_p$ family.

In this subsection and its terminal consequences, $K=-K\subset\R^n$, $n\ge3$, has boundary of
class $C^{1,\beta}$, with $0<\beta<1$. No strict convexity is assumed.
Its centroid is the origin. Lemma~\ref{lem:continuous-flux} applies. Put
\[
 g_K(x)=f_{K^{\rm iso}}(S_K(x)),\qquad x\in\partial K.
\]
Thus $g_K$ is the frozen density used by the melting construction.
For isotropic $K$, $g_K=f_K$; on an arbitrary centrally symmetric body,
it may differ from the physical equilibrium-to-cone ratio on $K$.
It is positive, continuous and even, and
\begin{equation}\label{eq:terminal-original-melt}
 \mathcal M_t(K)
 =\conv\bigl(\{0\}\cup
       \{e^{-t g_K(x)}x:x\in\partial K\}\bigr).
\end{equation}
Define
\[
 m_K=\min_{\partial K}g_K,\qquad
 Z_K=\{x\in\partial K:g_K(x)=m_K\},\qquad
 Q_K=\conv Z_K.
\]
The compact set $Z_K$ is nonempty and symmetric, so $0\in Q_K$ and
$\rad(Q_K)>0$, where $\rad(L)=\max\{\lVert x\rVert_2:x\in L\}$.
The set $Q_K$ need not have nonempty interior.
For the central section function and the intersection body of Lutwak~\cite{Lutwak1988}, write
\[
 \mathfrak s_K(u)=|K\cap u^\perp|_{n-1},\qquad
 \rho_{IK}(u)=\mathfrak s_K(u),\qquad W_K=(IK)^\circ.
\]
Busemann's theorem~\cite{Busemann1949} makes $IK$ a convex body.
Consequently the radial--polar identity gives
$h_{W_K}(u)=1/\mathfrak s_K(u)$; this is a support function, and
\begin{equation}\label{eq:terminal-W}
 W_K=\bigcap_{u\in\Sph^{n-1}}
       \{x:\langle x,u\rangle\le \mathfrak s_K(u)^{-1}\}.
\end{equation}

\begin{lemma}[The two terminal limits]\label{lem:terminal-two-limits}
In the Hausdorff metric,
\begin{equation}\label{eq:terminal-two-limits}
 e^{m_Kt}\mathcal M_t(K)\longrightarrow Q_K
       \quad(t\to\infty),\qquad
 \eta^{-1}K_{|K|/2-\eta}\longrightarrow W_K
       \quad(\eta\downarrow0).
\end{equation}
Moreover, $W_K$ has nonempty interior and is strictly convex.
\end{lemma}

\begin{proof}
For $u\in\Sph^{n-1}$, the support function of the first rescaled family is
\[
 h_t(u)=\max\Bigl(0,\max_{x\in\partial K}
                  e^{-t(g_K(x)-m_K)}\langle x,u\rangle\Bigr).
\]
It decreases with $t$ and is at least $h_{Q_K}(u)$. If a sequence of
maximizers has a limit outside $Z_K$, its contribution tends to zero. If
its limit belongs to $Z_K$, the limiting contribution is at most
$h_{Q_K}(u)$. Compactness therefore gives $h_t(u)\to h_{Q_K}(u)$.
All $h_t$ have Lipschitz constant at most $\rad(K)$ on the sphere, so the
convergence is uniform. This proves the first limit, including when
$Q_K$ is lower dimensional, and does not assume convexity of the radial
precursor in~\eqref{eq:terminal-original-melt}.

For the second limit, let $s_\eta(u)>0$ be the unique cap threshold for
which
\[
 |K\cap\{x:\langle x,u\rangle\ge s_\eta(u)\}|
       =|K|/2-\eta.
\]
Writing $\mathfrak s_K(u,s)=|K\cap\{x:\langle x,u\rangle=s\}|_{n-1}$, symmetry
and Cavalieri's formula imply
\[
 \eta=\int_0^{s_\eta(u)} \mathfrak s_K(u,s)\,ds.
\]
The section function is jointly continuous near
$\Sph^{n-1}\times\{0\}$, and $\min_u \mathfrak s_K(u,0)>0$. Consequently
$s_\eta(u)=O(\eta)$ uniformly and
\[
 \sup_u\left|\frac{s_\eta(u)}\eta-\frac1{\mathfrak s_K(u)}\right|
       \longrightarrow0.
\]
The positive limiting thresholds and~\eqref{eq:terminal-W} give, for
every $\varepsilon>0$ and all sufficiently small $\eta$,
\[
 (1-\varepsilon)W_K\subset
 \eta^{-1}K_{|K|/2-\eta}\subset(1+\varepsilon)W_K.
\]
This proves the second Hausdorff limit by comparing the cap thresholds
with the corresponding support inequalities.

Finally,
\[
 \mathfrak s_K(u)=\frac1{n-1}\int_{\Sph^{n-1}\cap u^\perp}
                           \rho_K(v)^{n-1}\,dS_{n-2}(v).
\]
The radial function $\rho_K$ is $C^{1,\beta}$. Local smooth rotations
of the equator therefore show that $\mathfrak s_K$ is $C^1$. Its positive radial graph
parametrizes a $C^1$ boundary of $IK$. The polar of a convex body with
$C^1$ boundary is strictly convex. For completeness, a boundary segment
in $(IK)^\circ$ would yield two distinct supporting normals at a common
point of $\partial(IK)$, contradicting its unique tangent hyperplane.
Boundedness and positivity of $\mathfrak s_K$ also show that $0\in\operatorname{int}W_K$.
No positive-curvature claim about $IK$ is needed.
\end{proof}

\begin{theorem}[Global terminal synchronization rigidity]
\label{thm:terminal-rigidity}
Under the assumptions above, the joint limit
\begin{align}
 \Delta_\infty(K)
 &:=\lim_{\substack{t\to\infty\\\delta\uparrow|K|/2}}
 d_H\left(\frac{\mathcal M_t(K)}{\rad(\mathcal M_t(K))},
          \frac{K_\delta}{\rad(K_\delta)}\right)\notag\\
 &=d_H\left(\frac{Q_K}{\rad(Q_K)},
            \frac{W_K}{\rad(W_K)}\right)
 \label{eq:terminal-gap}
\end{align}
exists. It vanishes if and only if $K$ is an ellipsoid.
Thus each fixed nonellipsoidal $K$ has a strictly positive separation
between the two normalized terminal profiles.
\end{theorem}

\begin{proof}
The two limits in Lemma~\ref{lem:terminal-two-limits}, positivity of
their circumradii, and continuity of circumradius under Hausdorff
convergence prove~\eqref{eq:terminal-gap}.
Suppose that $\Delta_\infty(K)=0$. Then $Q_K=cW_K$ for some $c>0$.
Hence $Q_K$ is full dimensional and strictly convex. Every point of
$\partial Q_K$ is an extreme point. An extreme point of the convex hull
of a compact set belongs to that set (by Carath\'eodory's theorem), so
\[
 \partial Q_K\subset Z_K\subset\partial K.
\]
Both bodies contain the origin in their interiors. Their boundary points
on every positive ray must therefore coincide, giving $Q_K=K$. It
follows that $Z_K=\partial K$, and $g_K$ is constant. Its cone-probability
mean is one, so $g_K\equiv1$ and $f_{K^{\rm iso}}\equiv1$. Thus
$\mu_{K^{\rm iso}}=\nu_{K^{\rm iso}}$. Lemma~\ref{lem:rigidity} implies
$K^{\rm iso}=\mathbb D_2^n$, and $K$ is an ellipsoid.

Conversely, on an ellipsoid $\mathcal M_t(K)=e^{-t}K$ and all its
volume floating bodies are homothetic to $K$, as in
Theorem~\ref{thm:ellipsoids}. Their circumradius-normalized shapes
therefore coincide for all parameters, proving $\Delta_\infty(K)=0$.
\end{proof}

\begin{corollary}[Asymptotic matching already forces an ellipsoid]
\label{cor:terminal-matching}
Suppose that there are sequences $t_j\to\infty$ and
$\delta_j\uparrow|K|/2$ such that
\begin{equation}\label{eq:terminal-relative-matching}
 \frac{d_H(\mathcal M_{t_j}(K),K_{\delta_j})}
      {\rad(\mathcal M_{t_j}(K))}\longrightarrow0.
\end{equation}
Then $K$ is an ellipsoid. In particular, either of the following
conditions forces $K$ to be an ellipsoid:
\begin{enumerate}[label=(\roman*)]
 \item $\mathcal M_{t_j}(K)=K_{\delta_j}$ for such a sequence;
 \item the entire melting family can be synchronized with the floating
 family by a time change whose cap levels tend to $|K|/2$.
\end{enumerate}
Conversely, ellipsoids admit exact synchronization of the full families.
\end{corollary}

\begin{proof}
For nonzero compact sets $A,B$ containing the origin,
$|\rad(A)-\rad(B)|\le d_H(A,B)$ and
\[
 d_H\left(\frac A{\rad(A)},\frac B{\rad(B)}\right)
 \le\frac{2d_H(A,B)}{\rad(A)}.
\]
Apply this with $A=\mathcal M_{t_j}(K)$ and $B=K_{\delta_j}$.
Equation~\eqref{eq:terminal-relative-matching} gives
$\Delta_\infty(K)=0$, and Theorem~\ref{thm:terminal-rigidity} applies.
The converse follows from exact synchronization on ellipsoids.
\end{proof}

\begin{corollary}[Exact volume matching and terminal separation]
\label{cor:terminal-volume-matching}
For each $t>0$ there is a unique $\delta_K(t)\in(0,|K|/2)$ satisfying
\[
 |K_{\delta_K(t)}|=|\mathcal M_t(K)|.
\]
The function $\delta_K$ is continuous and strictly increasing, with
$\delta_K(t)\uparrow|K|/2$ as $t\to\infty$. Define the scale-free,
exactly volume-matched discrepancy
\[
 D_K(t)=\frac{d_H(\mathcal M_t(K),K_{\delta_K(t)})}
                   {|\mathcal M_t(K)|^{1/n}}.
\]
Then
\begin{equation}\label{eq:terminal-volume-gap}
 \lim_{t\to\infty}D_K(t)=
 \begin{cases}
 d_H\!\left(Q_K/|Q_K|^{1/n},\,W_K/|W_K|^{1/n}\right),&|Q_K|>0,\\[3pt]
 +\infty,&|Q_K|=0.
 \end{cases}
\end{equation}
In the first case the limit is zero precisely when $K$ is an ellipsoid,
and is strictly positive and finite otherwise. For ellipsoids the
discrepancy vanishes identically for every $t>0$.
\end{corollary}

\begin{proof}
For $0<\delta<|K|/2$ let $s_\delta(u)>0$ denote the cap threshold defining
$K_\delta$. It is jointly continuous in $(\delta,u)$, and strictly
decreases in $\delta$ for every $u$. For $\delta_2>\delta_1$,
\[
 c=\max_{u\in\Sph^{n-1}}\frac{s_{\delta_2}(u)}{s_{\delta_1}(u)}<1,
 \qquad K_{\delta_2}\subset c K_{\delta_1}.
\]
Thus the floating-body volume is strictly decreasing. Uniform continuity
of the positive thresholds on compact parameter intervals implies
Hausdorff and volume continuity, using multiplicative Wulff sandwiches.
The endpoint limits are $K_\delta\to K$ as $\delta\downarrow0$ and
$K_\delta\to\{0\}$ as $\delta\uparrow|K|/2$. Hence their volumes run
continuously and strictly decreasingly through $(0,|K|)$.

Similarly, continuity of $g_K$ gives Hausdorff continuity of the
melting family. If $M_K=\max g_K$, then
$e^{-tM_K}K\subset\mathcal M_t(K)\subset e^{-tm_K}K$.
Moreover, for $t_2>t_1$,
\[
 \mathcal M_{t_2}(K)\subset
     e^{-m_K(t_2-t_1)}\mathcal M_{t_1}(K).
\]
Its volume therefore decreases continuously and strictly from $|K|$ to
zero. This proves the assertions about $\delta_K$.

If $|Q_K|>0$, Lemma~\ref{lem:terminal-two-limits} and continuity of
volume under Hausdorff convergence imply
\[
 \frac{\mathcal M_t(K)}{|\mathcal M_t(K)|^{1/n}}
      \longrightarrow \frac{Q_K}{|Q_K|^{1/n}},\qquad
 \frac{K_{\delta_K(t)}}{|K_{\delta_K(t)}|^{1/n}}
      \longrightarrow \frac{W_K}{|W_K|^{1/n}}.
\]
Equal volumes give the finite limit in~\eqref{eq:terminal-volume-gap}.
Its zero set is the same as in Theorem~\ref{thm:terminal-rigidity}.

If $|Q_K|=0$, then
$|e^{m_Kt}\mathcal M_t(K)|\to0$ while
$\rad(e^{m_Kt}\mathcal M_t(K))\to\rad(Q_K)>0$. Consequently the
circumradius of the volume-normalized melt tends to infinity. The
volume-normalized floating body converges to
$W_K/|W_K|^{1/n}$ and has bounded circumradius. Since Hausdorff distance
is at least the difference of circumradii, $D_K(t)\to+\infty$.
Exact equality for ellipsoids follows from their homothetic floating
and melting families and the uniqueness of the volume match.
\end{proof}

\begin{remark}[Scope and geometric mechanism]\label{rem:terminal-scope}
The conclusion is global in shape but assumes central symmetry and a
terminal comparison. It does not settle the weaker condition that the
two initial velocities agree. In particular it does not classify all
solutions of $q^{n+1}/\kappa=\mathrm{constant}$. The obstruction is
geometric: the terminal frozen melt remembers only the minimum set of
its initial density; unless that density is constant, its limit cannot
be both full dimensional and strictly convex. The terminal floating
profile is the strictly convex polar intersection body.

The value of $\Delta_\infty$ uses the ambient Euclidean norm; its zero
set and the synchronization statements are affine invariant. An
affinely invariant numerical version is obtained by evaluating
$\Delta_\infty(K^{\rm iso})$ in isotropic position. We assert
positivity for each fixed nonellipsoid, not a uniform quantitative lower
bound over an unrestricted class of bodies.
\end{remark}

\begin{proposition}[Terminal degeneration arbitrarily close to a ball]
\label{prop:terminal-near-ball}
For every $n\ge3$ there is a smooth one-parameter family of origin-symmetric
strictly convex bodies $K_\varepsilon\to B_2^n$ in $C^\infty$, with
$\varepsilon\downarrow0$, whose terminal melting sets $Q_{K_\varepsilon}$
are line segments. In particular,
\[
 \lim_{t\to\infty}D_{K_\varepsilon}(t)=+\infty
       \quad(\varepsilon>0\text{ sufficiently small}),
 \qquad
 \lim_{\varepsilon\downarrow0}\Delta_\infty(K_\varepsilon)=1,
 \qquad \Delta_\infty(B_2^n)=0.
\]
The initial equilibrium-sampling penalty nevertheless satisfies
\[
 \mathscr R(K_\varepsilon)-1
 =c_n\varepsilon^2+o(\varepsilon^2),\qquad
 c_n=\frac{864}{n(n+6)(n+1)^2(n-1)^3}>0.
\]
\end{proposition}

\begin{proof}
Fix $e\in\Sph^{n-1}$ and set
\[
 P_4(z)=\frac{(n+2)(n+4)z^4-6(n+2)z^2+3}{(n-1)(n+1)},
 \qquad
 \rho_{K_\varepsilon}(\theta)=1-\varepsilon P_4(\langle\theta,e\rangle).
\]
The function $P_4(\langle\theta,e\rangle)$ is a degree-four spherical
harmonic normalized to be one at the poles. For sufficiently small
$\varepsilon$, this radial function defines a $C^\infty_+$ body, invariant
under rotations fixing $e$ and under $x\mapsto-x$.

We record the needed smooth-domain first variation of the frozen density.
For a fixed smooth mean-zero spherical harmonic $h_k$ of degree $k\ge3$,
and $\rho=1+\varepsilon h_k$, differentiation of the exterior Dirichlet
problem gives
\[
 U_0(r)=r^{2-n},\qquad
 U'_0(r,\theta)=(n-2)r^{-(k+n-2)}h_k(\theta).
\]
Taking the normal derivative at the moving boundary gives
\[
 q_\varepsilon=(n-2)\bigl(1+(k-1)\varepsilon h_k\bigr)+O(\varepsilon^2),
 \qquad
 \langle x,\mathbf n_\varepsilon\rangle=1+\varepsilon h_k+O(\varepsilon^2).
\]
The first variations of volume and capacity vanish. Hence the physical
equilibrium-to-cone ratio is $1+(k-2)\varepsilon h_k+O(\varepsilon^2)$.
For our even degree-four path the centroid is exactly zero and
\[
 \Sigma_{K_\varepsilon}=\frac1{n+2}I+O(\varepsilon^2),
\]
since the first variations of volume and all second moments are integrals
of $h_4$ against polynomials of spherical degree at most two. Thus, after
discarding a uniform dilation (which does not change the density ratio),
passage to isotropic position changes the body by $O(\varepsilon^2)$ only.
All remainders here hold in $C^2$ for this fixed smooth perturbation: pull
the exterior problem back by a smooth radial diffeomorphism equal to the
identity away from a fixed collar. Its coefficients depend smoothly on
$\varepsilon$ in every required H\"older norm. Differentiating twice
and applying exterior Schauder estimates gives a uniform $C^2$ Taylor
remainder for the boundary flux. The normalization has the same smooth
dependence. No estimate uniform over unbounded frequencies is used.

Consequently, with the frozen affinely normalized density pulled back to
the original radial sphere,
\begin{equation}\label{eq:terminal-zonal-density}
 g_{K_\varepsilon}(\rho_{K_\varepsilon}(\theta)\theta)
 =1-2\varepsilon P_4(\langle\theta,e\rangle)+O(\varepsilon^2)
 \quad\text{in }C^2(\Sph^{n-1}).
\end{equation}
The unique global maxima of $P_4$ on $[-1,1]$ are $P_4(\pm1)=1$:
indeed
\[
 P_4'(z)=\frac{4(n+2)z\bigl((n+4)z^2-3\bigr)}{(n-1)(n+1)},
\]
and its other critical values are $3/(n^2-1)$ and
$-6/((n-1)(n+4))$, both smaller than one. Its tangential Hessian at each
pole is
\[
 -\frac{4(n+2)}{n-1}\,I.
\]
Thus $-2P_4$ has precisely two nondegenerate global minima at $\pm e$.
The axial and central symmetries keep these poles critical for the exact
density. Equation~\eqref{eq:terminal-zonal-density}, using its $C^0$
part away from the poles and its $C^2$ part near them, shows that they
are the only global minima for all sufficiently small positive
$\varepsilon$. It follows that
\[
 Q_{K_\varepsilon}=[-(1-\varepsilon)e,(1-\varepsilon)e].
\]
The divergent volume-matched limit now follows from
Corollary~\ref{cor:terminal-volume-matching}.

The normalized melting limit is the fixed segment $[-e,e]$, while the
normalized floating limit tends to the Euclidean unit ball because the
central section functions of $K_\varepsilon$ converge uniformly to that
of the ball. Since $d_H([-e,e],B_2^n)=1$, this proves the assertion about
$\Delta_\infty$. Finally, isotropic normalization and similarity invariance give,
with the unit-ball dilation $K_\varepsilon^\flat$ of
Section~\ref{sec:coercivity},
\[
 \rho_{K_\varepsilon^\flat}-1
 =-\varepsilon P_4(\langle\theta,e\rangle)
       +O(\varepsilon^2)
 \quad\text{in }C^{2,\alpha}(\Sph^{n-1}).
\]
The uniform expansion~\eqref{eq:uniform-remainder} in
Theorem~\ref{thm:coercivity}, whose proof is independent of the present
example, therefore yields the degree-four sampling expansion below;
the normalization correction changes its quadratic term by
$O(\varepsilon^3)$.
Namely,
\[
 \mathscr R(K_\varepsilon)-1
 =\frac{36\varepsilon^2}{(n-1)^2(n+1)}
       \int_{\Sph^{n-1}}P_4(\langle\theta,e\rangle)^2\,d\sigma(\theta)
       +o(\varepsilon^2),
\]
where $\sigma$ is normalized spherical measure. The elementary zonal
integral is $24/[n(n-1)(n+1)(n+6)]$, giving the stated $c_n$.
\end{proof}

\begin{remark}
This example concerns the original frozen melting family. It shows why
the terminal comparison is a rigidity test, not a continuous quantitative
substitute for the small-cap approximation deficit. No estimate with a
finite right-hand side depending only on the initial sampling penalty can
bound the exactly volume-normalized terminal discrepancy in a whole
smooth neighborhood of the ball.
\end{remark}

\section{Boundary sampling and surface floating}\label{sec:approximation}

Approximating a convex body by a random inscribed polytope requires a
choice of boundary distribution. For each fixed sampling law, the
leading expected missing volume quantifies the approximation quality
as the number of independent points grows. We ask how the equilibrium
probability used in the melting construction performs relative to
normalized affine surface area, which minimizes the leading coefficient
in the classical smooth density class. The comparison is made on the
same body, so it isolates the effect of the sampling law.

We recall the classical random-polytope coefficient,
identify the same quantity in equilibrium surface floating, and relate
it to the initial discrepancy from Section~\ref{sec:floating-tests}.
On isotropic $K$ this comparison uses $\mu_K$ directly. We recall the
classical coefficients for arbitrary physical bodies, and then use
the isotropic representative when an affine invariant is required.

\subsection{The classical approximation coefficient}

Let $K$ be $C^2_+$ and let $\varphi$ be a strictly positive continuous
surface probability density on $\partial K$. Write $P_N^\varphi$
for the convex hull of $N$ independent boundary points with this
density, put $d=n-1$, and define
\[
 \mathcal I_K(\varphi)
 =\int_{\partial K}\kappa_K^{1/d}\varphi^{-2/d}\dd S,
 \qquad \gamma=\frac{n+1}{n-1}.
\]
The boundary-random-polytope theorem gives
\begin{equation}\label{eq:classical-random}
 |K|-\mathbb E|P_N^\varphi|
 =c_n\mathcal I_K(\varphi)N^{-2/d}+o(N^{-2/d}),
\end{equation}
where $c_n>0$ depends only on the dimension
\cite{SchuettWerner2000,SchuettWerner2003,BoroFodorHug2013}.
Theorem~1.2 of \cite{BoroFodorHug2013} also covers bodies admitting
an inner rolling ball, with generalized curvature in the integral.
For the $\ell_p$ family, Theorem~\ref{lp:sample:thm:all-p} below
establishes the same asymptotic for every $1<p<\infty$, both for
positive continuous densities and for the actual affine-area law.
Its proof combines the classical local calculation with integrable
estimates at the coordinate sections.

Let
\[
 a_K=p_K^{\rm aff}=\frac{\kappa_K^{1/(n+1)}}{\as(K)},\qquad
 \alpha_K=a_K\dd S,\qquad p_K=\frac{q_K}{\Capacity(K)}.
\]
For any admissible $\varphi$, Jensen's inequality gives
\begin{equation}\label{eq:approximation-optimum}
 \mathcal I_K(\varphi)
 =\as(K)^\gamma\int_{\partial K}
       (a_K/\varphi)^\gamma\varphi\dd S
 \ge\as(K)^\gamma,
\end{equation}
with equality exactly for $\varphi=a_K$. Thus normalized affine
area is the optimal boundary sampling law in this class.
For equilibrium sampling define
\begin{equation}\label{eq:physical-ratio-definition}
 \mathscr R_{\rm phys}(K)
 =\frac{\mathcal I_K(p_K)}{\as(K)^\gamma}
 =\int_{\partial K}\left(\frac{d\alpha_K}{d\mu_K}\right)^\gamma
     d\mu_K.
\end{equation}
This is similarity invariant. For isotropic $K$, write
$\mathscr R(K)=\mathscr R_{\rm phys}(K)$; for arbitrary $K$ set
$\mathscr R(K)=\mathscr R_{\rm phys}(K^{\rm iso})$. Equivalently, the latter
ratio compares $\widehat\mu_K$ with $\alpha_K$. For probabilities $P\ll Q$ and $\gamma>1$,
the R\'enyi divergence \cite{Renyi1961}, with natural logarithms, is
\[
 D_\gamma(P\Vert Q)=\frac1{\gamma-1}
 \log\int\left(\frac{dP}{dQ}\right)^\gamma dQ.
\]
Hence $\mathscr R_{\rm phys}(K)=
\exp((\gamma-1)D_\gamma(\alpha_K\Vert\mu_K))$.
R\'enyi divergences also occur in affine convex geometry through
other pairs of natural measures; see \cite{Werner2012}.

\begin{definition}[Normalized approximation coefficient and affine-area deficit]
\label{def:normalized-approximation-quantities}
With $d=n-1$ and $\gamma=(n+1)/(n-1)$, set
\begin{equation}\label{eq:normalized-relative-coefficient}
 D(K)=\mathscr R(K)-1,\qquad
 \widehat\Psi(K)=
 \frac{\mathcal I_K(p_K)}{n^\gamma\omega_n^{2/d}}
 \quad\text{for isotropic }K.
\end{equation}
For an arbitrary convex body, define $\widehat\Psi(K)=\widehat\Psi(K^{\rm iso})$.
The affine isoperimetric ratio and deficit are
\begin{equation}\label{eq:affine-isoperimetric-deficit}
 \mathscr A(K)=\frac{\as(K)^{n+1}}
      {n^{n+1}\omega_n^2|K|^{n-1}},\qquad
 \Delta_{\mathrm{AI}}(K)=1-\mathscr A(K).
\end{equation}
\end{definition}

These quantities are affine invariant. For $\widehat\Psi$ this follows
from the canonical isotropic representative and similarity invariance
of the physical coefficient divided by volume. The classical affine
isoperimetric inequality gives $0<\mathscr A(K)\le1$, with equality
exactly for ellipsoids; see Petty~\cite{Petty1985} and
Lutwak~\cite[Theorem~B]{Lutwak1986}.
The definitions give the exact identity
\begin{equation}\label{eq:normalized-deficit-identity}
 \widehat\Psi(K)
 =(1+D(K))(1-\Delta_{\mathrm{AI}}(K))^{1/d}.
\end{equation}
The ratio $\mathscr R$ measures the extra sampling cost relative to
the optimal density on the same body. The coefficient $\widehat\Psi$
compares relative approximation errors across isotropically normalized
shapes; it is normalized to one on ellipsoids. The local extremal
consequence is proved in Section~\ref{sec:normalized-local-application}.

\subsection{Equilibrium surface floating and the same coefficient}

For a $C^2_+$ body $K$, let $F^{\rm eq}_\varepsilon(K)$ be the
intersection of all closed halfspaces $H^+$ for which the opposite
closed halfspace $H^-$ satisfies
$\mu_K(\partial K\cap H^-)\le\varepsilon$.
This specializes the surface-body construction of Sch\"utt--Werner
\cite[Definition~1 and Theorem~14]{SchuettWerner2004} to equilibrium
probability. The proof below records the local cap calculation and the
normalization of the resulting coefficient.
It uses boundary mass, while $K_\delta$ uses cap volume.

\begin{proposition}[Equilibrium floating and the R\'enyi factor]\label{prop:equilibrium-floating}
Let $K$ be $C^2_+$, let $p_K=\dd\mu_K/\dd S>0$ and put
\[
 \mathcal A_{\mathrm{eq}}(K):=\int_{\partial K}\kappa_K^{1/d}p_K^{-2/d}\dd S,\qquad \gamma:=\frac{n+1}{n-1}=1+\frac2d.
\]
Then
\begin{equation}\label{eq:floating-renyi-bridge}
 \lim_{\varepsilon\downarrow0}\frac{|K|-|F^{\mathrm{eq}}_\varepsilon(K)|}{\varepsilon^{2/d}}
 =\frac{\mathcal A_{\mathrm{eq}}(K)}{2\omega_d^{2/d}}
 =\frac{\as(K)^\gamma}{2\omega_d^{2/d}}
 \exp\!\left(\frac2d D_\gamma(\alpha_K\Vert\mu_K)\right).
\end{equation}
The ratio $\mathcal A_{\mathrm{eq}}(K)/|K|$ is an invariant of an arbitrary original body $H$ if $K=H^{\rm iso}$. In particular $\mathcal A_{\mathrm{eq}}(K)\ge\as(K)^\gamma$, with equality precisely when $\mu_K=\alpha_K$. For bodies sufficiently close to a Euclidean ball in $C^{2,\alpha}$, equality forces an ellipsoid by Theorem~\ref{thm:local}; a global equality classification is not proved here.
\end{proposition}
\begin{proof}
For $u\in\Sph^{n-1}$ let $x(u)$ be the support point and write $\kappa=\kappa_K(x(u))$, $p=p_K(x(u))$. A quadratic graph parametrization of $\partial K$ and positivity of $p$ give, uniformly in $u$, the cap formula
\[
 \mu_K\{y:\langle y,u\rangle\ge h_K(u)-s\}
 =2^{d/2}\omega_d\,p\,\kappa^{-1/2}s^{d/2}(1+o(1)).
\]
The hyperplane cutting off equilibrium probability $\varepsilon$ therefore has inward depth
$\frac{\varepsilon^{2/d}}{2\omega_d^{2/d}}\kappa^{1/d}p^{-2/d}+o(\varepsilon^{2/d})$, uniformly in $u$. Since $K$ is $C^2_+$, smooth upper and lower approximations to this continuous depth profile give supporting convex bodies sandwiching the intersection of halfspaces. Its support function has the same first-order expansion; the first variation of volume yields the first equality in~\eqref{eq:floating-renyi-bridge}.

For the second, put $a(x)=\kappa_K(x)^{1/(n+1)}/\as(K)$. Then
\[
 \mathcal A_{\mathrm{eq}}(K)=\as(K)^\gamma\int_{\partial K}a(x)^\gamma p_K(x)^{1-\gamma}\dd S
 =\as(K)^\gamma e^{(\gamma-1)D_\gamma(\alpha_K\Vert\mu_K)}.
\]
Nonnegativity and the equality case follow from R\'enyi divergence. Volume-one isotropic representatives of affinely equivalent bodies differ only by an orthogonal map; this proves the last invariance statement.
\end{proof}

\begin{corollary}[Equilibrium sampling versus optimal affine-area sampling]\label{cor:random-approx}
Let $K$ be $C^2_+$ and let $P_N^{\mathrm{eq}}$ and $P_N^{\mathrm{aff}}$ be convex hulls of $N$ independent points sampled on $\partial K$ from $\mu_K$ and $\alpha_K$, respectively. Then
\begin{equation}\label{eq:random-ratio}
 \lim_{N\to\infty}
 \frac{|K|-\mathbb E|P_N^{\mathrm{eq}}|}{|K|-\mathbb E|P_N^{\mathrm{aff}}|}
 =\exp\!\left(\frac2d D_\gamma(\alpha_K\Vert\mu_K)\right).
\end{equation}
\end{corollary}
\begin{proof}
The established boundary-random-polytope asymptotic of Sch\"utt--Werner~\cite{SchuettWerner2000,SchuettWerner2003}
and B\"or\"oczky--Fodor--Hug~\cite{BoroFodorHug2013} says that for a positive continuous surface probability density $p$,
\[
 |K|-\mathbb E|P_N^p|=c_nN^{-2/d}\int_{\partial K}\kappa_K^{1/d}p^{-2/d}\dd S+o(N^{-2/d})
\]
with a dimension-dependent $c_n>0$. For $p=p_K$ the integral is $\mathcal A_{\mathrm{eq}}(K)$; for the affine surface-area density it is $\as(K)^\gamma$. Divide the two expansions and invoke Proposition~\ref{prop:equilibrium-floating}.
\end{proof}

For an isotropic $C^2_+$ body, write
\[
 E_{\rm eq}(N)=|K|-\mathbb E|P_N^{\rm eq}|,\qquad
 E_{\rm aff}(N)=|K|-\mathbb E|P_N^{\rm aff}|.
\]
Equation~\eqref{eq:random-ratio} identifies $D(K)=\mathscr R(K)-1$
as the limiting relative excess of $E_{\rm eq}(N)$ over
$E_{\rm aff}(N)$. It also gives an interpretation in terms of the
required number of points. For each fixed $s>0$, the two asymptotics imply
\[
 \lim_{N\to\infty}
 \frac{E_{\rm eq}(\lfloor sN\rfloor)}{E_{\rm aff}(N)}
 =\mathscr R(K)s^{-2/(n-1)}.
\]
Thus equilibrium sampling uses $\mathscr R(K)^{(n-1)/2}$ times as many
points to attain the same leading expected volume error as affine-area
sampling. This is an asymptotic comparison for fixed body, dimension,
and sampling laws.

The comparison has a direct interpretation in terms of the physical-coordinate
melting family $C_t(K)$, after choosing an interior point as the origin.
Its initial inward normal speed is
$v_K(x)=n|K|p_K(x)$, so the established random-polytope asymptotic reads
\[
 \lim_{N\to\infty}N^{2/d}
       \bigl(|K|-\mathbb E|P_N^{\mathrm{eq}}|\bigr)
 =c_n(n|K|)^{2/d}\int_{\partial K}
       \kappa_K^{1/d}v_K^{-2/d}\dd S.
\]
For isotropic $K$, $C_t(K)=\mathcal M_t(K)$ and $|K|=1$, so this
interpretation applies directly to the melting family. For an arbitrary
body $H$ in the original coordinates, the initial speed of $\mathcal M_t(H)$
instead uses the transported density $\widehat p_H$.

For an isotropic $C^2_+$ body, the time calibration in
\eqref{eq:intro-initial} gives the initial inward normal speeds
\[
 v_K(x)=np_K(x),\qquad
 v_K^{\rm float}(x)=na_K(x)
\]
for melting and classical volume floating, respectively. Therefore the
same equality $\mu_K=\alpha_K$ characterizes both agreement of these
initial speeds and attainment of the optimal leading coefficient by
equilibrium sampling; see Theorem~\ref{thm:matching} and
\eqref{eq:approximation-optimum}. The sampling ratio consequently
connects the initial motion with a quantitative approximation property
of the measure that determines it.

With the surface-floating time parameter $\tau=\varepsilon^{2/d}$,
the initial inward support speed of
$F^{\mathrm{eq}}_{\tau^{d/2}}(K)$ is
\[
 v_K^{\mathrm{surf}}(x)
 =\frac{\kappa_K(x)^{1/d}p_K(x)^{-2/d}}{2\omega_d^{2/d}}.
\]
Together with the melting speed $v_K=n|K|p_K$, this determines the
Gauss curvature pointwise:
\[
 \kappa_K(x)=
 \bigl(2\omega_d^{2/d}v_K^{\mathrm{surf}}(x)\bigr)^d
 \left(\frac{v_K(x)}{n|K|}\right)^2.
\]

\subsection{Density discrepancy and first-order matching}
\label{sec:global-matching-stability}

The approximation ratio controls the discrepancy of the two boundary
probabilities without a near-ball assumption. Throughout this subsection
$K$ is $C^2_+$. Write $\widehat\mu_K=\widehat p_K\dd S$ for the
pushforward of physical equilibrium probability from its isotropic
representative. For isotropic $K$, $\widehat\mu_K=\mu_K$ and
$\widehat p_K=p_K$. The normalized affine surface-area probability is
$\alpha_K=a_K\dd S$, with $a_K=\kappa_K^{1/(n+1)}/\as(K)$.
As in~\eqref{eq:random-ratio}, set
\[
\mathscr R(K)=\int_{\partial K}\left(\frac{a_K}{\widehat p_K}\right)^\gamma
\widehat p_K\dd S,\qquad \gamma=\frac{n+1}{n-1}.
\]
The ratio is affine invariant because both sampling measures are
transported by invertible affine maps.

We use the total-variation convention of Section~\ref{sec:global-volume}
and natural logarithms. For densities $p,q$ with respect to a common
dominating measure $\lambda$, write
\[
 \KL(P\Vert Q)=\int p\log\frac pq\dd\lambda.
\]
We use the classical Csisz\'ar--Kullback--Pinsker inequality
\cite{Csiszar1967,Kullback1967}, in the normalization
\[
 \KL(P\Vert Q)\ge2\TV(P,Q)^2.
\]
Indeed, let $A=\{p\ge q\}$ and put $a=P(A)$, $b=Q(A)$.
Jensen's inequality on $A$ and its complement gives
\[
 \KL(P\Vert Q)\ge
 a\log\frac ab+(1-a)\log\frac{1-a}{1-b}.
\]
For fixed $b\in(0,1)$, the expression on the right vanishes together
with its first derivative at $a=b$, while its second derivative in $a$
is $1/[a(1-a)]\ge4$. It is therefore at least
$2(a-b)^2=2\TV(P,Q)^2$. The degenerate endpoint cases follow by a
limit (or are trivial when the two probabilities coincide).

\begin{remark}[The initial discrepancy as a velocity difference]
\label{rem:melting-velocity-defect}
In dimension three, let
$v_M=3|K|\widehat p_K$ be the initial inward normal speed of
$\mathcal M_t(K)$, and let $v_F=3|K|a_K$ be the inward floating
speed after the leading-volume calibration of
Theorem~\ref{thm:matching}. Then
\begin{equation}\label{eq:melting-velocity-defect}
 D(K)=\int_{\partial K}
       \frac{(a_K-\widehat p_K)^2}{\widehat p_K}\,dS
 =\frac1{3|K|}\int_{\partial K}
       \frac{(v_F-v_M)^2}{v_M}\,dS.
\end{equation}
Indeed, $\gamma=2$ and both densities integrate to one, so
$\mathscr R(K)-1=\int a_K^2/\widehat p_K\,dS-1
=\int(a_K-\widehat p_K)^2/\widehat p_K\,dS$.
\end{remark}

\begin{proposition}[A global bound for the density discrepancy]
\label{thm:global-TV}
Every $C^2_+$ body $K$ satisfies
\begin{equation}\label{eq:global-TV}
\mathscr R(K)-1\ge\frac{4}{n-1}\TV(\widehat\mu_K,\alpha_K)^2
=\frac1{n-1}\left(\int_{\partial K}|\widehat p_K-a_K|\dd S\right)^2.
\end{equation}
In dimension $n=3$ the final coefficient $1/(n-1)$ can be replaced by $1$.
Equality $\mathscr R(K)=1$ holds precisely when the two probabilities coincide.
\end{proposition}
\begin{proof}
Write $r=a_K/\widehat p_K$. By Jensen's inequality with respect to
$\alpha_K$ and the Csisz\'ar--Kullback--Pinsker inequality,
\[
\mathscr R(K)=\int e^{(\gamma-1)\log r}\dd\alpha_K
\ge e^{(\gamma-1)\KL(\alpha_K\Vert\widehat\mu_K)}
\ge e^{2(\gamma-1)\TV(\alpha_K,\widehat\mu_K)^2}.
\]
Now use $e^z\ge1+z$ and $\gamma-1=2/(n-1)$. The stronger assertion
when $n=3$ follows from $\gamma=2$ and Cauchy--Schwarz:
$\mathscr R(K)-1=\int(r-1)^2\dd\widehat\mu_K
\ge(\int|r-1|\dd\widehat\mu_K)^2$.
\end{proof}

Theorem~\ref{thm:matching} identifies the corresponding geometric
profile, with $\beta_n=2/(n+1)$ and
$t_K(\delta)=b_n\as(K)\delta^{\beta_n}/(n|K|)$:
\begin{equation}\label{eq:global-profile}
\delta^{-\beta_n}\left(h_{K_\delta}(u)-
 h_{\mathcal M_{t_K(\delta)}(K)}(u)\right)
\longrightarrow b_n\as(K)(\widehat p_K-a_K)(x_K(u)).
\end{equation}
Let $\mathfrak G(K)$ be the limit of
\[
\delta^{-\beta_n}\int_{\partial K}\left|
 h_{K_\delta}(\mathbf n_K(x))-
 h_{\mathcal M_{t_K(\delta)}(K)}(\mathbf n_K(x))\right|\dd S(x).
\]
\begin{corollary}[Global stability of first-order geometric matching]
\label{cor:global-matching}
The limit $\mathfrak G(K)$ exists and satisfies
\begin{equation}\label{eq:global-matching}
\mathscr R(K)-1\ge
\frac{\mathfrak G(K)^2}{(n-1)b_n^2\as(K)^2}.
\end{equation}
The ratio $\mathfrak G(K)/(b_n\as(K))$ is affine invariant.
\end{corollary}
\begin{proof}
Uniform convergence in~\eqref{eq:global-profile} and compactness of
$\partial K$ yield
$\mathfrak G(K)=b_n\as(K)\int_{\partial K}|\widehat p_K-a_K|\dd S$.
Apply Proposition~\ref{thm:global-TV} and use invariance of total variation
under invertible affine pushforwards.
\end{proof}

\begin{corollary}[Uniform Hausdorff matching on controlled classes]
\label{cor:global-Hausdorff}
Fix $0<\alpha<1$. Suppose a class $\mathcal K$ of $C^2_+$ bodies
satisfies uniformly
$\as(K)\le A_0$, $\kappa_K\le\kappa_0$, and
$\|(\widehat p_K-a_K)\circ x_K\|_{C^{0,\alpha}(\Sph^{n-1})}\le H_0$.
Then, with a constant depending only on these bounds and $n,\alpha$,
\[
\lim_{\delta\downarrow0}\delta^{-\beta_n}
 d_H(K_\delta,\mathcal M_{t_K(\delta)}(K))
\le C(\mathscr R(K)-1)^{\alpha/[2(n-1+\alpha)]}.
\]
No near-ellipsoid hypothesis is imposed.
\end{corollary}
\begin{proof}
Set $F(u)=(\widehat p_K-a_K)(x_K(u))$.
Since $\dd S=\kappa_K(x_K(u))^{-1}\dd u$, the upper curvature bound and
Proposition~\ref{thm:global-TV} imply
$\|F\|_{L^1(\Sph^{n-1})}\le
\kappa_0\sqrt{(n-1)(\mathscr R(K)-1)}$.
A geodesic cap around a maximum of $|F|$ gives the elementary interpolation
bound $\|F\|_\infty\le C\|F\|_1^{\alpha/(n-1+\alpha)}$
when $\|F\|_{C^{0,\alpha}}\le H_0$.
The conclusion follows from the uniform support profile
\eqref{eq:global-profile} and $d_H(K,L)=\|h_K-h_L\|_\infty$.
\end{proof}

\subsection{A facet obstruction valid for every polytope}\label{subsec:every-facet}

Let $P$ be a full-dimensional polytope, and let $\mu_P$ be its equilibrium boundary probability. Define the surface-floating intersection
\begin{equation}\label{eq:surfaceFloating}
F_\varepsilon^{\rm eq}(P)
=\bigcap\{H^+: \mu_P(\partial P\cap H^-)\le\varepsilon\},
\end{equation}
where the intersection runs over closed halfspaces $H^+$ with the oppositely oriented closed halfspace $H^-$. This definition makes sense on facets without trying to invert a cap-mass function that has a jump at a supporting hyperplane.

\begin{theorem}[Persistence of every interior facet patch]\label{thm:facet}
Let $P\subset\R^n$, $n\ge3$, be a polytope. Let $F$ be any facet and $C\subset F^\circ$ any compact set. Then there exists $\varepsilon_C>0$ such that
\begin{equation}\label{eq:patch}
C\subset F^{\rm eq}_\varepsilon(P)\qquad(0<\varepsilon<\varepsilon_C).
\end{equation}
Consequently, for every facet outer unit normal $u_F$,
\[
h_{F^{\rm eq}_\varepsilon(P)}(u_F)=h_P(u_F)
\qquad\text{for all sufficiently small }\varepsilon>0.
\]
If $0\in\operatorname{int}P$ and $f_P=\dd\mu_P/\dd\nu_P$ has the uniform positive essential lower bound $m_P$ established for convex bodies in Lemma~\ref{lem:flux}, then the \emph{actual} frozen capacitary melt satisfies
\[
h_{C_t(P)}(u_F)\le e^{-m_Pt}h_P(u_F)<h_P(u_F)
\qquad(t>0).
\]
Thus equilibrium surface floating and genuine melting have incompatible facet-support behavior, for every polytope, not just the cube.
\end{theorem}
\begin{proof}
On the relative interior of a facet, odd reflection of $1-U_P$
across the supporting hyperplane gives a harmonic extension. Thus the
physical flux $q_P$ is real analytic there; the Hopf lemma makes it
strictly positive. Hence $\mu_P|_{F^\circ}$ has a continuous strictly positive density $p_F$ with respect to relative $(n-1)$-dimensional surface measure.

Since $C\Subset F^\circ$, choose $r>0$ such that the closed relative
balls $\overline B_F(x,r)$ lie in $F^\circ$ for every $x\in C$.
Their union is compact, so $p_F\ge a>0$ there for some $a$.
Consider an admissible halfspace $H^+$ in \eqref{eq:surfaceFloating} which does \emph{not} contain a point $x\in C$. Then $x$ belongs to the interior of $H^-$; restricting $H^-$ to the affine hyperplane of $F$, we obtain either the full hyperplane or a relative halfspace containing $x$. In either case,
\[
\mathcal H^{n-1}(H^-\cap B_F(x,r))\ge\tfrac12\omega_{n-1}r^{n-1}.
\]
It follows that
$\mu_P(\partial P\cap H^-)\ge \frac{a}{2}\omega_{n-1}r^{n-1}=:\varepsilon_C$,
contrary to admissibility if $\varepsilon<\varepsilon_C$. Every admissible $H^+$ therefore contains every $x\in C$, proving \eqref{eq:patch}.

For any supporting normal $u$, the halfspaces $\{z:\langle z,u\rangle\le h_P(u)+\delta\}$, $\delta>0$, cut off zero boundary mass. Sending $\delta\downarrow0$ gives $F^{\rm eq}_\varepsilon(P)\subset P$. Choosing any $x\in F^\circ$ and using \eqref{eq:patch} yields equality of the support height in direction $u_F$. The containment $C_t(P)\subset e^{-m_Pt}P$ follows directly from the essential-image definition of the melt and the positive lower bound for $f_P$. Since $0\in\operatorname{int}P$, all supporting heights are positive, giving the strict inequality.
\end{proof}

\paragraph{The boundary-measure mechanism.}
The persistence assertion also holds with $\mu_P$ replaced by any
boundary probability whose restriction to each relative facet interior
has a locally positive continuous surface density. Indeed, after the
first paragraph the persistence proof uses only a positive lower density bound on
a fixed compact facet patch. Potential theory supplies this property
for equilibrium probability, and the lower flux bound supplies the
strict melting contraction in the same direction.

For the cube $B_\infty^n=[-1,1]^n$, each facet has equilibrium mass
$1/(2n)$. Central reflection within a facet divides its equilibrium
mass equally across every relative hyperplane through that center.
Any boundary cap containing a facet center therefore has probability
at least $1/(4n)$. Thus
$h_{F^{\rm eq}_\varepsilon(B_\infty^n)}(e_i)=1$ for
$0<\varepsilon<1/(4n)$, whereas
$h_{\mathcal M_t(B_\infty^n)}(e_i)<1$ for every $t>0$.
Here scalar covariance makes the physical and affine-normalized
melts agree. The facet theorem also applies to the crosspolytope
$B_1^n$. It compares equilibrium surface floating with melting;
classical volume floating does not have this facet persistence.

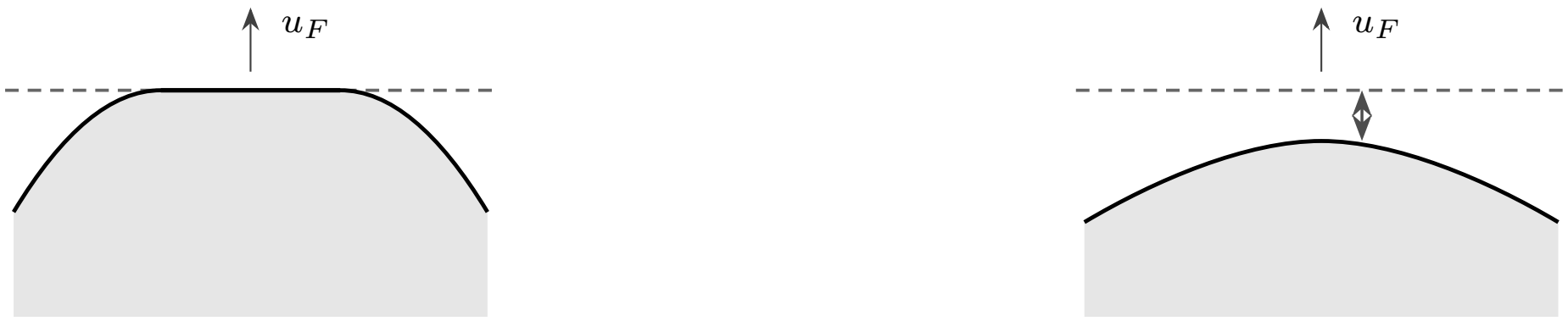
\begin{figure}[htbp]
\centering
\begin{minipage}[t]{0.47\textwidth}
\centering
\begin{tikzpicture}[scale=1.32]
  \draw[meltaux] (-1.45,0.92) -- (1.45,0.92);
  \fill[black!10] (-1.40,-0.42) -- (-1.40,0.20)
     .. controls (-1.11,0.68) and (-0.82,0.92) .. (-0.53,0.92)
     -- (0.53,0.92)
     .. controls (0.82,0.92) and (1.11,0.68) .. (1.40,0.20)
     -- (1.40,-0.42) -- cycle;
  \draw[meltoutline] (-1.40,0.20)
     .. controls (-1.11,0.68) and (-0.82,0.92) .. (-0.53,0.92)
     -- (0.53,0.92)
     .. controls (0.82,0.92) and (1.11,0.68) .. (1.40,0.20);
  \draw[meltheavy] (-0.53,0.92) -- (0.53,0.92);
  \draw[-{Stealth[length=1.8mm]},black!75] (0,1.03) -- (0,1.41);
  \node[font=\scriptsize,anchor=west] at (0.08,1.29) {$u_F$};
\end{tikzpicture}

\small (a) Equilibrium surface floating

\vspace{2pt}
{\footnotesize $h_{F^{\rm eq}_\varepsilon(P)}(u_F)=h_P(u_F)$}
\end{minipage}
\hfill
\begin{minipage}[t]{0.47\textwidth}
\centering
\begin{tikzpicture}[scale=1.32]
  \draw[meltaux] (-1.45,0.92) -- (1.45,0.92);
  \fill[black!10] (-1.40,-0.42) -- (-1.40,0.14)
     .. controls (-0.98,0.39) and (-0.44,0.62) .. (0,0.62)
     .. controls (0.44,0.62) and (0.98,0.39) .. (1.40,0.14)
     -- (1.40,-0.42) -- cycle;
  \draw[meltoutline] (-1.40,0.14)
     .. controls (-0.98,0.39) and (-0.44,0.62) .. (0,0.62)
     .. controls (0.44,0.62) and (0.98,0.39) .. (1.40,0.14);
  \draw[<->,>=Stealth,black!70,line width=0.65pt] (0.24,0.62) -- (0.24,0.92);
  \draw[-{Stealth[length=1.8mm]},black!75] (0,1.03) -- (0,1.41);
  \node[font=\scriptsize,anchor=west] at (0.08,1.29) {$u_F$};
\end{tikzpicture}

\small (b) Frozen capacitary melting

\vspace{2pt}
{\footnotesize $h_{C_t(P)}(u_F)<h_P(u_F)$}
\end{minipage}
\caption{The different responses of a facet of an $n$-dimensional polytope, $n\ge3$, to equilibrium surface floating and frozen melting (schematic normal-section profiles). The dashed line is the supporting hyperplane of the original facet with outer normal $u_F$. \emph{Left:} for sufficiently small $\varepsilon$, equilibrium surface floating preserves every fixed compact patch in the relative interior of the facet, and hence its support height. \emph{Right:} at every positive time $t$, the frozen melt has strictly smaller support height in the same direction. The drawn profiles illustrate these two statements of Theorem~\ref{thm:facet}; they are not computed sections, and no boundary-shape or regularity assertion is intended.}
\label{fig:facet-comparison}
\end{figure}

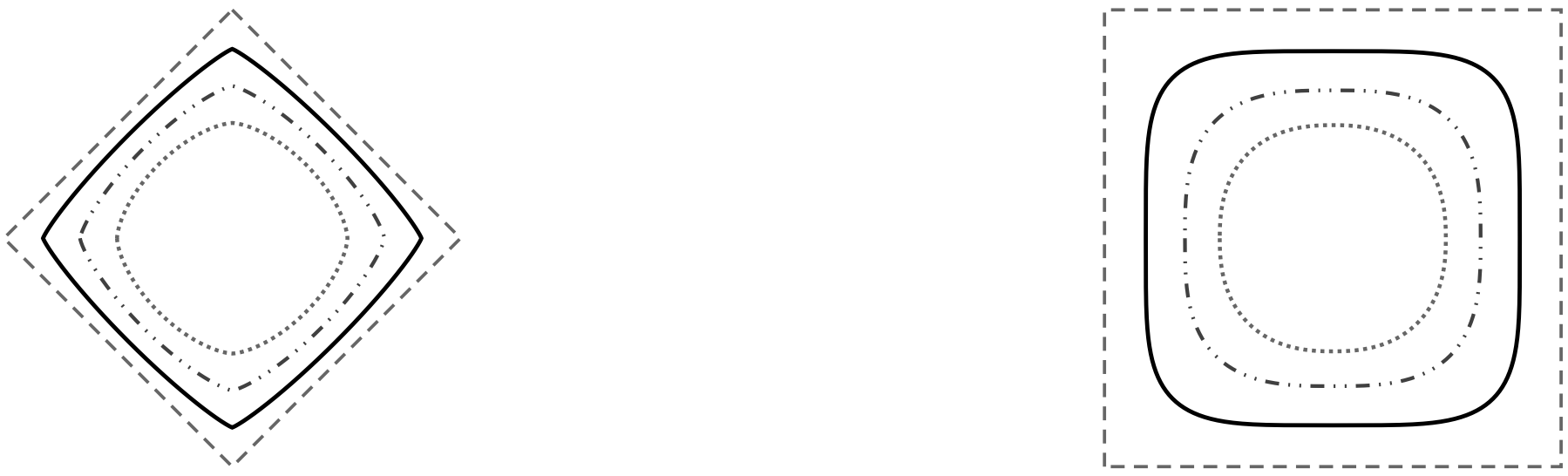
\begin{figure}[H]
\centering
\begin{minipage}[t]{0.47\textwidth}
\centering
\begin{tikzpicture}[scale=1.65]
  \draw[meltaux] (0,1.05) -- (1.05,0) -- (0,-1.05) -- (-1.05,0) -- cycle;
\draw[meltoutline] plot coordinates {
    (-0.8700000000,-0.0000000000) (-0.8681782843,-0.0045987713) (-0.8627272529,-0.0153201109) (-0.8536891563,-0.0309021985)
    (-0.8411340888,-0.0507161878) (-0.8251595078,-0.0742928154) (-0.8058895648,-0.1012279209) (-0.7834742571,-0.1311472331)
    (-0.7580884051,-0.1636903247) (-0.7299304654,-0.1985026716) (-0.6992211907,-0.2352317282) (-0.6662021486,-0.2735252212)
    (-0.6311341145,-0.3130307660) (-0.5942953532,-0.3533963203) (-0.5559798104,-0.3942711852) (-0.5164952323,-0.4353073757)
    (-0.4761612383,-0.4761612383) (-0.4353073757,-0.5164952323) (-0.3942711852,-0.5559798104) (-0.3533963203,-0.5942953532)
    (-0.3130307660,-0.6311341145) (-0.2735252212,-0.6662021486) (-0.2352317282,-0.6992211907) (-0.1985026716,-0.7299304654)
    (-0.1636903247,-0.7580884051) (-0.1311472331,-0.7834742571) (-0.1012279209,-0.8058895648) (-0.0742928154,-0.8251595078)
    (-0.0507161878,-0.8411340888) (-0.0309021985,-0.8536891563) (-0.0153201109,-0.8627272529) (-0.0045987713,-0.8681782843)
    (-0.0000000000,-0.8700000000) (0.0045987713,-0.8681782843) (0.0153201109,-0.8627272529) (0.0309021985,-0.8536891563)
    (0.0507161878,-0.8411340888) (0.0742928154,-0.8251595078) (0.1012279209,-0.8058895648) (0.1311472331,-0.7834742571)
    (0.1636903247,-0.7580884051) (0.1985026716,-0.7299304654) (0.2352317282,-0.6992211907) (0.2735252212,-0.6662021486)
    (0.3130307660,-0.6311341145) (0.3533963203,-0.5942953532) (0.3942711852,-0.5559798104) (0.4353073757,-0.5164952323)
    (0.4761612383,-0.4761612383) (0.5164952323,-0.4353073757) (0.5559798104,-0.3942711852) (0.5942953532,-0.3533963203)
    (0.6311341145,-0.3130307660) (0.6662021486,-0.2735252212) (0.6992211907,-0.2352317282) (0.7299304654,-0.1985026716)
    (0.7580884051,-0.1636903247) (0.7834742571,-0.1311472331) (0.8058895648,-0.1012279209) (0.8251595078,-0.0742928154)
    (0.8411340888,-0.0507161878) (0.8536891563,-0.0309021985) (0.8627272529,-0.0153201109) (0.8681782843,-0.0045987713)
    (0.8700000000,-0.0000000000) (0.8681782843,0.0045987713) (0.8627272529,0.0153201109) (0.8536891563,0.0309021985)
    (0.8411340888,0.0507161878) (0.8251595078,0.0742928154) (0.8058895648,0.1012279209) (0.7834742571,0.1311472331)
    (0.7580884051,0.1636903247) (0.7299304654,0.1985026716) (0.6992211907,0.2352317282) (0.6662021486,0.2735252212)
    (0.6311341145,0.3130307660) (0.5942953532,0.3533963203) (0.5559798104,0.3942711852) (0.5164952323,0.4353073757)
    (0.4761612383,0.4761612383) (0.4353073757,0.5164952323) (0.3942711852,0.5559798104) (0.3533963203,0.5942953532)
    (0.3130307660,0.6311341145) (0.2735252212,0.6662021486) (0.2352317282,0.6992211907) (0.1985026716,0.7299304654)
    (0.1636903247,0.7580884051) (0.1311472331,0.7834742571) (0.1012279209,0.8058895648) (0.0742928154,0.8251595078)
    (0.0507161878,0.8411340888) (0.0309021985,0.8536891563) (0.0153201109,0.8627272529) (0.0045987713,0.8681782843)
    (-0.0000000000,0.8700000000) (-0.0045987713,0.8681782843) (-0.0153201109,0.8627272529) (-0.0309021985,0.8536891563)
    (-0.0507161878,0.8411340888) (-0.0742928154,0.8251595078) (-0.1012279209,0.8058895648) (-0.1311472331,0.7834742571)
    (-0.1636903247,0.7580884051) (-0.1985026716,0.7299304654) (-0.2352317282,0.6992211907) (-0.2735252212,0.6662021486)
    (-0.3130307660,0.6311341145) (-0.3533963203,0.5942953532) (-0.3942711852,0.5559798104) (-0.4353073757,0.5164952323)
    (-0.4761612383,0.4761612383) (-0.5164952323,0.4353073757) (-0.5559798104,0.3942711852) (-0.5942953532,0.3533963203)
    (-0.6311341145,0.3130307660) (-0.6662021486,0.2735252212) (-0.6992211907,0.2352317282) (-0.7299304654,0.1985026716)
    (-0.7580884051,0.1636903247) (-0.7834742571,0.1311472331) (-0.8058895648,0.1012279209) (-0.8251595078,0.0742928154)
    (-0.8411340888,0.0507161878) (-0.8536891563,0.0309021985) (-0.8627272529,0.0153201109) (-0.8681782843,0.0045987713)
  } -- cycle;
\draw[black!75,dash dot dot,line width=0.8pt] plot coordinates {
    (-0.7000000000,-0.0000000000) (-0.6987032198,-0.0067754357) (-0.6948210488,-0.0196451345) (-0.6883779566,-0.0365444653)
    (-0.6794145915,-0.0566438811) (-0.6679875823,-0.0794003512) (-0.6541692618,-0.1043935333) (-0.6380473166,-0.1312672525)
    (-0.6197243665,-0.1597029368) (-0.5993174771,-0.1894059225) (-0.5769576126,-0.2200978716) (-0.5527890341,-0.2515124331)
    (-0.5269686522,-0.2833927665) (-0.4996653432,-0.3154902015) (-0.4710592405,-0.3475636201) (-0.4413410147,-0.3793793141)
    (-0.4107111610,-0.4107111610) (-0.3793793141,-0.4413410147) (-0.3475636201,-0.4710592405) (-0.3154902015,-0.4996653432)
    (-0.2833927665,-0.5269686522) (-0.2515124331,-0.5527890341) (-0.2200978716,-0.5769576126) (-0.1894059225,-0.5993174771)
    (-0.1597029368,-0.6197243665) (-0.1312672525,-0.6380473166) (-0.1043935333,-0.6541692618) (-0.0794003512,-0.6679875823)
    (-0.0566438811,-0.6794145915) (-0.0365444653,-0.6883779566) (-0.0196451345,-0.6948210488) (-0.0067754357,-0.6987032198)
    (-0.0000000000,-0.7000000000) (0.0067754357,-0.6987032198) (0.0196451345,-0.6948210488) (0.0365444653,-0.6883779566)
    (0.0566438811,-0.6794145915) (0.0794003512,-0.6679875823) (0.1043935333,-0.6541692618) (0.1312672525,-0.6380473166)
    (0.1597029368,-0.6197243665) (0.1894059225,-0.5993174771) (0.2200978716,-0.5769576126) (0.2515124331,-0.5527890341)
    (0.2833927665,-0.5269686522) (0.3154902015,-0.4996653432) (0.3475636201,-0.4710592405) (0.3793793141,-0.4413410147)
    (0.4107111610,-0.4107111610) (0.4413410147,-0.3793793141) (0.4710592405,-0.3475636201) (0.4996653432,-0.3154902015)
    (0.5269686522,-0.2833927665) (0.5527890341,-0.2515124331) (0.5769576126,-0.2200978716) (0.5993174771,-0.1894059225)
    (0.6197243665,-0.1597029368) (0.6380473166,-0.1312672525) (0.6541692618,-0.1043935333) (0.6679875823,-0.0794003512)
    (0.6794145915,-0.0566438811) (0.6883779566,-0.0365444653) (0.6948210488,-0.0196451345) (0.6987032198,-0.0067754357)
    (0.7000000000,-0.0000000000) (0.6987032198,0.0067754357) (0.6948210488,0.0196451345) (0.6883779566,0.0365444653)
    (0.6794145915,0.0566438811) (0.6679875823,0.0794003512) (0.6541692618,0.1043935333) (0.6380473166,0.1312672525)
    (0.6197243665,0.1597029368) (0.5993174771,0.1894059225) (0.5769576126,0.2200978716) (0.5527890341,0.2515124331)
    (0.5269686522,0.2833927665) (0.4996653432,0.3154902015) (0.4710592405,0.3475636201) (0.4413410147,0.3793793141)
    (0.4107111610,0.4107111610) (0.3793793141,0.4413410147) (0.3475636201,0.4710592405) (0.3154902015,0.4996653432)
    (0.2833927665,0.5269686522) (0.2515124331,0.5527890341) (0.2200978716,0.5769576126) (0.1894059225,0.5993174771)
    (0.1597029368,0.6197243665) (0.1312672525,0.6380473166) (0.1043935333,0.6541692618) (0.0794003512,0.6679875823)
    (0.0566438811,0.6794145915) (0.0365444653,0.6883779566) (0.0196451345,0.6948210488) (0.0067754357,0.6987032198)
    (-0.0000000000,0.7000000000) (-0.0067754357,0.6987032198) (-0.0196451345,0.6948210488) (-0.0365444653,0.6883779566)
    (-0.0566438811,0.6794145915) (-0.0794003512,0.6679875823) (-0.1043935333,0.6541692618) (-0.1312672525,0.6380473166)
    (-0.1597029368,0.6197243665) (-0.1894059225,0.5993174771) (-0.2200978716,0.5769576126) (-0.2515124331,0.5527890341)
    (-0.2833927665,0.5269686522) (-0.3154902015,0.4996653432) (-0.3475636201,0.4710592405) (-0.3793793141,0.4413410147)
    (-0.4107111610,0.4107111610) (-0.4413410147,0.3793793141) (-0.4710592405,0.3475636201) (-0.4996653432,0.3154902015)
    (-0.5269686522,0.2833927665) (-0.5527890341,0.2515124331) (-0.5769576126,0.2200978716) (-0.5993174771,0.1894059225)
    (-0.6197243665,0.1597029368) (-0.6380473166,0.1312672525) (-0.6541692618,0.1043935333) (-0.6679875823,0.0794003512)
    (-0.6794145915,0.0566438811) (-0.6883779566,0.0365444653) (-0.6948210488,0.0196451345) (-0.6987032198,0.0067754357)
  } -- cycle;
\draw[black!60,densely dotted,line width=0.85pt] plot coordinates {
    (-0.5300000000,-0.0000000000) (-0.5291763915,-0.0108387627) (-0.5267092788,-0.0264685469) (-0.5226097888,-0.0445469752)
    (-0.5168964307,-0.0643355472) (-0.5095950428,-0.0854012175) (-0.5007387189,-0.1074349761) (-0.4903677158,-0.1301915739)
    (-0.4785293436,-0.1534632756) (-0.4652778399,-0.1770665901) (-0.4506742313,-0.2008349017) (-0.4347861847,-0.2246141228)
    (-0.4176878535,-0.2482600261) (-0.3994597215,-0.2716365761) (-0.3801884541,-0.2946148804) (-0.3599667618,-0.3170725437)
    (-0.3388932894,-0.3388932894) (-0.3170725437,-0.3599667618) (-0.2946148804,-0.3801884541) (-0.2716365761,-0.3994597215)
    (-0.2482600261,-0.4176878535) (-0.2246141228,-0.4347861847) (-0.2008349017,-0.4506742313) (-0.1770665901,-0.4652778399)
    (-0.1534632756,-0.4785293436) (-0.1301915739,-0.4903677158) (-0.1074349761,-0.5007387189) (-0.0854012175,-0.5095950428)
    (-0.0643355472,-0.5168964307) (-0.0445469752,-0.5226097888) (-0.0264685469,-0.5267092788) (-0.0108387627,-0.5291763915)
    (-0.0000000000,-0.5300000000) (0.0108387627,-0.5291763915) (0.0264685469,-0.5267092788) (0.0445469752,-0.5226097888)
    (0.0643355472,-0.5168964307) (0.0854012175,-0.5095950428) (0.1074349761,-0.5007387189) (0.1301915739,-0.4903677158)
    (0.1534632756,-0.4785293436) (0.1770665901,-0.4652778399) (0.2008349017,-0.4506742313) (0.2246141228,-0.4347861847)
    (0.2482600261,-0.4176878535) (0.2716365761,-0.3994597215) (0.2946148804,-0.3801884541) (0.3170725437,-0.3599667618)
    (0.3388932894,-0.3388932894) (0.3599667618,-0.3170725437) (0.3801884541,-0.2946148804) (0.3994597215,-0.2716365761)
    (0.4176878535,-0.2482600261) (0.4347861847,-0.2246141228) (0.4506742313,-0.2008349017) (0.4652778399,-0.1770665901)
    (0.4785293436,-0.1534632756) (0.4903677158,-0.1301915739) (0.5007387189,-0.1074349761) (0.5095950428,-0.0854012175)
    (0.5168964307,-0.0643355472) (0.5226097888,-0.0445469752) (0.5267092788,-0.0264685469) (0.5291763915,-0.0108387627)
    (0.5300000000,-0.0000000000) (0.5291763915,0.0108387627) (0.5267092788,0.0264685469) (0.5226097888,0.0445469752)
    (0.5168964307,0.0643355472) (0.5095950428,0.0854012175) (0.5007387189,0.1074349761) (0.4903677158,0.1301915739)
    (0.4785293436,0.1534632756) (0.4652778399,0.1770665901) (0.4506742313,0.2008349017) (0.4347861847,0.2246141228)
    (0.4176878535,0.2482600261) (0.3994597215,0.2716365761) (0.3801884541,0.2946148804) (0.3599667618,0.3170725437)
    (0.3388932894,0.3388932894) (0.3170725437,0.3599667618) (0.2946148804,0.3801884541) (0.2716365761,0.3994597215)
    (0.2482600261,0.4176878535) (0.2246141228,0.4347861847) (0.2008349017,0.4506742313) (0.1770665901,0.4652778399)
    (0.1534632756,0.4785293436) (0.1301915739,0.4903677158) (0.1074349761,0.5007387189) (0.0854012175,0.5095950428)
    (0.0643355472,0.5168964307) (0.0445469752,0.5226097888) (0.0264685469,0.5267092788) (0.0108387627,0.5291763915)
    (-0.0000000000,0.5300000000) (-0.0108387627,0.5291763915) (-0.0264685469,0.5267092788) (-0.0445469752,0.5226097888)
    (-0.0643355472,0.5168964307) (-0.0854012175,0.5095950428) (-0.1074349761,0.5007387189) (-0.1301915739,0.4903677158)
    (-0.1534632756,0.4785293436) (-0.1770665901,0.4652778399) (-0.2008349017,0.4506742313) (-0.2246141228,0.4347861847)
    (-0.2482600261,0.4176878535) (-0.2716365761,0.3994597215) (-0.2946148804,0.3801884541) (-0.3170725437,0.3599667618)
    (-0.3388932894,0.3388932894) (-0.3599667618,0.3170725437) (-0.3801884541,0.2946148804) (-0.3994597215,0.2716365761)
    (-0.4176878535,0.2482600261) (-0.4347861847,0.2246141228) (-0.4506742313,0.2008349017) (-0.4652778399,0.1770665901)
    (-0.4785293436,0.1534632756) (-0.4903677158,0.1301915739) (-0.5007387189,0.1074349761) (-0.5095950428,0.0854012175)
    (-0.5168964307,0.0643355472) (-0.5226097888,0.0445469752) (-0.5267092788,0.0264685469) (-0.5291763915,0.0108387627)
  } -- cycle;
\end{tikzpicture}

\small (a) $B_1^2$ (crosspolytope)
\end{minipage}
\hfill
\begin{minipage}[t]{0.47\textwidth}
\centering
\begin{tikzpicture}[scale=1.65]
  \draw[meltaux] (-1.05,-1.05) rectangle (1.05,1.05);
\draw[meltoutline] plot coordinates {
    (-0.8600000000,-0.0000000000) (-0.8595394424,-0.2252318339) (-0.8581570275,-0.3063290904) (-0.8558505134,-0.3664907677)
    (-0.8526161122,-0.4159562580) (-0.8484484117,-0.4585839267) (-0.8433402606,-0.4963106702) (-0.8372826146,-0.5302651522)
    (-0.8302643352,-0.5611692379) (-0.8222719349,-0.5895150994) (-0.8132892565,-0.6156543149) (-0.8032970702,-0.6398470830)
    (-0.7922725715,-0.6622913821) (-0.7801887493,-0.6831412225) (-0.7670135898,-0.7025185863) (-0.7527090635,-0.7205215256)
    (-0.7372298253,-0.7372298253) (-0.7205215256,-0.7527090635) (-0.7025185863,-0.7670135898) (-0.6831412225,-0.7801887493)
    (-0.6622913821,-0.7922725715) (-0.6398470830,-0.8032970702) (-0.6156543149,-0.8132892565) (-0.5895150994,-0.8222719349)
    (-0.5611692379,-0.8302643352) (-0.5302651522,-0.8372826146) (-0.4963106702,-0.8433402606) (-0.4585839267,-0.8484484117)
    (-0.4159562580,-0.8526161122) (-0.3664907677,-0.8558505134) (-0.3063290904,-0.8581570275) (-0.2252318339,-0.8595394424)
    (-0.0000000000,-0.8600000000) (0.2252318339,-0.8595394424) (0.3063290904,-0.8581570275) (0.3664907677,-0.8558505134)
    (0.4159562580,-0.8526161122) (0.4585839267,-0.8484484117) (0.4963106702,-0.8433402606) (0.5302651522,-0.8372826146)
    (0.5611692379,-0.8302643352) (0.5895150994,-0.8222719349) (0.6156543149,-0.8132892565) (0.6398470830,-0.8032970702)
    (0.6622913821,-0.7922725715) (0.6831412225,-0.7801887493) (0.7025185863,-0.7670135898) (0.7205215256,-0.7527090635)
    (0.7372298253,-0.7372298253) (0.7527090635,-0.7205215256) (0.7670135898,-0.7025185863) (0.7801887493,-0.6831412225)
    (0.7922725715,-0.6622913821) (0.8032970702,-0.6398470830) (0.8132892565,-0.6156543149) (0.8222719349,-0.5895150994)
    (0.8302643352,-0.5611692379) (0.8372826146,-0.5302651522) (0.8433402606,-0.4963106702) (0.8484484117,-0.4585839267)
    (0.8526161122,-0.4159562580) (0.8558505134,-0.3664907677) (0.8581570275,-0.3063290904) (0.8595394424,-0.2252318339)
    (0.8600000000,-0.0000000000) (0.8595394424,0.2252318339) (0.8581570275,0.3063290904) (0.8558505134,0.3664907677)
    (0.8526161122,0.4159562580) (0.8484484117,0.4585839267) (0.8433402606,0.4963106702) (0.8372826146,0.5302651522)
    (0.8302643352,0.5611692379) (0.8222719349,0.5895150994) (0.8132892565,0.6156543149) (0.8032970702,0.6398470830)
    (0.7922725715,0.6622913821) (0.7801887493,0.6831412225) (0.7670135898,0.7025185863) (0.7527090635,0.7205215256)
    (0.7372298253,0.7372298253) (0.7205215256,0.7527090635) (0.7025185863,0.7670135898) (0.6831412225,0.7801887493)
    (0.6622913821,0.7922725715) (0.6398470830,0.8032970702) (0.6156543149,0.8132892565) (0.5895150994,0.8222719349)
    (0.5611692379,0.8302643352) (0.5302651522,0.8372826146) (0.4963106702,0.8433402606) (0.4585839267,0.8484484117)
    (0.4159562580,0.8526161122) (0.3664907677,0.8558505134) (0.3063290904,0.8581570275) (0.2252318339,0.8595394424)
    (-0.0000000000,0.8600000000) (-0.2252318339,0.8595394424) (-0.3063290904,0.8581570275) (-0.3664907677,0.8558505134)
    (-0.4159562580,0.8526161122) (-0.4585839267,0.8484484117) (-0.4963106702,0.8433402606) (-0.5302651522,0.8372826146)
    (-0.5611692379,0.8302643352) (-0.5895150994,0.8222719349) (-0.6156543149,0.8132892565) (-0.6398470830,0.8032970702)
    (-0.6622913821,0.7922725715) (-0.6831412225,0.7801887493) (-0.7025185863,0.7670135898) (-0.7205215256,0.7527090635)
    (-0.7372298253,0.7372298253) (-0.7527090635,0.7205215256) (-0.7670135898,0.7025185863) (-0.7801887493,0.6831412225)
    (-0.7922725715,0.6622913821) (-0.8032970702,0.6398470830) (-0.8132892565,0.6156543149) (-0.8222719349,0.5895150994)
    (-0.8302643352,0.5611692379) (-0.8372826146,0.5302651522) (-0.8433402606,0.4963106702) (-0.8484484117,0.4585839267)
    (-0.8526161122,0.4159562580) (-0.8558505134,0.3664907677) (-0.8581570275,0.3063290904) (-0.8595394424,0.2252318339)
  } -- cycle;
\draw[black!75,dash dot dot,line width=0.8pt] plot coordinates {
    (-0.6800000000,-0.0000000000) (-0.6794538305,-0.0911393434) (-0.6778153204,-0.1445584883) (-0.6750844572,-0.1891715376)
    (-0.6712611907,-0.2287350560) (-0.6663453898,-0.2647826223) (-0.6603367784,-0.2981203717) (-0.6532348499,-0.3292311103)
    (-0.6450387571,-0.3584280750) (-0.6357471723,-0.3859256424) (-0.6253581135,-0.4118761336) (-0.6138687286,-0.4363907409)
    (-0.6012750279,-0.4595522447) (-0.5875715521,-0.4814231550) (-0.5727509576,-0.5020511473) (-0.5568034968,-0.5214728182)
    (-0.5397163577,-0.5397163577) (-0.5214728182,-0.5568034968) (-0.5020511473,-0.5727509576) (-0.4814231550,-0.5875715521)
    (-0.4595522447,-0.6012750279) (-0.4363907409,-0.6138687286) (-0.4118761336,-0.6253581135) (-0.3859256424,-0.6357471723)
    (-0.3584280750,-0.6450387571) (-0.3292311103,-0.6532348499) (-0.2981203717,-0.6603367784) (-0.2647826223,-0.6663453898)
    (-0.2287350560,-0.6712611907) (-0.1891715376,-0.6750844572) (-0.1445584883,-0.6778153204) (-0.0911393434,-0.6794538305)
    (-0.0000000000,-0.6800000000) (0.0911393434,-0.6794538305) (0.1445584883,-0.6778153204) (0.1891715376,-0.6750844572)
    (0.2287350560,-0.6712611907) (0.2647826223,-0.6663453898) (0.2981203717,-0.6603367784) (0.3292311103,-0.6532348499)
    (0.3584280750,-0.6450387571) (0.3859256424,-0.6357471723) (0.4118761336,-0.6253581135) (0.4363907409,-0.6138687286)
    (0.4595522447,-0.6012750279) (0.4814231550,-0.5875715521) (0.5020511473,-0.5727509576) (0.5214728182,-0.5568034968)
    (0.5397163577,-0.5397163577) (0.5568034968,-0.5214728182) (0.5727509576,-0.5020511473) (0.5875715521,-0.4814231550)
    (0.6012750279,-0.4595522447) (0.6138687286,-0.4363907409) (0.6253581135,-0.4118761336) (0.6357471723,-0.3859256424)
    (0.6450387571,-0.3584280750) (0.6532348499,-0.3292311103) (0.6603367784,-0.2981203717) (0.6663453898,-0.2647826223)
    (0.6712611907,-0.2287350560) (0.6750844572,-0.1891715376) (0.6778153204,-0.1445584883) (0.6794538305,-0.0911393434)
    (0.6800000000,-0.0000000000) (0.6794538305,0.0911393434) (0.6778153204,0.1445584883) (0.6750844572,0.1891715376)
    (0.6712611907,0.2287350560) (0.6663453898,0.2647826223) (0.6603367784,0.2981203717) (0.6532348499,0.3292311103)
    (0.6450387571,0.3584280750) (0.6357471723,0.3859256424) (0.6253581135,0.4118761336) (0.6138687286,0.4363907409)
    (0.6012750279,0.4595522447) (0.5875715521,0.4814231550) (0.5727509576,0.5020511473) (0.5568034968,0.5214728182)
    (0.5397163577,0.5397163577) (0.5214728182,0.5568034968) (0.5020511473,0.5727509576) (0.4814231550,0.5875715521)
    (0.4595522447,0.6012750279) (0.4363907409,0.6138687286) (0.4118761336,0.6253581135) (0.3859256424,0.6357471723)
    (0.3584280750,0.6450387571) (0.3292311103,0.6532348499) (0.2981203717,0.6603367784) (0.2647826223,0.6663453898)
    (0.2287350560,0.6712611907) (0.1891715376,0.6750844572) (0.1445584883,0.6778153204) (0.0911393434,0.6794538305)
    (-0.0000000000,0.6800000000) (-0.0911393434,0.6794538305) (-0.1445584883,0.6778153204) (-0.1891715376,0.6750844572)
    (-0.2287350560,0.6712611907) (-0.2647826223,0.6663453898) (-0.2981203717,0.6603367784) (-0.3292311103,0.6532348499)
    (-0.3584280750,0.6450387571) (-0.3859256424,0.6357471723) (-0.4118761336,0.6253581135) (-0.4363907409,0.6138687286)
    (-0.4595522447,0.6012750279) (-0.4814231550,0.5875715521) (-0.5020511473,0.5727509576) (-0.5214728182,0.5568034968)
    (-0.5397163577,0.5397163577) (-0.5568034968,0.5214728182) (-0.5727509576,0.5020511473) (-0.5875715521,0.4814231550)
    (-0.6012750279,0.4595522447) (-0.6138687286,0.4363907409) (-0.6253581135,0.4118761336) (-0.6357471723,0.3859256424)
    (-0.6450387571,0.3584280750) (-0.6532348499,0.3292311103) (-0.6603367784,0.2981203717) (-0.6663453898,0.2647826223)
    (-0.6712611907,0.2287350560) (-0.6750844572,0.1891715376) (-0.6778153204,0.1445584883) (-0.6794538305,0.0911393434)
  } -- cycle;
\draw[black!60,densely dotted,line width=0.85pt] plot coordinates {
    (-0.5200000000,-0.0000000000) (-0.5194779786,-0.0421696088) (-0.5179125427,-0.0750622710) (-0.5153055727,-0.1050598908)
    (-0.5116601884,-0.1332088610) (-0.5069807265,-0.1599480874) (-0.5012727092,-0.1855054914) (-0.4945428024,-0.2100116011)
    (-0.4867987622,-0.2335445448) (-0.4780493689,-0.2561514080) (-0.4683043466,-0.2778596516) (-0.4575742649,-0.2986837615)
    (-0.4458704204,-0.3186293792) (-0.4332046939,-0.3376960037) (-0.4195893754,-0.3558788329) (-0.4050369511,-0.3731700643)
    (-0.3895598400,-0.3895598400) (-0.3731700643,-0.4050369511) (-0.3558788329,-0.4195893754) (-0.3376960037,-0.4332046939)
    (-0.3186293792,-0.4458704204) (-0.2986837615,-0.4575742649) (-0.2778596516,-0.4683043466) (-0.2561514080,-0.4780493689)
    (-0.2335445448,-0.4867987622) (-0.2100116011,-0.4945428024) (-0.1855054914,-0.5012727092) (-0.1599480874,-0.5069807265)
    (-0.1332088610,-0.5116601884) (-0.1050598908,-0.5153055727) (-0.0750622710,-0.5179125427) (-0.0421696088,-0.5194779786)
    (-0.0000000000,-0.5200000000) (0.0421696088,-0.5194779786) (0.0750622710,-0.5179125427) (0.1050598908,-0.5153055727)
    (0.1332088610,-0.5116601884) (0.1599480874,-0.5069807265) (0.1855054914,-0.5012727092) (0.2100116011,-0.4945428024)
    (0.2335445448,-0.4867987622) (0.2561514080,-0.4780493689) (0.2778596516,-0.4683043466) (0.2986837615,-0.4575742649)
    (0.3186293792,-0.4458704204) (0.3376960037,-0.4332046939) (0.3558788329,-0.4195893754) (0.3731700643,-0.4050369511)
    (0.3895598400,-0.3895598400) (0.4050369511,-0.3731700643) (0.4195893754,-0.3558788329) (0.4332046939,-0.3376960037)
    (0.4458704204,-0.3186293792) (0.4575742649,-0.2986837615) (0.4683043466,-0.2778596516) (0.4780493689,-0.2561514080)
    (0.4867987622,-0.2335445448) (0.4945428024,-0.2100116011) (0.5012727092,-0.1855054914) (0.5069807265,-0.1599480874)
    (0.5116601884,-0.1332088610) (0.5153055727,-0.1050598908) (0.5179125427,-0.0750622710) (0.5194779786,-0.0421696088)
    (0.5200000000,-0.0000000000) (0.5194779786,0.0421696088) (0.5179125427,0.0750622710) (0.5153055727,0.1050598908)
    (0.5116601884,0.1332088610) (0.5069807265,0.1599480874) (0.5012727092,0.1855054914) (0.4945428024,0.2100116011)
    (0.4867987622,0.2335445448) (0.4780493689,0.2561514080) (0.4683043466,0.2778596516) (0.4575742649,0.2986837615)
    (0.4458704204,0.3186293792) (0.4332046939,0.3376960037) (0.4195893754,0.3558788329) (0.4050369511,0.3731700643)
    (0.3895598400,0.3895598400) (0.3731700643,0.4050369511) (0.3558788329,0.4195893754) (0.3376960037,0.4332046939)
    (0.3186293792,0.4458704204) (0.2986837615,0.4575742649) (0.2778596516,0.4683043466) (0.2561514080,0.4780493689)
    (0.2335445448,0.4867987622) (0.2100116011,0.4945428024) (0.1855054914,0.5012727092) (0.1599480874,0.5069807265)
    (0.1332088610,0.5116601884) (0.1050598908,0.5153055727) (0.0750622710,0.5179125427) (0.0421696088,0.5194779786)
    (-0.0000000000,0.5200000000) (-0.0421696088,0.5194779786) (-0.0750622710,0.5179125427) (-0.1050598908,0.5153055727)
    (-0.1332088610,0.5116601884) (-0.1599480874,0.5069807265) (-0.1855054914,0.5012727092) (-0.2100116011,0.4945428024)
    (-0.2335445448,0.4867987622) (-0.2561514080,0.4780493689) (-0.2778596516,0.4683043466) (-0.2986837615,0.4575742649)
    (-0.3186293792,0.4458704204) (-0.3376960037,0.4332046939) (-0.3558788329,0.4195893754) (-0.3731700643,0.4050369511)
    (-0.3895598400,0.3895598400) (-0.4050369511,0.3731700643) (-0.4195893754,0.3558788329) (-0.4332046939,0.3376960037)
    (-0.4458704204,0.3186293792) (-0.4575742649,0.2986837615) (-0.4683043466,0.2778596516) (-0.4780493689,0.2561514080)
    (-0.4867987622,0.2335445448) (-0.4945428024,0.2100116011) (-0.5012727092,0.1855054914) (-0.5069807265,0.1599480874)
    (-0.5116601884,0.1332088610) (-0.5153055727,0.1050598908) (-0.5179125427,0.0750622710) (-0.5194779786,0.0421696088)
  } -- cycle;
\end{tikzpicture}

\small (b) $B_\infty^2$ (cube)
\end{minipage}
\caption{Schematic inward deformation of the polytopal endpoints.
The dashed outer contours are the original diamond and square; the
inner contours are nested convex superellipses, with the same signed
permutation symmetries, illustrating the strict facet-support loss in
Theorem~\ref{thm:facet}. They represent neither computed time slices
nor terminal shapes. The terminal profiles have the opposite
polytopal types, as proved in Theorem~\ref{lp:thm:endpoint-duality}.}
\label{fig:endpoint-schematic}
\end{figure}

Figure~\ref{fig:facet-comparison} isolates the rigorous change of support
height at a single facet. The complementary schematic
Figure~\ref{fig:endpoint-schematic} instead shows the two endpoint
models $B_1^2$ and $B_\infty^2$ as complete planar shapes. Neither
drawing is a computed trajectory.

\section{Local rigidity and sharp geometric stability}\label{sec:local-stability}

This section proves local equilibrium--affine rigidity and quantitative
stability after affine normalization. The main analytic estimate is a
uniform nonlinear remainder for the capacitary boundary flux, controlled
by the $H^2$ norm of the radial perturbation. Combined with the exact
spherical-harmonic linearization, it gives coercivity of the initial
sampling defect. The local inverse theorem identifies the ellipsoidal
zero set, and sharp interpolation yields the Hausdorff moduli.

The distinction between the topology of shape differentiability and
the weaker norm controlled by the second variation is central to
quantitative shape stability; see \cite{DambrineLamboley2019}.
Here the specific task is to bound the nonlinear capacitary-flux
remainder in $L^2$ by
$C\|h\|_{C^{2,\alpha}}\|h\|_{H^2}$.
Lemma~\ref{lem:flux-mixed-remainder} isolates this estimate.
Together with the curvature expansion and probability normalization,
it yields the uniform $H^2$ remainder needed for
Theorem~\ref{thm:coercivity}.

In this section, $\alpha_K$ is the affine-area probability, whereas
an unsubscripted $0<\alpha<1$ specifies H\"older regularity.
The local perturbation $h$ is radial; the support function of a body
is written $h_K$ when needed. The affine isoperimetric deficit is
$\Delta_{\mathrm{AI}}$ and the finite-time volume excess is $\Delta_t$;
the local Hausdorff distance below is denoted $\mathfrak h(K)$.

\subsection{Local rigidity of equilibrium--affine coincidence}\label{subsec:local-rigidity}

For a function on the sphere, $\nabla_\Sph$ and $\Delta_\Sph$
denote its spherical gradient and Laplace--Beltrami operator; we also
write $\nabla$ and $\Delta$ when their angular meaning is clear.
Let $\Pi_k$ be the $L^2(\sigma)$-orthogonal projection onto the
degree-$k$ spherical harmonics, and put $h_k=\Pi_kh$. Our sign convention
is $-\Delta_\Sph h_k=k(k+n-2)h_k$. We use the spectral Sobolev norms
\[
 \|h\|_{H^s(\Sph^{n-1})}^2
 =\sum_{k\ge0}(1+k(k+n-2))^s\|h_k\|_{L^2(\sigma)}^2,
\]
and write $\PiLo=\Pi_0+\Pi_1+\Pi_2$ and $\PiHi=I-\PiLo$.
The low harmonics have a direct geometric interpretation. To first
order, degrees zero and one describe dilations and translations of
the Euclidean ball, while degree two describes trace-free linear
deformations. Together these are precisely the infinitesimal
ellipsoidal degrees of freedom. They are removed by the affine gauge
in the local inverse theorem and constrained, to first order, by
centering and covariance normalization in the stability estimates.
The modes of degree at least three therefore measure the transverse,
nonellipsoidal perturbations.

Fix $0<\alpha<1$ and denote by $X=C^{2,\alpha}(\Sph^{n-1})$ and
$Y=C^{0,\alpha}(\Sph^{n-1})$ the usual H\"older spaces. For $h\in X$ of sufficiently small norm, let
\[
K_h=\{r\theta:0\le r\le1+h(\theta),\ \theta\in\Sph^{n-1}\}.
\]
The boundary is $C^{2,\alpha}$ and strictly convex, with positive Gauss curvature. Pull the physical flux and Gauss curvature back to $\Sph^{n-1}$ via $x_h(\theta)=(1+h(\theta))\theta$, and set
\begin{equation}\label{eq:G}
\mathcal G(h)(\theta)=\log q_{K_h}(x_h(\theta))
-\frac1{n+1}\log\kappa_{K_h}(x_h(\theta)).
\end{equation}
Equality of the two normalized probabilities is equivalent to $\mathcal G(h)$ being constant. The finite-dimensional projection $\PiLo$ is bounded on all the H\"older spaces used below.

\begin{theorem}[Local ellipsoidal rigidity and a quantitative inverse estimate]\label{thm:local}
For every $n\ge3$ and $0<\alpha<1$, there exist $\varepsilon>0$ and $C<\infty$ with the following property. Whenever $\|h\|_{C^{2,\alpha}}<\varepsilon$, there exists a unique ellipsoid $E_h$ in a fixed small neighborhood of the unit ball whose radial function satisfies
\begin{equation}\label{eq:gauge}
\PiLo(\rho_{E_h}-1)=\PiLo h.
\end{equation}
Moreover,
\begin{equation}\label{eq:stability}
\|\rho_{K_h}-\rho_{E_h}\|_{C^{2,\alpha}(\Sph^{n-1})}
\le C\,\|\PiHi\mathcal G(h)\|_{C^{0,\alpha}(\Sph^{n-1})}.
\end{equation}
Consequently, $\PiHi\mathcal G(h)=0$ forces $K_h=E_h$. In particular,
\[
\mu_{K_h}=\alpha_{K_h}\quad\Longrightarrow\quad K_h\ \text{is an ellipsoid}.
\]
The estimate uses the physical charge density of the body under consideration. For the affinely equivariant melting construction, it is applied to the isotropic representative, dilated to a neighborhood of the unit ball.
\end{theorem}

\begin{lemma}[Ellipsoids solve the boundary equation]\label{lem:ell}
If $E$ is an ellipsoid in $\R^n$, then
\begin{equation}\label{eq:ellEq}
q_E(x)=c_E\kappa_E(x)^{1/(n+1)}\qquad(x\in\partial E)
\end{equation}
for some $c_E>0$, and hence $\mu_E=\alpha_E$.
\end{lemma}
\begin{proof}
Translation does not affect either density. After an orthogonal change of coordinates, write
$E=\{x:\sum_{i=1}^n x_i^2/a_i^2\le1\}$, $a_i>0$. For an exterior point $x$, let $\lambda(x)>0$ satisfy
$\sum_i x_i^2/(a_i^2+\lambda(x))=1$.
Consider the confocal-coordinate expression
\[
U_E(x)=\frac{\displaystyle\int_{\lambda(x)}^\infty \prod_{i=1}^n(a_i^2+s)^{-1/2}\dd s}
{\displaystyle\int_0^\infty\prod_{i=1}^n(a_i^2+s)^{-1/2}\dd s}.
\]
For a direct harmonicity check, put
$S_j=\sum_i x_i^2/(a_i^2+\lambda)^j$ and
$P(\lambda)=\prod_i(a_i^2+\lambda)^{-1/2}$.
Implicit differentiation of the confocal equation gives
\[
 \lVert \nabla\lambda\rVert_2^2=\frac4{S_2},\qquad
 \Delta\lambda=\frac2{S_2}\sum_i\frac1{a_i^2+\lambda}.
\]
If $F(t)=\int_t^\infty P(s)\,ds/\int_0^\infty P(s)\,ds$,
then $F''/F'=-\frac12\sum_i(a_i^2+t)^{-1}$.
Consequently $\Delta(F\circ\lambda)=0$ outside $E$.
Its boundary value and decay identify it with the capacitary potential. Put $D(x)=\big(\sum_i x_i^2/a_i^4\big)^{1/2}$ for $x\in\partial E$. Differentiating the confocal equation gives $\lVert \nabla\lambda(x)\rVert_2=2/D(x)$ at the boundary. Thus $q_E(x)=A_E/D(x)$ for a positive constant $A_E$. The Gauss-curvature formula for an ellipsoid is
\[
\kappa_E(x)=\frac{1}{(\prod_i a_i)^2}\,D(x)^{-(n+1)}.
\]
Consequently $q_E/\kappa_E^{1/(n+1)}$ is constant. After normalizing to probabilities, the constant disappears.
\end{proof}

\begin{lemma}[Smoothness of the boundary residual]\label{lem:smooth}
The map $\mathcal G:X\supset B_\varepsilon(0)\to Y$ defined in \eqref{eq:G} is continuously Fr\'echet differentiable near $0$.
\end{lemma}
\begin{proof}
Choose a smooth radial cutoff $\chi$ equal to one near $r=1$ and zero for $r\ge2$, and map the fixed exterior of the unit ball to the exterior of $K_h$ by
\[
\Phi_h(r\theta)=(r+\chi(r)h(\theta))\theta.
\]
For sufficiently small $\|h\|_{C^{2,\alpha}}$, this is a $C^{2,\alpha}$ diffeomorphism. The pulled-back equilibrium potential solves a fixed exterior Dirichlet problem with coefficient matrix
\[
A_h=\det D\Phi_h\,(D\Phi_h)^{-1}(D\Phi_h)^{-T}.
\]
The map $h\mapsto A_h$ is $C^1$ into $C^{1,\alpha}$ and the coefficients remain uniformly elliptic. Subtract the fixed harmonic boundary lift $r^{2-n}$, so that the unknown has zero boundary trace. Here is the precise exterior space used for this assertion.
Fix $\tau\in(2-n,0)$ and equip $C^{k,\alpha}_\tau(\Omega)$ with
the norm
\[
 \|v\|_{C^{k,\alpha}(1\le\lVert x\rVert_2\le2)}
 +\sup_{R\ge1}R^{-\tau}
       \|v(R\,\cdot)\|_{C^{k,\alpha}(1\le\lVert x\rVert_2\le2)},
 \qquad \Omega=\R^n\setminus\overline B.
\]
Write $X_\tau=\{v\in C^{2,\alpha}_\tau(\Omega):v|_{\partial B}=0\}$
and $Y_\tau=C^{0,\alpha}_{\tau-2}(\Omega)$. The operator
$\Delta:X_\tau\to Y_\tau$ is a bounded isomorphism. Here is a direct
verification for the exterior ball. With the convention $-\Delta\Gamma_n
=\delta_0$, its Dirichlet Green kernel is
\[
 G_\Omega(x,y)=\Gamma_n(x-y)
       -\lVert y\rVert_2^{2-n}\Gamma_n\!\left(x-\frac{y}{\lVert y\rVert_2^2}\right),
 \qquad x,y\in\Omega.
\]
It vanishes for $\lVert x\rVert_2=1$ and satisfies $0\le G_\Omega(x,y)\le
\Gamma_n(x-y)$. For $f\in Y_\tau$ define
\[
 v(x)=-\int_\Omega G_\Omega(x,y)f(y)\,dy.
\]
This integral converges absolutely: at infinity its integrand is
bounded after angular integration by a constant times $r^{\tau-1}$,
and $\tau<0$. For $\lVert x\rVert_2=R\ge2$, split the integral into
$1<\lVert y\rVert_2<R/2$, $R/2\le \lVert y\rVert_2\le2R$, and $\lVert y\rVert_2>2R$. The corresponding
upper bounds, with $F=\|f\|_{Y_\tau}$, are
\[
 CF R^{2-n}\int_1^{R/2}s^{\tau+n-3}\,ds,
 \qquad CF R^{\tau-2}\int_{\lVert z\rVert_2<3R}\lVert z\rVert_2^{2-n}\,dz,
 \qquad CF\int_{2R}^\infty s^{\tau-1}\,ds.
\]
They are all at most $C F R^\tau$, using both $2-n<\tau$ and
$\tau<0$. On $1\le \lVert x\rVert_2\le2$ the same integral is uniformly bounded.
The kernel representation gives $v|_{\partial B}=0$ and
$\Delta v=f$. Boundary Schauder estimates near the fixed unit
sphere and rescaled interior estimates on the annuli
$R<\lVert x\rVert_2<2R$ yield
\[
 \|v\|_{X_\tau}\le C(n,\alpha,\tau)\|f\|_{Y_\tau}.
\]
The boundary and interior estimates used here are respectively
\cite[Theorem~6.6 and Corollary~6.7]{GilbargTrudinger} and
\cite[Theorem~6.2]{GilbargTrudinger}. Uniqueness follows from the
maximum principle because every element of $X_\tau$ tends to zero
at infinity.

Set $L_h=\operatorname{div}(A_h\nabla\cdot)$. Its perturbation
$\mathcal P_h=L_h-\Delta$ is supported in the fixed annulus and obeys
\[
 \|\mathcal P_h\|_{\mathcal L(X_\tau,Y_\tau)}
 \le C\|A_h-I\|_{C^{1,\alpha}}
 \le C\|h\|_{C^{2,\alpha}}.
\]
Consequently
$L_h^{-1}=(I+\Delta^{-1}\mathcal P_h)^{-1}\Delta^{-1}$ exists for sufficiently
small $h$ and depends continuously Fr\'echet differentiably on $h$.
The pulled-back potential is $u_h=u_0+w_h$, where $u_0=r^{2-n}$ and
\[
 w_h=-L_h^{-1}\operatorname{div}((A_h-I)\nabla u_0)\in X_\tau.
\]
This proves the claimed $C^1$ dependence of $u_h$ in the weighted
$C^{2,\alpha}$ space. The physical gradient is obtained by multiplying
$\nabla u_h$ by $(D\Phi_h)^{-T}$ at the fixed boundary; hence its
normal component is $C^1$ with values in $C^{1,\alpha}(\mathbb S^{n-1})$.
The radial Gauss-curvature formula is a smooth function of
$1+h,\nabla_\mathbb S h,\nabla_\mathbb S^2h$ on this neighborhood,
and therefore defines a $C^1$ map into $C^{0,\alpha}$.
Flux and curvature remain uniformly positive. Their logarithms
therefore give the asserted $C^1$ map $\mathcal G$.

\end{proof}

\begin{lemma}[Exact linearization at the ball]\label{lem:linearization}
Let $\Lambda$ denote the positive exterior Dirichlet-to-Neumann operator on $\Sph^{n-1}$, normalized by
$\Lambda Y_k=(k+n-2)Y_k$ on degree-$k$ spherical harmonics. Then
\begin{equation}\label{eq:DF}
D\mathcal G(0)=\Lambda-(n-1)I+\frac{\Delta_\Sph+(n-1)I}{n+1}.
\end{equation}
Equivalently, if $h_k$ is a degree-$k$ spherical harmonic,
\begin{equation}\label{eq:multiplier}
D\mathcal G(0)[h_k]
=-\frac{(k-1)(k-2)}{n+1}h_k.
\end{equation}
In particular, the only nonconstant null modes have degrees one and two.
\end{lemma}
\begin{proof}
The computation can be made for an arbitrary
$h\in C^{2,\alpha}(\mathbb S^{n-1})$ without using density of smooth
functions in this H\"older norm. Write $m=n-2$, let
$u_0=r^{-m}$, and set $V_h(r\theta)=\chi(r)h(\theta)\theta$.
The derivative of the pulled-back coefficient matrix at zero is
\[
 B[h]=(\operatorname{div}V_h)I-DV_h-(DV_h)^T.
\]
Differentiating the fixed-domain problem gives the zero-boundary
material derivative $v_h$ satisfying
\[
 \Delta v_h=-\operatorname{div}(B[h]\nabla u_0).
\]
Let $\mathcal E h$ be the decaying exterior harmonic extension of
$h$. The identity
$\operatorname{div}(B[h]\nabla u_0)=-\Delta(V_h\cdot\nabla u_0)$
shows, by uniqueness, that
\[
 v_h=m\mathcal E h+V_h\cdot\nabla u_0.
\]
Since $\chi=1$ near $r=1$,
\[
 -\partial_rv_h|_{r=1}
   =m\bigl(\Lambda-(n-1)I\bigr)h.
\]
The normal factor relating the physical flux to
$-\partial_ru_h|_{r=1}$ has vanishing linear part. Therefore
\[
 D(\log\widetilde q)(0)[h]=(\Lambda-(n-1)I)h.
\]
The radial curvature formula gives directly
$D(\log\widetilde\kappa)(0)[h]=-(\Delta_\mathbb S+(n-1)I)h$.
This proves the operator identity for every $h$ in the stated space.

For clarity, the boundedness
$\Lambda:C^{2,\alpha}\to C^{1,\alpha}$ follows from the
ordinary boundary Schauder estimate on the ball: Kelvin transformation
gives $\Lambda=(n-2)I+\Lambda_{\rm int}$, where
$\Lambda_{\rm int}$ is the interior Dirichlet-to-Neumann map.
On a degree-$k$ harmonic,
$\mathcal E h_k=r^{-(k+n-2)}h_k$, so
$\Lambda h_k=(k+n-2)h_k$. Substituting
$\Delta_\mathbb S h_k=-k(k+n-2)h_k$ yields
\[
 D\mathcal G(0)[h_k]
 =-\frac{(k-1)(k-2)}{n+1}h_k.
\]
The resulting spectral identities may also be read in $L^2$,
where spherical harmonics form a complete orthogonal system;
no convergence in the big $C^{2,\alpha}$ norm is required.
\end{proof}

\begin{proof}[Proof of Theorem~\ref{thm:local}]
Write $X_0=\PiLo X$, $X_1=\PiHi X$ and similarly $Y_1=\PiHi Y$. Since projection onto the finite-dimensional space of degrees at most two is bounded on all these H\"older spaces, these are closed complementary subspaces. Put
\[
\Psi(a,b)=\PiHi\mathcal G(a+b),\qquad (a,b)\in X_0\times X_1.
\]
By Lemma~\ref{lem:linearization}, the operator
$L=D_b\Psi(0,0):X_1\to Y_1$
acts on degree-$k$ harmonics, $k\ge3$, by the nonzero multiplier
$-(k-1)(k-2)/(n+1)$. Its principal part is $\Delta_\Sph/(n+1)$; the exterior Dirichlet-to-Neumann operator and zeroth-order terms map $C^{2,\alpha}$ to $C^{1,\alpha}$, and hence compactly into $C^{0,\alpha}$. Therefore $L$ is a Fredholm operator of index zero between $X_1$ and $Y_1$. Its kernel is zero by the multiplier formula, so it is a bounded isomorphism.

The Banach-space implicit-function theorem and Lemma~\ref{lem:smooth} provide neighborhoods of zero and a unique $C^1$ function $b_*(a)\in X_1$ such that
$\Psi(a,b_*(a))=0$.
On the other hand, a translated ellipsoid near the ball is parametrized by its center $c\in\R^n$ and a positive-definite matrix $Q$ near $I$; its support function is $c\cdot u+\sqrt{u^T Q u}$. The differential of its radial function at $(c,Q)=(0,I)$ is
\[
(c,B)\longmapsto c\cdot\theta+\tfrac12\theta^TB\theta,
\]
whose image is precisely $X_0$ (translations, dilation, and traceless quadratic deformations). Thus the map from the ellipsoid parameters to the low harmonic projection of its radial perturbation is a local diffeomorphism. For every sufficiently small $a\in X_0$ there is a unique nearby ellipsoid $E(a)$ with $\PiLo(\rho_{E(a)}-1)=a$.

Lemma~\ref{lem:ell} gives $\mathcal G(\rho_{E(a)}-1)$ constant, hence $\Psi(a,\PiHi(\rho_{E(a)}-1))=0$. By uniqueness from the implicit-function theorem,
$\PiHi(\rho_{E(a)}-1)=b_*(a)$. Therefore every sufficiently small solution of $\PiHi\mathcal G(h)=0$ is a nearby ellipsoid.

For the quantitative estimate, write $h=a+b$ and $h_E=a+b_*(a)$. By shrinking the fixed neighborhood, continuity of $D_b\Psi$ ensures
$\|D_b\Psi(a,z)-L\|_{X_1\to Y_1}\le(2\|L^{-1}\|)^{-1}$
for every $z$ on the segment from $b_*(a)$ to $b$. The Banach-space fundamental theorem of calculus and $\Psi(a,b_*(a))=0$ yield
\[
\|\Psi(a,b)\|_{Y_1}\ge \frac{1}{2\|L^{-1}\|}\|b-b_*(a)\|_{X_1}.
\]
Because $h-h_E=b-b_*(a)$, this is \eqref{eq:stability} with $C=2\|L^{-1}\|$. Finally $\mu_{K_h}=\alpha_{K_h}$ implies that $\mathcal G(h)$ is constant, so $\PiHi\mathcal G(h)=0$ and $K_h$ is an ellipsoid.
\end{proof}

\subsection{Uniform nonlinear coercivity in isotropic position}\label{sec:coercivity}

Let $\sigma$ be probability surface measure on $\mathbb S^{n-1}$, let
$d=n-1$, and put $\gamma=(n+1)/(n-1)$. We work in isotropic position,
but dilate the body for the local calculations so that the reference
ball has radius one. For isotropic $K$, put
\[
 K^\flat=\frac{K}{\sqrt{n+2}\,L_K}.
\]
For arbitrary $K$ use $(K^{\rm iso})^\flat$, denoted by $K^\flat$ as well.
Thus $b_{K^\flat}=0$ and $\Sigma_{K^\flat}=I_n/(n+2)$; equivalently
$K^\flat=\Sigma_K^{-1/2}(K-b_K)/\sqrt{n+2}$. The normalized reference
body is the unit ball. By similarity invariance,
$\mathscr R(K)=\mathscr R_{\rm phys}(K^\flat)$, with the ratio as in
Section~\ref{sec:approximation}.

\begin{theorem}[Uniform nonlinear approximation stability]\label{thm:coercivity}
Fix $n\ge3$ and $0<\alpha<1$. There are $\delta,c,C>0$, depending only
on $n,\alpha$, with the following property. Suppose
$\rho_{K^\flat}=1+h$ and $\|h\|_{C^{2,\alpha}}\le\delta$. Then
\[
 c\|h\|_{H^2(\mathbb S^{n-1})}^2
 \le \mathscr R(K)-1
 \le C\|h\|_{H^2(\mathbb S^{n-1})}^2.
\]
More precisely, for every sufficiently small radial perturbation $h$,
without imposing a normalization, one has the uniform remainder estimate
\begin{equation}\label{eq:uniform-remainder}
\left|\mathscr R_{\rm phys}(K_h)-1
 -\frac{1}{(n-1)^2(n+1)}
 \sum_{k\ge3}(k-1)^2(k-2)^2\|h_k\|_{L^2(\sigma)}^2\right|
 \le C\|h\|_{C^{2,\alpha}}\|h\|_{H^2}^2.
\end{equation}
The first assertion is a nonlinear estimate on an entire fixed
neighborhood; it is stronger than a directional second-variation formula.
\end{theorem}

The analytic input can be stated independently of the normalization
and of the approximation functional.

\begin{lemma}[A uniform remainder for the physical capacitary flux]
\label{lem:flux-mixed-remainder}
Fix $n\ge3$ and $0<\alpha<1$. There are $\delta,C>0$, depending only
on $n,\alpha$, such that the following holds. Let
$h\in C^{2,\alpha}(\Sph^{n-1})$ satisfy
$\|h\|_{C^{2,\alpha}}\le\delta$, and let $K_h$ have radial function
$1+h$. Define the pulled-back physical flux by
\[
 \widetilde q_h\colon\Sph^{n-1}\longrightarrow(0,\infty),\qquad
 \widetilde q_h(\theta)=q_{K_h}((1+h(\theta))\theta).
\]
Let $\Lambda$ be the positive exterior Dirichlet-to-Neumann operator
of the unit ball, so that $\Lambda h_k=(k+n-2)h_k$. Then
\begin{equation}\label{eq:flux-remainder}
 \left\|\widetilde q_h-(n-2)
       -(n-2)(\Lambda-(n-1)I)h\right\|_{L^2(\sigma)}
 \le C\|h\|_{C^{2,\alpha}}\|h\|_{H^2},
\end{equation}
and
\[
 \|\widetilde q_h-(n-2)\|_{C^0}
       \le C\|h\|_{C^{2,\alpha}},\qquad
 \widetilde q_h\ge\frac{n-2}{2}.
\]
No volume, centroid, or covariance constraint is imposed on $K_h$.
\end{lemma}

\begin{proof}
Set $\varepsilon=\|h\|_{C^{2,\alpha}}$ and fix the cutoffs and charts
used below. The constants depend only on $n,\alpha$ and are uniform
in $h$ for $\varepsilon\le\delta$.

For this proof, write $B_R=\{x\in\R^n:\lVert x\rVert_2<R\}$.
On $\Omega=\mathbb R^n\setminus\overline{B_1}$, choose a smooth radial
cutoff $\chi$ that equals one near $1$ and vanishes for $r\ge2$, and set
\[
 \Phi_h(r\theta)=(r+\chi(r)h(\theta))\theta,\qquad
 A_h=(\det D\Phi_h)(D\Phi_h)^{-1}(D\Phi_h)^{-T}.
\]
Let $B[h]=DA_0[h]$. The entries of $A_h$ are smooth functions of
$h$ and its first angular derivatives, with fixed smooth radial
coefficients. Taylor's formula and one differentiation therefore give
\begin{equation}\label{eq:matrix-remainder}
\|A_h-I\|_{W^{1,\infty}}\le C\varepsilon,
 \quad \|B[h]\|_{H^1(1<\lVert x\rVert_2<2)}\le C\|h\|_{H^2},
 \quad \|A_h-I-B[h]\|_{H^1(1<\lVert x\rVert_2<2)}
       \le C\varepsilon\|h\|_{H^2}.
\end{equation}
To justify the last estimate, work in a fixed finite atlas of the
annulus and collect $h$ and its first angular derivatives in $\zeta_h$.
Each matrix entry has the form $\mathfrak A(x,\zeta_h)$, with smooth
$\mathfrak A$ and $\mathfrak A(x,0)=I$. Taylor's formula gives
\[
 \mathfrak A(x,\zeta_h)-\mathfrak A(x,0)
       -D_z\mathfrak A(x,0)\zeta_h
 =\int_0^1(1-t)D_z^2\mathfrak A(x,t\zeta_h)[\zeta_h,\zeta_h]\,dt.
\]
The remainder is bounded pointwise by $C\lVert \zeta_h\rVert_2^2$, and one spatial
derivative is bounded by
$C(\lVert \zeta_h\rVert_2^2+\lVert \zeta_h\rVert_2\,|D\zeta_h|)$ for small $\zeta_h$.
Here $\|\zeta_h\|_\infty\le C\varepsilon$ and
$\|\zeta_h\|_{H^1}\le C\|h\|_{H^2}$. Thus
\[
 \|A_h-I-B[h]\|_{H^1}
 \le C\varepsilon\|h\|_{H^2}.
\]
The small factor is controlled in $L^\infty$. In particular,
the $H^1$ coefficient remainders involve at most two tangential
derivatives of $h$; the argument does not require third derivatives.
Similarly $\|A_h-I\|_{W^{1,\infty}}\le C\|h\|_{C^2}$ and
$\|B[h]\|_{H^1}\le C\|h\|_{H^2}$.
All three perturbation matrices vanish for $r\ge2$.

Write $u_h=U_{K_h}\circ\Phi_h$ and $u_0=r^{2-n}$.
The function $u_h-u_0$ belongs to $\dot H^1_0(\Omega)$, the closure
of $C_c^\infty(\Omega)$ in the gradient norm, and has zero boundary
trace. The Hardy inequality in dimension $n\ge3$ controls its local
$L^2$ norm by its global gradient norm. Let $v_h\in\dot H^1_0(\Omega)$
be the unique weak solution of
\[
 \Delta v_h=-\operatorname{div}(B[h]\nabla u_0).
\]
Energy testing and fixed-domain boundary $H^2$ regularity imply
\begin{equation}\label{eq:linear-potential-estimate}
\|\nabla v_h\|_{L^2(\Omega)}
 +\|v_h\|_{H^2(1<\lVert x\rVert_2<3)}\le C\|h\|_{H^2}.
\end{equation}
Here is a precise form of the boundary estimate used both here and
below. For uniformly elliptic $A\in W^{1,\infty}$, equal to $I$
outside $B_2$, a weak solution $w\in\dot H^1_0(\Omega)$ of
$\operatorname{div}(A\nabla w)=\operatorname{div}F$, with
$F\in H^1(\Omega;\R^n)$ vanishing for $\lVert x\rVert_2\ge2$, satisfies
\begin{equation}\label{eq:fixed-domain-H2}
\|w\|_{H^2(1<\lVert x\rVert_2<3)}
 \le C\bigl(\|F\|_{H^1}+\|\nabla w\|_{L^2(\Omega)}\bigr).
\end{equation}
To obtain \eqref{eq:fixed-domain-H2}, multiply $w$ by a fixed cutoff supported in $B_4$ and
equal to one on $B_3$. On the smooth bounded annulus $B_4\setminus
\overline{B_1}$ this product has zero Dirichlet data on both boundary
components. Its equation has an $L^2$ right-hand side bounded by
$C(\|F\|_{H^1}+\|w\|_{H^1(1<\lVert x\rVert_2<4)})$.
The boundary $H^2$ estimate for a divergence-form operator with
$W^{1,\infty}$ coefficients applies~\cite[Theorem~8.12]{GilbargTrudinger}; the Hardy inequality supplies
the required local $L^2$ bound. The constants are uniform because
the domain is fixed and the ellipticity and $W^{1,\infty}$ bounds
are uniform. For the applications below, $A=A_h$ is symmetric and
uniformly elliptic, and every source field belongs to $H^1$ with
support in the same fixed annulus. Thus the estimate applies to both
the linearized problem and its nonlinear remainder, without requiring
uniform boundary regularity for a moving physical domain.

Now put $z_h=u_h-u_0-v_h$. Direct subtraction, with no neglected
terms, gives
\[
 \operatorname{div}(A_h\nabla z_h)
 =-\operatorname{div}\left[
 (A_h-I-B[h])\nabla u_0+(A_h-I)\nabla v_h\right].
\]
By \eqref{eq:matrix-remainder}--\eqref{eq:linear-potential-estimate}
the vector field on the right has $H^1$ norm at most
$C\varepsilon\|h\|_{H^2}$. For the product involving $v_h$ we use
$\|PQ\|_{H^1}\le C\|P\|_{W^{1,\infty}}\|Q\|_{H^1}$;
and the right-hand side has the required regularity. Energy testing followed by \eqref{eq:fixed-domain-H2} gives
\begin{equation}\label{eq:potential-remainder}
\|z_h\|_{H^2(1<\lVert x\rVert_2<3)}
 +\|\nabla z_h\|_{L^2(\Omega)}
 \le C\varepsilon\|h\|_{H^2}.
\end{equation}
Consequently its normal derivative on the fixed sphere is bounded
in $H^{1/2}$, hence in $L^2$, by the same quantity.

Since $\chi'=0$ at $r=1$, the physical flux pulled to the sphere is
\[
 \widetilde q_h(\theta)
 =-\partial_r u_h(1,\theta)
   \left(1+\frac{\lVert \nabla h\rVert_2^2}{(1+h)^2}\right)^{1/2}.
\]
The last factor has zero linear term. If $\Lambda$ is the positive
exterior Dirichlet-to-Neumann map, then
\[
 -\partial_r v_h(1,\cdot)
  =(n-2)(\Lambda-(n-1)I)h.
\]
Indeed the Eulerian variation is the exterior harmonic extension
of $(n-2)h$, and the material variation adds
$\chi(r)h\partial_ru_0(r)$. Combining this identity with \eqref{eq:potential-remainder} proves
\eqref{eq:flux-remainder}.
The same fixed-domain equation, now with its $C^{1,\alpha}$
coefficients and local Schauder estimates, gives
$\|\widetilde q_h-(n-2)\|_{C^0}\le C\varepsilon$.
For completeness, the global $C^0$ control needed in the local
Schauder estimate follows directly by comparing $U_{K_h}$ to the
capacitary potentials of $B_{1-\|h\|_\infty}$ and
$B_{1+\|h\|_\infty}$; boundary points inside the latter ball
are handled by the bound $U\le1$ and the lower ball potential.
After decreasing $\delta$, the stated uniform lower bound follows.
\end{proof}

\begin{proof}[Proof of Theorem~\ref{thm:coercivity}]
Set $\varepsilon=\|h\|_{C^{2,\alpha}}$. Lemma~\ref{lem:flux-mixed-remainder}
gives the physical-flux remainder \eqref{eq:flux-remainder} and a
uniform positive lower bound for $\widetilde q_h$. All constants below
depend only on $n,\alpha$ and are uniform for $\varepsilon\le\delta$.
We first work without normalization; the centroid and covariance
conditions are used only in the second step.

\paragraph{1. Curvature, normalization, and the probability ratio.}
The radial curvature formula is smooth in
$(h,\nabla h,\nabla^2h)$ near zero. Its pointwise Taylor remainder,
and that of the radial surface Jacobian $J_h$, obey
\begin{equation}\label{eq:curvature-remainder}
\left\|\widetilde\kappa_h^{1/(n+1)}-1
       +\frac{\Delta h+(n-1)h}{n+1}\right\|_{L^2}
       \le C\varepsilon\|h\|_{H^2},
 \qquad
 \|J_h-1-(n-1)h\|_{L^2}
       \le C\varepsilon\|h\|_{H^2}.
\end{equation}
Write $\overline h=\int h\,d\sigma$,
$C_h=\operatorname{Cap}(K_h)$, and $A_h^{\rm as}=\operatorname{as}(K_h)$.
Integration of \eqref{eq:flux-remainder} and \eqref{eq:curvature-remainder}, and the fact that
$\Lambda$ has constant-mode eigenvalue $n-2$, yield
\[
 \frac{C_h}{(n-2)|\mathbb S^{n-1}|}
 =1+(n-2)\overline h+O(\varepsilon\|h\|_{H^2}),
 \quad
 \frac{A_h^{\rm as}}{|\mathbb S^{n-1}|}
 =1+\frac{n(n-1)}{n+1}\overline h
       +O(\varepsilon\|h\|_{H^2}).
\]
The density ratio $r_h=d\alpha_{K_h}/d\mu_{K_h}$, evaluated at
$(1+h(\theta))\theta$, equals
$C_h\widetilde\kappa_h^{1/(n+1)}/(A_h^{\rm as}\widetilde q_h)$.
Uniform positive lower bounds and the preceding estimates give
\begin{equation}\label{eq:ratio-remainder}
\|r_h-1-Th\|_{L^2(\sigma)}
       \le C\varepsilon\|h\|_{H^2},
 \qquad \|r_h-1\|_\infty\le C\varepsilon,
\end{equation}
where
\[
 T=-\Lambda+(n-1)I
       -\frac{\Delta+(n-1)I}{n+1}
       -\frac{2}{n+1}\Pi_0,
 \qquad
 Th=\sum_{k\ge3}\frac{(k-1)(k-2)}{n+1}h_k.
\]
The pulled-back equilibrium probability is $w_h\,d\sigma$ with
$w_h=|\mathbb S^{n-1}|\widetilde q_hJ_h/C_h=1+O(\varepsilon)$
uniformly. Also $\int(r_h-1)w_h\,d\sigma=0$ exactly. Hence
\[
 \mathscr R_{\rm phys}(K_h)-1
 =\int\left[r_h^\gamma-1-\gamma(r_h-1)\right]w_h\,d\sigma
 =\frac{\gamma(\gamma-1)}2\|Th\|_{L^2(\sigma)}^2
      +O(\varepsilon\|h\|_{H^2}^2).
\]
This proves \eqref{eq:uniform-remainder}. It also shows directly that the deficit is
comparable to $\|r_h-1\|_{L^2(\sigma)}^2$ in the fixed neighborhood.

\paragraph{2. The covariance constraints remove the null modes.}
For $L=K^\flat$ and $\rho_L=1+h$, its centroid and covariance identities
are
\begin{equation}\label{eq:moment-identities}
\int\theta_i(1+h)^{n+1}\,d\sigma=0,
 \quad
 \int\theta_i\theta_j(1+h)^{n+2}\,d\sigma
 =\frac{\delta_{ij}}{n}\int(1+h)^n\,d\sigma.
\end{equation}
The trace of the second identity gives
$\int[(1+h)^{n+2}-(1+h)^n]d\sigma=0$ and controls $\Pi_0h$.
Its traceless part controls $\Pi_2h$, while the first identity
controls $\Pi_1h$. Taylor expansion in these finite-dimensional
identities gives the stronger estimate
\begin{equation}\label{eq:low-mode-bound}
\|\Pi_{\le2}h\|_{H^2}\le C\|h\|_{L^2}^2
       \le C\varepsilon\|h\|_{H^2}.
\end{equation}
Since $(k-1)(k-2)$ is comparable to $1+k(k+n-2)$ for $k\ge3$,
\[
 c_n\|\Pi_{\ge3}h\|_{H^2}
 \le\|Th\|_{L^2}\le C_n\|h\|_{H^2}.
\]
For small enough $\delta$, \eqref{eq:low-mode-bound} and \eqref{eq:ratio-remainder} show
$\|r_h-1\|_{L^2}\asymp\|h\|_{H^2}$. The preceding exact
probability identity therefore proves the asserted two-sided
nonlinear inequality.
\end{proof}

\begin{remark}[Physical and affine-normalized ratios]
For a general physical body $K$, affine normalization changes
Newtonian equilibrium. The theorem concerns
$\mathscr R(K)=\mathscr R_{\rm phys}(K^\flat)$.
The uniform remainder \eqref{eq:uniform-remainder} also holds for the physical ratio, but
the nonlinear coercivity in the canonical radial norm uses \eqref{eq:moment-identities}.
Thus it does not assert affine covariance of physical equilibrium.
\end{remark}

\subsection{The spectral second variation}
\label{sec:spectral-approx}

The uniform remainder estimate identifies the quadratic term of the
approximation deficit and makes its affine null directions explicit.
For $h=\sum_{k\ge0}h_k\in H^2(\Sph^{n-1})$ set
\begin{equation}\label{eq:quadratic-form}
 \Qform(h)=\frac1{(n-1)^2(n+1)}
 \sum_{k\ge3}(k-1)^2(k-2)^2\|h_k\|_{L^2(\sigma)}^2.
\end{equation}

\begin{corollary}[Second variation of the equilibrium-sampling penalty]
\label{thm:spectral-approx}
If $h\in C^{2,\alpha}(\Sph^{n-1})$ and $K_\varepsilon$ has radial
function $1+\varepsilon h$, then
\begin{equation}\label{eq:spectral-approx}
 \mathscr R_{\rm phys}(K_\varepsilon)
 =1+\varepsilon^2\Qform(h)+O_h(|\varepsilon|^3).
\end{equation}
The quadratic form vanishes exactly on the spherical harmonics of
degrees zero, one, and two, which are the infinitesimal ellipsoidal
deformations of the ball.
\end{corollary}
\begin{proof}
Apply \eqref{eq:uniform-remainder} with perturbation $\varepsilon h$.
Its right-hand side is bounded by
$C|\varepsilon|^3\|h\|_{C^{2,\alpha}}\|h\|_{H^2}^2$.
The uniform remainder establishes the quadratic expansion for every
fixed perturbation. All coefficients in \eqref{eq:quadratic-form} are strictly positive
for $k\ge3$, giving the null space. The identification with the
ellipsoid tangent space was established in the proof of
Theorem~\ref{thm:local}.
\end{proof}

\subsection{A local extremal application of the melting measure}
\label{sec:normalized-local-application}

Global stability of the affine isoperimetric inequality in
Banach--Mazur distance was established by B\"or\"oczky
\cite[Theorem~1.2]{Boro2010}; see also \cite{CaglarWerner} for
related stability results. In a $C^{2,\alpha}$ neighborhood of the
ellipsoids, the result below relates this geometric deficit to the
initial matching penalty and the normalized melting coefficient.
Its quadratic forms give sharp limiting comparison constants.

The measure used here is precisely the measure defining the melt:
$\mu_K$ in isotropic position and $\widehat\mu_K=(S_K^{-1})_\#\mu_{K^{\rm iso}}$
in arbitrary coordinates. The following result compares the initial
matching penalty with the affine-area loss and gives a local extremal
theorem for boundary approximation with this sampling law.

Use the dilation $K^\flat$ from Theorem~\ref{thm:coercivity}, so the
reference body is the unit ball and $D(K)=\mathscr R_{\rm phys}(K^\flat)-1$
by similarity invariance. Affine invariance also gives
$\Delta_{\rm AI}(K)=\Delta_{\rm AI}(K^\flat)$.
We use the equilibrium quadratic form \(\Qform\) from
\eqref{eq:quadratic-form} and introduce the geometric comparison form
\begin{equation}\label{eq:local-QA}
 \mathcal Q_{\mathrm{AI}}(h)
 =\frac n{2(n+1)}
   \sum_{k\ge3}(k-1)(k-2)(k+n-1)(k+n)
                            \|h_k\|_{L^2(\sigma)}^2.
\end{equation}
Throughout this subsection put \(d=n-1\). The analytic input is the
uniform remainder \eqref{eq:uniform-remainder}, already proved in
Theorem~\ref{thm:coercivity}. Its one-point form suffices after
isotropic normalization and dilation to the unit-ball gauge. The additional geometric estimate is proved next.

\begin{lemma}[The geometric comparison term]
\label{lem:local-AI}
For all sufficiently small \(h\in C^{2,\alpha}(\Sph^{n-1})\),
\begin{equation}\label{eq:local-AI-remainder}
 \left|\Delta_{\rm AI}(K_h)-\mathcal Q_{\mathrm{AI}}(h)\right|
 \le C\|h\|_{C^2}\|h\|_{H^2}^2.
\end{equation}
\end{lemma}

\begin{proof}
Set \(S=n\omega_n\) and use \(\langle\cdot\rangle=\int\cdot\,d\sigma\).
For a support function \(s\), the standard support representations are
\[
 \frac{\as(K)}S=\left\langle
       \det(\nabla^2s+sI)^{n/(n+1)}\right\rangle,
 \qquad
 \frac{|K|}{\omega_n}=\left\langle s\det(\nabla^2s+sI)\right\rangle.
\]
Take \(s=1+tf_k\) and \(\lambda=k(k+n-2)\) for \(k\ge1\).
Writing \(B=\nabla^2f_k+f_k I\), integration of the spherical Bochner
identity gives
\[
 \langle(\operatorname{tr}B)^2\rangle
       =(d-\lambda)^2\|f_k\|_2^2,\qquad
 \langle\operatorname{tr}(B^2)\rangle
       =(\lambda^2-n\lambda+d)\|f_k\|_2^2.
\]
Expanding both determinants and using
\(\mathscr A(K)=\as(K)^{n+1}/(n^{n+1}\omega_n^2|K|^{n-1})\) yields
\[
 [t^2]\log\mathscr A(K_t)
  =-\frac n{2(n+1)}(\lambda-d)(\lambda-2n)\|f_k\|_2^2.
\]
The factors are \((k-1)(k+n-1)\) and \((k-2)(k+n)\).
The constant mode vanishes by scale invariance, and orthogonality
diagonalizes the quadratic form. Since the first variation of \(\mathscr A\)
at the ball is zero and radial and support coordinates have the same
first variation there, the quadratic coefficient of \(\Delta_{\rm AI}\)
in radial coordinates is \(\mathcal Q_{\mathrm{AI}}\).

For a uniform remainder set \(\rho=1+h\) and use the exact radial formulas
\[
 \frac{\as(K_h)}S
 =\left\langle \rho^{nd/(n+1)}
  \det\!\left(I-\rho^{-1}\nabla^2\rho
          +2\rho^{-2}\nabla\rho\otimes\nabla\rho\right)^{1/(n+1)}
                  \right\rangle,
 \qquad
 \frac{|K_h|}{\omega_n}=\langle\rho^n\rangle.
\]
To see the first formula, parametrize the boundary by
$x=\rho(\theta)\theta$; its outward normal is
$(\rho\theta-\nabla\rho)/(\rho^2+\lVert \nabla\rho\rVert_2^2)^{1/2}$.
Inserting this in the determinant formula for the radial Gauss
curvature and multiplying by the radial area element gives the
expression above. Their integrands are smooth
functions of \((h,\nabla h,\nabla^2h)\) in a fixed small \(C^2\)
neighborhood. Taylor's formula bounds the integrated third-order
remainder by
\(C\|h\|_{C^2}\int(h^2+\lVert \nabla h\rVert_2^2+|\nabla^2h|^2)\,d\sigma\).
The positive scalar normalizations defining \(\mathscr A\) preserve this bound,
which is \eqref{eq:local-AI-remainder}. The calculation first for
smooth functions extends by approximation in \(C^2\) and \(H^2\),
with uniform \(C^2\) control.
\end{proof}

\begin{theorem}[Local maximality for the normalized melting coefficient]
\label{thm:local-normalized-maximum}
Fix \(n\ge3\) and \(0<\alpha<1\). There are \(\delta,c,C>0\),
depending only on \(n,\alpha\), such that if
\(\rho_{K^\flat}=1+h\) and \(\|h\|_{C^{2,\alpha}}\le\delta\), then
\begin{equation}\label{eq:local-three-deficits}
 D(K)\asymp\Delta_{\rm AI}(K)
        \asymp1-\widehat\Psi(K)\asymp\|h\|_{H^2}^2,
\end{equation}
with comparison constants \(c,C\). In particular
\(\widehat\Psi(K)\le1\), with equality exactly for ellipsoids
in the stated neighborhood.
\end{theorem}

\begin{proof}
The centroid and covariance conditions for \(\rho=1+h\) are
\[
 \langle\theta_i\rho^{n+1}\rangle=0,
 \qquad
 \langle\theta_i\theta_j\rho^{n+2}\rangle
       =\frac{\delta_{ij}}n\langle\rho^n\rangle.
\]
Their linear, trace and traceless parts imply
\[
 \|\PiLo h\|_{H^2}\le C\|h\|_2^2
                         \le C\delta\|h\|_{H^2}.
\]
Consequently \(\Qform(h)\asymp\|h\|_{H^2}^2\).
For \(k\ge3\) the ratio of the coefficients of \(\mathcal Q_{\mathrm{AI}}\) and \(\Qform\) is
\begin{equation}\label{eq:local-spectrum-ratio}
 r_k=\frac{nd^2}{2}
          \frac{(k+n-1)(k+n)}{(k-1)(k-2)}.
\end{equation}
It decreases strictly to \(nd^2/2\), and therefore
\(\mathcal Q_{\mathrm{AI}}/d-\Qform\) is positive and comparable to \(\Qform\), since
\(nd/2-1>0\). \eqref{eq:uniform-remainder}, Lemma~\ref{lem:local-AI}, and
\(\widehat\Psi=(1+D)(1-\Delta_{\rm AI})^{1/d}\) give
\[
 1-\widehat\Psi(K)=\mathcal Q_{\mathrm{AI}}(h)/d-\Qform(h)
          +O\bigl(\|h\|_{C^{2,\alpha}}\|h\|_{H^2}^2\bigr).
\]
The scalar product remainder is absorbed because both deficits are
\(O(\|h\|_{H^2}^2)\) and \(\|h\|_{H^2}\le C\|h\|_{C^2}\).
Shrinking \(\delta\) proves the comparisons. Equality forces \(h=0\),
which is exactly the ellipsoid case in the affine-normalized statement.
\end{proof}

\begin{proposition}[Optimal limiting comparison constants]
\label{prop:local-sharp-comparisons}
Put
\[
 c_n^- =\frac{n(n-1)^2}{2},\qquad
 c_n^+ =\frac{n(n-1)^2(n+2)(n+3)}4,\qquad
 d_n^\pm=\frac{c_n^\pm}{n-1}-1.
\]
For every \(\varepsilon>0\), a sufficiently small neighborhood in
Theorem~\ref{thm:local-normalized-maximum} satisfies
\begin{align*}
 (c_n^- -\varepsilon)D(K)
 &\le\Delta_{\rm AI}(K)
          \le(c_n^+ +\varepsilon)D(K),\\
 (d_n^- -\varepsilon)D(K)
 &\le1-\widehat\Psi(K)
          \le(d_n^+ +\varepsilon)D(K).
\end{align*}
For centrally symmetric bodies replace the upper constants by
\[
 c_{n,\mathrm{even}}^+
   =\frac{n(n-1)^2(n+3)(n+4)}{12},\qquad
 d_{n,\mathrm{even}}^+
   =\frac{c_{n,\mathrm{even}}^+}{n-1}-1.
\]
These constants are optimal as the neighborhood shrinks.
\end{proposition}

\begin{proof}
Divide the uniform expansions by
\(\Qform(h)\asymp\|h\|_{H^2}^2\). The extrema of
\eqref{eq:local-spectrum-ratio} are
\(\inf_{k\ge3}r_k=c_n^-\) and \(r_3=c_n^+\).
For centrally symmetric normalized bodies only even degrees occur,
and the maximum is \(r_4=c_{n,\mathrm{even}}^+\).
The constants for \(1-\widehat\Psi\) follow by division by \(d\)
and subtraction of one. For upper sharpness use perturbations
\(tY_3\), or \(tY_4\) in the symmetric class, followed by centroid
and covariance normalization. This normalization leaves the first
variation unchanged because its low-degree projection vanishes.
For lower sharpness let the degree tend to infinity, choosing each
amplitude small enough that its \(C^{2,\alpha}\) norm and its relative
remainder tend to zero. Even degrees suffice in the symmetric class.
These arguments concern limiting constants, not exact nonlinear
constants on a fixed neighborhood.
\end{proof}

\begin{corollary}[Boundary approximation with the melting measure]
\label{cor:local-melting-sampling}
Let \(P_N^{\widehat\mu}(K)\) be the convex hull of \(N\) independent
points sampled from \(\widehat\mu_K\). Define
\[
 \mathfrak c_n
   =\frac{d\,\Gamma(n+1+2/d)}{2(n+1)!\,\omega_d^{2/d}},\qquad
 \mathfrak B_n=\mathfrak c_n n^\gamma\omega_n^{2/d},
\]
where \(\Gamma\) is Euler's gamma function and \(\mathfrak c_n\) is the
constant \(c_n\) in \eqref{eq:classical-random}. For the bodies in
Theorem~\ref{thm:local-normalized-maximum},
\begin{equation}\label{eq:local-melting-sampling}
 \lim_{N\to\infty}N^{2/d}
     \frac{\mathbb E[|K|-|P_N^{\widehat\mu}(K)|]}{|K|}
 =\mathfrak B_n\widehat\Psi(K)\le\mathfrak B_n.
\end{equation}
Equality in the limiting bound holds exactly for ellipsoids.
The deficit from \(\mathfrak B_n\) is
\(\mathfrak B_n(1-\widehat\Psi(K))\), so the preceding quantitative
and sharp limiting comparisons apply to it.
\end{corollary}

\begin{proof}
For isotropic $K$, the classical boundary-sampling asymptotic
\cite{SchuettWerner2000,SchuettWerner2003,BoroFodorHug2013} has leading coefficient
$\mathfrak c_n\mathcal I_K(p_K)$, and $|K|=1$. By definition this equals
$\mathfrak B_n\widehat\Psi(K)$. For an arbitrary body the affine map
from $K^{\rm iso}$ to $K$ takes the sample law to $\widehat\mu_K$ and
preserves relative volumes. Apply the theorem.
\end{proof}

For each fixed nonellipsoid in this neighborhood, its expected relative
missing volume is smaller than the ball value for all sufficiently
large \(N\). The threshold may depend on the body; the asymptotic alone
does not supply a uniform finite-sample threshold as ellipsoids are
approached. The approximation theorem requires the stated local
hypothesis and uses the melting measure throughout.

\subsection{Dimension-sharp local control of the Hausdorff distance}
\label{sec:sharp-modulus}

Use the unit-ball gauge $K^\flat$ of Theorem~\ref{thm:coercivity},
obtained from the isotropic representative by a uniform dilation.
Write $\rho_{K^\flat}=1+h$, and set
\[
 D(K)=\mathscr R(K)-1,\qquad
 \mathfrak h(K)=d_H(K^\flat,B_2^n)=\|h\|_\infty.
\]
The last equality follows by comparing the circumradius and centered
inradius with those of the unit ball. The quantities $D$ and $\mathfrak h$
are affine invariant: a change of affine coordinates changes $K^\flat$ only
by an orthogonal map. Moreover, in a fixed neighborhood of the ball,
\begin{equation}\label{eq:ellipsoid-distance}
 \inf_{E\text{ ellipsoid}}d_H(K^\flat,E)
 \le\mathfrak h(K)\le
 C\inf_{E\text{ ellipsoid}}d_H(K^\flat,E).
\end{equation}
Indeed centroid and covariance depend Lipschitz continuously on the
Hausdorff distance on convex bodies between two fixed concentric balls.
This follows from the inclusion of their symmetric difference in a
boundary layer of thickness $O(d_H)$ and the corresponding estimates
for moments of degrees at most two. Normalization fixes $K^\flat$ and
sends every ellipsoid to the unit ball; the matrix square-root map is
Lipschitz on the resulting compact set of positive definite matrices.
Ellipsoids at a fixed positive distance from $K^\flat$ are immaterial to
the infimum, since the unit ball is an available competitor.

\begin{theorem}[Sharp local Hausdorff moduli]\label{thm:sharp-modulus}
Fix $n\ge3$, $0<\alpha<1$, and a sufficiently small $M>0$.
On the class $\|\rho_{K^\flat}-1\|_{C^{2,\alpha}}\le M$, there is
$C=C(n,\alpha,M)$ such that, for $0<D(K)<1/2$,
\begin{equation}\label{eq:sharp-moduli}
 \mathfrak h(K)\le C\begin{cases}
 D(K)^{1/2},& n=3,4,\\
 \bigl[D(K)\log(e/D(K))\bigr]^{1/2},& n=5,\\
 D(K)^{(2+\alpha)/(n-1+2\alpha)},& n\ge6.
 \end{cases}
\end{equation}
At $D(K)=0$ one has $\mathfrak h(K)=0$. These orders are optimal
on every such fixed neighborhood: in dimensions three and four the
power $1/2$ cannot be increased; in dimension five the logarithmic
factor cannot be omitted or replaced by a smaller order factor;
in dimensions at least six the displayed power cannot be increased.
The exponent for $n\ge6$ depends on the chosen H\"older exponent
$\alpha$, and its sharpness is relative to the stated
$C^{2,\alpha}$ class and fixed a-priori bound $M$.
The same assertions hold with the distance to ellipsoids in
\eqref{eq:ellipsoid-distance}.
\end{theorem}

\begin{proof}[Upper bounds]
Put $d=n-1$, $B=\|h\|_{H^2}$, and $M_h=\|h\|_{C^{2,\alpha}}$.
The preceding nonlinear theorem gives $B\asymp D(K)^{1/2}$.
For $d\le3$ the Sobolev embedding $H^2(\mathbb S^d)\subset C^0$
gives the first estimate. The critical logarithmic estimate is of
Brezis--Wainger type \cite[Theorem~1]{BrezisWainger1980}.
We give the endpoint and higher-dimensional Fourier argument to record
the dependence on the $C^{2,\alpha}$ bound used here.

Use a fixed finite atlas and smooth partition of unity on the sphere.
Each localized function has an extension $g$ to $\mathbb R^d$ with
$\|g\|_{H^2}\le CB$ and $\|g\|_{C^{2,\alpha}}\le CM_h$.
Choose a Schwartz function $\psi$ whose Fourier transform equals one
near zero and is supported in a fixed ball. Then $\int\psi=1$
and all its moments of orders one and two vanish. For $0<r<1/2$,
Taylor's formula with a $C^{2,\alpha}$ remainder gives
\[
 \|g-\psi_r*g\|_\infty\le CM_h r^{2+\alpha}.
\]
Fourier inversion and Cauchy--Schwarz yield
\[
 \|\psi_r*g\|_\infty
 \le CB\left(\int_{\lVert \xi\rVert_2\le C/r}
                 (1+\lVert \xi\rVert_2^2)^{-2}\,d\xi\right)^{1/2}
 \le CB\begin{cases}
 \sqrt{\log(e/r)},& d=4,\\
 r^{-(d-4)/2},& d>4.
 \end{cases}
\]
Summing the fixed finite atlas gives these same estimates for $h$.
For $d=4$, take $r=(B/M_h)^{1/(2+\alpha)}$ when this is small;
the complementary range follows by adjusting the constant. This gives
\[
 \|h\|_\infty\le CB\sqrt{\log(e+M_h/B)}.
\]
For $d>4$, balance the two terms with
$r=(B/M_h)^{2/(d+2\alpha)}$ to obtain
\begin{equation}\label{eq:interpolation}
 \|h\|_\infty
 \le C M_h^{(d-4)/(d+2\alpha)}
             B^{(4+2\alpha)/(d+2\alpha)}.
\end{equation}
The case in which this choice is not small is again covered by
increasing $C$. Since $M_h\le M$, substitution of
$B\asymp D^{1/2}$ proves \eqref{eq:sharp-moduli}.
\end{proof}

\begin{proof}[Sharpness]
We first explain the effect of the exact affine normalization on the
examples. If $g$ is small in $C^{2,\alpha}$ and
$\Pi_{\le2}g=0$, the moment formulas for the radial body $K_g$
give
\[
 \lVert b_{K_g}\rVert_2+\left\|(n+2)\Sigma_{K_g}-I\right\|
      \le C\|g\|_{L^2}^2.
\]
Consequently the radial function of $K_g^\flat$ differs from $1+g$
in $C^0$ by $O(\|g\|_{L^2}^2)$.
The $H^2$ norm of the normalized perturbation
$\widetilde g=\rho_{K_g^\flat}-1$ is bounded above and below,
up to an additive $O(\|g\|_{L^2}^2)$, by fixed positive multiples
of $\|g\|_{H^2}$. To include translations explicitly, write
$K_g^\flat=A(K_g-b)$ and $\tau=\|A-I\|+\lVert b\rVert_2=O(\|g\|_{L^2}^2)$.
Define
\[
 F(\theta)=\frac{A((1+g(\theta))\theta-b)}
 {\lVert A((1+g(\theta))\theta-b)\rVert_2},\qquad
 e(\theta)=\lVert A((1+g(\theta))\theta-b)\rVert_2-(1+g(\theta)).
\]
For $\widetilde g=\rho_{K_g^\flat}-1$ the exact identity is
$\widetilde g\circ F=g+e$. One has
$\|F-\mathrm{id}\|_{C^{2,\alpha}}\le C\tau$,
$\|e\|_\infty\le C\tau$, and
$\|e\|_{H^2}\le C\tau(1+\|g\|_{H^2})$.
Composition by $F$ and $F^{-1}$ is uniformly bounded on $H^2$,
giving the claimed two-sided norm comparison.
The same maps have uniform $C^{2,\alpha}$ bounds. These observations
justify using high-mode examples before applying the exact
centroid/covariance normalization. Taking all amplitude constants
sufficiently small ensures positive radius and positive second
fundamental form throughout the examples.

For $d\le3$, a fixed nonzero harmonic of degree three, multiplied by
$\varepsilon\to0$, gives $D\asymp\varepsilon^2$ and
$\mathfrak h\asymp\varepsilon$, proving sharpness of $1/2$.

For $d>4$, choose a nonzero smooth bump $\varphi$ supported in a
coordinate ball and, for $r\downarrow0$, set in that chart
\[
 g_r=\eta r^{2+\alpha}\varphi(\cdot/r)
       -\Pi_{\le2}\bigl[\eta r^{2+\alpha}\varphi(\cdot/r)\bigr],
\]
where $\eta>0$ is fixed sufficiently small. Scaling and the
finite rank of the projection give
\[
 \|g_r\|_{C^{2,\alpha}}\le C\eta,\qquad
 \|g_r\|_\infty\asymp\eta r^{2+\alpha},\qquad
 \|g_r\|_{H^2}^2\asymp\eta^2 r^{d+2\alpha}.
\]
The subtracted projection has size $O(\eta r^{d+2+\alpha})$
in every fixed smooth norm. The covariance correction is still
smaller than the leading displayed terms. Thus the normalized
examples satisfy
$\mathfrak h\asymp\eta r^{2+\alpha}$ and
$D\asymp\eta^2r^{d+2\alpha}$, which rules out every larger
power in \eqref{eq:sharp-moduli}.

For the critical case $d=4$, let $\{Y_{kj}\}_{j=1}^{N_k}$ be an
orthonormal basis of the degree-$k$ harmonics in $L^2(\sigma)$,
fix $e\in\mathbb S^4$, and put
\[
 Z_k(x,e)=\sum_{j=1}^{N_k}Y_{kj}(x)Y_{kj}(e),\quad
 \lambda_k=k(k+3),\quad
 G_N(x)=\sum_{k=3}^N\frac{Z_k(x,e)}{(1+\lambda_k)^2}.
\]
The addition theorem and $N_k\asymp k^3$ give
\[
 T_N:=G_N(e)=\|G_N\|_{H^2}^2
     =\sum_{k=3}^N\frac{N_k}{(1+\lambda_k)^2}
     \asymp\log N,
 \qquad \|G_N\|_{L^2}\le C.
\]
The pointwise bound $|Z_k(x,e)|\le N_k$ and the Bernstein
inequality along great circles imply
$\|Z_k(\cdot,e)\|_{C^{2,\alpha}}\le Ck^{2+\alpha}N_k$.
Summing gives $\|G_N\|_{C^{2,\alpha}}\le CN^{2+\alpha}$.
Take $a_N=\eta N^{-(2+\alpha)}$ and $g_N=a_NG_N$.
These functions have no low modes, remain in the fixed small
$C^{2,\alpha}$ neighborhood, and obey
\[
 \|g_N\|_\infty\asymp a_N\log N,\qquad
 \|g_N\|_{H^2}^2\asymp a_N^2\log N.
\]
Their exact affine normalization changes the uniform norm by
only $O(a_N^2)$ and preserves the displayed $H^2$ order.
The nonlinear theorem therefore gives
\[
 \mathfrak h(K_{g_N})\asymp a_N\log N,
 \quad D(K_{g_N})\asymp a_N^2\log N,
 \quad \log\frac1{D(K_{g_N})}\asymp\log N.
\]
This attains the logarithmic order in
\eqref{eq:sharp-moduli}, completing the proof.
\end{proof}

\section{Small initial-matching defect far from ellipsoids}
\label{sec:initial-obstruction}

The following construction shows that the initial matching defect $D$
of Section~\ref{sec:global-matching-stability} does not control distance
from ellipsoids on the entire class of smooth positively curved bodies.
It preserves cube symmetry throughout, so passage to isotropic position is
only a similarity. This limitation is compatible with the global
finite-time volume stability of Section~\ref{sec:global-volume},
which controls a different defect.
Here $C^\infty_+$ means smooth boundary with positive principal
curvatures. For symmetric bodies we use the affine Banach--Mazur distance
already defined in Subsection~\ref{sec:snapshot-stability}; in this
case it can equivalently be written with a centered ellipsoid
$E\subset H\subset aE$.

The geometric idea is to bend the almost flat facets of a cube very
slightly, prescribing their curvature so that normalized affine
surface-area probability approaches the equilibrium probability of
the limiting cube on facet interiors. A Monge--Amp\`ere equation
provides the required convex graphs. The transitions between facets
are then smoothed while their contribution to the sampling defect is
controlled. Crucially, the limiting body remains a cube and hence
stays a definite Banach--Mazur distance from ellipsoids. The order of
the limits in bending, smoothing and facet approximation is part of
the argument below.

\begin{theorem}[Failure of unrestricted global initial-matching stability]
\label{thm:initial-obstruction}
For every $n\ge3$ there are $C^\infty_+$ convex bodies $K_k\subset\R^n$
in isotropic position, with all signed-permutation symmetries,
such that, with $Q=[-1,1]^n$,
\begin{align}
 K_k&\longrightarrow\mathbb D_\infty^n=\tfrac12 Q
       &&\text{in Hausdorff distance},\label{eq:cube-limit}\\
 0<D(K_k)&\longrightarrow0,
 &d_{\mathrm{BM}}(K_k,B_2^n)&\longrightarrow\sqrt n,\label{eq:cube-defect}\\
 \as(K_k)&\longrightarrow0,
 &\Delta_{\mathrm{AI}}(K_k)&\longrightarrow1.\label{eq:cube-affine-degeneration}
\end{align}
In particular, no function $\omega(s)\to0$ as $s\downarrow0$ can satisfy
\[
 d_{\mathrm{BM}}(K,B_2^n)-1\le\omega(D(K))
\]
for all smooth positively curved isotropic bodies, even
with cube symmetry and fixed positive inner and outer radius bounds.
\end{theorem}

Each body in the sequence has positive principal curvatures, but there
are no common lower and upper curvature bounds. The theorem does not
produce a nonellipsoidal exact zero of $D$ and does not settle
global exact initial-matching rigidity.

\subsection{Uniform lower flux and local convergence}

Lemma~\ref{lem:flux} gives
$q_H\ge c_n/\operatorname{diam}(H)$ almost everywhere.
For bodies contained in a fixed ball, capacity is bounded above.
Consequently
\begin{equation}\label{eq:cube-uniform-p-lower}
 p_H=q_H/\Capacity(H)\ge c>0
\end{equation}
with a common constant depending only on $n$ and the radius of the
containing ball. We need no upper flux bound.

We use two distinct Hausdorff limits. For fixed $k$, the bent bodies
$H_{k,\epsilon}$ converge to $Q$ as $\epsilon\downarrow0$, with
\[
 Q\subset H_{k,\epsilon}\subset(1+\epsilon M_k)Q
\]
by \eqref{eq:cube-bent-sandwich}. For fixed $k,\epsilon$, the rounded
bodies $H_{k,\epsilon,\eta}$ converge to $H_{k,\epsilon}$ as
$\eta\downarrow0$. Their common positive inradius then gives
\[
 (1-\delta_\eta)H_{k,\epsilon}
 \subset H_{k,\epsilon,\eta}
 \subset(1+\delta_\eta)H_{k,\epsilon},
 \qquad \delta_\eta\longrightarrow0.
\]
In each limit, monotonicity, capacity homogeneity, and the maximum
principle give convergence of capacities and locally uniform convergence
of the potentials outside the respective limiting body. The convergence
of normal fluxes requires a separate local argument.

Fix a compact patch strictly inside an open facet of $Q$, and first
fix the index $k$ of the prescribed Monge--Amp\`ere density. As
$\epsilon\downarrow0$, the graph of the corresponding regular face of
$H_{k,\epsilon}$ converges in $C^j$ for every fixed $j$ to the flat
facet graph; its local chart norms and ellipticity bounds can thus be
chosen uniformly for sufficiently small $\epsilon$, with constants
depending on $k$ and the chosen patch. Flatten these graphs onto a
fixed half-ball. The pullbacks of $U_{H_{k,\epsilon}}-1$ are bounded
between minus one and zero, vanish on the flat boundary part, and solve
uniformly elliptic equations with controlled coefficients. Local
boundary Schauder estimates give precompactness in $C^1$ on a smaller
half-ball. The preceding potential comparison identifies every
subsequential limit with the pullback of $U_Q-1$, so the normal
derivatives converge on the patch. Capacity convergence then gives
convergence of the equilibrium probability densities.

For the second limit fix $k,\epsilon$ and a compact patch in a regular
face of $H_{k,\epsilon}$. As $\eta\downarrow0$, the log-sum-exp graphs
converge there with all derivatives. Apply the same argument to the
pullbacks of $U_{H_{k,\epsilon,\eta}}-1$. Here the chart bounds and
Schauder constants may depend on $k,\epsilon$ and the patch, but are
uniform for sufficiently small $\eta$. Neither limit requires estimates
near edges or seams, or constants uniform in $k$; see
\cite{GilbargTrudinger} for the boundary estimates.

The intermediate bodies have finitely many smooth seams of dimension
at most $n-2$. These have zero surface area and, by boundary absolute continuity of $\mu_H$
\cite[Proposition~1.5 and Theorem~1.7]{Jerison}, carry no equilibrium charge.
Thus the classical flux densities on the regular patches account for
the entire equilibrium probability.

\subsection{Prescribing the leading affine-area density on cube facets}

Put $m=n-1\ge2$ and $\gamma=(n+1)/(n-1)$. Let $p_Q$ be equilibrium
probability density on the cube. On $B=(-1,1)^m$ set
\[
 b(y)=p_Q(y,1).
\]
This is positive and smooth in $B$, invariant under signed permutations,
and
\[
 2n\int_B b(y)\,dy=1.
\]
The other facets have the same density in their corresponding coordinates.
Choose $0<c_0<\operatorname*{ess\,inf}_{\partial Q}p_Q$.
Let $\chi_k\in C_c^\infty(B)$ be signed-permutation invariant,
$0\le\chi_k\le1$, and $\chi_k\to1$ pointwise in $B$. Define
\[
 b_k=\chi_k b+(1-\chi_k)c_0\quad\text{in }B,
 \qquad b_k=c_0\quad\text{outside }B.
\]
This is a smooth positive function on $\R^m$. On the original facet,
$0<b_k\le b$. Set
\begin{equation}\label{eq:cube-target-moments}
 B_k=2n\int_B b_k\,dy,\qquad
 C_k=2n\int_B b_k^\gamma b^{1-\gamma}\,dy,\qquad
 d_k=\frac{C_k}{B_k^\gamma}-1.
\end{equation}
Dominated convergence, with dominating function $b$, gives
$B_k\to1$, $C_k\to1$, and $d_k\to0$. Jensen gives $d_k\ge0$.

In fact $d_k>0$. Equality would make $b_k/b$ constant almost everywhere,
whereas $b_k$ is constant on a nonempty open strip of a planar facet and
$b$ cannot be constant on any such patch. If the flux were constant
on a flat patch, odd harmonic reflection of $U_Q-1$ and uniqueness
for the harmonic Cauchy problem would make $U_Q$ affine near that
patch. Unique continuation in the connected exterior would then make
it affine everywhere, contradicting its boundary value and decay.

We record the local density prescription separately from the later
construction of a closed convex body.

\begin{lemma}[Realization of an affine-area density on a convex graph]
\label{lem:facet-density-realization}
Let $m\ge2$, $L>0$, and
\[
 \Omega_L=\{y\in\R^m:\lVert y\rVert_2<L\}.
\]
For every strictly positive
$\psi\in C^\infty(\overline{\Omega_L})$, there is a unique smooth
strictly convex function $u$ on $\overline{\Omega_L}$ such that
\[
 \det D^2u=\psi^{m+2}\quad\text{in }\Omega_L,
 \qquad u=0\quad\text{on }\partial\Omega_L.
\]
For $\epsilon>0$ define
\[
 X_\epsilon\colon\Omega_L\longrightarrow\R^{m+1},\qquad
 X_\epsilon(y)=(y,1-\epsilon u(y)),
 \qquad \Gamma_\epsilon=X_\epsilon(\Omega_L).
\]
The graph $\Gamma_\epsilon$ has positive principal curvatures as the
upper boundary of the convex hypograph of $1-\epsilon u$.
Let $\kappa_\epsilon$ and $dS$ denote its Gauss curvature and surface
measure. For every Borel set $A\subset\Omega_L$,
\begin{equation}\label{eq:facet-density-realization}
 \int_{X_\epsilon(A)}\kappa_\epsilon^{1/(m+2)}\,dS
 =\epsilon^{m/(m+2)}\int_A\psi(y)\,dy.
\end{equation}
If $\psi$ is invariant under a subgroup of $O(m)$, then $u$ has the
same invariance.
\end{lemma}

\begin{proof}
The Dirichlet theorem of Caffarelli--Nirenberg--Spruck
\cite[Theorem~1.1]{CNS1984} applies: $\Omega_L$ is smoothly uniformly
convex, the right-hand side is smooth and strictly positive on its
closure, and the zero boundary data are smooth. It gives the stated
unique smooth strictly convex solution. In particular $u<0$ in
$\Omega_L$. Uniqueness applied after an orthogonal change of variables
proves the symmetry assertion.

The graph of the strictly concave function $1-\epsilon u$ has positive
principal curvatures with the convex-body convention. Its graph
curvature and area formulas are
\[
 \kappa_\epsilon(X_\epsilon(y))
  =\frac{\epsilon^m\det D^2u(y)}
         {(1+\epsilon^2\lVert Du(y)\rVert_2^2)^{(m+2)/2}},
 \qquad
 dS=\sqrt{1+\epsilon^2\lVert Du(y)\rVert_2^2}\,dy.
\]
Substituting $\det D^2u=\psi^{m+2}$ cancels the slope factor and gives
\eqref{eq:facet-density-realization} by integration. This identity is
exact for every $\epsilon>0$.
\end{proof}

Apply the lemma with $m=n-1$, choose $L>3\sqrt m$, and take
$\psi=b_k$. For fixed $k$, denote its solution by $f_k$, so that
\begin{equation}\label{eq:cube-MA}
 \det D^2f_k=b_k^{n+1}\quad\text{in }\Omega_L,\qquad
 f_k=0\quad\text{on }\partial\Omega_L.
\end{equation}
The function $f_k$ is negative in $\Omega_L$ and invariant under signed
permutations. Only the compact cube $[-2,2]^m\subset\Omega_L$ will be
used. Derivative bounds may depend on $k$; the bending and smoothing
limits below are taken with $k$ fixed before the diagonal sequence is
chosen.

The lemma prescribes the affine-area density on a single graph. The
following construction proves global convexity and controls the
junctions between graphs as well as the equilibrium densities of the
resulting bodies. Cube symmetry will make their centroid zero and their
covariance a scalar matrix, so that the final passage to isotropic
position is a similarity.

\subsection{Bent facets and their exact curvature integrals}

For $x\in[-2,2]^n$, let $x_{[i]}$ be the vector obtained by deleting
coordinate $i$, and set
\[
 \phi_{i,\sigma}(x)=\sigma x_i+\epsilon f_k(x_{[i]}),
 \qquad 1\le i\le n,\quad \sigma\in\{-1,1\}.
\]
Define
\[
 H_{k,\epsilon}
 =\{x\in[-2,2]^n:\phi_{i,\sigma}(x)\le1\text{ for all }i,\sigma\}.
\]
These functions are convex, so the body is convex and has all cube
symmetries. If $M_k=\max_{[-2,2]^m}(-f_k)$ and
$\epsilon M_k<1/2$, then
\begin{equation}\label{eq:cube-bent-sandwich}
 Q\subset H_{k,\epsilon}\subset(1+\epsilon M_k)Q
 \subset(-2,2)^n.
\end{equation}
The auxiliary box is inactive. We also take $\epsilon$ so small that
$\epsilon\sqrt n\,\|Df_k\|_{C^0([-2,2]^m)}<1/2$; this will ensure
transversality of the active faces.

The regular face where $\phi_{i,\sigma}$ is active is parametrized by
\[
 x_i=\sigma(1-\epsilon f_k(y)),\qquad x_{[i]}=y,
\]
over a domain $D_{i,\sigma,\epsilon}$. It contains $[-1,1]^m$
and is contained in $[-1-\epsilon M_k,1+\epsilon M_k]^m$.
Every compact subcube of $B$ belongs to a uniquely active face for
small $\epsilon$. Distinct active faces meet transversely, since
their normals are small perturbations of different signed coordinate
vectors. Opposite signs of one coordinate cannot both be active.
Thus the seams have zero surface area and are of the type considered
above.

Applying Lemma~\ref{lem:facet-density-realization}, after the appropriate
coordinate permutation and reflection, gives on each regular face
\begin{equation}\label{eq:cube-exact-facet-as}
 \kappa^{1/(n+1)}dS
 =\epsilon^{m/(n+1)}b_k(y)\,dy.
\end{equation}
Let $\as_{\rm reg}(H_{k,\epsilon})$ and $I_{\rm reg}(H_{k,\epsilon})$
denote, respectively, the integrals of
$\kappa^{1/(n+1)}$ and $\kappa^{1/m}p_{k,\epsilon}^{-2/m}$
over these regular faces, using the equilibrium density
$p_{k,\epsilon}$.
This identity proves
\begin{equation}\label{eq:cube-facet-as-limit}
 \epsilon^{-m/(n+1)}\as_{\rm reg}(H_{k,\epsilon})
 \longrightarrow B_k.
\end{equation}
The second integral satisfies
\[
 \frac{I_{\rm reg}(H_{k,\epsilon})}{\epsilon}
 =\sum_{i,\sigma}\int_{D_{i,\sigma,\epsilon}}
 b_k(y)^\gamma
 \left[p_{k,\epsilon}(x(y))
       \sqrt{1+\epsilon^2\lVert Df_k(y)\rVert_2^2}\right]^{-2/m}dy.
\]
By \eqref{eq:cube-bent-sandwich} and smooth convergence on compact
facet patches, $p_{k,\epsilon}(x(y))\to b(y)$ for every $y\in B$.
The common lower bound \eqref{eq:cube-uniform-p-lower} and the fixed-$k$
bounds for $b_k$ and $Df_k$ dominate all integrands. The projection
domains converge to $[-1,1]^m$ and their outer strips have vanishing
volume. Hence dominated convergence gives
\begin{equation}\label{eq:cube-facet-I-limit}
 \epsilon^{-1}I_{\rm reg}(H_{k,\epsilon})\longrightarrow C_k,
 \qquad
 \frac{I_{\rm reg}(H_{k,\epsilon})}
      {\as_{\rm reg}(H_{k,\epsilon})^\gamma}
 \longrightarrow1+d_k.
\end{equation}
All flux convergence statements in the argument are localized to the
regular facets.

\subsection{Smoothing the seams while controlling curvature}

For fixed $k,\epsilon$, define
\[
 F_{k,\epsilon,\eta}(x)
 =\eta\log\sum_{i,\sigma}e^{\phi_{i,\sigma}(x)/\eta},
 \qquad
 H_{k,\epsilon,\eta}
 =\{x\in[-2,2]^n:F_{k,\epsilon,\eta}(x)\le1\}.
\]
Since
$\max\phi\le F\le\max\phi+\eta\log(2n)$, these bodies contain
a fixed smaller cube for small $\eta$, their outer box is inactive,
and they converge to $H_{k,\epsilon}$ in Hausdorff distance.

Their boundaries are $C^\infty_+$. To see this, the Hessian of $F$
is the sum of a nonnegative covariance matrix and
$\sum_{i,\sigma}w_{i,\sigma}D^2\phi_{i,\sigma}$, with all weights
positive. Every nonzero vector has a nonzero projection onto at
least one coordinate hyperplane, and $D^2f_k$ is positive definite.
The latter weighted sum is therefore positive definite. Since a
strict sublevel is nonempty, the gradient of $F$ cannot vanish on
$F=1$. The level hypersurface has positive principal curvatures.
All cube symmetries are retained.

On each compact regular-face patch a single $\phi$ has a fixed gap
to the other constraints. There $F$ converges to that $\phi$ with
all derivatives. Thus curvature and equilibrium flux converge on
compact regular patches.

It remains to control the complement. Total surface area is continuous
under Hausdorff convergence of convex bodies; this also follows from
Cauchy's projection formula and continuity of projected volumes.
Exhaust the regular boundary of $H_{k,\epsilon}$ by compact face
cores. Their corresponding smooth patches have convergent area,
so the upper limit of the area left over is bounded by the limiting
total area minus the sum of the core areas. This tends to zero as the
cores exhaust the faces, since the seams have zero surface area.

For every smooth convex body, $\int\kappa\,dS=|\Sph^{n-1}|$.
For a measurable boundary piece $A$ and $0<s<1$, H\"older yields
\begin{equation}\label{eq:cube-curvature-tail}
 \int_A\kappa^s\,dS
 \le|\Sph^{n-1}|^s|A|^{1-s}.
\end{equation}
Take $s=1/(n+1)$ for affine area. Take $s=1/m<1$ and use
\eqref{eq:cube-uniform-p-lower} for the other integral:
\[
 \int_A\kappa^{1/m}p^{-2/m}\,dS
 \le c^{-2/m}|\Sph^{n-1}|^{1/m}|A|^{(m-1)/m}.
\]
The seam contributions vanish. Compact-core convergence therefore gives,
for fixed $k,\epsilon$,
\begin{equation}\label{eq:cube-rounding-limits}
 \as(H_{k,\epsilon,\eta})\to\as_{\rm reg}(H_{k,\epsilon}),
 \qquad
 \mathcal I_{H_{k,\epsilon,\eta}}(p_{H_{k,\epsilon,\eta}})\to I_{\rm reg}(H_{k,\epsilon}).
\end{equation}
The restriction $n\ge3$ is essential here: when $m=1$, the second
area exponent is zero.

\subsection{Choosing the sequence and passing to isotropic position}

For each $k$, first choose $\epsilon_k>0$ so small that
\[
 d_H(H_{k,\epsilon_k},Q)<k^{-1},\qquad
 \as_{\rm reg}(H_{k,\epsilon_k})<k^{-1},
\]
and the final ratio in \eqref{eq:cube-facet-I-limit} differs from
$1+d_k$ by less than $d_k/4$. Then choose $\eta_k>0$, with
$k,\epsilon_k$ fixed, so that the Hausdorff rounding error and the
affine-area error are less than $k^{-1}$, and the ratio error from
\eqref{eq:cube-rounding-limits} is less than $d_k/4$.
For $H_k=H_{k,\epsilon_k,\eta_k}$ this gives
\[
 \frac{d_k}{2}<(\mathscr R_{\rm phys}(H_k)-1)<\frac{3d_k}{2},\qquad
 H_k\to Q,\qquad \as(H_k)\to0.
\]
No uniformity in the three limits has been assumed.

Cube symmetry makes the centroid zero and the covariance matrix a
scalar multiple of the identity. Set $K_k=|H_k|^{-1/n}H_k$. Then $K_k$
is isotropic of volume one, and $K_k\to\mathbb D_\infty^n=\tfrac12Q$ since $|H_k|\to2^n$.
Similarity invariance gives
$D(K_k)=\mathscr R_{\rm phys}(K_k)-1=\mathscr R_{\rm phys}(H_k)-1\to0$.
Affine surface area still tends to zero, while $|K_k|=1$.
Hence $\Delta_{\rm AI}(K_k)\to1$.

Hausdorff convergence with positive inradius supplies multiplicative
inclusions with factors tending to one, so
$d_{\rm BM}(H_k,B_2^n)\to d_{\rm BM}(Q,B_2^n)=\sqrt n$.
Here is an elementary proof of the last equality.
The inclusion $B_2^n\subset Q\subset\sqrt n B_2^n$ gives one direction.
If $E=\{x:x^TMx\le1\}$ and $E\subset Q\subset aE$, then
$\operatorname{tr}M^{-1}\le n$, whereas averaging $x^TMx\le a^2$
over the sign vectors gives $\operatorname{tr}M\le a^2$.
The inequality
$\operatorname{tr}M\,\operatorname{tr}M^{-1}\ge n^2$
forces $a\ge\sqrt n$.
To relate this to the general distance, write a candidate ellipsoid
as $e+E_0$, with $E_0$ centered. From
$Q\subset e+E_0\subset aQ+(1-a)z$ and their reflected inclusions,
Minkowski averaging gives $Q\subset E_0\subset aQ$.
Thus $E_0/a\subset Q\subset a(E_0/a)$, and the centered calculation
covers the general definition as well.
This proves Theorem~\ref{thm:initial-obstruction}.

\begin{corollary}[A direct limitation of initial melting stability]
\label{cor:cube-melting-velocity}
In dimension three, the sequence above satisfies
\[
 \frac13\int_{\partial K_k}
       \frac{(v_F-v_M)^2}{v_M}\,dS\longrightarrow0,
 \qquad d_{\rm BM}(K_k,B_2^3)\longrightarrow\sqrt3,
\]
where $v_M$ is the initial inward speed of the normalized melt
and $v_F$ is the leading-volume-calibrated floating speed.
In every dimension $n\ge3$,
\[
 \int_{\partial K_k}|a_{K_k}-p_{K_k}|\,dS\longrightarrow0.
\]
\end{corollary}

\begin{proof}
The first claim is \eqref{eq:melting-velocity-defect}.
For the second, $K_k$ is already isotropic, so
$\widehat p_{K_k}=p_{K_k}$. Proposition~\ref{thm:global-TV} gives
\[
 \int_{\partial K_k}|a_{K_k}-p_{K_k}|\,dS
 \le\sqrt{(n-1)D(K_k)}\longrightarrow0.
\]
\end{proof}

Thus a global stability theorem must exclude this degeneration or use
a stronger melting quantity. These examples concern a mean initial
discrepancy; no small uniform pointwise discrepancy is asserted.
They also satisfy $\widehat\Psi(K_k)\to0$ by \eqref{eq:normalized-deficit-identity}.
The exact global classification of the zero set of $D$ remains open.

\begin{corollary}[The finite-time volume separates the degenerating sequence]
\label{cor:cube-finite-time-separation}
For the sequence in Theorem~\ref{thm:initial-obstruction},
every fixed $T>0$ satisfies
\[
 \liminf_{k\to\infty}\Delta_T(K_k)
 \ge\frac{(nT)^2}{2}
       \operatorname{TV}(\mu_Q,\nu_Q)^2>0.
\]
Thus vanishing initial matching defect does not force a small
finite-time melting-volume excess.
\end{corollary}

\begin{proof}
Equilibrium and cone probabilities converge weakly under
$K_k\to\mathbb D_\infty^n$, as proved in
Theorem~\ref{thm:actual-volume-shape-modulus}. Total variation is
lower semicontinuous for weak convergence on a common compact set:
express the variation norm as a supremum over continuous functions
bounded by one. Its value is unchanged by the common dilation.
Consequently
\[
 \liminf_k\operatorname{TV}(\mu_{K_k},\nu_{K_k})
 \ge\operatorname{TV}(\mu_Q,\nu_Q)>0.
\]
Strict positivity follows from equilibrium--cone rigidity
(Lemma~\ref{lem:rigidity}), since the cube is not an ellipsoid. Now use
\eqref{eq:actual-volume-TV}. The argument uses only the finite-time volume estimate for each
member of the sequence.
\end{proof}

\section{Melting of \texorpdfstring{$\ell_p$}{lp} balls}\label{sec:lp}

The $\ell_p$ balls are fundamental model bodies in the geometry of
finite-dimensional Banach spaces. They test the melting--floating
comparison beyond the uniformly curved class and across markedly
different boundary geometries. Their classical affine surface-area
formula leads to an explicit sampling law; they also yield a global
equality classification within this family and distinguish the
hypotheses needed for floating asymptotics from those needed for
boundary random polytopes. Coordinate directions provide a direct
comparison with the convexified melt. The two nonsmooth endpoint
bodies also admit nondegenerate terminal shapes that remain separated
from Euclidean balls. The results below are stated for each fixed
dimension $n\ge3$; the local asymptotic constants
are not asserted to be uniform as $n\to\infty$.

The central geometric phenomenon in this model family is the
terminal behavior. For the two polytopal endpoints the limiting
shapes can be determined exactly, while for smooth non-Euclidean
$\ell_p$ balls the terminal profile is known to be non-strictly
convex but is not yet explicitly identified. The classical
$\ell_p$ affine-area formulas and the sampling calculations
provide tools for these conclusions and for the separate axial
floating--melting comparison.

Boundary approximation gives a further conclusion throughout the
finite range $1<p<\infty$. Theorem~\ref{lp:sample:thm:all-p} proves
the missing-volume asymptotic despite the unbounded curvature for
$p<2$ and the degeneracy of the affine-area density at coordinate
sections. Theorem~\ref{lp:thm:random} then identifies the actual
asymptotic ratio of equilibrium and affine-area sampling with
$\mathscr R_p$. These statements apply directly to both probability
laws and give the expansion at $p=2$ its two-sided sampling
interpretation.

\begin{figure}[H]
\centering
\begin{tikzpicture}
\begin{axis}[
  width=0.72\textwidth,
  height=0.34\textwidth,
  xmin=1, xmax=5,
  ymin=0.30, ymax=0.76,
  axis lines=left,
  xlabel={$p$},
  ylabel={exponent},
  xtick={1,2,3,4,5},
  ytick={0.35,0.45,0.5,0.6,0.7,0.75},
  tick label style={font=\small},
  label style={font=\small},
  legend style={font=\small, draw=none, at={(0.03,1.09)}, anchor=north west, row sep=8pt},
  domain=1:5,
  samples=150,
  clip=false
]
\addplot[black, line width=1pt] {x/(x+2)};
\addlegendentry{$\eta_{3,p}=\dfrac{p}{p+2}$}
\addplot[black, densely dashed, line width=1pt] {0.5};
\addlegendentry{$\beta_3=\dfrac{2}{4}$}
\addplot[black!70, densely dotted, line width=0.8pt] coordinates {(2,0.30) (2,0.76)};
\node[font=\small, anchor=south west] at (axis cs:2.34,0.575) {$p=2$};
\end{axis}
\end{tikzpicture}
\caption{Exact comparison of the axial exponents in dimension $n=3$. The solid curve is the axial exponent $\eta_{3,p}=p/(n+p-1)$ for the classical volume floating body, and the dashed line is the exponent $\beta_3=2/(n+1)$ governing the volume-matching time for the melt. They coincide exactly at $p=2$. This marks the Euclidean transition between the two axial regimes and explains why the coordinate comparisons in the $\ell_p$ family naturally split at the ball.}
\label{fig:lp-exponents}
\end{figure}
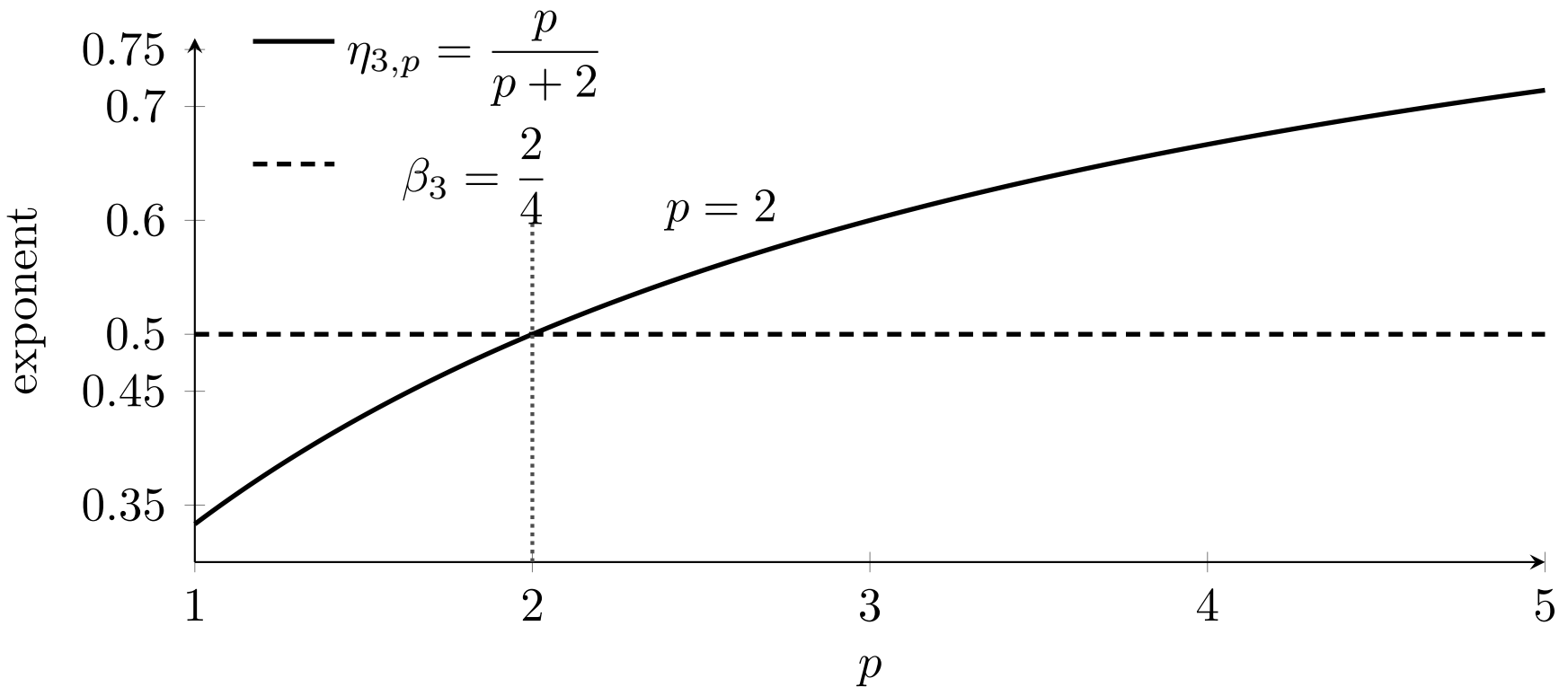

\begin{figure}[H]
\centering
\begin{minipage}[t]{0.31\textwidth}
\centering
\begin{tikzpicture}[scale=1.95]
  \draw[meltaux, line join=round] (1.0000000000,0.0000000000) -- (0.9928060658,0.0487734344) -- (0.9799100129,0.0965127123) -- (0.9636386287,0.1429422876)
    -- (0.9449106997,0.1879544242) -- (0.9242815733,0.2315204817) -- (0.9021271155,0.2736572687) -- (0.8787138924,0.3144088581)
    -- (0.8542342876,0.3538354274) -- (0.8288269963,0.3920059746) -- (0.8025901945,0.4289933966) -- (0.7755905491,0.4648710851)
    -- (0.7478696437,0.4997105199) -- (0.7194486923,0.5335795157) -- (0.6903320665,0.5665408856) -- (0.6605099745,0.5986513455)
    -- (0.6299605249,0.6299605249) -- (0.5986513455,0.6605099745) -- (0.5665408856,0.6903320665) -- (0.5335795157,0.7194486923)
    -- (0.4997105199,0.7478696437) -- (0.4648710851,0.7755905491) -- (0.4289933966,0.8025901945) -- (0.3920059746,0.8288269963)
    -- (0.3538354274,0.8542342876) -- (0.3144088581,0.8787138924) -- (0.2736572687,0.9021271155) -- (0.2315204817,0.9242815733)
    -- (0.1879544242,0.9449106997) -- (0.1429422876,0.9636386287) -- (0.0965127123,0.9799100129) -- (0.0487734344,0.9928060658)
    -- (0.0000000000,1.0000000000) -- (-0.0487734344,0.9928060658) -- (-0.0965127123,0.9799100129) -- (-0.1429422876,0.9636386287)
    -- (-0.1879544242,0.9449106997) -- (-0.2315204817,0.9242815733) -- (-0.2736572687,0.9021271155) -- (-0.3144088581,0.8787138924)
    -- (-0.3538354274,0.8542342876) -- (-0.3920059746,0.8288269963) -- (-0.4289933966,0.8025901945) -- (-0.4648710851,0.7755905491)
    -- (-0.4997105199,0.7478696437) -- (-0.5335795157,0.7194486923) -- (-0.5665408856,0.6903320665) -- (-0.5986513455,0.6605099745)
    -- (-0.6299605249,0.6299605249) -- (-0.6605099745,0.5986513455) -- (-0.6903320665,0.5665408856) -- (-0.7194486923,0.5335795157)
    -- (-0.7478696437,0.4997105199) -- (-0.7755905491,0.4648710851) -- (-0.8025901945,0.4289933966) -- (-0.8288269963,0.3920059746)
    -- (-0.8542342876,0.3538354274) -- (-0.8787138924,0.3144088581) -- (-0.9021271155,0.2736572687) -- (-0.9242815733,0.2315204817)
    -- (-0.9449106997,0.1879544242) -- (-0.9636386287,0.1429422876) -- (-0.9799100129,0.0965127123) -- (-0.9928060658,0.0487734344)
    -- (-1.0000000000,0.0000000000) -- (-0.9928060658,-0.0487734344) -- (-0.9799100129,-0.0965127123) -- (-0.9636386287,-0.1429422876)
    -- (-0.9449106997,-0.1879544242) -- (-0.9242815733,-0.2315204817) -- (-0.9021271155,-0.2736572687) -- (-0.8787138924,-0.3144088581)
    -- (-0.8542342876,-0.3538354274) -- (-0.8288269963,-0.3920059746) -- (-0.8025901945,-0.4289933966) -- (-0.7755905491,-0.4648710851)
    -- (-0.7478696437,-0.4997105199) -- (-0.7194486923,-0.5335795157) -- (-0.6903320665,-0.5665408856) -- (-0.6605099745,-0.5986513455)
    -- (-0.6299605249,-0.6299605249) -- (-0.5986513455,-0.6605099745) -- (-0.5665408856,-0.6903320665) -- (-0.5335795157,-0.7194486923)
    -- (-0.4997105199,-0.7478696437) -- (-0.4648710851,-0.7755905491) -- (-0.4289933966,-0.8025901945) -- (-0.3920059746,-0.8288269963)
    -- (-0.3538354274,-0.8542342876) -- (-0.3144088581,-0.8787138924) -- (-0.2736572687,-0.9021271155) -- (-0.2315204817,-0.9242815733)
    -- (-0.1879544242,-0.9449106997) -- (-0.1429422876,-0.9636386287) -- (-0.0965127123,-0.9799100129) -- (-0.0487734344,-0.9928060658)
    -- (0.0000000000,-1.0000000000) -- (0.0487734344,-0.9928060658) -- (0.0965127123,-0.9799100129) -- (0.1429422876,-0.9636386287)
    -- (0.1879544242,-0.9449106997) -- (0.2315204817,-0.9242815733) -- (0.2736572687,-0.9021271155) -- (0.3144088581,-0.8787138924)
    -- (0.3538354274,-0.8542342876) -- (0.3920059746,-0.8288269963) -- (0.4289933966,-0.8025901945) -- (0.4648710851,-0.7755905491)
    -- (0.4997105199,-0.7478696437) -- (0.5335795157,-0.7194486923) -- (0.5665408856,-0.6903320665) -- (0.5986513455,-0.6605099745)
    -- (0.6299605249,-0.6299605249) -- (0.6605099745,-0.5986513455) -- (0.6903320665,-0.5665408856) -- (0.7194486923,-0.5335795157)
    -- (0.7478696437,-0.4997105199) -- (0.7755905491,-0.4648710851) -- (0.8025901945,-0.4289933966) -- (0.8288269963,-0.3920059746)
    -- (0.8542342876,-0.3538354274) -- (0.8787138924,-0.3144088581) -- (0.9021271155,-0.2736572687) -- (0.9242815733,-0.2315204817)
    -- (0.9449106997,-0.1879544242) -- (0.9636386287,-0.1429422876) -- (0.9799100129,-0.0965127123) -- (0.9928060658,-0.0487734344) -- cycle;
  \draw[meltoutline, line join=round] (0.8400000000,0.0000000000) -- (0.8364919739,0.0410942155) -- (0.8290764203,0.0816569001) -- (0.8188807155,0.1214694796)
    -- (0.8064215841,0.1604072264) -- (0.7920426798,0.1983963632) -- (0.7759978580,0.2353963767) -- (0.7584832194,0.2713896354)
    -- (0.7396532125,0.3063743921) -- (0.7196301695,0.3403597218) -- (0.6985106229,0.3733617065) -- (0.6763698308,0.4054004752)
    -- (0.6532652038,0.4364978540) -- (0.6292390056,0.4666754522) -- (0.6043205495,0.4959530579) -- (0.5785280311,0.5243472432)
    -- (0.5518700994,0.5518700994) -- (0.5243472432,0.5785280311) -- (0.4959530579,0.6043205495) -- (0.4666754522,0.6292390056)
    -- (0.4364978540,0.6532652038) -- (0.4054004752,0.6763698308) -- (0.3733617065,0.6985106229) -- (0.3403597218,0.7196301695)
    -- (0.3063743921,0.7396532125) -- (0.2713896354,0.7584832194) -- (0.2353963767,0.7759978580) -- (0.1983963632,0.7920426798)
    -- (0.1604072264,0.8064215841) -- (0.1214694796,0.8188807155) -- (0.0816569001,0.8290764203) -- (0.0410942155,0.8364919739)
    -- (0.0000000000,0.8400000000) -- (-0.0410942155,0.8364919739) -- (-0.0816569001,0.8290764203) -- (-0.1214694796,0.8188807155)
    -- (-0.1604072264,0.8064215841) -- (-0.1983963632,0.7920426798) -- (-0.2353963767,0.7759978580) -- (-0.2713896354,0.7584832194)
    -- (-0.3063743921,0.7396532125) -- (-0.3403597218,0.7196301695) -- (-0.3733617065,0.6985106229) -- (-0.4054004752,0.6763698308)
    -- (-0.4364978540,0.6532652038) -- (-0.4666754522,0.6292390056) -- (-0.4959530579,0.6043205495) -- (-0.5243472432,0.5785280311)
    -- (-0.5518700994,0.5518700994) -- (-0.5785280311,0.5243472432) -- (-0.6043205495,0.4959530579) -- (-0.6292390056,0.4666754522)
    -- (-0.6532652038,0.4364978540) -- (-0.6763698308,0.4054004752) -- (-0.6985106229,0.3733617065) -- (-0.7196301695,0.3403597218)
    -- (-0.7396532125,0.3063743921) -- (-0.7584832194,0.2713896354) -- (-0.7759978580,0.2353963767) -- (-0.7920426798,0.1983963632)
    -- (-0.8064215841,0.1604072264) -- (-0.8188807155,0.1214694796) -- (-0.8290764203,0.0816569001) -- (-0.8364919739,0.0410942155)
    -- (-0.8400000000,0.0000000000) -- (-0.8364919739,-0.0410942155) -- (-0.8290764203,-0.0816569001) -- (-0.8188807155,-0.1214694796)
    -- (-0.8064215841,-0.1604072264) -- (-0.7920426798,-0.1983963632) -- (-0.7759978580,-0.2353963767) -- (-0.7584832194,-0.2713896354)
    -- (-0.7396532125,-0.3063743921) -- (-0.7196301695,-0.3403597218) -- (-0.6985106229,-0.3733617065) -- (-0.6763698308,-0.4054004752)
    -- (-0.6532652038,-0.4364978540) -- (-0.6292390056,-0.4666754522) -- (-0.6043205495,-0.4959530579) -- (-0.5785280311,-0.5243472432)
    -- (-0.5518700994,-0.5518700994) -- (-0.5243472432,-0.5785280311) -- (-0.4959530579,-0.6043205495) -- (-0.4666754522,-0.6292390056)
    -- (-0.4364978540,-0.6532652038) -- (-0.4054004752,-0.6763698308) -- (-0.3733617065,-0.6985106229) -- (-0.3403597218,-0.7196301695)
    -- (-0.3063743921,-0.7396532125) -- (-0.2713896354,-0.7584832194) -- (-0.2353963767,-0.7759978580) -- (-0.1983963632,-0.7920426798)
    -- (-0.1604072264,-0.8064215841) -- (-0.1214694796,-0.8188807155) -- (-0.0816569001,-0.8290764203) -- (-0.0410942155,-0.8364919739)
    -- (0.0000000000,-0.8400000000) -- (0.0410942155,-0.8364919739) -- (0.0816569001,-0.8290764203) -- (0.1214694796,-0.8188807155)
    -- (0.1604072264,-0.8064215841) -- (0.1983963632,-0.7920426798) -- (0.2353963767,-0.7759978580) -- (0.2713896354,-0.7584832194)
    -- (0.3063743921,-0.7396532125) -- (0.3403597218,-0.7196301695) -- (0.3733617065,-0.6985106229) -- (0.4054004752,-0.6763698308)
    -- (0.4364978540,-0.6532652038) -- (0.4666754522,-0.6292390056) -- (0.4959530579,-0.6043205495) -- (0.5243472432,-0.5785280311)
    -- (0.5518700994,-0.5518700994) -- (0.5785280311,-0.5243472432) -- (0.6043205495,-0.4959530579) -- (0.6292390056,-0.4666754522)
    -- (0.6532652038,-0.4364978540) -- (0.6763698308,-0.4054004752) -- (0.6985106229,-0.3733617065) -- (0.7196301695,-0.3403597218)
    -- (0.7396532125,-0.3063743921) -- (0.7584832194,-0.2713896354) -- (0.7759978580,-0.2353963767) -- (0.7920426798,-0.1983963632)
    -- (0.8064215841,-0.1604072264) -- (0.8188807155,-0.1214694796) -- (0.8290764203,-0.0816569001) -- (0.8364919739,-0.0410942155) -- cycle;
  \draw[black!70, dash dot dot, line width=0.8pt, line join=round] (0.6800000000,0.0000000000) -- (0.6783399389,0.0333247043) -- (0.6742431994,0.0664071589) -- (0.6681217371,0.0991064977)
    -- (0.6601929866,0.1313205499) -- (0.6506158866,0.1629707957) -- (0.6395185287,0.1939958248) -- (0.6270086235,0.2243472728)
    -- (0.6131785473,0.2539868705) -- (0.5981082082,0.2828841147) -- (0.5818669043,0.3110143400) -- (0.5645146760,0.3383570755)
    -- (0.5461033863,0.3648946168) -- (0.5266776494,0.3906107664) -- (0.5062756754,0.4154897091) -- (0.4849300676,0.4395149940)
    -- (0.4626686001,0.4626686001) -- (0.4395149940,0.4849300676) -- (0.4154897091,0.5062756754) -- (0.3906107664,0.5266776494)
    -- (0.3648946168,0.5461033863) -- (0.3383570755,0.5645146760) -- (0.3110143400,0.5818669043) -- (0.2828841147,0.5981082082)
    -- (0.2539868705,0.6131785473) -- (0.2243472728,0.6270086235) -- (0.1939958248,0.6395185287) -- (0.1629707957,0.6506158866)
    -- (0.1313205499,0.6601929866) -- (0.0991064977,0.6681217371) -- (0.0664071589,0.6742431994) -- (0.0333247043,0.6783399389)
    -- (0.0000000000,0.6800000000) -- (-0.0333247043,0.6783399389) -- (-0.0664071589,0.6742431994) -- (-0.0991064977,0.6681217371)
    -- (-0.1313205499,0.6601929866) -- (-0.1629707957,0.6506158866) -- (-0.1939958248,0.6395185287) -- (-0.2243472728,0.6270086235)
    -- (-0.2539868705,0.6131785473) -- (-0.2828841147,0.5981082082) -- (-0.3110143400,0.5818669043) -- (-0.3383570755,0.5645146760)
    -- (-0.3648946168,0.5461033863) -- (-0.3906107664,0.5266776494) -- (-0.4154897091,0.5062756754) -- (-0.4395149940,0.4849300676)
    -- (-0.4626686001,0.4626686001) -- (-0.4849300676,0.4395149940) -- (-0.5062756754,0.4154897091) -- (-0.5266776494,0.3906107664)
    -- (-0.5461033863,0.3648946168) -- (-0.5645146760,0.3383570755) -- (-0.5818669043,0.3110143400) -- (-0.5981082082,0.2828841147)
    -- (-0.6131785473,0.2539868705) -- (-0.6270086235,0.2243472728) -- (-0.6395185287,0.1939958248) -- (-0.6506158866,0.1629707957)
    -- (-0.6601929866,0.1313205499) -- (-0.6681217371,0.0991064977) -- (-0.6742431994,0.0664071589) -- (-0.6783399389,0.0333247043)
    -- (-0.6800000000,0.0000000000) -- (-0.6783399389,-0.0333247043) -- (-0.6742431994,-0.0664071589) -- (-0.6681217371,-0.0991064977)
    -- (-0.6601929866,-0.1313205499) -- (-0.6506158866,-0.1629707957) -- (-0.6395185287,-0.1939958248) -- (-0.6270086235,-0.2243472728)
    -- (-0.6131785473,-0.2539868705) -- (-0.5981082082,-0.2828841147) -- (-0.5818669043,-0.3110143400) -- (-0.5645146760,-0.3383570755)
    -- (-0.5461033863,-0.3648946168) -- (-0.5266776494,-0.3906107664) -- (-0.5062756754,-0.4154897091) -- (-0.4849300676,-0.4395149940)
    -- (-0.4626686001,-0.4626686001) -- (-0.4395149940,-0.4849300676) -- (-0.4154897091,-0.5062756754) -- (-0.3906107664,-0.5266776494)
    -- (-0.3648946168,-0.5461033863) -- (-0.3383570755,-0.5645146760) -- (-0.3110143400,-0.5818669043) -- (-0.2828841147,-0.5981082082)
    -- (-0.2539868705,-0.6131785473) -- (-0.2243472728,-0.6270086235) -- (-0.1939958248,-0.6395185287) -- (-0.1629707957,-0.6506158866)
    -- (-0.1313205499,-0.6601929866) -- (-0.0991064977,-0.6681217371) -- (-0.0664071589,-0.6742431994) -- (-0.0333247043,-0.6783399389)
    -- (0.0000000000,-0.6800000000) -- (0.0333247043,-0.6783399389) -- (0.0664071589,-0.6742431994) -- (0.0991064977,-0.6681217371)
    -- (0.1313205499,-0.6601929866) -- (0.1629707957,-0.6506158866) -- (0.1939958248,-0.6395185287) -- (0.2243472728,-0.6270086235)
    -- (0.2539868705,-0.6131785473) -- (0.2828841147,-0.5981082082) -- (0.3110143400,-0.5818669043) -- (0.3383570755,-0.5645146760)
    -- (0.3648946168,-0.5461033863) -- (0.3906107664,-0.5266776494) -- (0.4154897091,-0.5062756754) -- (0.4395149940,-0.4849300676)
    -- (0.4626686001,-0.4626686001) -- (0.4849300676,-0.4395149940) -- (0.5062756754,-0.4154897091) -- (0.5266776494,-0.3906107664)
    -- (0.5461033863,-0.3648946168) -- (0.5645146760,-0.3383570755) -- (0.5818669043,-0.3110143400) -- (0.5981082082,-0.2828841147)
    -- (0.6131785473,-0.2539868705) -- (0.6270086235,-0.2243472728) -- (0.6395185287,-0.1939958248) -- (0.6506158866,-0.1629707957)
    -- (0.6601929866,-0.1313205499) -- (0.6681217371,-0.0991064977) -- (0.6742431994,-0.0664071589) -- (0.6783399389,-0.0333247043) -- cycle;
  \node[meltlabel] at (0,-1.30) {$p=3/2$};
\end{tikzpicture}
\end{minipage}
\hfill
\begin{minipage}[t]{0.31\textwidth}
\centering
\begin{tikzpicture}[scale=1.95]
  \draw[meltaux] (0,0) circle (1);
  \draw[meltoutline] (0,0) circle (0.84);
  \draw[black!70, dash dot dot, line width=0.8pt] (0,0) circle (0.68);
  \node[meltlabel] at (0,-1.30) {$p=2$};
\end{tikzpicture}
\end{minipage}
\hfill
\begin{minipage}[t]{0.31\textwidth}
\centering
\begin{tikzpicture}[scale=1.95]
  \draw[meltaux, line join=round] (1.0000000000,0.0000000000) -- (0.9999985438,0.0491267782) -- (0.9999764762,0.0984890865) -- (0.9998789974,0.1483180385)
    -- (0.9996090128,0.1988345952) -- (0.9990182210,0.2502410373) -- (0.9978942486,0.3027079109) -- (0.9959438706,0.3563544150)
    -- (0.9927731663,0.4112201098) -- (0.9878671965,0.4672263872) -- (0.9805748461,0.5241281749) -- (0.9701089322,0.5814609171)
    -- (0.9555764147,0.6384957472) -- (0.9360550526,0.6942257411) -- (0.9107249346,0.7474126381) -- (0.8790405995,0.7967159588)
    -- (0.8408964153,0.8408964153) -- (0.7967159588,0.8790405995) -- (0.7474126381,0.9107249346) -- (0.6942257411,0.9360550526)
    -- (0.6384957472,0.9555764147) -- (0.5814609171,0.9701089322) -- (0.5241281749,0.9805748461) -- (0.4672263872,0.9878671965)
    -- (0.4112201098,0.9927731663) -- (0.3563544150,0.9959438706) -- (0.3027079109,0.9978942486) -- (0.2502410373,0.9990182210)
    -- (0.1988345952,0.9996090128) -- (0.1483180385,0.9998789974) -- (0.0984890865,0.9999764762) -- (0.0491267782,0.9999985438)
    -- (0.0000000000,1.0000000000) -- (-0.0491267782,0.9999985438) -- (-0.0984890865,0.9999764762) -- (-0.1483180385,0.9998789974)
    -- (-0.1988345952,0.9996090128) -- (-0.2502410373,0.9990182210) -- (-0.3027079109,0.9978942486) -- (-0.3563544150,0.9959438706)
    -- (-0.4112201098,0.9927731663) -- (-0.4672263872,0.9878671965) -- (-0.5241281749,0.9805748461) -- (-0.5814609171,0.9701089322)
    -- (-0.6384957472,0.9555764147) -- (-0.6942257411,0.9360550526) -- (-0.7474126381,0.9107249346) -- (-0.7967159588,0.8790405995)
    -- (-0.8408964153,0.8408964153) -- (-0.8790405995,0.7967159588) -- (-0.9107249346,0.7474126381) -- (-0.9360550526,0.6942257411)
    -- (-0.9555764147,0.6384957472) -- (-0.9701089322,0.5814609171) -- (-0.9805748461,0.5241281749) -- (-0.9878671965,0.4672263872)
    -- (-0.9927731663,0.4112201098) -- (-0.9959438706,0.3563544150) -- (-0.9978942486,0.3027079109) -- (-0.9990182210,0.2502410373)
    -- (-0.9996090128,0.1988345952) -- (-0.9998789974,0.1483180385) -- (-0.9999764762,0.0984890865) -- (-0.9999985438,0.0491267782)
    -- (-1.0000000000,0.0000000000) -- (-0.9999985438,-0.0491267782) -- (-0.9999764762,-0.0984890865) -- (-0.9998789974,-0.1483180385)
    -- (-0.9996090128,-0.1988345952) -- (-0.9990182210,-0.2502410373) -- (-0.9978942486,-0.3027079109) -- (-0.9959438706,-0.3563544150)
    -- (-0.9927731663,-0.4112201098) -- (-0.9878671965,-0.4672263872) -- (-0.9805748461,-0.5241281749) -- (-0.9701089322,-0.5814609171)
    -- (-0.9555764147,-0.6384957472) -- (-0.9360550526,-0.6942257411) -- (-0.9107249346,-0.7474126381) -- (-0.8790405995,-0.7967159588)
    -- (-0.8408964153,-0.8408964153) -- (-0.7967159588,-0.8790405995) -- (-0.7474126381,-0.9107249346) -- (-0.6942257411,-0.9360550526)
    -- (-0.6384957472,-0.9555764147) -- (-0.5814609171,-0.9701089322) -- (-0.5241281749,-0.9805748461) -- (-0.4672263872,-0.9878671965)
    -- (-0.4112201098,-0.9927731663) -- (-0.3563544150,-0.9959438706) -- (-0.3027079109,-0.9978942486) -- (-0.2502410373,-0.9990182210)
    -- (-0.1988345952,-0.9996090128) -- (-0.1483180385,-0.9998789974) -- (-0.0984890865,-0.9999764762) -- (-0.0491267782,-0.9999985438)
    -- (0.0000000000,-1.0000000000) -- (0.0491267782,-0.9999985438) -- (0.0984890865,-0.9999764762) -- (0.1483180385,-0.9998789974)
    -- (0.1988345952,-0.9996090128) -- (0.2502410373,-0.9990182210) -- (0.3027079109,-0.9978942486) -- (0.3563544150,-0.9959438706)
    -- (0.4112201098,-0.9927731663) -- (0.4672263872,-0.9878671965) -- (0.5241281749,-0.9805748461) -- (0.5814609171,-0.9701089322)
    -- (0.6384957472,-0.9555764147) -- (0.6942257411,-0.9360550526) -- (0.7474126381,-0.9107249346) -- (0.7967159588,-0.8790405995)
    -- (0.8408964153,-0.8408964153) -- (0.8790405995,-0.7967159588) -- (0.9107249346,-0.7474126381) -- (0.9360550526,-0.6942257411)
    -- (0.9555764147,-0.6384957472) -- (0.9701089322,-0.5814609171) -- (0.9805748461,-0.5241281749) -- (0.9878671965,-0.4672263872)
    -- (0.9927731663,-0.4112201098) -- (0.9959438706,-0.3563544150) -- (0.9978942486,-0.3027079109) -- (0.9990182210,-0.2502410373)
    -- (0.9996090128,-0.1988345952) -- (0.9998789974,-0.1483180385) -- (0.9999764762,-0.0984890865) -- (0.9999985438,-0.0491267782) -- cycle;
  \draw[meltoutline, line join=round] (0.8400000000,0.0000000000) -- (0.8399912244,0.0412661227) -- (0.8399066212,0.0827235818) -- (0.8396244988,0.1245465292)
    -- (0.8389835330,0.1668842007) -- (0.8377810821,0.2098532366) -- (0.8357678315,0.2535273999) -- (0.8326416608,0.2979239500)
    -- (0.8280429076,0.3429866026) -- (0.8215537212,0.3885659716) -- (0.8127050135,0.4343998800) -- (0.8009950474,0.4800979554)
    -- (0.7859231732,0.5251370754) -- (0.7670397040,0.5688754155) -- (0.7440078443,0.6105914580) -- (0.7166668059,0.6495489307)
    -- (0.6850796261,0.6850796261) -- (0.6495489307,0.7166668059) -- (0.6105914580,0.7440078443) -- (0.5688754155,0.7670397040)
    -- (0.5251370754,0.7859231732) -- (0.4800979554,0.8009950474) -- (0.4343998800,0.8127050135) -- (0.3885659716,0.8215537212)
    -- (0.3429866026,0.8280429076) -- (0.2979239500,0.8326416608) -- (0.2535273999,0.8357678315) -- (0.2098532366,0.8377810821)
    -- (0.1668842007,0.8389835330) -- (0.1245465292,0.8396244988) -- (0.0827235818,0.8399066212) -- (0.0412661227,0.8399912244)
    -- (0.0000000000,0.8400000000) -- (-0.0412661227,0.8399912244) -- (-0.0827235818,0.8399066212) -- (-0.1245465292,0.8396244988)
    -- (-0.1668842007,0.8389835330) -- (-0.2098532366,0.8377810821) -- (-0.2535273999,0.8357678315) -- (-0.2979239500,0.8326416608)
    -- (-0.3429866026,0.8280429076) -- (-0.3885659716,0.8215537212) -- (-0.4343998800,0.8127050135) -- (-0.4800979554,0.8009950474)
    -- (-0.5251370754,0.7859231732) -- (-0.5688754155,0.7670397040) -- (-0.6105914580,0.7440078443) -- (-0.6495489307,0.7166668059)
    -- (-0.6850796261,0.6850796261) -- (-0.7166668059,0.6495489307) -- (-0.7440078443,0.6105914580) -- (-0.7670397040,0.5688754155)
    -- (-0.7859231732,0.5251370754) -- (-0.8009950474,0.4800979554) -- (-0.8127050135,0.4343998800) -- (-0.8215537212,0.3885659716)
    -- (-0.8280429076,0.3429866026) -- (-0.8326416608,0.2979239500) -- (-0.8357678315,0.2535273999) -- (-0.8377810821,0.2098532366)
    -- (-0.8389835330,0.1668842007) -- (-0.8396244988,0.1245465292) -- (-0.8399066212,0.0827235818) -- (-0.8399912244,0.0412661227)
    -- (-0.8400000000,0.0000000000) -- (-0.8399912244,-0.0412661227) -- (-0.8399066212,-0.0827235818) -- (-0.8396244988,-0.1245465292)
    -- (-0.8389835330,-0.1668842007) -- (-0.8377810821,-0.2098532366) -- (-0.8357678315,-0.2535273999) -- (-0.8326416608,-0.2979239500)
    -- (-0.8280429076,-0.3429866026) -- (-0.8215537212,-0.3885659716) -- (-0.8127050135,-0.4343998800) -- (-0.8009950474,-0.4800979554)
    -- (-0.7859231732,-0.5251370754) -- (-0.7670397040,-0.5688754155) -- (-0.7440078443,-0.6105914580) -- (-0.7166668059,-0.6495489307)
    -- (-0.6850796261,-0.6850796261) -- (-0.6495489307,-0.7166668059) -- (-0.6105914580,-0.7440078443) -- (-0.5688754155,-0.7670397040)
    -- (-0.5251370754,-0.7859231732) -- (-0.4800979554,-0.8009950474) -- (-0.4343998800,-0.8127050135) -- (-0.3885659716,-0.8215537212)
    -- (-0.3429866026,-0.8280429076) -- (-0.2979239500,-0.8326416608) -- (-0.2535273999,-0.8357678315) -- (-0.2098532366,-0.8377810821)
    -- (-0.1668842007,-0.8389835330) -- (-0.1245465292,-0.8396244988) -- (-0.0827235818,-0.8399066212) -- (-0.0412661227,-0.8399912244)
    -- (0.0000000000,-0.8400000000) -- (0.0412661227,-0.8399912244) -- (0.0827235818,-0.8399066212) -- (0.1245465292,-0.8396244988)
    -- (0.1668842007,-0.8389835330) -- (0.2098532366,-0.8377810821) -- (0.2535273999,-0.8357678315) -- (0.2979239500,-0.8326416608)
    -- (0.3429866026,-0.8280429076) -- (0.3885659716,-0.8215537212) -- (0.4343998800,-0.8127050135) -- (0.4800979554,-0.8009950474)
    -- (0.5251370754,-0.7859231732) -- (0.5688754155,-0.7670397040) -- (0.6105914580,-0.7440078443) -- (0.6495489307,-0.7166668059)
    -- (0.6850796261,-0.6850796261) -- (0.7166668059,-0.6495489307) -- (0.7440078443,-0.6105914580) -- (0.7670397040,-0.5688754155)
    -- (0.7859231732,-0.5251370754) -- (0.8009950474,-0.4800979554) -- (0.8127050135,-0.4343998800) -- (0.8215537212,-0.3885659716)
    -- (0.8280429076,-0.3429866026) -- (0.8326416608,-0.2979239500) -- (0.8357678315,-0.2535273999) -- (0.8377810821,-0.2098532366)
    -- (0.8389835330,-0.1668842007) -- (0.8396244988,-0.1245465292) -- (0.8399066212,-0.0827235818) -- (0.8399912244,-0.0412661227) -- cycle;
  \draw[black!70, dash dot dot, line width=0.8pt, line join=round] (0.6800000000,0.0000000000) -- (0.6799474007,0.0334036738) -- (0.6796315158,0.0669378618) -- (0.6788427284,0.1006968065)
    -- (0.6773793093,0.1347391220) -- (0.6750352667,0.1690875320) -- (0.6715957343,0.2037263387) -- (0.6668360779,0.2385977639)
    -- (0.6605241658,0.2735980678) -- (0.6524258745,0.3085744575) -- (0.6423139534,0.3433239609) -- (0.6299801060,0.3775955442)
    -- (0.6152496184,0.4110966520) -- (0.5979971656,0.4435049245) -- (0.5781617221,0.4744850630) -- (0.5557580433,0.5037097292)
    -- (0.5308822439,0.5308822439) -- (0.5037097292,0.5557580433) -- (0.4744850630,0.5781617221) -- (0.4435049245,0.5979971656)
    -- (0.4110966520,0.6152496184) -- (0.3775955442,0.6299801060) -- (0.3433239609,0.6423139534) -- (0.3085744575,0.6524258745)
    -- (0.2735980678,0.6605241658) -- (0.2385977639,0.6668360779) -- (0.2037263387,0.6715957343) -- (0.1690875320,0.6750352667)
    -- (0.1347391220,0.6773793093) -- (0.1006968065,0.6788427284) -- (0.0669378618,0.6796315158) -- (0.0334036738,0.6799474007)
    -- (0.0000000000,0.6800000000) -- (-0.0334036738,0.6799474007) -- (-0.0669378618,0.6796315158) -- (-0.1006968065,0.6788427284)
    -- (-0.1347391220,0.6773793093) -- (-0.1690875320,0.6750352667) -- (-0.2037263387,0.6715957343) -- (-0.2385977639,0.6668360779)
    -- (-0.2735980678,0.6605241658) -- (-0.3085744575,0.6524258745) -- (-0.3433239609,0.6423139534) -- (-0.3775955442,0.6299801060)
    -- (-0.4110966520,0.6152496184) -- (-0.4435049245,0.5979971656) -- (-0.4744850630,0.5781617221) -- (-0.5037097292,0.5557580433)
    -- (-0.5308822439,0.5308822439) -- (-0.5557580433,0.5037097292) -- (-0.5781617221,0.4744850630) -- (-0.5979971656,0.4435049245)
    -- (-0.6152496184,0.4110966520) -- (-0.6299801060,0.3775955442) -- (-0.6423139534,0.3433239609) -- (-0.6524258745,0.3085744575)
    -- (-0.6605241658,0.2735980678) -- (-0.6668360779,0.2385977639) -- (-0.6715957343,0.2037263387) -- (-0.6750352667,0.1690875320)
    -- (-0.6773793093,0.1347391220) -- (-0.6788427284,0.1006968065) -- (-0.6796315158,0.0669378618) -- (-0.6799474007,0.0334036738)
    -- (-0.6800000000,0.0000000000) -- (-0.6799474007,-0.0334036738) -- (-0.6796315158,-0.0669378618) -- (-0.6788427284,-0.1006968065)
    -- (-0.6773793093,-0.1347391220) -- (-0.6750352667,-0.1690875320) -- (-0.6715957343,-0.2037263387) -- (-0.6668360779,-0.2385977639)
    -- (-0.6605241658,-0.2735980678) -- (-0.6524258745,-0.3085744575) -- (-0.6423139534,-0.3433239609) -- (-0.6299801060,-0.3775955442)
    -- (-0.6152496184,-0.4110966520) -- (-0.5979971656,-0.4435049245) -- (-0.5781617221,-0.4744850630) -- (-0.5557580433,-0.5037097292)
    -- (-0.5308822439,-0.5308822439) -- (-0.5037097292,-0.5557580433) -- (-0.4744850630,-0.5781617221) -- (-0.4435049245,-0.5979971656)
    -- (-0.4110966520,-0.6152496184) -- (-0.3775955442,-0.6299801060) -- (-0.3433239609,-0.6423139534) -- (-0.3085744575,-0.6524258745)
    -- (-0.2735980678,-0.6605241658) -- (-0.2385977639,-0.6668360779) -- (-0.2037263387,-0.6715957343) -- (-0.1690875320,-0.6750352667)
    -- (-0.1347391220,-0.6773793093) -- (-0.1006968065,-0.6788427284) -- (-0.0669378618,-0.6796315158) -- (-0.0334036738,-0.6799474007)
    -- (0.0000000000,-0.6800000000) -- (0.0334036738,-0.6799474007) -- (0.0669378618,-0.6796315158) -- (0.1006968065,-0.6788427284)
    -- (0.1347391220,-0.6773793093) -- (0.1690875320,-0.6750352667) -- (0.2037263387,-0.6715957343) -- (0.2385977639,-0.6668360779)
    -- (0.2735980678,-0.6605241658) -- (0.3085744575,-0.6524258745) -- (0.3433239609,-0.6423139534) -- (0.3775955442,-0.6299801060)
    -- (0.4110966520,-0.6152496184) -- (0.4435049245,-0.5979971656) -- (0.4744850630,-0.5781617221) -- (0.5037097292,-0.5557580433)
    -- (0.5308822439,-0.5308822439) -- (0.5557580433,-0.5037097292) -- (0.5781617221,-0.4744850630) -- (0.5979971656,-0.4435049245)
    -- (0.6152496184,-0.4110966520) -- (0.6299801060,-0.3775955442) -- (0.6423139534,-0.3433239609) -- (0.6524258745,-0.3085744575)
    -- (0.6605241658,-0.2735980678) -- (0.6668360779,-0.2385977639) -- (0.6715957343,-0.2037263387) -- (0.6750352667,-0.1690875320)
    -- (0.6773793093,-0.1347391220) -- (0.6788427284,-0.1006968065) -- (0.6796315158,-0.0669378618) -- (0.6799474007,-0.0334036738) -- cycle;
  \node[meltlabel] at (0,-1.30) {$p=4$};
\end{tikzpicture}
\end{minipage}
\caption{\textbf{Schematic early-time geometry.} Dashed contours:
$B_{3/2}^2$, $B_2^2$, and $B_4^2$.
The middle panel shows homothetic circles of radii $1$, $0.84$, and
$0.68$. The other panels use nested convex superellipses $rB_q^2$:
$(r,q)=(0.84,1.65),(0.68,1.8)$ on the left and
$(0.84,3.4),(0.68,2.8)$ on the right. Their ordered inscribed
polygonal approximations preserve convexity. These chosen contours
illustrate inward deformation only; they are not computed melting
snapshots, exact sections of the $n\ge3$ construction, or terminal
profiles.}
\label{fig:lp-schematic}
\end{figure}
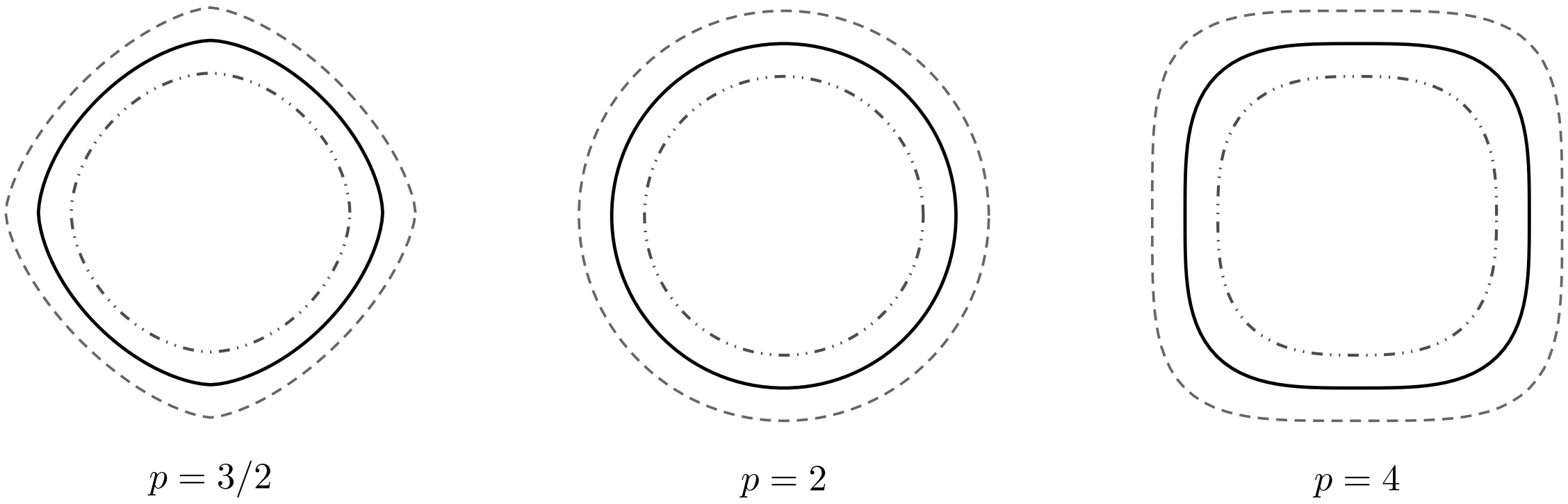

Figure~\ref{fig:lp-schematic} complements the exact exponent comparison
in Figure~\ref{fig:lp-exponents} with nested convex planar contours.
It illustrates schematically the distinction between Euclidean
self-similarity and non-homothetic inward deformation; the contours
are chosen for illustration and carry no quantitative melting-time
or terminal-profile information.

Throughout this section, $n\ge3$, $1<p<\infty$, and
\[
 B_p^n=\left\{x\in\R^n:\sum_{i=1}^n|x_i|^p\le1\right\},
 \qquad
 V_{n,p}=|B_p^n|
 =\frac{2^n\Gamma(1+1/p)^n}{\Gamma(1+n/p)}.
\]
Here $\Gamma$ is Euler's gamma function. The centroid is zero and the covariance matrix is
$\Sigma_{B_p^n}=s_{n,p}^2 I$, where
\[
 s_{n,p}^2=
 \frac{\Gamma(3/p)\Gamma(1+n/p)}
 {\Gamma(1/p)\Gamma(1+(n+2)/p)}.
\]
Sign changes and permutations give the scalar form. The constant
follows by integrating $x_1^2$ over the positive orthant and using
the beta integral; the same change of variables appears below.
Consequently $\mathbb D_p^n=V_{n,p}^{-1/n}B_p^n$ is isotropic. By similarity covariance,
the equilibrium probability transported back to $B_p^n$ equals its physical
equilibrium probability. Write
\[
 C_p=\Capacity(B_p^n),\qquad q_p=-\partial_{\mathbf n} U_{B_p^n},
 \qquad \varphi_p=\frac{q_p}{C_p},\qquad
 \mu_p=\varphi_p\dd S,\qquad \nu_p=\nu_{B_p^n,0}.
\]
We reserve $p$ for the exponent of the ball; $\varphi$ below denotes a
surface sampling density.

For classical volume floating, Werner--Ye
\cite[Theorem~1]{WernerYe2011} proved that, for any
$0<\delta<V_{n,p}/2$, the identity
$(B_p^n)_\delta=cB_p^n$ with $0<c<1$ holds exactly when $p=2$.
Their theorem also includes the two polytopal endpoints.
We compare this classical equality case with the separate melting
homothety and terminal-profile results below.

\subsection{The global volume law, including the polytopal endpoints}

Although the computations below assume $1<p<\infty$, the global
volume results also apply to the cross-polytope
$B_1^n=\{x:\sum_i|x_i|\le1\}$ and the cube $B_\infty^n=[-1,1]^n$.

\begin{corollary}[The volume extremal test for $\ell_p$ balls]
\label{lp:cor:global-volume}
For every $1\le p\le\infty$ and $t\ge0$,
\[
 |\mathcal M_t(B_p^n)|\ge e^{-nt}|B_p^n|.
\]
Equality at a positive time holds exactly when $p=2$. For every
$p\ne2$, the relative excess $e^{nt}|\mathcal M_t(B_p^n)|/|B_p^n|-1$
is strictly increasing on $(0,\infty)$ and tends to infinity.
The logarithmic decay formula of Theorem~\ref{thm:actual-decay-rate}
holds throughout $1\le p\le\infty$, using the essential infimum
of the frozen density, including at the two polytopal endpoints.
\end{corollary}

\begin{proof}
Apply Theorems~\ref{thm:actual-volume} and \ref{thm:actual-decay-rate}.
An ellipsoid with all signed permutation symmetries is a Euclidean
ball. The axial radius of $B_p^n$ is one, whereas its radius in the
direction $(1,\ldots,1)/\sqrt n$ is $n^{1/2-1/p}$, with $1/\infty=0$.
These radii coincide exactly when $p=2$.
\end{proof}

\subsection{Curvature and the exact affine-area probability}

Put
\[
 \mathcal U_p=\{x\in\partial B_p^n:x_1\cdots x_n\ne0\},
 \qquad
 D_p(x)=\left(\sum_{i=1}^n|x_i|^{2p-2}\right)^{1/2}.
\]
The complement of $\mathcal U_p$ has surface measure zero. On each
orthant patch in $\mathcal U_p$ the boundary is smooth and has positive
Gauss curvature. Direct differentiation gives
\begin{equation}\label{lp:eq:geometry}
 \mathbf n_i(x)=\frac{\operatorname{sgn}(x_i)|x_i|^{p-1}}{D_p(x)},
 \qquad
 \langle x,\mathbf n(x)\rangle=\frac1{D_p(x)},
 \qquad
 \kappa_p(x)=
 (p-1)^{n-1}\frac{\prod_{i=1}^n|x_i|^{p-2}}{D_p(x)^{n+1}}.
\end{equation}
For completeness, the curvature formula follows by applying
\[
 \kappa=
 \frac{\det(D^2F)\,\langle(D^2F)^{-1}\nabla F,\nabla F\rangle}
 {\lVert \nabla F\rVert_2^{n+1}}
\]
to $F(x)=\sum_i|x_i|^p$ on an orthant, and using $F=1$.

Cone measure, normalized surface measure, and the pushforward of
the latter to simplex coordinates are distinct reference measures;
their densities need not have the same behavior near coordinate
strata. The comparison between cone and surface probabilities on
$\ell_p^n$ spheres was investigated by Naor--Romik
\cite{NaorRomik2003} and Naor~\cite{Naor2007}. The affine-area law
below involves an additional curvature reweighting.

The cone-probability representation used below is classical. The
normalized generalized-Gaussian construction was established by
Schechtman--Zinn \cite{SchechtmanZinn1990} and independently by
Rachev--R\"uschendorf \cite{RachevRueschendorf1991}; see also
Barthe--Gu\'edon--Mendelson--Naor
\cite[Theorem~2]{BartheGuedonMendelsonNaor2005} for its explicit
cone-measure formulation. The affine-area law below follows by
reweighting this representation with the curvature factor.

For $a>0$, the Dirichlet law with equal parameters $a$ is the
probability law on $\{y_i>0:\sum_i y_i=1\}$ with density
\[
 \frac{\Gamma(na)}{\Gamma(a)^n}\prod_{i=1}^n y_i^{a-1}
\]
with respect to $\dd y_1\cdots\dd y_{n-1}$, where
$y_n=1-\sum_{i<n}y_i$.

The closed gamma-function expression for $\as(B_p^n)$ is classical:
it already appears explicitly in Werner's account
\cite[Sec.~2, Example~(ii)]{Werner2006FloatingIllumination}. We rederive it in the
following proposition together with the probability laws required
for the comparison with equilibrium sampling and melting.

\begin{proposition}[Affine-area formula and sampling law]\label{lp:prop:affine}
Set
\[
 a_p=\frac{p-2}{n+1},\qquad
 \beta_{n,p}=\frac{n+p-1}{p(n+1)},\qquad
 W_p(x)=\prod_{i=1}^n|x_i|^{a_p}.
\]
Then
\begin{equation}\label{lp:eq:Z}
 Z_{n,p}:=\int W_p\dd\nu_p
 =\frac{\Gamma(n/p)}{\Gamma(n\beta_{n,p})}
 \left(\frac{\Gamma(\beta_{n,p})}{\Gamma(1/p)}\right)^n,
\end{equation}
and the affine surface area is
\begin{equation}\label{lp:eq:affine-area}
 A_p:=\as(B_p^n)
 =2^n p^{1-n}(p-1)^{(n-1)/(n+1)}
 \frac{\Gamma(\beta_{n,p})^n}{\Gamma(n\beta_{n,p})}.
\end{equation}
Its normalized affine-area probability $\alpha_p$ satisfies
\begin{equation}\label{lp:eq:affine-cone}
 w_p:=\frac{\dd\alpha_p}{\dd\nu_p}=\frac{W_p}{Z_{n,p}}.
\end{equation}
Under $\nu_p$, the signs are independent and uniform, independently of
$(|X_1|^p,\ldots,|X_n|^p)$, and this vector has the Dirichlet law with
all parameters $1/p$. Under $\alpha_p$ the same sign statement holds,
and the Dirichlet parameters are all $\beta_{n,p}$.
\end{proposition}

\begin{proof}
The cone density and \eqref{lp:eq:geometry} give
\[
 \dd\nu_p=\frac{\dd S}{nV_{n,p}D_p},\qquad
 \kappa_p^{1/(n+1)}\dd S
 =nV_{n,p}(p-1)^{(n-1)/(n+1)}W_p\dd\nu_p.
\]
The change of variables $z_i=x_i^p$ in the positive orthant of $B_p^n$
has Jacobian $p^{-n}\prod_i z_i^{1/p-1}$ on
$\{z_i>0,\sum_i z_i<1\}$. Separating $\sum_i z_i$ from the normalized
coordinates proves the Dirichlet statement for cone probability;
equivalently, it is the angular part of the uniform-volume radial
decomposition. The Dirichlet moment formula is
\[
 \mathbb E\prod_{i=1}^nY_i^{t_i}
 =\frac{\Gamma(n/p)}{\Gamma(n/p+\sum_i t_i)}
 \prod_{i=1}^n\frac{\Gamma(1/p+t_i)}{\Gamma(1/p)},
 \qquad t_i>-1/p.
\]
Taking $t_i=a_p/p$ proves \eqref{lp:eq:Z}; these parameters are
admissible because $\beta_{n,p}>0$. Multiplication of the Dirichlet
density by $\prod_iY_i^{a_p/p}$ shifts each parameter from $1/p$ to
$\beta_{n,p}$, proving \eqref{lp:eq:affine-cone} and the second
sampling law. Finally,
\[
 A_p=nV_{n,p}(p-1)^{(n-1)/(n+1)}Z_{n,p},
\]
and the identities $\Gamma(1+s)=s\Gamma(s)$ give
\eqref{lp:eq:affine-area}.
\end{proof}

This computation also specifies a direct sampler for affine-area
probability: take independent gamma variables $G_i$ of shape
$\beta_{n,p}$ and rate one, and independent uniform signs
$\varepsilon_i$, and put
$X_i=\varepsilon_i(G_i/\sum_jG_j)^{1/p}$.
The expression in \eqref{lp:eq:affine-area} equals $|\Sph^{n-1}|$ at
$p=2$. At the two polytopal ends it gives
\begin{align}
 A_p&\sim
 2^n\frac{\Gamma(n/(n+1))^n}{\Gamma(n^2/(n+1))}
 (p-1)^{(n-1)/(n+1)} &&(p\downarrow1),\label{lp:eq:endpoint-one}\\
 A_p&\sim
 2^n\frac{\Gamma(1/(n+1))^n}{\Gamma(n/(n+1))}
 p^{-n(n-1)/(n+1)} &&(p\to\infty).\label{lp:eq:endpoint-infinity}
\end{align}
Thus the exact formula agrees with the vanishing affine area of the
crosspolytope and the cube. The powers above follow from ordinary
gamma-function continuity and the explicit prefactors; the endpoint bodies are treated only as limits.

The three reference measures in this description should be distinguished.
The densities $w_p=d\alpha_p/d\nu_p$ and $d\alpha_p/dS$ vanish on
approach to the coordinate strata for $p>2$. Nevertheless the density
of $Y=(|X_i|^p)_i$ with respect to Lebesgue measure on the simplex is
proportional to $\prod_iY_i^{\beta_{n,p}-1}$ and is unbounded at its
boundary for every $p>1$, since
\[
 \frac1{n+1}<\beta_{n,p}<\frac n{n+1}<1.
\]
There is no contradiction: the transformation from the boundary to
the simplex also changes the reference measure.

\subsection{A global equality classification within the family}

\begin{lemma}[Regularity of the equilibrium law]\label{lp:lem:flux}
For each fixed $1<p<\infty$, $q_p$ is continuous and strictly positive
on $\partial B_p^n$. In particular, with $m_p:=\min f_p$ and $M_p:=\max f_p$,
one has $0<m_p\le M_p<\infty$ and
\[
 m_p\le f_p(x):=\frac{\dd\mu_p}{\dd\nu_p}(x)
 =\frac{nV_{n,p}}{C_p}\,q_p(x)D_p(x)\le M_p.
\]
\end{lemma}
\begin{proof}
The boundary is $C^{1,\eta}$ for every
$0<\eta<\min\{1,p-1\}$. Apply Lemma~\ref{lem:continuous-flux}
and use the continuous positive factor $D_p$.
\end{proof}

\begin{theorem}[Equilibrium--affine-area rigidity for $\ell_p$ balls]
\label{lp:thm:rigidity}
For $1<p<\infty$,
\[
 \mu_p=\alpha_p\quad\Longleftrightarrow\quad p=2.
\]
The same assertion holds for the affine-normalized equilibrium
probability.
\end{theorem}
\begin{proof}
Suppose that $\mu_p=\alpha_p$. Then $f_p=w_p$ almost everywhere.
Both functions are continuous on each open orthant patch, and cone
probability has a positive density there, so equality holds
pointwise on $\mathcal U_p$. Approach a boundary point with exactly
one zero coordinate through $\mathcal U_p$. For $p>2$, $w_p$ tends
to zero; for $1<p<2$, it tends to infinity. Both conclusions
contradict Lemma~\ref{lp:lem:flux}. At $p=2$ both probabilities are
uniform surface probability. Scalar covariance proves the
affine-normalized assertion.
\end{proof}

This is a classification for the entire one-parameter family. It
does not settle the corresponding global equilibrium--affine-area
equation for arbitrary convex bodies. The proof also explains why
a $C^2_+$ argument cannot simply be applied uniformly in $p$:
curvature vanishes at coordinate strata when $p>2$, and is unbounded
on approach to those strata when $p<2$.

\subsection{Coordinate caps and the actual convexified melt}

The strict convexity and $C^{1,\eta}$ boundary of $B_p^n$ allow
Lemma~\ref{lem:melting} to be applied throughout $1<p<\infty$.
In particular the convexified melting body satisfies, uniformly in $u$,
\begin{equation}\label{lp:eq:support-variation}
 h_{\mathcal M_t(B_p^n)}(u)
 =h_{B_p^n}(u)-t\,h_{B_p^n}(u)f_p(x(u))+o(t),
\end{equation}
and its first volume derivative is $-nV_{n,p}$.
No positive-curvature assumption or convexity of the radial precursor
is used in this assertion.

\begin{proposition}[Exact axial cap and support]\label{lp:prop:axis}
Let $(B_p^n)_\delta$ denote the classical volume floating body,
$0<\delta<V_{n,p}/2$. There is a unique $s\in(0,1)$ with
\begin{equation}\label{lp:eq:axis-cap}
 \delta=V_{n-1,p}\int_{1-s}^{1}(1-r^p)^{(n-1)/p}\dd r,
\end{equation}
and
\begin{equation}\label{lp:eq:axis-support}
 h_{(B_p^n)_\delta}(e_1)=1-s.
\end{equation}
Consequently, with
\[
 \eta_{n,p}=\frac{p}{n+p-1},\qquad
 d_{n,p}=\frac1p
 \left(\frac{n+p-1}{V_{n-1,p}}\right)^{p/(n+p-1)},
\]
one has
\begin{equation}\label{lp:eq:axis-asymptotic}
 h_{(B_p^n)_\delta}(e_1)
 =1-d_{n,p}\delta^{\eta_{n,p}}+o(\delta^{\eta_{n,p}}).
\end{equation}
For the frozen melt,
\begin{equation}\label{lp:eq:melt-axis}
 h_{\mathcal M_t(B_p^n)}(e_1)
 =1-\lambda_p t+o(t),\qquad
 \lambda_p=\frac{nV_{n,p}}{C_p}q_p(e_1)>0.
\end{equation}
\end{proposition}

\begin{proof}
The section at coordinate $x_1=r$ is
$(1-|r|^p)^{1/p}B_p^{n-1}$, proving \eqref{lp:eq:axis-cap}.
It is necessary to check that this cutting plane supports the
\emph{intersection} defining the floating body. Put $a=1-s$ and
write $z=(x_2,\ldots,x_n)$,
\[
 R(z)=(1-\|z\|_p^p)^{1/p},\qquad
 L(R,t)=\min\{2R,\max\{0,R-t\}\}.
\]
For $a\ge0$ and every real $v$,
\begin{equation}\label{lp:eq:paired-cap}
 L(R,a-v)+L(R,a+v)\ge2L(R,a).
\end{equation}
This follows directly by considering whether $a\pm v$ belongs to
$[-R,R]$; equivalently, clipping the affine function $R-t$ at
$0$ and $2R$ can only increase its symmetric average about a
nonnegative argument.

Every oriented halfspace through $ae_1$ with positive first
normal component can be written $x_1\ge a-b\cdot z$.
Pair $z$ and $-z$ in its volume integral and use
$R(z)=R(-z)$ and \eqref{lp:eq:paired-cap}. Its intersection with
$B_p^n$ has volume at least the axial cap volume $\delta$.
If the first normal component is nonpositive, this volume is at
least $V_{n,p}/2$ by central symmetry. Since $ae_1\in\operatorname{int}B_p^n$, moving a cutting plane
strictly past this point toward the center increases its cap volume
strictly. It follows that $ae_1$
belongs to every retained $\delta$-halfspace: a cutting plane
strictly before $ae_1$ would cut strictly more than $\delta$.
The axial cutting plane bounds the support from above by $a$.
This proves \eqref{lp:eq:axis-support}.

Since $1-r^p=p(1-r)(1+o(1))$ as $r\uparrow1$,
\[
 \delta\sim
 \frac{V_{n-1,p}p^{(n+p-1)/p}}{n+p-1}
 s^{(n+p-1)/p}.
\]
Inverting gives \eqref{lp:eq:axis-asymptotic}. Finally,
\eqref{lp:eq:support-variation} applies by
Lemma~\ref{lp:lem:flux}; at $e_1$ the support value and $D_p$
both equal one, giving \eqref{lp:eq:melt-axis}.
\end{proof}

\begin{corollary}[Failure of initial synchronization]\label{lp:cor:axis-discrepancy}
Set $\beta_n=2/(n+1)$ and
\[
 c_p=\frac{b_nA_p}{nV_{n,p}},
 \qquad
 b_n=\frac12\left(\frac{n+1}{\omega_{n-1}}\right)^{2/(n+1)}.
\]
For every $0<\delta<V_{n,p}/2$ there is a unique exact
volume-matching time $\tau_p(\delta)>0$ such that
\[
 |\mathcal M_{\tau_p(\delta)}(B_p^n)|=|(B_p^n)_\delta|,
 \qquad \tau_p(\delta)\sim c_p\delta^{\beta_n}.
\]
If $p>2$, the signed axial comparison is
\begin{equation}\label{lp:eq:flat-signed}
 \lim_{\delta\downarrow0}\delta^{-\beta_n}
 \bigl[h_{(B_p^n)_\delta}(e_1)
       -h_{\mathcal M_{\tau_p(\delta)}(B_p^n)}(e_1)\bigr]
 =\lambda_pc_p>0,
\end{equation}
and therefore
\begin{equation}\label{lp:eq:flat-discrepancy}
 \liminf_{\delta\downarrow0}\delta^{-\beta_n}
 d_H\bigl((B_p^n)_\delta,\mathcal M_{\tau_p(\delta)}(B_p^n)\bigr)
 \ge\lambda_pc_p>0.
\end{equation}
If $1<p<2$, then
\begin{equation}\label{lp:eq:singular-signed}
 \lim_{\delta\downarrow0}\delta^{-\eta_{n,p}}
 \bigl[h_{\mathcal M_{\tau_p(\delta)}(B_p^n)}(e_1)
       -h_{(B_p^n)_\delta}(e_1)\bigr]
 =d_{n,p}>0,
\end{equation}
so
\begin{equation}\label{lp:eq:singular-discrepancy}
 \liminf_{\delta\downarrow0}\delta^{-\eta_{n,p}}
 d_H\bigl((B_p^n)_\delta,\mathcal M_{\tau_p(\delta)}(B_p^n)\bigr)
 \ge d_{n,p}>0,
\end{equation}
and therefore the left side of \eqref{lp:eq:flat-discrepancy}
with $\liminf$ replaced by $\lim$ is $+\infty$.
For $p=2$ the exactly volume-matched bodies coincide for every
$0<\delta<V_{n,2}/2$.
\end{corollary}
\begin{proof}
Lemma~\ref{lp:lem:flux} gives, for $s>0$,
\[
 e^{-sM_p}\mathcal M_t(B_p^n)
 \subset\mathcal M_{t+s}(B_p^n)
 \subset e^{-sm_p}\mathcal M_t(B_p^n).
\]
The volume is consequently continuous and strictly decreasing from
$V_{n,p}$ to zero. The centrally symmetric floating body has
positive volume for $\delta<V_{n,p}/2$: its continuous directional
cutoffs are all strictly positive. This proves existence and
uniqueness of the exact matching time.
The floating-volume theorem for arbitrary convex bodies
\cite[Thm.~1]{SchuettWerner1990}, together with
\eqref{lp:eq:affine-area}, gives
\[
 V_{n,p}-|(B_p^n)_\delta|
 =b_nA_p\delta^{\beta_n}+o(\delta^{\beta_n}).
\]
Lemma~\ref{lem:melting} gives
$V_{n,p}-|\mathcal M_t(B_p^n)|=nV_{n,p}t+o(t)$,
so inversion at zero proves
$\tau_p(\delta)\sim c_p\delta^{\beta_n}$. Now
\[
 \eta_{n,p}-\beta_n
 =\frac{(p-2)(n-1)}{(n+p-1)(n+1)}.
\]
For $p>2$ the floating axial recession is $o(\delta^{\beta_n})$,
whereas the melting axial recession is
$\lambda_pc_p\delta^{\beta_n}+o(\delta^{\beta_n})$.
For $p<2$ the melting axial recession is
$o(\delta^{\eta_{n,p}})$ and the floating recession has the
positive leading coefficient $d_{n,p}$.
The Hausdorff distance is bounded below by the absolute difference
of support values in the direction $e_1$.
At $p=2$ both families consist of concentric Euclidean balls, so
equal volume gives equality of bodies.
\end{proof}

The axial asymptotics change regime at the Euclidean exponent $p=2$.

\subsection{Terminal geometry and homothety}

With $f_p$ as above define
\[
 m_p=\min_{\partial B_p^n}f_p,\qquad
 Z_p=\{x\in\partial B_p^n:f_p(x)=m_p\},\qquad
 Q_p=\conv Z_p.
\]
Scalar covariance and similarity invariance give
\[
 \mathcal M_t(B_p^n)=\conv\bigl(\{0\}\cup
       \{e^{-tf_p(x)}x:x\in\partial B_p^n\}\bigr).
\]
The terminal comparison of Section~\ref{sec:rigidity} applies,
since $B_p^n$ is centrally symmetric and $C^{1,\eta}$ for some
$\eta>0$. Its symmetry yields more: the terminal hull cannot
collapse to a lower-dimensional set.

\begin{theorem}[$\ell_p$ terminal geometry]
\label{thm:lp-terminal}
Let $n\ge3$ and $1<p<\infty$.
\begin{enumerate}[label=(\roman*)]
\item The body $\mathcal M_t(B_p^n)$ is homothetic to $B_p^n$ for
some $t>0$ if and only if $p=2$.
\item The terminal body $Q_p$ has nonempty interior. Writing
$R_p=\max_{x\in Q_p}\lVert x\rVert_2$, one has
\begin{equation}\label{eq:lp-terminal-roundness}
 \frac{R_p}{\sqrt n}B_2^n\subset Q_p\subset R_pB_2^n.
\end{equation}
Moreover,
\begin{equation}\label{eq:lp-terminal-volume}
 |\mathcal M_t(B_p^n)|
 =e^{-nm_pt}\bigl(|Q_p|+o(1)\bigr)
 \qquad(t\to\infty).
\end{equation}
\item If $p\ne2$, then $0<m_p<1$ and
\[
 \frac{|\mathcal M_t(B_p^n)|}{e^{-nt}|B_p^n|}\longrightarrow\infty.
\]
\item Let $\delta_p(t)$ be the unique exact volume match with
$(B_p^n)_{\delta_p(t)}$. The limit
\begin{equation}\label{eq:lp-terminal-gap}
 \lim_{t\to\infty}
 \frac{d_H(\mathcal M_t(B_p^n),(B_p^n)_{\delta_p(t)})}
 {|\mathcal M_t(B_p^n)|^{1/n}}
 =d_H\!\left(
   \frac{Q_p}{|Q_p|^{1/n}},
   \frac{(IB_p^n)^\circ}{|(IB_p^n)^\circ|^{1/n}}
        \right)
\end{equation}
is finite, and is strictly positive exactly when $p\ne2$.
For $p=2$, the matched families agree at every time.
\end{enumerate}
\end{theorem}

\begin{proof}
Let $\mathcal H_n$ be the group of signed permutation matrices.
Uniqueness of the capacitary potential gives
$f_p(Tx)=f_p(x)$ for $T\in\mathcal H_n$. Hence $Z_p$, $Q_p$, and
the whole melting family are invariant under this group.

The function $f_p$ is positive and continuous with cone-probability
mean one. If it were constant, it would equal one, so
Lemma~\ref{lem:rigidity} would make $B_p^n$ an ellipsoid. As observed
in the proof of Corollary~\ref{lp:cor:global-volume}, signed-permutation
symmetry then forces $p=2$. Conversely, $f_2\equiv1$.
Since $B_p^n$ is strictly convex, Theorem~\ref{thm:floating-homothety}
proves the centered snapshot assertion. Both $B_p^n$ and its melting
bodies have the same unique center of symmetry, so permitting a
translation cannot produce another homothety. This proves (i).
Positivity, mean one, and nonconstancy give $0<m_p<1$ for $p\ne2$.

Choose $x\in Z_p$ of maximal Euclidean norm $R_p>0$; this is also
the circumradius of $Q_p$. For a unit vector $u$, averaging over
independent sign changes and then permutations gives
\[
 \frac1{|\mathcal H_n|}\sum_{T\in\mathcal H_n}
                 (u\cdot Tx)^2=\frac{\lVert x\rVert_2^2}{n}.
\]
The orbit is centrally symmetric, so
\[
 h_{Q_p}(u)\ge\max_{T\in\mathcal H_n}u\cdot Tx
 =\max_{T\in\mathcal H_n}|u\cdot Tx|
 \ge\frac{R_p}{\sqrt n}.
\]
This proves \eqref{eq:lp-terminal-roundness}, in particular
$|Q_p|>0$. The terminal Hausdorff convergence
$e^{m_pt}\mathcal M_t(B_p^n)\to Q_p$ and continuity of volume give
\eqref{eq:lp-terminal-volume}. Its quotient by $e^{-nt}|B_p^n|$
tends to infinity when $m_p<1$, proving (iii).

Apply Corollary~\ref{cor:terminal-volume-matching}.
Its degenerate alternative cannot occur because $|Q_p|>0$.
The finite gap vanishes exactly for ellipsoids, hence exactly for
$p=2$. This proves (iv).
\end{proof}

\begin{corollary}[Non-strict convexity of non-Euclidean terminal profiles]
\label{lp:cor:terminal-not-strictly-convex}
Let $n\ge3$ and $1<p<\infty$, $p\ne2$. Then the terminal
body $Q_p$ is not strictly convex. In particular, it cannot be
homothetic to $B_q^n$ for any $1<q<\infty$; hence the identity
$Q_p=cB_{p^*}^n$, where $p^*=p/(p-1)$, fails for every such $p$.
\end{corollary}
\begin{proof}
By Theorem~\ref{thm:lp-terminal}, $Q_p=\conv Z_p$ is a
full-dimensional convex body and contains the origin in its
interior. The set $Z_p$ is compact and contained in
$\partial B_p^n$. Suppose $Q_p$ were strictly convex. Every point
of $\partial Q_p$ would then be an extreme point of $Q_p$.
Since every extreme point of the convex hull of a compact set
belongs to that set, it follows that
\[
 \partial Q_p\subseteq Z_p\subseteq\partial B_p^n.
\]
Every ray from the origin meets the boundaries of the two
full-dimensional convex bodies $Q_p$ and $B_p^n$ in exactly one
point. The inclusion therefore implies $Q_p=B_p^n$, whence
$Z_p=\partial B_p^n$ and $f_p$ is constant. By the
equilibrium--cone rigidity statement, Lemma~\ref{lem:rigidity},
$B_p^n$ must be a Euclidean ball, which is possible only for
$p=2$. This contradiction proves the first assertion.
Every $B_q^n$ with $1<q<\infty$ is strictly convex, so the
remaining assertions follow.
\end{proof}

\begin{remark}[What symmetry determines, and what it does not]
The group argument proves a nondegenerate terminal shape without
locating any minimizer of the equilibrium-to-cone ratio. In particular,
no assertion is made that $Z_p$ consists of axis points or of
diagonal points. Such a location statement would require a separate
potential-theoretic argument. Formula~\eqref{eq:lp-terminal-volume}
also leaves $m_p$ implicit. It is a genuine asymptotic statement,
not an explicit formula for the equilibrium charge on $B_p^n$.

The same group estimate applies to every time slice of melting
and floating. After volume normalization each circumradius is
at most $\sqrt n\,|B_2^n|^{-1/n}$. Since both bodies contain the
origin, their Hausdorff distance is at most the larger circumradius.
Thus the left-hand side of \eqref{eq:lp-terminal-gap}, before taking
the limit, is bounded by $\sqrt n\,|B_2^n|^{-1/n}$ for all $t>0$.
\end{remark}

\subsection{Terminal profiles of the polytopal endpoints}
\label{lp:subsec:terminal-endpoints}

The principal result of this subsection is an exact geometric
identification, rather than merely the existence of a rescaled
limit: cube and crosspolytope exchange roles at terminal time, up
to a scalar factor. We first establish the general essential-minimum
limit and then locate its minimizing sets by a strict flux comparison.

The limiting cases $B_1^n$ and $B_\infty^n$ have nonsmooth boundaries,
so the continuous-density version of the terminal theorem cannot be
applied directly.  Nevertheless, the essential-support definition
\eqref{eq:convhull} permits a terminal limit without assuming
boundary regularity.  This distinguishes the trivial shrinkage to the origin from the
nontrivial limiting shape obtained by exponential rescaling.

Let $P$ be either $B_1^n$ or $B_\infty^n$.  Signed-permutation symmetry
makes its covariance matrix a scalar multiple of the identity. Thus
$|P|^{-1/n}P$ is isotropic and, by similarity covariance,
the physical equilibrium-to-cone ratio
\[
  f_P=\frac{d\mu_P}{d\nu_P}
\]
is the frozen ratio in the affinely normalized melting construction,
also in the original coordinates of $P$.  Put
\[
 m_P=\operatorname*{ess\,inf}_{\partial P} f_P,
 \qquad
 S_{P,k}=\operatorname{supp}\bigl(
       \mathbf1_{\{f_P<m_P+1/k\}}\nu_P\bigr),
 \quad k\ge1,
\]
and define the \emph{essential minimum set} and its convex hull by
\begin{equation}\label{lp:eq:endpoint-essential-minimum}
 Z_P=\bigcap_{k\ge1}S_{P,k},\qquad Q_P=\conv Z_P.
\end{equation}
The sets $S_{P,k}$ are nonempty, nested compact subsets of
$\partial P$, so $Z_P$ is nonempty and compact.  These definitions
use only the equivalence class of $f_P$ and are independent of its
values on sets of cone measure zero.

\begin{lemma}[Essential-minimum limit for the polytopal endpoints]
\label{lp:lem:endpoint-laplace}
For $P\in\{B_1^n,B_\infty^n\}$,
\begin{equation}\label{lp:eq:endpoint-laplace}
 e^{m_Pt}\mathcal M_t(P)\longrightarrow Q_P
 \qquad(t\to\infty)
\end{equation}
in the Hausdorff metric.  The body $Q_P$ is centrally symmetric,
invariant under signed coordinate permutations and has nonempty
interior, and $0<m_P<1$.  If $R_P=\max_{x\in Q_P}\lVert x\rVert_2$, then
\begin{equation}\label{lp:eq:endpoint-orbit-inclusions}
 \frac{R_P}{\sqrt n}B_2^n\subset Q_P\subset R_PB_2^n.
\end{equation}
In particular,
\begin{equation}\label{lp:eq:endpoint-volume}
 |\mathcal M_t(P)|=e^{-nm_Pt}(|Q_P|+o(1)).
\end{equation}
\end{lemma}

\begin{proof}
The density $f_P$ is positive and finite $\nu_P$-almost everywhere.
By Lemma~\ref{lem:flux} it has a strictly positive essential lower
bound.  Since $\int f_P\,d\nu_P=1$, its essential infimum is at
most one.  Equality would imply $f_P=1$ almost everywhere and
$\mu_P=\nu_P$, which by Lemma~\ref{lem:rigidity} would make $P$
an ellipsoid.  Neither of the two polytopes is an ellipsoid;
hence $0<m_P<1$.
For $u\in\Sph^{n-1}$, the support-function formula in the
proof of Theorem~\ref{thm:global} gives
\[
 h_t(u):=h_{e^{m_Pt}\mathcal M_t(P)}(u)
 =\operatorname*{ess\,sup}_{x\in\partial P}
  e^{-t(f_P(x)-m_P)}\langle x,u\rangle_+,
 \qquad a_+=\max\{a,0\}.
\]
Fix $k\ge1$.  On $\{f_P\ge m_P+1/k\}$ the displayed
integrand is at most $R(P)e^{-t/k}$, where
$R(P)=\max_{x\in P}\lVert x\rVert_2$; on the complementary set it is
bounded by $\langle x,u\rangle_+$.  Consequently
\[
 \limsup_{t\to\infty}h_t(u)
 \le h_{\conv(\{0\}\cup S_{P,k})}(u).
\]
As $k\to\infty$, the supports of these nested nonempty compact
sets converge pointwise to the support of
$\conv(\{0\}\cup Z_P)$.

For the reverse inequality, fix $z\in Z_P$ and an arbitrary
neighborhood $U$ of $z$.  Choose $k(t)=\lceil t^2\rceil+1$.
The definition of support ensures
$\nu_P(U\cap\{f_P<m_P+1/k(t)\})>0$ for every $t>0$.
On this set the exponential factor is at least
$e^{-t/k(t)}$, which tends to one.  Shrinking $U$ towards $z$
gives
\[
 \liminf_{t\to\infty}h_t(u)\ge\langle z,u\rangle_+.
\]
Take the supremum over $z\in Z_P$.  This proves pointwise
convergence of support functions.  The rescaled bodies all lie in
$P$ because $f_P\ge m_P$ almost everywhere.  Their support
functions are therefore uniformly Lipschitz on the sphere, so the
convergence is uniform and gives Hausdorff convergence to
$\conv(\{0\}\cup Z_P)$.

Uniqueness of the equilibrium measure and invariance of cone
probability show that $f_P$, and hence every $S_{P,k}$ and $Z_P$,
is invariant (up to null sets) under the signed-permutation group
$\mathcal H_n$.  Thus $Z_P=-Z_P$, so $0\in Q_P$ and the limiting
hull above is $Q_P$.  Choose $z\in Z_P$ with $\lVert z\rVert_2=R_P>0$.
For any unit vector $u$,
\[
 \frac1{|\mathcal H_n|}\sum_{T\in\mathcal H_n}
       \langle u,Tz\rangle^2=\frac{R_P^2}{n}.
\]
Since the orbit is centrally symmetric, its convex hull has
support at least $R_P/\sqrt n$ in every unit direction.  This
yields \eqref{lp:eq:endpoint-orbit-inclusions} and $|Q_P|>0$.
Volume continuity under Hausdorff convergence proves
\eqref{lp:eq:endpoint-volume}.
\end{proof}

The preceding lemma separates the terminal limit from the problem of
locating the minima of the equilibrium-to-cone density. The latter is
solved on the open facets by reflection and the maximum principle.
A uniform separation estimate is then needed to prevent near-minimizers
from accumulating at edges or vertices. These two steps identify the
essential minimum set without assigning any value to the flux on the
lower-dimensional facet skeleton.

\begin{lemma}[Strict reflection comparison for the flux]
\label{lp:lem:endpoint-reflection}
Let $P\subset\R^n$, $n\ge3$, be a convex body invariant under the
reflection $R_0$ across $v^\perp$, where $\lVert v\rVert_2=1$.  For $c>0$ let
\[
 R_cx=x-2(\langle x,v\rangle-c)v.
\]
Suppose that $F$ is a facet of $P$ with outer unit normal $n_F$
satisfying $\langle n_F,v\rangle=0$. If
$y,R_cy\in F^\circ$ and $\langle y,v\rangle>c$, then
\begin{equation}\label{lp:eq:flux-reflection}
 q_P(y)>q_P(R_cy),
\end{equation}
where $q_P=-\partial_{n_F}U_P$ is the exterior Newtonian flux on
$F^\circ$.
\end{lemma}

\begin{proof}
Put $w=1-U_P$ in the exterior of $P$ and extend $w$ by zero on
$P$. Thus $w$ is positive and harmonic outside $P$, vanishes
continuously on its boundary, and tends to one at infinity. The
reflection symmetry and convexity of $P$ imply the cap-inclusion
property
\begin{equation}\label{lp:eq:reflected-cap-inclusion}
 R_c\bigl(P\cap\{\langle x,v\rangle>c\}\bigr)\subset P.
\end{equation}
Indeed, every nonempty section of $P$ along a line parallel to $v$
is, by convexity and $R_0$-symmetry, an interval centered at its
intersection with $v^\perp$. For $s>c>0$ one has $|2c-s|<s$,
which proves the inclusion section by section.

Let
\[
 \Omega_c=\{\langle x,v\rangle>c\}\setminus R_cP.
\]
Because $P$ is invariant under $R_0$, one has
$R_cP=P+2cv$. If $x\in\Omega_c$, then $R_cx\notin P$ by the
definition of $\Omega_c$; moreover, the cap inclusion
\eqref{lp:eq:reflected-cap-inclusion} implies $x\notin P$.
Thus both terms in
\[
 H_c(x)=w(x)-w(R_cx)
\]
are evaluated in the exterior of $P$, and $H_c$ is harmonic
in $\Omega_c$. On its boundary in the reflection plane
we have $H_c=0$. On the part lying in $\partial(R_cP)$ we have
$w(R_cx)=0$ and $w(x)\ge0$, so $H_c\ge0$ there as well. Finally,
$H_c(x)\to0$ as $\lVert x\rVert_2\to\infty$. The maximum principle gives
$H_c\ge0$ in $\Omega_c$.

The domain $\Omega_c$, the exterior of a compact convex set within
an open halfspace, is connected. Moreover, the inequality is strict
somewhere on its boundary: a point of $R_cP=P+2cv$ maximizing
$\langle x,v\rangle$ lies strictly beyond the corresponding support
plane of $P$ and therefore has $w(x)>0$. By the strong maximum
principle, $H_c>0$ throughout $\Omega_c$.

Both $y$ and $R_cy$ lie in the relative interior of the same flat
facet, and $R_c$ preserves its supporting hyperplane because
$v\perp n_F$. Consequently, near $y$ the function $H_c$ is smooth
up to the flat boundary patch, vanishes on that patch, and is
strictly positive on the exterior side. The Hopf boundary lemma
therefore yields
\[
 0<\partial_{n_F}H_c(y)
   =\partial_{n_F}w(y)-\partial_{n_F}w(R_cy)
   =q_P(y)-q_P(R_cy),
\]
which is~\eqref{lp:eq:flux-reflection}.
\end{proof}

\begin{lemma}[The unique facet minima]
\label{lp:lem:endpoint-facet-minima}
On each facet of $B_\infty^n$, the Newtonian flux $q_{B_\infty^n}$
has its unique minimum at the facet center. On each facet of
$B_1^n$, the flux $q_{B_1^n}$ has its unique minimum at the facet
barycenter. Moreover, on either polytope, for every $\varepsilon>0$
there is $\delta_\varepsilon>0$ such that on every relative facet
interior,
\begin{equation}\label{lp:eq:endpoint-uniform-separation}
 \operatorname{dist}(x,\mathcal C_P)\ge\varepsilon
 \quad\Longrightarrow\quad
 q_P(x)\ge q_P(c_F)+\delta_\varepsilon,
\end{equation}
where $\mathcal C_P$ denotes the set of all facet centers and
$c_F$ is the center of the facet containing $x$. The facet-center
flux is independent of $F$ by symmetry.
\end{lemma}

\begin{proof}
For the cube, by sign changes and coordinate permutations it
suffices to consider the facet
\[
 F=\{x_1=1,\ |x_j|<1\ (2\le j\le n)\}.
\]
Fix $j\ge2$. Reflection across $x_j=0$ preserves $B_\infty^n$
and is tangent to $F$. By Lemma~\ref{lp:lem:endpoint-reflection},
replacing $x_j$ by a number with strictly smaller absolute value,
without changing the other coordinates, strictly decreases $q_P$.
Repeatedly decreasing the absolute values of $x_2,\ldots,x_n$
shows that $e_1$ is the unique minimum on this facet. At the endpoint
of a coordinate reduction, where the auxiliary reflecting plane would
have $c=0$, the comparison follows by continuity from reductions with
$c>0$; strictness between the original point and the endpoint follows
by inserting any strictly intermediate reduction.
If $\lVert x-e_1\rVert_2\ge\varepsilon$, at least one tangential coordinate has
absolute value at least $\varepsilon/\sqrt{n-1}$. Decrease that
coordinate to a fixed $\rho\in(0,\min\{1,\varepsilon/\sqrt{n-1}\})$
and all other tangential coordinates to zero. The reflection
comparison gives
$q_P(x)\ge q_P(e_1+\rho e_2)>q_P(e_1)$, proving the uniform
separation for the cube.

For the crosspolytope we may restrict to the positive facet
\[
 F=\bigl\{x_i>0,\ \sum_{i=1}^n x_i=1\bigr\},
 \qquad b=(1/n,\ldots,1/n).
\]
For $i\ne j$, reflection across $x_i=x_j$ preserves $B_1^n$;
its normal is $v=(e_i-e_j)/\sqrt2$, tangent to $F$. Thus, whenever
$x_i>x_j$, Lemma~\ref{lp:lem:endpoint-reflection} shows that a
positive transfer $x_i\mapsto x_i-s$, $x_j\mapsto x_j+s$ with
$0<s<(x_i-x_j)/2$ strictly decreases the flux. The endpoint
$s=(x_i-x_j)/2$ follows by continuity, with strict decrease from
the original point obtained by passing through an intermediate
transfer. Hence the same strict ordering holds for the full
coordinate equalization. Starting from any
$x\ne b$, repeatedly transfer mass from a coordinate above $1/n$
to one below $1/n$, stopping when one of the two reaches $1/n$.
Each transfer stays within $F$, strictly decreases the flux, and
fixes at least one additional coordinate at $1/n$. After finitely
many steps we reach $b$. Hence $b$ is the unique minimum.

For the uniform separation, fix $\varepsilon>0$ and take
$x\in F$ with $\lVert x-b\rVert_2\ge\varepsilon$. Put
\[
  y=b+\frac{\varepsilon}{2\lVert x-b\rVert_2}(x-b).
\]
Every coordinate of $y$ is at least $1/(2n)$ and
$\lVert y-b\rVert_2=\varepsilon/2$. We verify the required finite-transfer
comparison directly. Starting from $z=x$, choose any unmatched
coordinates with $z_i>y_i$ and $z_j<y_j$, and transfer
$s=\min\{z_i-y_i,y_j-z_j\}$ from $i$ to $j$.
Because $y$ lies on the segment from $x$ to $b$, every such donor
has $y_i\ge1/n$ and every such recipient has $y_j\le1/n$;
these properties persist because no transfer crosses a target value.
Consequently
\[
 z_i-z_j=(z_i-y_i)+(y_i-y_j)+(y_j-z_j)\ge2s,
\]
so each transfer is in the range of the comparison already proved
and cannot increase $q_P$. It stays in $F$ and fixes at least one
additional coordinate at its target. The equal coordinate sums
therefore give $z=y$ after finitely many steps, proving
$q_P(x)\ge q_P(y)$ without a regularity assumption at the skeleton.
The points $y$ belong to a compact subset of $F$ separated from
$b$; continuity and strict minimality there give
$q_P(y)\ge q_P(b)+\delta_\varepsilon$ for some
$\delta_\varepsilon>0$. Symmetry gives the assertion on every
facet. No value of the flux on the lower-dimensional skeleton is
needed in this argument.
\end{proof}

\begin{theorem}[Exact terminal duality for the cube and crosspolytope]
\label{lp:thm:endpoint-duality}
For every $n\ge3$, the essential minimum sets of the frozen
melting density on the two polytopal members of the $\ell_p$ family
are exactly the facet-center sets:
\[
 Z_{B_\infty^n}=\{\pm e_1,\ldots,\pm e_n\},
 \qquad
 Z_{B_1^n}=\left\{\frac1n(\varepsilon_1,\ldots,\varepsilon_n):
             \varepsilon_i\in\{-1,1\}\right\}.
\]
Consequently their terminal shapes are the scaled polar bodies,
\begin{equation}\label{lp:eq:endpoint-exact-profiles}
 Q_\infty:=Q_{B_\infty^n}=B_1^n,
 \qquad
 Q_1:=Q_{B_1^n}=\frac1n B_\infty^n,
\end{equation}
and the Hausdorff limits are
\begin{equation}\label{lp:eq:endpoint-exact-limits}
 e^{m_\infty t}\mathcal M_t(B_\infty^n)\longrightarrow B_1^n,
 \qquad
 e^{m_1t}\mathcal M_t(B_1^n)\longrightarrow\frac1n B_\infty^n.
\end{equation}
In particular,
\begin{equation}\label{lp:eq:endpoint-exact-volume}
 \begin{aligned}
 |\mathcal M_t(B_\infty^n)|
   &=e^{-nm_\infty t}\left(\frac{2^n}{n!}+o(1)\right),\\
 |\mathcal M_t(B_1^n)|
   &=e^{-nm_1t}\left(\frac{2^n}{n^n}+o(1)\right).
 \end{aligned}
\end{equation}
After normalizing to fixed positive volume, neither melting family
converges to a Euclidean ball.
\end{theorem}

\begin{proof}
On the relative interior of any facet of either polytope,
$\langle x,n_F\rangle$ is constant and strictly positive. The
relation between equilibrium and cone probabilities therefore gives
\[
 f_P(x)=\frac{n|P|}{\Capacity(P)}
       \frac{q_P(x)}{\langle x,n_F\rangle}.
\]
It follows that, on every facet interior, minimizing $f_P$ is
equivalent to minimizing $q_P$. The unique minima found in
Lemma~\ref{lp:lem:endpoint-facet-minima} have the same value on all
facets by signed-permutation symmetry. Since cone probability has a
strictly positive density on every facet interior, the essential
minimum $m_P$ equals this common value of $f_P$.

The uniform separation~\eqref{lp:eq:endpoint-uniform-separation},
together with the fact that $f_P$ is a fixed positive multiple of
$q_P$ on each facet, shows that no point away from a facet center
belongs to every essential near-minimum support $S_{P,k}$. In particular, the finite set of facet centers has
positive distance from the lower-dimensional facet skeleton, so the
uniform separation excludes possible minimizing sequences
approaching an edge or a vertex. Every facet center belongs to each
$S_{P,k}$ by continuity on that facet and strict minimality. Thus
$Z_P$ is exactly the asserted finite set of centers.

Taking convex hulls proves~\eqref{lp:eq:endpoint-exact-profiles}.
Lemma~\ref{lp:lem:endpoint-laplace} then gives the two Hausdorff
limits and, by volume continuity, the asymptotic
formulas~\eqref{lp:eq:endpoint-exact-volume}. Both limiting bodies
are polytopes with nonempty interior and are not Euclidean balls.
The corresponding fixed-volume normalizations converge to
positive scalar multiples of those polytopes, proving the final
assertion.
\end{proof}

\begin{remark}[What remains implicit]
The terminal shapes in~\eqref{lp:eq:endpoint-exact-profiles} are
explicit, but the decay exponents $m_1$ and $m_\infty$ still depend
on the Newtonian fluxes at the facet centers; no closed formulas for
these exponents are claimed. The theorem concerns the terminal
rescaling, not a homothetic identity at finite positive time, and
it establishes no quantitative rate of approach to the terminal
bodies.
\end{remark}

The two polytopal endpoints and the Euclidean member suggest a more
specific terminal-shape question for the smooth $\ell_p$ family.
By Corollary~\ref{lp:cor:terminal-not-strictly-convex}, it cannot be
a duality law involving the strictly convex balls $B_{p^*}^n$.
The following alternative is consistent with the known endpoint
profiles but remains open for $p\ne2$.

\begin{conjecture}[Axial--diagonal dichotomy for terminal melting]
\label{lp:conj:axial-diagonal}
For every $n\ge3$ and $1<p<\infty$, $p\ne2$, the complete
minimum set of $f_p=d\mu_p/d\nu_p$ on $\partial B_p^n$ is
\[
 Z_p=\begin{cases}
 n^{-1/p}\{(\varepsilon_1,\ldots,\varepsilon_n):
                  \varepsilon_i\in\{-1,1\}\},&1<p<2,\\
 \{\pm e_1,\ldots,\pm e_n\},&2<p<\infty.
 \end{cases}
\]
Consequently, the predicted terminal bodies would be
\[
 Q_p=\begin{cases}
 n^{-1/p}B_\infty^n,&1<p<2,\\
 B_1^n,&2<p<\infty.
 \end{cases}
\]
\end{conjecture}

\begin{remark}[Geometric equivalence and perturbative motivation]
The two parts of Conjecture~\ref{lp:conj:axial-diagonal} can be
formulated either as descriptions of the minimum sets or as
identities for the terminal bodies. Indeed, every extreme point
of $Q_p=\conv Z_p$ belongs to $Z_p\subset\partial B_p^n$.
If $Q_p=n^{-1/p}B_\infty^n$, its vertices are therefore in
$Z_p$, while $Z_p\subset \partial B_p^n\cap n^{-1/p}B_\infty^n$
forces every $|x_i|=n^{-1/p}$.
If $Q_p=B_1^n$, its vertices are in $Z_p$, while
$Z_p\subset\partial B_p^n\cap B_1^n$ forces $x=\pm e_i$.
Conversely, each asserted minimum set has the indicated convex
hull. Thus determining the minimum locations is exactly the
missing potential-theoretic step.

There is a first-order indication in favor of this dichotomy.
The uniform expansion in the proof of
Corollary~\ref{lp:cor:penalty-terminal-rate} has the form
$f_{2+\varepsilon}(\rho_\varepsilon(\theta)\theta)
=1+\varepsilon F(\theta)+O_{C^0}(\varepsilon^2)$, where
$F=(\Lambda-nI)H+2\overline H$. By the degree-four calculation
in the proof of Proposition~\ref{lp:prop:quadratic-penalty},
its degree-four harmonic component is
\[
  \Pi_4F(\theta)=-\frac{n+6}{12}
       \left(\sum_{i=1}^n\theta_i^4-\frac3{n+2}\right).
\]
This component favors the coordinate axes for $\varepsilon>0$
and the equal-modulus diagonals for $\varepsilon<0$.
However, $F$ also has higher-degree components; this observation
does not identify the global minima of $F$, much less those of
$f_p$ for an entire interval of $p$.
In particular, no terminal shape in
Conjecture~\ref{lp:conj:axial-diagonal} is claimed as a theorem.
\end{remark}

\subsection{Boundary sampling and the approximation penalty}

\begin{proposition}[Finite strict penalty for every $p>1$]
\label{lp:prop:penalty}
For $\gamma=(n+1)/(n-1)$ define
\begin{equation}\label{lp:eq:penalty}
 \mathscr R_p
 =\int\left(\frac{\dd\alpha_p}{\dd\mu_p}\right)^\gamma\dd\mu_p
 =\int w_p^\gamma f_p^{1-\gamma}\dd\nu_p.
\end{equation}
Then $\mathscr R_p<\infty$ for every $1<p<\infty$, and
\[
 \mathscr R_p=1\quad\Longleftrightarrow\quad p=2.
\]
Equivalently,
\begin{equation}\label{lp:eq:coefficient-functional}
 \int_{\partial B_p^n}
 \kappa_p^{1/(n-1)}\varphi_p^{-2/(n-1)}\dd S
 =A_p^\gamma\mathscr R_p.
\end{equation}
\end{proposition}
\begin{proof}
Lemma~\ref{lp:lem:flux} reduces finiteness to
$\int W_p^\gamma\dd\nu_p<\infty$. The corresponding Dirichlet
moment has parameter
\[
 \zeta_{n,p}=\frac1p+\frac{p-2}{p(n-1)}
 =\frac{n+p-3}{p(n-1)}>0.
\]
More explicitly,
\[
 \int w_p^\gamma\dd\nu_p
 =Z_{n,p}^{-\gamma}
 \frac{\Gamma(n/p)}{\Gamma(n\zeta_{n,p})}
 \left(\frac{\Gamma(\zeta_{n,p})}{\Gamma(1/p)}\right)^n.
\]
Since $\int(\dd\alpha_p/\dd\mu_p)\dd\mu_p=1$, strict Jensen
inequality gives $\mathscr R_p\ge1$, with equality exactly when
$\alpha_p=\mu_p$. Apply Theorem~\ref{lp:thm:rigidity}.
The last identity follows by writing
$\dd\alpha_p/\dd S=\kappa_p^{1/(n+1)}/A_p$.
\end{proof}

The finite integral in Proposition~\ref{lp:prop:penalty} has the
boundary-approximation interpretation throughout the finite $\ell_p$
family. We prove a sampling theorem that also covers the actual
probability $\alpha_p$ from Proposition~\ref{lp:prop:affine}, including
its vanishing or unbounded surface density at coordinate strata.

The purpose is to compare the expected volume errors of two actual
sampling procedures on $B_p^n$, with the same number of independent
points. This makes $\mathscr R_p$ the approximation cost of using the
initial equilibrium law instead of affine-area probability. Establishing
the comparison throughout $1<p<\infty$ also gives the quadratic
expansion at $p=2$ its sampling interpretation from both sides,
despite the different curvature and density behavior there.

Throughout the proof put
\[
 K=B_p^n,\qquad d=n-1,\qquad \gamma=\frac{n+1}{n-1},\qquad
 h(x)=\langle x,\mathbf n(x)\rangle=\frac1{D_p(x)}.
\]
The last identity and the curvature formula are
\eqref{lp:eq:geometry}; in particular $h$ is bounded above and below
by positive constants. For a probability $\lambda$ on $\partial K$,
write $P_N^\lambda$ for the convex hull of $N$ independent samples
with that law. The constant $c_n$ is the dimensional constant in
\eqref{eq:classical-random}.

\begin{theorem}[Boundary sampling for every finite $p>1$]
\label{lp:sample:thm:all-p}
Fix $n\ge3$ and $1<p<\infty$.
\begin{enumerate}[label=\textup{(\roman*)},leftmargin=*]
\item For every strictly positive continuous surface probability
 density $\varphi$ on $\partial B_p^n$,
\begin{equation}\label{lp:sample:eq:positive-asymptotic}
 \lim_{N\to\infty}N^{2/d}
 \bigl(V_{n,p}-\mathbb E|P_N^{\varphi\dd S}|\bigr)
 =c_n\int_{\partial B_p^n}
       \kappa_p^{1/d}\varphi^{-2/d}\dd S<\infty.
\end{equation}
\item For independent samples from $\alpha_p$ itself,
\begin{equation}\label{lp:sample:eq:affine-asymptotic}
 \lim_{N\to\infty}N^{2/d}
 \bigl(V_{n,p}-\mathbb E|P_N^{\alpha_p}|\bigr)
 =c_n A_p^\gamma.
\end{equation}
\end{enumerate}
\end{theorem}

For $p\ge2$, part (i) is covered by the rolling-ball theorem
\cite[Theorem~1.2]{BoroFodorHug2013}, because $\partial B_p^n$ is
$C^2$. The proof below also handles $1<p<2$ and the singular behavior
of the affine-area density. It uses that density directly, with no
exchange of a density-regularization limit and $N\to\infty$.

\paragraph{Uniform radial graphs and empty boundary patches}

In the estimates on $B_p^n$, constants denoted by $c,C$ may change
from line to line and depend only on $n,p$ and the fixed sampling
law, unless stated otherwise. They never depend on $x,t,N$.
The auxiliary lemmas below specify their dependence on the bodies
and fixed geometric parameters occurring in their statements.

We use finitely many signed-permutation charts in which the
distinguished coordinate satisfies
\begin{equation}\label{lp:sample:eq:largest-coordinate}
 x_n=\max_i|x_i|\ge n^{-1/p}.
\end{equation}
Thus any point can be moved into such a chart by an orthogonal signed
permutation. Define $F:\R^n\to\R$ by $F(y)=\sum_{j=1}^n|y_j|^p$
and set, for $i\le d$,
\[
 \beta_i=\frac{F_i(x)}{F_n(x)},\qquad
 E_i=e_i-\beta_i e_n,\qquad r_i=|x_i|.
\]
Here $|\beta_i|\le1$, and the $E_i$ form a uniformly nondegenerate
basis of the tangent space at $x$.

\begin{lemma}[Uniform graph estimate]\label{lp:sample:lem:graph}
There are $r_0,c,C>0$ such that, in every chart
\eqref{lp:sample:eq:largest-coordinate}, the boundary near $x$ has the form
\begin{equation}\label{lp:sample:eq:graph}
 X_x(u)=(1-\lambda_x(u))x+\sum_{i=1}^d u_iE_i,
 \qquad \lVert u\rVert_2<r_0,
\end{equation}
where $\lambda_x$ is $C^1$,
$\lambda_x(0)=0$, $D\lambda_x(0)=0$, and $\lambda_x\ge0$.
The surface Jacobian $J_x(u)$ of this parametrization satisfies
$c\le J_x(u)\le C$. If $|u_i|\le s_i$ and the resulting box is
contained in this chart, then
\begin{equation}\label{lp:sample:eq:graph-bound}
 \lambda_x(u)\le
 C\sum_{i=1}^d(r_i+s_i)^{p-2}s_i^2.
\end{equation}
\end{lemma}

\begin{proof}
For every fixed $p>1$ there is $C(p)$ such that
\begin{equation}\label{lp:sample:eq:scalar}
 0\le |a+b|^p-|a|^p-p|a|^{p-2}ab
 \le C(p)(|a|+|b|)^{p-2}b^2.
\end{equation}
The linear term is zero when $a=0$, and the expression on the right
is interpreted as zero when $a=b=0$. For $a\ne0$, homogeneity and a
change of sign reduce the upper estimate to $a=1$. The quotient by
$(1+|b|)^{p-2}b^2$ has finite limits at zero and at infinity and is
bounded on the remaining compact sets. The lower estimate is
convexity. At $a=0$ the upper estimate holds with constant one.
We also record that
\begin{equation}\label{lp:sample:eq:monotone}
 \frac{\dd}{\dd r}\bigl[r^2(a+r)^{p-2}\bigr]
 =r(a+r)^{p-3}(2a+pr)\ge0\qquad(a,r\ge0),
\end{equation}
with the endpoint understood by continuity.

Since $\nabla F(x)\cdot x=p$, the derivative with respect to
$\lambda$ of
$F((1-\lambda)x+\sum u_iE_i)$ equals $-p$ at $(\lambda,u)=(0,0)$.
Uniform continuity of $\nabla F$ on a compact neighborhood gives a
common small cylinder on which this derivative is at most $-p/2$.
The $C^1$ implicit-function theorem, uniformly on the compact family
of charts, gives \eqref{lp:sample:eq:graph}. Tangency and convexity give
$F(x+\sum u_iE_i)\ge1$, so $\lambda_x(u)\ge0$, and integration of
the transverse derivative yields
\begin{equation}\label{lp:sample:eq:lambda-remainder}
 \lambda_x(u)\le C\left[F\left(x+\sum_i u_iE_i\right)-1\right].
\end{equation}
The vectors $x,E_1,\ldots,E_d$ form a basis, so the parametrization
is injective. At $u=0$ its surface Jacobian is
$\sqrt{1+\sum_i\beta_i^2}\in[1,\sqrt n]$.
Uniform $C^1$ control, after shrinking the common cylinder, gives
the stated Jacobian bounds.

Apply \eqref{lp:sample:eq:scalar} with $v=\sum_i u_iE_i$. The linear terms
sum to zero. Since $v_i=u_i$ for $i\le d$, while
$v_n=-\sum_i\beta_i u_i$, and $x_n$ is bounded away from zero,
\[
 F(x+v)-1\le C\sum_{i=1}^d
 \left[(r_i+|u_i|)^{p-2}u_i^2+r_i^{2p-2}u_i^2\right].
\]
The first terms are bounded using \eqref{lp:sample:eq:monotone}.
For $p\ge2$, $r_i^{2p-2}\le(r_i+s_i)^{p-2}$ because $r_i\le1$.
For $1<p<2$, the latter factor is bounded below on the small chart,
whereas $r_i^{2p-2}\le1$. Combining these observations with
\eqref{lp:sample:eq:lambda-remainder} proves \eqref{lp:sample:eq:graph-bound}.
\end{proof}

For a depth $0<t<1$, put $\varepsilon=t^{1/p}$ and choose
\begin{equation}\label{lp:sample:eq:scales}
 s_i=\eta\sqrt t\,(r_i+\varepsilon)^{(2-p)/2},
 \qquad 0<\eta\le1.
\end{equation}
Before fixing $\eta$, the following comparison is uniform in
$r_i\in[0,1]$, small $t$, and $0<\eta\le1$:
\begin{equation}\label{lp:sample:eq:eta-comparison}
 c(p)\eta(r_i+\varepsilon)
 \le r_i+s_i\le C(p)(r_i+\varepsilon).
\end{equation}
Indeed, if $r_i\ge\varepsilon$ then $s_i/r_i\le C(p)\eta$.
If $r_i<\varepsilon$, then $s_i/\varepsilon$ lies between two
positive multiples of $\eta$. Consequently,
\begin{equation}\label{lp:sample:eq:eta-power}
 (r_i+s_i)^{p-2}s_i^2
 \le C(p)\eta^{\min\{p,2\}}t.
\end{equation}
For $p\ge2$ use the upper bound in \eqref{lp:sample:eq:eta-comparison};
for $p<2$ use its lower bound. Choose $\eta>0$ once and for all
so that Lemma~\ref{lp:sample:lem:graph} and \eqref{lp:sample:eq:eta-power} imply
$\lambda_x(u)\le t/4$ whenever $|u_i|\le s_i$.
All the $s_i$ tend to zero uniformly in $x$ as $t\downarrow0$.
There is therefore a common $t_0>0$ for which these boxes lie in the
graph charts and
\begin{equation}\label{lp:sample:eq:small-height}
 0\le\lambda_x(u)\le t/4\qquad(0<t<t_0, |u_i|\le s_i).
\end{equation}

For each sign vector $\sigma\in\{-1,1\}^d$, let
\begin{equation}\label{lp:sample:eq:patches}
 Q_\sigma=\prod_{i=1}^d\sigma_i[s_i/2,s_i],
 \qquad \Gamma_\sigma=X_x(Q_\sigma).
\end{equation}
If $0\in P_N$ and $x_t=(1-t)x\notin P_N$, strict separation gives
a linear functional $\ell$ with
$\sup_{P_N}\ell<\ell(x_t)$, hence $\ell(x)>0$.
Choose $\sigma_i$ to agree with the sign of $\ell(E_i)$, arbitrarily
when it is zero. For every $u\in Q_\sigma$,
\[
 \ell(X_x(u)-x_t)
 =\sum_i u_i\ell(E_i)+(t-\lambda_x(u))\ell(x)>0.
\]
Thus $\Gamma_\sigma$ contains no sample. For any boundary sampling
law $\lambda$ this proves
\begin{equation}\label{lp:sample:eq:empty-patches}
 \Pr_\lambda\{x_t\notin P_N\}
 \le\Pr_\lambda\{0\notin P_N\}
       +\sum_{\sigma\in\{-1,1\}^d}
                         (1-\lambda(\Gamma_\sigma))^N.
\end{equation}
This is a union bound, with no independence assumption on the
patch-hit events.

\begin{lemma}[Fixed cores and full support]\label{lp:sample:lem:core}
Let $M$ be a convex body and let $\lambda$ be a probability measure
with full topological support on $\partial M$. For every fixed $\delta>0$,
\[
 \Pr\{d_H(P_N^\lambda,M)>\delta\}\le Ce^{-cN}.
\]
Here $c,C$ may depend on $M,\lambda,\delta$.
If $0\in\operatorname{int}M$, then for each fixed $0<\tau<1$,
\begin{equation}\label{lp:sample:eq:core}
 \Pr\{(1-\tau)M\not\subset P_N^\lambda\}\le Ce^{-cN}.
\end{equation}
The constants in this bound may depend on $M,\lambda,\tau$.
In particular $\Pr\{0\notin P_N^\lambda\}\le Ce^{-cN}$.
\end{lemma}

\begin{proof}
Choose a finite $\delta/4$-net $z_1,\ldots,z_m$ of $\partial M$.
Its convex hull is within $\delta/4$ of $M$, since
$M=\conv(\partial M)$. Each neighborhood
$\partial M\cap B(z_j,\delta/4)$ has positive probability. If every
one is hit, selecting one sampled point from each gives a polytope
within $\delta/2$ of $M$ and contained in $P_N^\lambda\subset M$.
The probability of failure is at most
$\sum_j(1-\lambda(B(z_j,\delta/4)\cap\partial M))^N$.
This proves the first assertion. If $rB_2^n\subset M$, a Hausdorff
error at most $\tau r$ implies
\[
 h_{P_N}(u)\ge h_M(u)-\tau r\ge(1-\tau)h_M(u)
 \quad(u\in\Sph^{n-1}),
\]
which proves \eqref{lp:sample:eq:core}.
\end{proof}

Both laws in Theorem~\ref{lp:sample:thm:all-p} have full support. This is
immediate for a positive continuous density. For $\alpha_p$, every
relatively open boundary set meets $\mathcal U_p$ in a nonempty
relatively open set, where the density is continuous and positive.

\paragraph{Patch masses and integrable radial domination}

First suppose $\varphi$ is strictly positive and continuous on the
whole boundary. Its minimum is positive, so Lemma~\ref{lp:sample:lem:graph}
gives
\begin{equation}\label{lp:sample:eq:positive-patch-mass}
 (\varphi\dd S)(\Gamma_\sigma)
 \ge c\prod_{i=1}^d s_i
 =c t^{d/2}\prod_{i=1}^d(r_i+\varepsilon)^{(2-p)/2}.
\end{equation}
For $p\ge2$ this is at least $ct^{d/2}$, because
$r_i+\varepsilon\le2$. For $1<p<2$ and $x\in\mathcal U_p$, it is
at least $c(t/M_\varphi(x))^{d/2}$, where
\begin{equation}\label{lp:sample:eq:positive-majorant}
 M_\varphi(x)=\prod_{i=1}^d|x_i|^{(p-2)/d}.
\end{equation}
For $p\ge2$ set $M_\varphi=1$.

The affine law requires control of the coordinate factors in its
density. Recall the exponent
\[
 a_p=\frac{p-2}{n+1}
\]
from Proposition~\ref{lp:prop:affine}.
On all sufficiently small graph charts, the distinguished coordinate
of $X_x(u)$ stays bounded away from zero. Formula
\eqref{lp:eq:geometry}, the bounds on $D_p$, and the graph Jacobian
therefore give, almost everywhere,
\begin{equation}\label{lp:sample:eq:weighted-density}
 \dd\alpha_p(X_x(u))\asymp
 \prod_{i=1}^d|(1-\lambda_x(u))x_i+u_i|^{a_p}\dd u.
\end{equation}
All constants here are uniform in $x,t$.

If $a_p<0$, the bound
$|(1-\lambda_x(u))x_i+u_i|\le C(r_i+s_i)$ immediately yields
\begin{equation}\label{lp:sample:eq:affine-mass-first}
 \alpha_p(\Gamma_\sigma)
 \ge c\prod_{i=1}^d s_i(r_i+s_i)^{a_p}.
\end{equation}
The coordinate-zero sets have surface measure zero, so their assigned
density values do not affect this argument. When $a_p=0$, the same
inequality follows directly.

For $a_p>0$, cancellation between $x_i$ and $u_i$ must be excluded on
a definite part of each interval. For every signed interval
$\sigma_i[s_i/2,s_i]$, choose a subinterval $I_i$ of length at least
$c s_i$ such that
\begin{equation}\label{lp:sample:eq:subinterval}
 |x_i+u_i|\ge c(r_i+s_i)\quad(u_i\in I_i).
\end{equation}
If $r_i\ge2s_i$, the whole interval works. If $r_i<2s_i$, remove
the interval of radius $s_i/16$ about $-x_i$; one remaining component
has length at least $3s_i/16$, and a subinterval of length $s_i/8$
satisfies \eqref{lp:sample:eq:subinterval}, with a fixed smaller constant.
These choices are coordinatewise and preserve the original signs.
Moreover, uniformly over the entire box,
\begin{equation}\label{lp:sample:eq:radial-cancellation}
 \frac{\lambda_x(u)r_i}{s_i}
 \le\frac{\sqrt t}{4\eta}
       r_i(r_i+\varepsilon)^{(p-2)/2}
 \le C(p)\frac{\sqrt t}{\eta}.
\end{equation}
After shrinking the fixed $t_0$, the radial perturbation
$\lambda_x(u)x_i$ is less than half the lower bound in
\eqref{lp:sample:eq:subinterval}, simultaneously on the product subbox
$\prod I_i$. Integrating \eqref{lp:sample:eq:weighted-density} over that
subbox proves \eqref{lp:sample:eq:affine-mass-first} for $a_p>0$ as well.
The dependence of $\lambda_x$ on all the coordinates causes no
problem because \eqref{lp:sample:eq:radial-cancellation} is uniform on the
whole box.

With $\eta$ now fixed, \eqref{lp:sample:eq:eta-comparison} and
\eqref{lp:sample:eq:scales} transform \eqref{lp:sample:eq:affine-mass-first} into
\begin{equation}\label{lp:sample:eq:affine-patch-mass}
 \alpha_p(\Gamma_\sigma)
 \ge c t^{d/2}\prod_{i=1}^d(r_i+\varepsilon)^{-a_p d/2},
 \qquad \frac{2-p}{2}+a_p=-\frac{a_p d}{2}.
\end{equation}
For $p\ge2$ this is at least $ct^{d/2}$. For $1<p<2$ and
$x\in\mathcal U_p$, it is at least
$c(t/M_\alpha(x))^{d/2}$, where
\begin{equation}\label{lp:sample:eq:affine-majorant}
 M_\alpha(x)=\prod_{i=1}^d|x_i|^{(p-2)/(n+1)}.
\end{equation}
For $p\ge2$ set $M_\alpha=1$.

Make the signed-permutation charts into a measurable partition, for
example by choosing the smallest index attaining the maximum absolute
coordinate and then its sign. This defines the relevant function
$M$ by \eqref{lp:sample:eq:positive-majorant} or \eqref{lp:sample:eq:affine-majorant} on
$\mathcal U_p$. On each chart, ordinary projection onto the other
$d$ coordinates has inverse surface Jacobian
$\sqrt{1+\sum_i\beta_i^2}\le\sqrt n$. The powers in $M$ are
greater than $-1$: they are $(p-2)/d$ or $(p-2)/(n+1)$ when
$1<p<2$. Integration over $[-1,1]^d$ consequently gives
\begin{equation}\label{lp:sample:eq:majorant-integrable}
 M\ge1\quad\text{almost everywhere},\qquad
 \int_{\partial K}M\dd S<\infty.
\end{equation}

Combining \eqref{lp:sample:eq:empty-patches}, Lemma~\ref{lp:sample:lem:core}, and the
two mass estimates yields, for either law and for
$x\in\mathcal U_p$,
\begin{equation}\label{lp:sample:eq:probability-bound}
 \Pr\{(1-t)x\notin P_N\}
 \le Ce^{-cN}+C\exp\left[-cN\left(\frac{t}{M(x)}\right)^{d/2}\right]
 \quad(0<t<t_0).
\end{equation}
For $t\ge t_0$, Lemma~\ref{lp:sample:lem:core} with the fixed inner core
$(1-t_0)K$ bounds the same probability by $Ce^{-cN}$.

The radial change of variables $y=(1-t)x$, $x\in\partial K$,
has volume element $(1-t)^d h(x)\dd t\dd S(x)$. Fubini's theorem
therefore gives the exact identity
\begin{equation}\label{lp:sample:eq:radial-fubini}
 V_{n,p}-\mathbb E|P_N|
 =\int_{\partial K}h(x)\int_0^1(1-t)^d
       \Pr\{(1-t)x\notin P_N\}\dd t\dd S(x).
\end{equation}
This identity does not require the random hull to contain the origin;
it integrates the missing-volume indicator over all radial points.
Since
\[
 \int_0^\infty
       e^{-cN(t/M)^{d/2}}\dd t
 =M N^{-2/d}\int_0^\infty e^{-cu^{d/2}}\dd u,
\]
the bounds above imply the uniform integrable domination
\begin{equation}\label{lp:sample:eq:domination}
 N^{2/d}h(x)\int_0^1(1-t)^d
       \Pr\{(1-t)x\notin P_N\}\dd t
 \le C M(x).
\end{equation}
The exponentially small terms are absorbed using $M\ge1$ and the
boundedness of $N^{2/d}e^{-cN}$ for $N\ge1$.

\paragraph{Local comparison and identification of the constant}

The remaining issue is to identify the pointwise radial limit on
$\mathcal U_p$. We retain the hypotheses of the classical local
calculation by passing to a body that is globally $C^2_+$.

\begin{lemma}[Exponential locality]\label{lp:sample:lem:locality}
Let $K,L$ be strictly convex $C^1$ bodies that agree in a neighborhood
of a common boundary point $x$. Let $W$ be a smaller common open
boundary patch containing $x$. Suppose probability measures $\mu$
on $\partial K$ and $\lambda$ on $\partial L$ have full support and
identical restrictions to $W$. Then there are $\delta,c,C>0$,
depending on $K,L,\mu,\lambda,W$, such that
\begin{equation}\label{lp:sample:eq:locality}
 \sup_{\lVert y-x\rVert_2<\delta}
 \left|\Pr_\mu\{y\notin P_N^\mu\}
             -\Pr_\lambda\{y\notin P_N^\lambda\}\right|
 \le Ce^{-cN}.
\end{equation}
\end{lemma}

\begin{proof}
Take $W$ to be the common boundary intersected with a sufficiently
small open Euclidean ball about $x$. Write
$m=\mu(W)=\lambda(W)\in(0,1)$. Couple each pair of samples by
using, with probability $m$, one identical point with the common
conditional law on $W$; otherwise use the two respective conditional
laws on the complements. Use independent choices for successive
indices. Both marginal sequences are iid, and their clouds in $W$
agree exactly.

Let $\mathbf n$ be the common outer normal at $x$. Strict convexity and
compactness give
\[
 a=\min_{M\in\{K,L\}}
       \min_{z\in\partial M\setminus W}\langle x-z,\mathbf n\rangle>0.
\]
Choose a small spherical neighborhood $V$ of $\mathbf n$ so that
$\langle x-z,u\rangle\ge3a/4$ for $u\in V$ and all such $z$.
If $\lVert y-x\rVert_2<a/4$, every sampled point outside $W$ then has
strictly smaller $u$-coordinate than $y$, for every $u\in V$.
The truth of the support inequality
$h_{P_N}(u)\ge\langle y,u\rangle$ is thus determined entirely by
the common cloud in $W$, for both hulls.

In the remaining directions, the uniqueness of the outer normal at
$x$ implies
\[
 b=\min_{M\in\{K,L\}}
       \min_{u\in\Sph^{n-1}\setminus V}
       \bigl(h_M(u)-\langle x,u\rangle\bigr)>0.
\]
If both hulls are within Hausdorff distance $b/4$ of their bodies,
and $\lVert y-x\rVert_2<b/4$, then for $u\notin V$,
\[
 h_{P_N}(u)-\langle y,u\rangle
 \ge h_M(u)-\langle x,u\rangle-b/4-\lVert y-x\rVert_2\ge b/2.
\]
On this event all the remaining support inequalities hold strictly
for both hulls. Since membership in a closed convex set is equivalent
to all its support inequalities, the two membership indicators agree
simultaneously near $x$. Lemma~\ref{lp:sample:lem:core} bounds the exceptional
probability by $Ce^{-cN}$, proving \eqref{lp:sample:eq:locality}.
\end{proof}

We next give the smooth comparison body explicitly. Fix
$x\in\mathcal U_p$, choose an even integer
$k>\max\{p-2,0\}$, and set
\[
 A_k=1-\frac{p-2}{k},\qquad
 B_k=\frac{(p-2)(k+1)}{k},\qquad
 C_k=\frac{(p-2)(p-k-2)}{2(k+2)}.
\]
For a small $\epsilon>0$, define
\begin{equation}\label{lp:sample:eq:smoothing}
 f_\epsilon(r)=
 \begin{cases}
 C_k\epsilon^p+\dfrac{pA_k}{2}\epsilon^{p-2}r^2
  +\dfrac{pB_k}{(k+1)(k+2)}\epsilon^{p-k-2}r^{k+2},
       & |r|\le\epsilon,\\[3pt]
 |r|^p,& |r|\ge\epsilon.
 \end{cases}
\end{equation}
This is even and $C^2$. Indeed,
\[
 A_k+\frac{B_k}{k+1}=1,\qquad A_k+B_k=p-1
\]
give matching first and second derivatives at $\epsilon$, while
$C_k$ matches the value; evenness handles $-\epsilon$.
On the inner interval,
\[
 f_\epsilon''(r)=p\epsilon^{p-2}
             \bigl(A_k+B_k(r/\epsilon)^k\bigr)>0.
\]
For $p\ge2$ the factor in parentheses is at least $A_k>0$; for
$1<p<2$ it is at least $A_k+B_k=p-1>0$. Hence
\begin{equation}\label{lp:sample:eq:comparison-body}
 L_\epsilon=\left\{y\in\R^n:
                         \sum_i f_\epsilon(y_i)\le1\right\}
\end{equation}
is a bounded $C^2_+$ strictly convex body containing the origin when
$\epsilon$ is sufficiently small. Its defining Hessian is positive
definite, and its gradient vanishes only at the origin. Taking also
$\epsilon<\frac12\min_i|x_i|$ makes $L_\epsilon$ agree exactly
with $K$ in a neighborhood of $x$.

Let $\varphi$ denote either density under consideration, restricted
to a common patch near $x$; it is continuous and strictly positive
there. Choose common patches $W\Subset U$ with original sampling
mass of $U$ less than one. Let $\chi$ be a continuous cutoff on
$\partial L_\epsilon$, with $0\le\chi\le1$, equal to one on $W$
and supported in $U$. Extend $\chi\varphi$ by zero outside $U$.
Writing
\[
 a_0=\int_{\partial L_\epsilon}\chi\varphi\dd S<1,
 \qquad b_0=\int_{\partial L_\epsilon}(1-\chi)\dd S>0,
\]
the function
\begin{equation}\label{lp:sample:eq:density-extension}
 \psi=\chi\varphi+\frac{1-a_0}{b_0}(1-\chi)
\end{equation}
is a continuous strictly positive probability density on the entire
comparison boundary, and agrees with $\varphi$ on $W$.

For a globally $C^2_+$ body $L$ containing the origin and a strictly
positive continuous surface density $\psi$, the classical
\emph{pointwise} radial calculation is
\begin{equation}\label{lp:sample:eq:classical-local}
 \lim_{N\to\infty}N^{2/d}\langle x,\mathbf n(x)\rangle
 \int_0^{N^{-1/d}}
       \Pr\{(1-t)x\notin P_N^{\psi\dd S}\}\dd t
 =c_n\kappa_L(x)^{1/d}\psi(x)^{-2/d}.
\end{equation}
Precisely, this is the radial quantity in
\cite[equation~(2.13), Lemma~3.2 and Section~4]{BoroFodorHug2013},
in the volume case, with projection space equal to the full ambient
space. Their cap reparametrization and comparison with the ball
give the constant $c_n$ in \eqref{eq:classical-random}. We use this pointwise
calculation, rather than infer it from a total-volume asymptotic.

Apply \eqref{lp:sample:eq:classical-local} to $L_\epsilon,\psi$.
For all sufficiently large $N$, the ray piece
$0\le t\le N^{-1/d}$ lies in the fixed neighborhood of
Lemma~\ref{lp:sample:lem:locality}. The difference of the two scaled radial
integrals is at most $C h(x)N^{1/d}e^{-cN}$ and therefore tends
to zero. Curvature, normal, support factor and sampling density
agree at $x$, so \eqref{lp:sample:eq:classical-local} holds for the original
law on $K$ at this $x$. Multiplication by $(1-t)^d$ changes no limit:
the difference is at most $dN^{-1/d}$ times the bounded unweighted
scaled integral.

Finally, $M(x)$ is finite at this fixed point. Estimate
\eqref{lp:sample:eq:probability-bound} makes the scaled integral over
$N^{-1/d}\le t\le t_0$ tend to zero, since the substitution
$u=N^{2/d}t/M(x)$ bounds it by a constant times
\[
 M(x)\int_{N^{1/d}/M(x)}^\infty e^{-cu^{d/2}}\dd u+o(1).
\]
The integral over $t\ge t_0$ tends to zero by the fixed-core
estimate. We have therefore proved, for every $x\in\mathcal U_p$,
\begin{equation}\label{lp:sample:eq:full-local-limit}
 \lim_{N\to\infty}N^{2/d}h(x)\int_0^1(1-t)^d
       \Pr\{(1-t)x\notin P_N\}\dd t
 =c_n\kappa_p(x)^{1/d}\varphi(x)^{-2/d}.
\end{equation}

\begin{proof}[Proof of Theorem~\ref{lp:sample:thm:all-p}]
Insert \eqref{lp:sample:eq:full-local-limit} into \eqref{lp:sample:eq:radial-fubini}.
The integrable bound \eqref{lp:sample:eq:domination} and
\eqref{lp:sample:eq:majorant-integrable} justify dominated convergence; the
omitted coordinate strata have surface measure zero. This proves
\eqref{lp:sample:eq:positive-asymptotic}, and proves the same integral formula
for the actual law $\alpha_p$. For that law, its integrand simplifies
on $\mathcal U_p$ to
\[
 \kappa_p^{1/d}\left(\frac{\kappa_p^{1/(n+1)}}{A_p}\right)^{-2/d}
 =A_p^{2/d}\kappa_p^{1/(n+1)}.
\]
Integration gives $A_p^{1+2/d}=A_p^\gamma$, proving
\eqref{lp:sample:eq:affine-asymptotic}.
\end{proof}

\begin{theorem}[Equilibrium approximation and its optimal coefficient]
\label{lp:thm:random}
Let $n\ge3$ and $1<p<\infty$. For equilibrium samples,
\begin{equation}\label{lp:eq:random-volume}
 V_{n,p}-\mathbb E|P_N^{\mu_p}|
 \sim c_n A_p^\gamma\mathscr R_p\,N^{-2/(n-1)}.
\end{equation}
The actual affine-area sampling law has leading coefficient
$c_nA_p^\gamma$, and
\begin{equation}\label{lp:sample:eq:literal-ratio}
 \lim_{N\to\infty}
 \frac{V_{n,p}-\mathbb E|P_N^{\mu_p}|}
      {V_{n,p}-\mathbb E|P_N^{\alpha_p}|}
 =\mathscr R_p.
\end{equation}
Moreover, $c_nA_p^\gamma$ is the infimum of the leading coefficients
over all strictly positive continuous surface probability densities
on $\partial B_p^n$. This infimum is attained in that class exactly
when $p=2$. Thus $\mathscr R_p>1$ for every $p\ne2$ is both a strict
penalty relative to that optimal infimum and the literal asymptotic
ratio to sampling from $\alpha_p$.
\end{theorem}

\begin{proof}
By Lemma~\ref{lp:lem:flux}, the equilibrium surface density
$\varphi_p=q_p/C_p$ is continuous and strictly positive. Apply
Theorem~\ref{lp:sample:thm:all-p}(i) and the coefficient identity
\eqref{lp:eq:coefficient-functional} to obtain
\eqref{lp:eq:random-volume}. Part (ii) gives the affine-area
coefficient and \eqref{lp:sample:eq:literal-ratio}. Finiteness and
the strict equality case for $\mathscr R_p$ are precisely
Proposition~\ref{lp:prop:penalty}, using
Theorem~\ref{lp:thm:rigidity}.

For the optimal infimum, put
\[
 a(x)=\frac{\kappa_p(x)^{1/(n+1)}}{A_p}
 \quad(x\in\mathcal U_p),\qquad
 I(\varphi)=\int_{\partial B_p^n}
                \kappa_p^{1/d}\varphi^{-2/d}\dd S.
\]
Jensen's inequality with respect to $\varphi\dd S$ gives
\[
 I(\varphi)=A_p^\gamma
       \int(a/\varphi)^\gamma\varphi\dd S\ge A_p^\gamma,
\]
with equality exactly when $\varphi=a$ almost everywhere.
For $p>2$, $a$ extends continuously by zero to the coordinate
strata. The positive continuous densities
\[
 a_\varepsilon=\frac{a+\varepsilon}
 {1+\varepsilon|\partial B_p^n|}
\]
satisfy
\[
 I(a_\varepsilon)=A_p^\gamma
 (1+\varepsilon|\partial B_p^n|)^{\gamma-1}
 \int a^\gamma(a+\varepsilon)^{1-\gamma}\dd S
 \longrightarrow A_p^\gamma.
\]
Indeed, the integrand is bounded by $a$ and converges to $a$ almost
everywhere.

For $1<p<2$, the density $a$ is bounded below by a positive constant
on $\mathcal U_p$ and tends to infinity on approach to every
coordinate stratum, by \eqref{lp:eq:geometry}. For $m\ge1$, let
$b_m=\min\{a,m\}$ on $\mathcal U_p$ and extend $b_m$ by the value
$m$ on the coordinate strata. Then $b_m$ is strictly positive and
continuous, with a lower bound independent of $m\ge1$. Write
$Z_m=\int b_m\dd S$ and $\varphi_m=b_m/Z_m$. Monotone convergence
gives $Z_m\to1$. The chart calculation leading to
\eqref{lp:sample:eq:majorant-integrable}, with exponent
$(p-2)/d>-1$, also gives $\int a^\gamma\dd S<\infty$. Hence
\[
 I(\varphi_m)=A_p^\gamma Z_m^{\gamma-1}
       \int a^\gamma b_m^{1-\gamma}\dd S
 \longrightarrow A_p^\gamma,
\]
by dominated convergence: the integrand tends to $a$ and is bounded
by a constant times $a^\gamma$. At $p=2$, the constant density $a$
already belongs to the admissible class and attains the infimum.
For $p\ne2$, the equality condition cannot hold for a strictly
positive continuous $\varphi$, because $a$ tends to zero or infinity
at the coordinate strata. This proves the claimed attainment statement.
\end{proof}

Under the uniform dilation from $B_p^n$ to the volume-one isotropic
ball $\mathbb D_p^n=V_{n,p}^{-1/n}B_p^n$, both $\mu_p$ and
$\alpha_p$ are transported to their corresponding probabilities.
All missing volumes are multiplied by $V_{n,p}^{-1}$. Thus the
leading coefficients on $\mathbb D_p^n$ are exactly
\[
 \frac{c_nA_p^\gamma\mathscr R_p}{V_{n,p}}
 \quad\text{and}\quad
 \frac{c_nA_p^\gamma}{V_{n,p}},
\]
respectively, and their asymptotic ratio remains $\mathscr R_p$.

\begin{remark}[Sampling hypotheses]
\label{lp:rem:random-scope}
Theorem~\ref{lp:sample:thm:all-p} supplies the boundary-random-polytope
interpretation for every fixed $1<p<\infty$. For $1<p<2$, an inner
ball cannot be tangent at an axis point: the boundary recession has
order $\lVert z\rVert_2^p$, whereas a tangent inner ball has quadratic
recession. The proof therefore uses the integrable estimate
\eqref{lp:sample:eq:domination} instead of imposing a uniform inner
rolling ball. For the actual affine-area law, the weighted patch
estimate handles the density that vanishes for $p>2$ and is unbounded
near coordinate strata for $1<p<2$.

All limits are for fixed $n,p$ and fixed sampling law. The endpoints
$p=1,\infty$ are excluded, and no uniformity at those endpoints or
uniform finite-sample error estimate is asserted. The regularizations
used in the infimum proof identify an infimum within the positive
continuous class; the asymptotic for $\alpha_p$ itself was proved
directly and does not rely on an interchange of limits.
\end{remark}

\subsection{Regularity at \texorpdfstring{$p=2$}{p=2}}
\label{subsec:lp-near2-regularity}

The radial function on the Euclidean sphere is
\[
 \rho_p(\theta)=\left(\sum_i|\theta_i|^p\right)^{-1/p}.
\]
Although $\rho_p\to1$ uniformly as $p\to2$, this is not convergence
in the $C^{2,\alpha}$ topology required by
Theorem~\ref{thm:coercivity}. Indeed, along
$\theta(s)=(\sqrt{1-s^2},s,0,\ldots,0)$, one has
\[
 \rho_p(\theta(s))
 =1+\frac{s^2}{2}-\frac{|s|^p}{p}
   +O(s^4+|s|^{p+2}+|s|^{2p})
 \quad(s\to0).
\]
For $1<p<2$ the second derivative is unbounded at zero. For $p>2$
the second derivative at zero is exactly one, whereas for $p=2$
the radial function is constant. Thus the $C^2$ discrepancy does
not tend to zero even from above.

The first radial derivative with respect to $p$ does exist in
weaker spaces and equals
\[
 H(\theta):=\left.\frac{\partial\rho_p(\theta)}{\partial p}
                       \right|_{p=2}
 =-\frac12\sum_{i=1}^n\theta_i^2\log|\theta_i|,
 \qquad 0\log0:=0.
\]
It belongs to $C^{1,\beta}$ for every $\beta<1$ and to $H^2$,
but not to $C^2$. The logarithmic singularities of its second
derivatives are square integrable across the coordinate sections.
Consequently, inserting $H$ into Corollary~\ref{thm:spectral-approx},
whose hypothesis is $C^{2,\alpha}$ regularity, does not by itself
prove an $\ell_p$ asymptotic. The following proposition supplies the required weak-regularity
argument.

\subsection{A two-sided expansion at the Euclidean ball}
\label{lp:subsec:near-two}

The lack of $C^2$ convergence of $B_p^n$ as $p\to2$ does not prevent
an expansion of the approximation integral. The flux can be varied
in $C^{1,\beta}$ coordinates, while the explicit affine-area formula
can be differentiated in $L^3$. This separates the two regularity
issues that a substitution into the smooth local theorem would hide.

The following lemma isolates the capacitary flux calculation for
general radial paths. The subsequent affine-area calculation uses
the explicit formula for the $\ell_p$ family.

\begin{lemma}[Capacitary flux expansion under radial perturbations]
\label{lem:flux-c1beta-variation}
Fix $0<\beta<1$. Let $K_\varepsilon$, $|\varepsilon|<\varepsilon_0$,
be convex bodies containing the origin in their interiors, with
$K_0=B_2^n$, whose radial functions satisfy
\[
 \rho_\varepsilon
 =1+\varepsilon H
     +O_{C^{1,\beta}(\Sph^{n-1})}(\varepsilon^2),
 \qquad H\in C^{1,\beta}(\Sph^{n-1}).
\]
For the radial parametrization
\[
 X_\varepsilon\colon\Sph^{n-1}\longrightarrow\partial K_\varepsilon,
 \qquad
 \theta\longmapsto\rho_\varepsilon(\theta)\theta,
\]
write $\widetilde q_\varepsilon
=q_{K_\varepsilon}\circ X_\varepsilon$ for the physical capacitary
flux pulled back to the sphere. Let
\[
 \Lambda\colon C^{1,\beta}(\Sph^{n-1})
       \longrightarrow C^{0,\beta}(\Sph^{n-1})
\]
be the positive exterior Dirichlet-to-Neumann map on the unit sphere;
thus $\Lambda Y_k=(k+n-2)Y_k$ for a degree-$k$ spherical harmonic.
Then, as $\varepsilon\to0$,
\begin{equation}\label{lp:eq:holder-flux-expansion}
 \widetilde q_\varepsilon
  =(n-2)\bigl[1+\varepsilon(\Lambda-(n-1)I)H\bigr]
          +O_{C^{0,\beta}}(\varepsilon^2).
\end{equation}
In particular, the flux stays uniformly positive for sufficiently
small $|\varepsilon|$. The remainder constant may depend on
$n$, $\beta$, $\|H\|_{C^{1,\beta}}$, and the bound for the quadratic
remainder in the radial expansion.
\end{lemma}

\begin{proof}
We work on
$\Omega=\mathbb R^n\setminus\overline{B_2^n}$, choose a smooth cutoff
$\chi$ which equals one near $r=1$ and vanishes for $r\ge2$, and set
\[
 \Phi_\varepsilon(r\theta)
  =\bigl(r+\chi(r)(\rho_\varepsilon(\theta)-1)\bigr)\theta.
\]
For small $\varepsilon$ this is a $C^{1,\beta}$ diffeomorphism onto
the exterior of $K_\varepsilon$. The pulled-back potential
$u_\varepsilon=U_{K_\varepsilon}\circ\Phi_\varepsilon$ satisfies
\[
 \operatorname{div}(A_\varepsilon\nabla u_\varepsilon)=0,
 \qquad
 A_\varepsilon
 =\det D\Phi_\varepsilon\,(D\Phi_\varepsilon)^{-1}
                          (D\Phi_\varepsilon)^{-T}
 =I+\varepsilon A_1+O_{C^{0,\beta}}(\varepsilon^2).
\]
The coefficient perturbation is supported in the fixed collar
$1\le r\le2$.

Here is the fixed-domain estimate needed for this expansion.
If $F\in C^{0,\beta}(\overline\Omega;\mathbb R^n)$ is supported in
that collar, the decaying zero-Dirichlet solution
$\mathcal G_\Omega F$ of $\Delta v=\operatorname{div}F$ obeys
\begin{equation}\label{lp:eq:fixed-holder-inverse}
 \|\mathcal G_\Omega F\|_{C^{1,\beta}(1\le\lVert x\rVert_2\le3)}
       +\|\nabla\mathcal G_\Omega F\|_{L^2(\Omega)}
       \le C\|F\|_{C^{0,\beta}}.
\end{equation}
We give the construction of this inverse on the unbounded domain.
Extend $F$ across the unit sphere to a compactly supported field
$\widetilde F\in C^{0,\beta}(\R^n;\R^n)$, with support in a fixed
ball and norm bounded by $C\|F\|_{C^{0,\beta}}$. With our convention
$-\Delta\Gamma_n=\delta_0$, put
\[
 w=-\sum_{i=1}^n\partial_i\Gamma_n*\widetilde F_i.
\]
Then $\Delta w=\operatorname{div}\widetilde F$ in distributions.
The Newtonian divergence-potential estimate gives the local
$C^{1,\beta}$ bound. Let $P[w|_{\Sph^{n-1}}]$ be the harmonic
Poisson extension to the unit ball and set
\[
 h(r\theta)=r^{2-n}
       P[w|_{\Sph^{n-1}}](\theta/r),\qquad r>1.
\]
The Kelvin transform shows that $h$ is harmonic outside the ball,
has the same boundary trace as $w$, and decays at infinity.
The sphere's Dirichlet estimate bounds $h$ in $C^{1,\beta}$ on
the fixed collar. Thus $v=w-h$ solves the required equation,
has zero boundary trace, and belongs to $\dot H^1_0(\Omega)$.
Indeed $v=O(r^{2-n})$ and $\nabla v=O(r^{1-n})$ outside a fixed
ball, so cutoff approximation at infinity is valid. Testing its
weak equation with $v$ gives
\[
 \|\nabla v\|_2^2=\int_\Omega F\cdot\nabla v
 \le\|F\|_2\|\nabla v\|_2.
\]
The support condition controls $\|F\|_2$ by its H\"older norm.
The same energy identity proves uniqueness in $\dot H^1_0$.
This constructs $\mathcal G_\Omega$ and proves the stated bound.
The local regularity estimates used here are the
divergence-form estimates of
\cite[\S8.11, Theorems~8.33--8.34 and Corollaries~8.35--8.36]
{GilbargTrudinger}; the decay and energy assertions have been
verified explicitly on the exterior domain.

With $u_0=r^{2-n}$ and $z_\varepsilon=u_\varepsilon-u_0$, the exact
equation is
\[
 z_\varepsilon
  =-\mathcal G_\Omega\bigl[(A_\varepsilon-I)
                       (\nabla u_0+\nabla z_\varepsilon)\bigr].
\]
Use the Banach space of functions in $\dot H^1_0(\Omega)$ that are
$C^{1,\beta}$ on $1\le\lVert x\rVert_2\le3$, with the sum of the two norms in
\eqref{lp:eq:fixed-holder-inverse}; here $\dot H^1_0$ is the
completion of $C_c^\infty(\Omega)$ in the gradient norm.
The operator multiplying $\nabla z_\varepsilon$ has norm
$O(|\varepsilon|)$ on this space. Its Neumann series therefore gives
\[
 z_\varepsilon=\varepsilon z_1
                 +O_{C^{1,\beta}(1\le\lVert x\rVert_2\le3)}(\varepsilon^2).
\]
This also constructs the transformed capacitary solution; uniqueness
for differences in $\dot H^1_0(\Omega)$ identifies it with the original
one.

To justify the Eulerian step at this regularity, put
$V=\chi H\theta$. The linearized matrix is
$A_1=(\operatorname{div}V)I-DV-DV^T$, and, since $\Delta u_0=0$,
\[
 \operatorname{div}(A_1\nabla u_0)
 =-\Delta(V\cdot\nabla u_0)
\]
in distributions. This identity follows by expanding derivatives for
smooth $V$ and then approximating in $C^1$; no pointwise second
derivative of $V$ is needed. The equation for $z_1$ therefore shows
that the Eulerian derivative $z_1-\chi H\partial_r u_0$ is harmonic in
$\Omega$, has boundary value $(n-2)H$, and decays at infinity.
Consequently
\[
 -\partial_rz_1(1,\cdot)
      =(n-2)(\Lambda-(n-1)I)H.
\]
Since $\chi'=0$ at $r=1$, the physical flux pulled to the sphere is
\[
 \widetilde q_\varepsilon
   =-\partial_ru_\varepsilon(1,\cdot)
      \left(1+
       \frac{\lVert \nabla\rho_\varepsilon\rVert_2^2}{\rho_\varepsilon^2}
      \right)^{1/2}.
\]
The last factor has zero linear term, which proves
\eqref{lp:eq:holder-flux-expansion}. The uniform positivity follows
from the constant term $n-2>0$.
\end{proof}

We now specialize to the $\ell_p$ family. Let $\sigma$ be probability
surface measure on $\mathbb S^{n-1}$ and write $H_k$ for the
degree-$k$ spherical-harmonic component of
\begin{equation}\label{lp:eq:H-direction}
 H(\theta)=-\frac12\sum_{i=1}^n\theta_i^2\log|\theta_i|,
 \qquad 0\log0:=0.
\end{equation}
As above, $H\in H^2(\mathbb S^{n-1})\cap C^{1,\beta}(\mathbb S^{n-1})$
for every $\beta<1$.

\begin{proposition}[Quadratic approximation penalty near $p=2$]
\label{lp:prop:quadratic-penalty}
For each fixed $n\ge3$, there exists $\varepsilon_n>0$ such that,
for $|p-2|<\varepsilon_n$,
\begin{equation}\label{lp:eq:quadratic-penalty}
 \mathscr R_p-1
   =A_n(p-2)^2+O_n(|p-2|^3),
 \qquad
 A_n=\frac1{(n-1)^2(n+1)}
       \sum_{k\ge3}(k-1)^2(k-2)^2\|H_k\|_{L^2(\sigma)}^2.
\end{equation}
The coefficient is finite and satisfies the explicit lower bound
\begin{equation}\label{lp:eq:An-lower}
 A_n\ge
 \frac{3(n+6)}{2(n-1)(n+1)(n+2)^2(n+4)}>0.
\end{equation}
By Theorem~\ref{lp:thm:random}, $\mathscr R_p$ is also the limiting
ratio of the expected missing volumes under equilibrium sampling and
sampling directly from $\alpha_p$, for every $1<p<\infty$.
Consequently \eqref{lp:eq:quadratic-penalty} gives the two-sided
expansion of this actual sampling ratio at $p=2$. The limit in the
sample size is taken for each fixed $p$; no uniform finite-sample
error estimate near $p=2$ is asserted.
\end{proposition}

\begin{proof}
Put $\varepsilon=p-2$ and
\[
 \rho_\varepsilon(\theta)
   =\left(\sum_i|\theta_i|^{2+\varepsilon}\right)^{-1/(2+\varepsilon)},
 \qquad K_\varepsilon=B_{2+\varepsilon}^n.
\]
All constants in this proof may depend on $n$. Fix, for example,
$\beta=1/2$ and restrict $|\varepsilon|<1/4$.

\paragraph{1. The radial path and the capacitary flux.}
The map $\varepsilon\mapsto\rho_\varepsilon$ is twice continuously
differentiable into $C^{1,\beta}$, and
\begin{equation}\label{lp:eq:weak-radial-path}
 \rho_\varepsilon=1+\varepsilon H+O_{C^{1,\beta}}(\varepsilon^2).
\end{equation}
Here is a quantitative justification of the Banach-space regularity.
Fix $b$ with $1/2<b<3/4$ and $|\varepsilon|\le1/4$. For
$0\le j\le3$, the functions
\[
 \partial_\varepsilon^j\partial_s|s|^{2+\varepsilon}
\]
are linear combinations of
$\operatorname{sgn}(s)|s|^{1+\varepsilon}\log^\ell|s|$ with
$0\le\ell\le j$. Their derivatives away from zero are bounded by
$C_b|s|^{b-1}$ on $[-1,1]$. Integration, also across zero, gives
a uniform $C^{0,b}$ bound. The parameter mean-value formula then
shows that the first two parameter derivatives vary continuously
in $C^{0,1/2}$. The same assertion without a spatial derivative
is immediate. Composition with the smooth coordinate functions
on the sphere, followed by the smooth parameter-dependent negative power of
$\sum_i|\theta_i|^{2+\varepsilon}$, proves that
$\varepsilon\mapsto\rho_\varepsilon$ is $C^2$ into $C^{1,1/2}$.
Its quadratic Taylor remainder is therefore bounded uniformly
in that norm. For the $H^2$ statement, the second spatial
derivatives and their first two parameter derivatives are
dominated by
\[
 C|s|^{-1/4}(1+|\log|s||^2),
\]
whose square is integrable locally transverse to every coordinate
section. Dominated convergence gives the asserted $H^2$ expansion.

Lemma~\ref{lem:flux-c1beta-variation}, applied to
\eqref{lp:eq:weak-radial-path}, gives
\eqref{lp:eq:holder-flux-expansion} for
\[
 \widetilde q_\varepsilon(\theta)
   =q_{K_\varepsilon}
        \bigl(\rho_\varepsilon(\theta)\theta\bigr).
\]
In particular, this flux stays uniformly positive.

\paragraph{2. Pullback of the two probabilities.}
Write $\overline H=\int H\,d\sigma$ and let
$b_\varepsilon\,d\sigma$ be the radial pullback of $\mu_{K_\varepsilon}$.
The radial surface Jacobian is
\[
 J_\varepsilon=\rho_\varepsilon^{n-1}
   \left(1+
       \frac{\lVert \nabla\rho_\varepsilon\rVert_2^2}{\rho_\varepsilon^2}
   \right)^{1/2}
 =1+\varepsilon(n-1)H+O_{C^{0,\beta}}(\varepsilon^2).
\]
Integrating $\widetilde q_\varepsilon J_\varepsilon$ to normalize
the probability and using $\int\Lambda H\,d\sigma=(n-2)\overline H$
gives
\begin{equation}\label{lp:eq:equilibrium-probability-expansion}
 b_\varepsilon=1+\varepsilon B+O_{C^{0,\beta}}(\varepsilon^2),
 \qquad B=\Lambda H-(n-2)\overline H.
\end{equation}

Put $L(\theta)=\sum_i\log|\theta_i|$ off the coordinate sections.
The curvature formula~\eqref{lp:eq:geometry}, together with
$J_\varepsilon=\rho_\varepsilon^n/(x\cdot\mathbf n(x))$ at
$x=\rho_\varepsilon(\theta)\theta$, gives the exact
radial pullback $a_\varepsilon\,d\sigma$ of $\alpha_{K_\varepsilon}$:
\begin{equation}\label{lp:eq:affine-pullback-near2}
 a_\varepsilon
  =\frac{\rho_\varepsilon^{\,n(1+\varepsilon/(n+1))}
            \exp(\varepsilon L/(n+1))}
   {\displaystyle\int
       \rho_\varepsilon^{\,n(1+\varepsilon/(n+1))}
            \exp(\varepsilon L/(n+1))\,d\sigma}.
\end{equation}
This identity holds almost everywhere, which suffices for both
probability measures. The numerator is twice continuously
differentiable into $L^3(\sigma)$ in a neighborhood of zero.
To see this directly, its first two parameter derivatives are
bounded in absolute value by
\[
 C(1+|L|^2)\prod_i|\theta_i|^{-\varepsilon_n/(n+1)}.
\]
The cube of this bound is integrable after shrinking
$\varepsilon_n$: under $\sigma$, the vector
$(\theta_1^2,\ldots,\theta_n^2)$ has Dirichlet parameters $1/2$,
and $\prod_i|\theta_i|^{-s}$ with any fixed logarithmic factors is
integrable for $s<1$. Therefore
\begin{equation}\label{lp:eq:affine-probability-expansion}
 a_\varepsilon
  =1+\varepsilon V+O_{L^3}(\varepsilon^2),
 \quad
 V=nH+\frac{L}{n+1}
          -\int\left(nH+\frac{L}{n+1}\right)d\sigma.
\end{equation}

The radial density ratio is $r_\varepsilon=a_\varepsilon/b_\varepsilon$.
Since $b_\varepsilon$ has a uniform positive lower bound,
\begin{equation}\label{lp:eq:lp-ratio-expansion}
 r_\varepsilon=1+\varepsilon TH+O_{L^3}(\varepsilon^2).
\end{equation}
For identification of the operator, the weak Laplacian of
\eqref{lp:eq:H-direction} is
\[
 \Delta_{\mathbb S^{n-1}}H=-L-(n-1)-2nH.
\]
There are no hypersurface delta terms because $H$ is $C^1$.
Subtracting \eqref{lp:eq:equilibrium-probability-expansion} from
\eqref{lp:eq:affine-probability-expansion} now gives
\[
 T=-\Lambda+\frac{n(n-1)}{n+1}I
       -\frac{\Delta_{\mathbb S^{n-1}}}{n+1}
       -\frac2{n+1}\Pi_0,
 \qquad
 TH=\sum_{k\ge3}\frac{(k-1)(k-2)}{n+1}H_k.
\]
This is the same spectral operator as in the smooth calculation,
obtained here without its curvature-neighborhood hypothesis.

\paragraph{3. Expansion of the integral without a uniform density bound.}
For $p<2$ the ratio $r_\varepsilon$ is unbounded near coordinate
sections. Instead of a uniform Taylor expansion, use the elementary
global estimate, valid for $r\ge0$ and $1<\gamma\le2$,
\begin{equation}\label{lp:eq:global-cubic-remainder}
 \left|r^\gamma-1-\gamma(r-1)
       -\frac{\gamma(\gamma-1)}2(r-1)^2\right|
       \le C_\gamma|r-1|^3.
\end{equation}
On $|r-1|\le1/2$ this is Taylor's theorem on a fixed interval
separated from zero. On the complement it follows from
$r^\gamma\le C(1+|r-1|^2)$ and $|r-1|\ge1/2$.
Both probabilities have mass one, so
$\int(r_\varepsilon-1)b_\varepsilon\,d\sigma=0$ exactly.
Set $\gamma=(n+1)/(n-1)\in(1,2]$. Equations
\eqref{lp:eq:lp-ratio-expansion} and
\eqref{lp:eq:global-cubic-remainder} yield
\[
 \begin{split}
 \mathscr R_{2+\varepsilon}-1
 &=\int\bigl[r_\varepsilon^\gamma-1
                -\gamma(r_\varepsilon-1)\bigr]
                 b_\varepsilon\,d\sigma\\
 &=\frac{\gamma(\gamma-1)}2\varepsilon^2
                     \|TH\|_{L^2(\sigma)}^2+O_n(|\varepsilon|^3).
 \end{split}
\]
Since $\gamma(\gamma-1)/2=(n+1)/(n-1)^2$, orthogonality gives
\eqref{lp:eq:quadratic-penalty}. Similarity invariance and the scalar
covariance of $B_p^n$ show that this is also the affine-normalized
integral. Finiteness of $A_n$ follows from $H\in H^2$.

\paragraph{4. An explicit nonzero component.}
The polynomial restricted to the sphere
\[
 F_4(\theta)=\sum_i\theta_i^4-\frac3{n+2}
\]
is a degree-four spherical harmonic. Dirichlet moments and their
parameter derivatives give
\[
 \|F_4\|_{L^2(\sigma)}^2
       =\frac{24(n-1)}{(n+2)^2(n+4)(n+6)},
 \qquad
 \langle H,F_4\rangle_{L^2(\sigma)}
       =-\frac{n-1}{(n+2)^2(n+4)}.
\]
We use the Dirichlet moment formula
\[
 \int\prod_i(\theta_i^2)^{a_i}\,d\sigma
 =\frac{\Gamma(n/2)}{\Gamma(n/2+\sum_i a_i)}
            \prod_i\frac{\Gamma(1/2+a_i)}{\Gamma(1/2)}.
\]
To spell out the moment calculation, let $Y_i=\theta_i^2$,
$S=\sum_iY_i^2$, and $U=\sum_iY_i\log Y_i$. Then
$F_4=S-3/(n+2)$ and $H=-U/4$. The Dirichlet moment formula yields
\[
 \mathbb E S=\frac3{n+2},\qquad
 \mathbb E S^2=
 \frac{105+9(n-1)}{(n+2)(n+4)(n+6)},
\]
which gives the stated variance of $F_4$. If $\psi=\Gamma'/\Gamma$,
differentiating the same formula gives
\[
 \operatorname{Cov}(U,S)=
 \frac{
 15\bigl(\psi(7/2)-\psi(3/2)\bigr)
 +3(n+4)\bigl(\psi(n/2+1)-\psi(n/2+3)\bigr)
 }{(n+2)(n+4)}.
\]
Using $\psi(s+1)-\psi(s)=1/s$, this reduces to
\[
 \operatorname{Cov}(U,S)
 =\frac{4(n-1)}{(n+2)^2(n+4)}.
\]
Consequently $\langle H,F_4\rangle=-\operatorname{Cov}(U,S)/4$,
as asserted. A sign-invariant homogeneous polynomial of degree four
is a linear combination of $\sum_i x_i^4$ and
$\sum_{i<j}x_i^2x_j^2$ after imposing permutation invariance;
the harmonic condition is one nonzero linear constraint.
Thus the invariant degree-four harmonic space is one-dimensional,
which also verifies the stated projection onto $F_4$.
Consequently
\[
 H_4=-\frac{n+6}{24}F_4.
\]
Retaining the $k=4$ term in the nonnegative series for $A_n$ proves
\eqref{lp:eq:An-lower}.
\end{proof}

The expansion gives a quantitative cost of leaving the Euclidean
member of the $\ell_p$ family. Its proof handles the different
curvature behavior for $p<2$ and $p>2$. Combined with
Theorem~\ref{lp:thm:random}, it also gives
\[
 \lim_{N\to\infty}
 \frac{V_{n,p}-\mathbb E|P_N^{\mu_p}|}
      {V_{n,p}-\mathbb E|P_N^{\alpha_p}|}
 =1+A_n(p-2)^2+O_n(|p-2|^3)
 \qquad(p\to2).
\]
The $N$-limit is taken at fixed $p$. Thus the same quadratic
coefficient measures the asymptotic cost of equilibrium sampling
relative to affine-area sampling on both sides of the Euclidean
ball.

\begin{corollary}[Approximation penalty and terminal decay]
\label{lp:cor:penalty-terminal-rate}
Let $m_p$ be the minimum frozen melting density and put
\[
 F=(\Lambda-nI)H+2\overline H,\qquad
 c_{n,+}=-\min_{\mathbb S^{n-1}}F,\qquad
 c_{n,-}=\max_{\mathbb S^{n-1}}F.
\]
Both constants are strictly positive. As $\varepsilon\downarrow0$,
\begin{equation}\label{lp:eq:minimum-cusp}
 m_{2+\varepsilon}=1-c_{n,+}\varepsilon+O_n(\varepsilon^2),
 \qquad
 m_{2-\varepsilon}=1-c_{n,-}\varepsilon+O_n(\varepsilon^2).
\end{equation}
Consequently, for $p\ne2$ sufficiently close to two,
\begin{equation}\label{lp:eq:penalty-terminal-comparison}
 1-m_p\asymp_n |p-2|
            \asymp_n\sqrt{\mathscr R_p-1}.
\end{equation}
More explicitly, define the terminal volume decay rate by
\[
 r_n(p):=-\lim_{t\to\infty}\frac1t
          \log|\mathcal M_t(B_p^n)|=nm_p.
\]
The one-sided derivatives are
\[
 r'_{n,-}(2)=n c_{n,-}>0,
 \qquad r'_{n,+}(2)=-n c_{n,+}<0.
\]
These conclusions take the terminal limit at each fixed $p$;
they assert no interchange with the limit $p\to2$.
\end{corollary}

\begin{proof}
The radial pullback of cone probability has density
\[
 \frac{\rho_\varepsilon^n}{\int\rho_\varepsilon^n\,d\sigma}
   =1+n\varepsilon(H-\overline H)
                  +O_{C^0}(\varepsilon^2).
\]
Divide \eqref{lp:eq:equilibrium-probability-expansion} by this
density to obtain the uniform expansion
\[
 f_{2+\varepsilon}(\rho_\varepsilon(\theta)\theta)
    =1+\varepsilon F(\theta)+O_{C^0}(\varepsilon^2).
\]
The continuous function $F$ has spherical mean zero. Its degree-four
component is $2H_4\ne0$, so $\min F<0<\max F$. Taking minima in the
uniform expansion proves \eqref{lp:eq:minimum-cusp}, for both signs
of the parameter. The strict positivity of the two constants and
Proposition~\ref{lp:prop:quadratic-penalty} then give
\eqref{lp:eq:penalty-terminal-comparison}.
\end{proof}

\begin{remark}[Endpoint bodies]
The cube $B_\infty^n$ and cross-polytope $B_1^n$ are covered by
the global definition, the polytopal facet comparison and the volume
and logarithmic decay laws of Corollary~\ref{lp:cor:global-volume}.
Their boundaries are not $C^{1,\beta}$, so the continuous-density
argument for the smooth $\ell_p$ family does not apply directly.
Instead, the essential-support argument and the strict reflection
comparison in Subsection~\ref{lp:subsec:terminal-endpoints}
establish their exact terminal shapes and volume prefactors.
These endpoint results do not, by themselves, locate the minimizers
of the equilibrium-to-cone ratio for $1<p<\infty$, $p\ne2$.
\end{remark}
\section{Further questions}\label{sec:questions}

\paragraph{Exact global initial-speed rigidity.}
Problem~\ref{prob:global-initial} asks whether the equality of the
initial melting and floating velocities determines an ellipsoid
without a smallness hypothesis.
Theorem~\ref{thm:local} gives local uniqueness, and
Theorem~\ref{lp:thm:rigidity} classifies the $\ell_p$ family for
$1<p<\infty$. The normalized cube construction has strictly positive defects tending
to zero and does not decide this exact equality question.
Finite-time volume and snapshot rigidity use the different equality
$\mu_K=\nu_K$; terminal synchronization uses information near
asymptotic extinction. Neither supplies a classification of
$\mu_K=\alpha_K$.
The condition studied by Crasta--Fragal\`a in
\cite[Theorem~3]{CrastaFragala2024}, namely
$q_K^2\langle x,\mathbf n_K\rangle=c\kappa_K$, is also a different
equation.

\paragraph{Global stability with controlled geometry.}
Theorem~\ref{thm:initial-obstruction} rules out a modulus
$\BM(K,B_2^n)-1\le\omega(\mathscr R(K)-1)$ on the full smooth class,
even with fixed inner and outer radii and cube symmetry.
The remaining question is which additional geometric hypotheses
permit an extension of the local approximation stability theorem.
The construction degenerates in curvature, so uniform regularity and
positive curvature bounds are natural conditions to examine; a theorem
on such a class still requires control of the exact zero set.

For finite-time melting data, Theorem~\ref{thm:actual-volume-shape-modulus}
already supplies a dimension-only modulus on all convex bodies, and
Theorem~\ref{thm:snapshot-power} gives powers on the stated regular
classes. An explicit unrestricted modulus and optimal exponents on
controlled classes remain to be determined. The terminal gap gives
another rigidity test, but Proposition~\ref{prop:terminal-near-ball}
shows that it is discontinuous at the ball and cannot be bounded above
by a modulus of the initial sampling deficit. A quantitative lower
bound for that gap in terms of distance from ellipsoids is a separate
question.

\paragraph{The normalized approximation extremum.}
Theorem~\ref{thm:local-normalized-maximum} proves
$\widehat\Psi(K)\le1$ in a fixed neighborhood after isotropic
normalization. A global extremal theorem for this same functional is
not established here. The cube sequence has
$\widehat\Psi(K_k)\to0$ and therefore does not refute a global upper
bound. A finite-sample comparison uniform near ellipsoids would also
require an error estimate relative to the geometric deficit, beyond
the leading boundary-sampling asymptotic.

\paragraph{Uniform sampling estimates and terminal geometry of the $\ell_p$ family.}
The exact Dirichlet law of Proposition~\ref{lp:prop:affine} makes
affine-area sampling explicit. Theorems~\ref{lp:sample:thm:all-p}
and \ref{lp:thm:random} establish the actual missing-volume
asymptotics for affine-area and equilibrium sampling throughout
$1<p<\infty$, including the coordinate-section degeneracies.
These limits are proved for each fixed $p$. Quantitative error
estimates uniform in $p$ would be needed to compare simultaneous
limits in the sample size and the exponent, in particular near
$p=2$ or a polytopal endpoint.

For the strictly convex members $1<p<\infty$, the principal remaining
terminal question is the full minimizer classification in
Conjecture~\ref{lp:conj:axial-diagonal}; determining the associated
minimum value $m_p$ would also identify the exact exponential
volume-decay rate.

\paragraph{Asymmetry and recomputed evolution.}
The volume laws hold without central symmetry, while removing central
symmetry from the terminal floating comparison requires a replacement
for the polar-intersection-body profile. Iterating a melting step while
recomputing equilibrium probability defines a different evolving
construction. Its relation to Stefan evolution and to geometric flows
associated with floating bodies is another possible direction; it is
not part of the frozen family defined here.

\clearpage
\section*{A personal note}
\phantomsection\addcontentsline{toc}{section}{A personal note}
The origins of this research program date back to 2010. At that time
I contacted Jan Pr\"u{\ss} at the University of Halle, who generously
explained to me the state of the analytic theory of Stefan problems.
The substantial analytic background required by that approach, together
with the extent of the existing literature, initially made it difficult
for me to develop the geometric idea further. The present paper returns
to it from the viewpoint of convex geometry, with the classical theory
of floating bodies as its guide. I remain grateful to Jan Pr\"u{\ss}
for those early explanations, which have been invaluable in shaping
my understanding of the subject.

\section*{Acknowledgement}
\phantomsection\addcontentsline{toc}{section}{Acknowledgement}
The author was supported by the German Research Foundation under DFG project 516672205 \emph{Limit theorems for the volume of random projections of $\ell_p$-balls}. Part of this work was carried out during a research semester of JP at Graz University of Technology. JP gratefully acknowledges the excellent working conditions and the hospitality provided during his stay. 

\section*{Statements and Declarations}
\phantomsection\addcontentsline{toc}{section}{Statements and Declarations}

\paragraph{Use of large language models.}
OpenAI's ChatGPT was used during the development and preparation of this
work to explore research questions, develop and check mathematical
arguments, assist with literature searches, and draft a preliminary version of the
manuscript, which was revised and refined by the author, who takes
full responsibility.

\phantomsection\addcontentsline{toc}{section}{References}
\begingroup 
\small
\bibliographystyle{amsplain}
\bibliography{Melting_Bodies_isotropic}
\endgroup
\bigskip
\begin{flushleft}
{\small Chair of Functional Analysis\\
Faculty of Computer Science and Mathematics, University of Passau\\
Dr.-Hans-Kapfinger-Stra\ss e 30, 94032 Passau, Germany\\[3pt]
Corresponding author: \href{mailto:joscha.prochno@uni-passau.de}{\nolinkurl{joscha.prochno@uni-passau.de}}\\[2pt]
ORCID: \href{https://orcid.org/0000-0002-0750-2850}{0000-0002-0750-2850}}
\end{flushleft}

\end{document}